\documentclass[11pt,reqno]{amsart}
\usepackage[a4paper,textwidth=13.2cm,textheight=21cm,centering]{geometry}
\usepackage{amsmath,amssymb,amsthm}

\usepackage{booktabs}
\usepackage{array}
\usepackage{enumitem}
\usepackage{xcolor}
\usepackage{url}
\usepackage[colorlinks=true,linkcolor=blue!50!black,citecolor=blue!50!black,urlcolor=blue!50!black]{hyperref}

\setlist{itemsep=1pt,topsep=3pt}
\allowdisplaybreaks[2]

\makeatletter
\renewcommand\section{\@startsection{section}{1}{\z@}{1.2\linespacing\@plus\linespacing}{.7\linespacing}{\normalfont\large\bfseries\centering}}
\renewcommand{\@seccntformat}[1]{\@ifundefined{prefix@#1}{}{\csname prefix@#1\endcsname}\csname the#1\endcsname.\quad}
\newcommand{\prefix@section}{\S}
\makeatother

\numberwithin{equation}{section}
\theoremstyle{plain}
\newtheorem{theorem}{Theorem}[section]
\newtheorem{lemma}[theorem]{Lemma}
\newtheorem{proposition}[theorem]{Proposition}
\newtheorem{corollary}[theorem]{Corollary}
\newtheorem{conjecture}[theorem]{Conjecture}
\newtheorem*{theoremA}{Theorem A}
\newtheorem*{theoremB}{Theorem B}
\newtheorem*{theoremC}{Theorem C}
\newtheorem*{theoremD}{Theorem D}
\newtheorem*{maintheorem}{Main Theorem}
\newtheorem*{classical}{Theorem}
\theoremstyle{definition}
\newtheorem{remark}[theorem]{Remark}

\newcommand{\proofof}[1]{\upshape\bfseries Proof of #1}

\newcommand{\Z}{\mathbb{Z}}
\newcommand{\R}{\mathbb{R}}
\newcommand{\re}{\operatorname{Re}}
\newcommand{\im}{\operatorname{Im}}
\newcommand{\erf}{\operatorname{erf}}
\newcommand{\erfc}{\operatorname{erfc}}
\newcommand{\coef}[1]{[Q^{#1}]}
\newcommand{\Pabs}{P^{\mathrm{abs}}}
\newcommand{\Es}{E^{*}}
\newcommand{\doi}[1]{doi:\href{https://doi.org/#1}{\nolinkurl{#1}}}
\newcommand{\smat}[1]{\left(\begin{smallmatrix}#1\end{smallmatrix}\right)}
\begin{document}

\title[The modulus-7 Borwein conjecture]{The modulus-7 Borwein conjecture}
\author{Alexander Dorokhin}

\begin{abstract}
Let $P_n(q)=(q;q)_{7n}/(q^7;q^7)_n=\sum_da_d(n)q^d$. Wang and Krattenthaler conjectured that the sign of $a_d(n)$ is governed by $d\bmod 7$, with a single sign change in the residue class $5$. We prove this conjecture for $n=1$ and for all $n\ge4$, and we show that it fails for $n=2,3$. Near the ends of $P_n$, for $d\le\Lambda(n)=\max\{21n+2,\lfloor\frac45n^2/(\log n)^2\rfloor\}$, we use Ramanujan's $7$-dissection of the Euler product, Andrews' description of the same dissection by modulus-$21$ Rogers--Ramanujan--Gordon products, an expansion of $P_n$ by the number of parts beyond $7n$ and an explicit circle-method estimate. This part covers the residue classes $3,4,6\pmod7$, in which the coefficients of $(q;q)_\infty/(q^7;q^7)_\infty$ vanish identically. In the central range $\Lambda(n)<d\le\frac{21}2n^2$ we use a saddle-point analysis in six dominant neighbourhoods of the primitive $7$th roots of unity, based on the modular transformation of $\eta(\tau)/\eta(7\tau)$ at the cusps $h/7$ and on an Euler--Maclaurin expansion near the centre; the minor arcs are controlled by a $\Gamma_0(7)$-invariance argument and by trigonometric majorants of $\log|1-z|$, and an exact identity shows that residue $5$ changes sign only once. All constants are certified in interval arithmetic, uniformly in $n\ge1001$, and the cases $n\le1000$ are verified by exact computation.
\end{abstract}

\maketitle

\section{Introduction}\label{sec:notation}

In 1990 Peter Borwein observed that the coefficients of the polynomial
\[
\frac{(q;q)_{3n}}{(q^3;q^3)_n}=\prod_{\substack{k\le3n\\3\nmid k}}(1-q^k)=(1-q)(1-q^2)(1-q^4)(1-q^5)\cdots(1-q^{3n-1})
\]
follow the sign pattern $+--+--\cdots$. This observation, together with two related ones, was recorded and studied by Andrews~\cite{And95}; it became known as the (First) Borwein conjecture. Andrews also recorded the Third Borwein conjecture, which predicts the pattern $+----$ for $(q;q)_{5n}/(q^5;q^5)_n$. The First Borwein conjecture was proved by Wang~\cite{W22}, who combined a saddle-point analysis of the generating function near the roots of unity with a computer check for small $n$. Wang and Krattenthaler~\cite{WK} turned this method into a general approach to sign patterns of this kind. They proved the Second Borwein conjecture (the same pattern for the square of the polynomial above) and part of a cubic analogue, and they proposed several new conjectures of the same type. Further Borwein-type conjectures modulo $3$ and $5$ were found by Berkovich and Dhar~\cite{BD}. A recent preprint of Ma~\cite{Ma} announces proofs of the Third Borwein conjecture and of the cubic conjecture. The circle method has long been used to prove sign patterns of the coefficients of infinite products~\cite{RS78}; for recent work on the infinite Borwein products $(q;q)_\infty/(q^p;q^p)_\infty$ and their real powers see \cite{SZ23}, \cite{HL}, \cite{Pad}.

This paper is devoted to the modulus-$7$ conjecture of Wang and Krattenthaler \cite[Conjecture~11.5]{WK}, \cite[Conjecture~3.11.4]{W25}, which concerns the polynomials
\begin{equation}\label{eq:Pn}
P_n(q)=\frac{(q;q)_{7n}}{(q^7;q^7)_n}=\prod_{\substack{k\le 7n\\ 7\nmid k}}(1-q^k)=\sum_{d=0}^{21n^2}a_d(n)\,q^d .
\end{equation}
The conjecture predicts the sign of $a_d(n)$ from $d\bmod7$ (Conjecture~\ref{conj:WK} below). As for modulus $5$, but unlike modulus $3$, there are residue classes in which the coefficients of the infinite product vanish identically: for $(q;q)_\infty/(q^7;q^7)_\infty$ these are the three classes $3$, $4$ and $6$ (for modulus $5$, the two classes $3$ and $4$). In such a class the sign of $a_d(n)$ is not inherited from the infinite product, and the main term of the saddle-point analysis of~\cite{WK} vanishes.

We prove the conjecture for all $n\ge4$ (Main Theorem in \S\ref{sec:statement}); for $n=1$ it is trivial, and for $n=2,3$ it fails (Theorem~B). The proof has two parts. Near the ends of $P_n$, for $n\ge2$ and $d\le14n+1$ (Theorem~A) and for $n\ge4$ and $d\le\Lambda(n)$, where $\Lambda(n)$ is of order $n^2/(\log n)^2$ (Theorem~C), we do not use a saddle-point analysis at the $7$th roots of unity, but work with exact identities near the ends of $P_n$. These are Ramanujan's $7$-dissection of the Euler product \cite[Ch.~19]{Ber}, \cite[Lemma~(2.1)]{Gar}, its description by modulus-$21$ Rogers--Ramanujan--Gordon products, which is a special case of a formula of Andrews \cite[Eq.~(2.5)]{And95}, and an expansion of $P_n$ by the number of its factors beyond $7n$. The analytic input is an explicit form of the circle method of Hardy and Ramanujan~\cite{HR18} for these products. In the central range $\Lambda(n)<d\le\frac{21}2n^2$ (Theorem~D, \S\ref{sec:D}) we use the saddle-point method of Wang and Krattenthaler~\cite{WK}, in six dominant neighbourhoods of the primitive $7$th roots of unity. Three ingredients of this part are modulus-$7$ versions of ingredients of Ma's treatment of the modulus $5$ \cite[\S\S2, 6, 9]{Ma}: an exact representation of $P_n$ near the cusps $h/7$ by the modular transformation of $\eta(\tau)/\eta(7\tau)$, an Euler--Maclaurin expansion near the centre, and, in the cancelling residues, the subtraction of the vanishing main term, which shifts the saddle point from $d$ to $d-7n$. The other ingredients are a bound for the minor arcs by the invariance of $|\eta(\tau)/\eta(7\tau)|$ under $\Gamma_0(7)$, trigonometric majorants of $\log|1-z|$ near the centre, in the spirit of the Erd\H{o}s--Tur\'an-type inequalities of \cite{Ler98}, \cite{LV99}, and an exact identity which shows that residue $5$ changes sign only once. Exact computation for $1\le n\le1000$ confirms that the only
exceptions occur at $n=2,3$ (Theorem~B).
All results are stated in \S\ref{sec:statement}. Theorems~A and~B are proved in \S\S\ref{sec:dissection}--\ref{sec:proofs}, Theorem~C in \S\ref{sec:C}, and Theorem~D and the Main Theorem in \S\ref{sec:D}; \S\ref{sec:remarks} collects remarks on the computations and on the failures for $n=2,3$.

In this paper we use the following conventions.
\begin{enumerate}[label=(\arabic*)]
\item For $|x|<1$ we use the $q$-Pochhammer symbols
\[
(a;x)_n=\prod_{i=0}^{n-1}(1-ax^i),\qquad (a;x)_\infty=\prod_{i\ge0}(1-ax^i),
\]
and $(a_1,\dots,a_r;x)_\infty=\prod_{i=1}^r(a_i;x)_\infty$.
\item $Q:=q^7$. For a power series $F(q)$ we write $[q^d]F$ for its coefficient of $q^d$. For a power series $F(Q)=\sum_{m\ge0}F_mQ^m$ in $Q$ we write $F_m=\coef{m}F$ for its $m$-th coefficient \emph{in $Q$}; for instance $B_m=\coef mB$ and $[R_5]_m=\coef mR_5$.
\item $F\succeq0$ means that all coefficients of $F$ are nonnegative, and $F\preceq G$ means $G-F\succeq0$.
\item Unless stated otherwise, congruences are modulo $7$, and ``residue $\rho$'' means $d\equiv\rho\pmod 7$ with $\rho\in\{0,\dots,6\}$. The residues $3,4,6$ are called \emph{cancelling}.
\item $\omega(k)=k(3k-1)/2$ for $k\in\Z$ (the generalized pentagonal numbers).
\item $\log$ is the natural logarithm, $\erf(x)=\frac2{\sqrt\pi}\int_0^xe^{-y^2}dy$ and $\erfc=1-\erf$.
\item A citation in the header of a statement points to the source of the result, or of the method of its proof. Statements without a citation are proved in full. Every statement recalls the objects it uses, together with the place where they were introduced.
\end{enumerate}

\section{The conjecture and the results}\label{sec:statement}

For $n\ge1$, $P_n(q)$ is the product of the $6n$ factors $1-q^k$ with $1\le k\le7n$, $7\nmid k$. Its degree is
\[
\sum_{\substack{k\le 7n\\7\nmid k}}k=\frac{7n(7n+1)}2-\frac{7n(n+1)}{2}=21n^2 .
\]
Each factor satisfies $q^k(1-q^{-k})=-(1-q^k)$. Since the number $6n$ of factors is even, $P_n$ is palindromic:
\begin{equation}\label{eq:palin}
a_d(n)=a_{21n^2-d}(n)\qquad(0\le d\le 21n^2).
\end{equation}
Since $21n^2\equiv0\pmod 7$, palindromy maps residue $\rho$ to residue $-\rho$, i.e.\ $0\leftrightarrow0$, $1\leftrightarrow6$, $2\leftrightarrow5$, $3\leftrightarrow4$.

\begin{conjecture}[Wang--Krattenthaler {\cite[Conjecture~11.5]{WK}}, {\cite[Conjecture~3.11.4]{W25}}]\label{conj:WK}
Let $P_n(q)=(q;q)_{7n}/(q^7;q^7)_n=\sum_da_d(n)q^d$. For all positive integers $n$ and all $m\ge0$:
\begin{enumerate}[label=\textup{(\roman*)},nosep]
\item $a_{7m}(n)\ge0$;
\item $a_{7m+\rho}(n)\le0$ for $\rho\in\{1,3,4,6\}$;
\item there is a real number $\alpha(n)$ such that $a_{7m+5}(n)\ge0$ for $m\le3\alpha(n)n^2$ and $a_{7m+5}(n)\le0$ for $m>3\alpha(n)n^2$.
\end{enumerate}
The signs in residue $2$ then follow from \eqref{eq:palin}.
\end{conjecture}

In \cite{WK} and \cite{W25}, part~(iii) comes with the numerical value $\alpha(n)\approx0.302$, which Wang and Krattenthaler explain by a saddle-point heuristic \cite[remark after Conjecture~3.11.4]{W25}. The Main Theorem settles (i)--(iii), with exceptions at $n=2,3$. Theorem~\ref{thm:position} below proves the predicted limit of $\alpha(n)$. Near the bottom ($d$ small), Conjecture~\ref{conj:WK} therefore predicts: residue $0$ nonnegative; residues $1,3,4,6$ nonpositive; residue $5$ nonnegative (its ``positive phase''); residue $2$ nonpositive (the mirror image of the negative phase of residue $5$). Near the top, the predictions are the mirror images. We call this the \emph{bottom pattern}:
\begin{equation}\label{eq:bottom}
a_d(n)\ge0\ \text{ if } d\equiv0,5,\qquad a_d(n)\le0\ \text{ if } d\equiv1,2,3,4,6\pmod 7 .
\end{equation}

\begin{theoremA}
Let $n\ge2$ and $P_n(q)=\sum_da_d(n)q^d$. Every $a_d(n)$ with $0\le d\le14n+1$ satisfies the bottom pattern \eqref{eq:bottom}. Equivalently, by \eqref{eq:palin}, for $21n^2-14n-1\le d\le21n^2$ we have $a_d(n)\ge0$ if $d\equiv0,2$ and $a_d(n)\le0$ if $d\equiv1,3,4,5,6$.

In other words, the $14n+2$ lowest and the $14n+2$ highest coefficients of $P_n$ satisfy parts \textup{(i)} and \textup{(ii)} of Conjecture~\ref{conj:WK}, and the sign change in part \textup{(iii)}, if it exists, happens beyond $d=14n+1$.
\end{theoremA}

The range contains the cancelling residues $3,4,6$, for which the coefficients of the infinite product vanish, so there the sign of $a_d(n)$ is not inherited from $P_\infty$. The hypothesis $n\ge2$ is needed only for residue $5$: for $n=1$ we have $a_{12}(1)=-1$, so residue $5$ is already in its negative phase at $d=12$ (which is consistent with Conjecture~\ref{conj:WK}).

\begin{theoremB}[computational]
Conjecture~\ref{conj:WK} holds for $n=1$ and for $4\le n\le1000$. It fails for $n=2$ and $n=3$: the only violations for $n\le 1000$ are
\[
a_{41}(2)=a_{43}(2)=+1,\qquad a_{55}(3)=a_{134}(3)=+1 .
\]
\end{theoremB}

The violating positions ($41\equiv55\equiv6$ and $43\equiv134\equiv1$) lie strictly between the two ranges of Theorem~A. Remark~\ref{rem:failures} explains where they come from.

\begin{theoremC}
Let $n\ge4$, $P_n(q)=\sum_da_d(n)q^d$, and
\begin{equation}\label{eq:Lambda}
\Lambda(n):=\max\Big\{21n+2,\ \Big\lfloor\frac45\,\frac{n^2}{(\log n)^2}\Big\rfloor\Big\}.
\end{equation}
Every $a_d(n)$ with $0\le d\le\Lambda(n)$ satisfies the bottom pattern \eqref{eq:bottom}. Equivalently, for $21n^2-\Lambda(n)\le d\le21n^2$ we have $a_d(n)\ge0$ if $d\equiv0,2$ and $a_d(n)\le0$ if $d\equiv1,3,4,5,6$. Moreover, if $n\ge420$, the inequalities are strict for $14n+1<d\le\Lambda(n)$.

In other words, for $n\ge4$ parts \textup{(i)} and \textup{(ii)} of Conjecture~\ref{conj:WK} hold for the $\Lambda(n)+1$ lowest and the $\Lambda(n)+1$ highest coefficients of $P_n$, and the sign change in part \textup{(iii)}, if it exists, happens beyond $d=\Lambda(n)$.
\end{theoremC}

The central range is covered by the following theorem.

\begin{theoremD}
Let $n\ge1001$, $P_n(q)=\sum_da_d(n)q^d$, and let $\Lambda(n)$ be as in \eqref{eq:Lambda}. For $\Lambda(n)<d\le\frac{21}2n^2$ we have $a_d(n)>0$ if $d\equiv0\pmod7$ and $a_d(n)<0$ if $d\equiv1,2,3,4,6\pmod7$. The coefficients $a_d(n)$ with $d\equiv5\pmod7$ and $\Lambda(n)<d\le\frac{21}2n^2$ change sign exactly once, from positive to negative: there is $d^\ast\equiv5\pmod7$ in this range such that, for $d\equiv5\pmod7$ in this range, $a_d(n)>0$ if $d<d^\ast$, $a_{d^\ast}(n)\le0$, and $a_d(n)<0$ if $d>d^\ast$.
\end{theoremD}

\begin{maintheorem}
Conjecture~\ref{conj:WK} holds for $n=1$ and for every $n\ge4$. It fails for $n=2$ and $n=3$.
\end{maintheorem}

The Main Theorem follows from Theorems~B, C and~D and palindromy (\S\ref{ssec:proofD}). The proof of Theorem~D, like those of Theorems~A and~C, is computer assisted: an explicit circle-method analysis reduces it to finitely many inequalities, which are verified in interval arithmetic in a form that is valid for all $n\ge1001$ simultaneously. Explicit error bounds in the circle method, combined with a finite computation, were used in the same way, for instance, in the proof of the Alder--Andrews conjecture~\cite{AJL11}.

\paragraph{Plan of the proof of Theorem A} By palindromy it suffices to treat $d\le14n+1$.
\begin{enumerate}[label=\arabic*.,nosep]
\item For $d\le7n$ we have $a_d(n)=p_d$, the coefficients of $P_\infty=(q;q)_\infty/(q^7;q^7)_\infty$, and their signs follow from Ramanujan's $7$-dissection of $(q;q)_\infty$ (\S\S\ref{sec:dissection}--\ref{sec:initial}).
\item For $7n<d\le14n+1$, the factor $H_n=P_n/P_\infty$ contributes only through its single parts. This gives an exact formula for $a_d(n)$ in terms of partial sums of the $p_i$ (\S\ref{sec:band}). The signs then reduce to two statements:
\begin{enumerate}[label=(\Roman*),nosep]
\item the partial sums $U_m$ of a certain series $b$ are $\le0$ (this handles residues $3,4,6$);
\item four explicit inequalities (R0), (R1), (R2), (R5) between coefficients of four series $A,B,C,D$ (residues $0,1,2,5$).
\end{enumerate}
\item Statement (I) is proved in \S\ref{sec:I}. The series $b$ is a signed sum of seven modulus-$21$ products. Their leading asymptotic constants cancel exactly, and the sign of $b_m$ is decided by a second-order term. An explicit circle-method estimate (Proposition~\ref{prop:master}) handles $m\ge10^4$, and a computer check handles $m<10^4$.
\item Statement (II) is proved in \S\ref{sec:II}. The left-hand sides are single coefficients of index about $2K$, which grow like $e^{2\pi\sqrt{2K/7}}$, and the right-hand sides are partial sums up to index $K$, which grow like $e^{2\pi\sqrt{K/7}}$. An explicit version of this comparison, based on the same Proposition~\ref{prop:master}, handles all indices $\ge10^4$, and a computer check handles the rest.
\end{enumerate}

The plans of the proofs of Theorems~C and~D are given at the beginning of \S\S\ref{sec:C} and~\ref{sec:D}.

\subsection{Overview: why \texorpdfstring{$b_m$}{b(m)} is negative}\label{ssec:heur}

This subsection is heuristic; it explains the mechanism that \S\ref{sec:I} makes rigorous.

\paragraph{The size of one product.} By Lemma~\ref{lem:R}, $R_a=R_a(Q)$ is the generating function of partitions into parts from $\{k\ge1:k\not\equiv0,\pm a\pmod{21}\}$, a set of density $\frac{18}{21}=\frac67$. By Meinardus' theorem~\cite{Mei}, \cite[Ch.~6]{And}, $\log\coef NR_a\sim2\sqrt{\nu N}=2\pi\sqrt{N/7}$, where $\nu=\frac67\,\zeta(2)=\frac{\pi^2}7$. The source of this growth is the behaviour of $R_a$ near $Q=1$. Lemma~\ref{lem:transf} below shows that, as $\re(1/z)\to\infty$,
\begin{equation}\label{eq:heur1}
R_a(e^{-z})\approx\frac{2s_a}{\sqrt{21}}\,e^{\nu/z+\gamma_az},\qquad s_a=\sin\frac{\pi a}{21},\quad\gamma_a=\frac{(2a-21)^2}{168}-\frac1{24}.
\end{equation}
The constant in front is proportional to $s_a$, and this is what drives everything below.

\paragraph{The saddle point.} By Cauchy's coefficient formula (stated in \S\ref{ssec:master}), the coefficient $F_N$ of a power series $F(Q)$ is
\begin{equation}\label{eq:cauchyphi}
F_N=\frac1{2\pi}\int_{-\pi}^{\pi}F(e^{-z})\,e^{Nz}\,d\varphi,\qquad z=t-i\varphi .
\end{equation}
For $F=e^{\nu/z}$ the integrand at $\varphi=0$ has size $e^{\nu/t+Nt}$. This is smallest at $t=t_N:=\sqrt{\nu/N}=\pi/\sqrt{7N}$, where $\nu/t=Nt=X_N:=\pi\sqrt{N/7}$. Writing $z=t(1-iu)$, i.e.\ $\varphi=tu$, and using $(1-iu)^{-1}=1+iu-u^2+O(|u|^3)$, the exponent becomes
\begin{equation}\label{eq:heurexpo}
\frac{\nu}{z}+Nz=X\Big((1-iu)+\frac1{1-iu}\Big)=2X-Xu^2+O(X|u|^3).
\end{equation}
So the integrand is concentrated on $|u|\lesssim X^{-1/2}$, and for $k=0,1$
\begin{equation}\label{eq:heur2}
\coef N\big(e^{\nu/z}z^k\big)\approx\frac{t^{k+1}}{2\pi}\int e^{X(1-iu)+X/(1-iu)}(1-iu)^k\,du\approx\frac{t^{k+1}}{2\pi}\,e^{2X}\sqrt{\pi/X}.
\end{equation}
Multiplying by $z$ costs a factor $t_N\asymp N^{-1/2}$. The integrals in \eqref{eq:heur2} are the $I_0,I_1$ of Lemma~\ref{lem:gauss}.

\paragraph{Cancellation in $b$.} By \eqref{eq:bR}, $b=\sum_ac_aQ^{\sigma_a}R_a$ with signs $c_a=\pm1$ and shifts $\sigma_a\in\{0,1,2\}$. Inserting \eqref{eq:heur1} and $Q^{\sigma}=e^{-\sigma z}$, we get $b(e^{-z})\approx\frac2{\sqrt{21}}e^{\nu/z}F(z)$ with
\begin{equation}\label{eq:Fheur}
F(z)=\sum_ac_as_ae^{(\gamma_a-\sigma_a)z}.
\end{equation}
The leading constants cancel: $F(0)=\sum_ac_as_a=0$ (Lemma~\ref{lem:F0}). Hence $F(z)=F'(0)z+O(z^2)$ with $F'(0)=-0.1264\ldots<0$, and \eqref{eq:heur2} with $k=1$ gives
\begin{equation}\label{eq:heur3}
b_m\approx\frac{2}{\sqrt{21}}\,F'(0)\,\frac{t_m^2}{2\pi}\,e^{2X_m}\sqrt{\pi/X_m},\qquad A_m\approx\frac{2}{\sqrt{21}}\,c_A\,\frac{t_m}{2\pi}\,e^{2X_m}\sqrt{\pi/X_m},
\end{equation}
where $c_A=s_{10}+s_4$ comes from $A=R_{10}+QR_4$. Thus $b_m/A_m\approx F'(0)\,t_m/c_A$: the sign of $b_m$ is the sign of $F'(0)$, and $|b_m|$ is smaller than $A_m$ by a factor of order $m^{-1/2}$. That a vanishing of the amplitude at the dominant singularity lowers the order of the coefficients, and that their sign is then decided by the next Taylor coefficient, is a classical phenomenon; compare Odlyzko's analysis of the differences $\Delta^rp(n)$ of the partition function, whose generating function is, up to a shift of the index, $(1-q)^r/(q;q)_\infty$~\cite{Odl88}. For differences of partition counts in residue classes the main terms cancel as well, but there the secondary terms come from other roots of unity~\cite{BFG}; here the cancellation happens among seven products at the same point $Q=1$. Summing, $U_m\approx b_m/(1-e^{-t_m})\approx b_m/t_m$, so $U_m/A_m\to F'(0)/c_A$. The exact values confirm this:
\begin{center}
\small
\begin{tabular}{rccccc|c}
\toprule
$m$ & $10$ & $10^2$ & $10^3$ & $10^4$ & $10^5$ & limit\\
\midrule
$b_m\sqrt m/A_m$ & $-0.0988$ & $-0.0861$ & $-0.0928$ & $-0.0951$ & $-0.0958$ & $-0.0962$\\
$U_m/A_m$ & $-0.0781$ & $-0.0815$ & $-0.0812$ & $-0.0811$ & $-0.0810$ & $-0.0810$\\
\bottomrule
\end{tabular}
\end{center}
The predicted limits are $F'(0)\pi/(c_A\sqrt7)$ and $F'(0)/c_A$; the convergence in the first row is slow because the next correction is again of relative order $m^{-1/2}$.

\paragraph{Making this rigorous.} There are three sources of error:
\begin{center}
\small
\renewcommand{\arraystretch}{1.25}
\begin{tabular}{lll}
\toprule
error & where & relative size\\
\midrule
Taylor remainder of $F$ & major arc $|\varphi|\le3t$ & $\asymp t\asymp m^{-1/2}$\\
error in \eqref{eq:heur1} & major arc $|\varphi|\le3t$ & $\approx e^{-0.19/t}$ (up to powers of $t$)\\
minor arc & $3t<|\varphi|\le\pi$ & $\approx e^{-0.25/t}$ (up to powers of $t$)\\
\bottomrule
\end{tabular}
\end{center}
The two exponential rates are explained by Lemmas~\ref{lem:transf} and~\ref{lem:minor} below. On the major arc $\re(1/z)\ge1/(10t)$, and the error in \eqref{eq:heur1} is at most $\Es(1/(10t))$, which is dominated by
\[
\delta_1\Big(\frac1{10t}\Big)=\frac{\csc\frac{\pi}{21}}{e^{4\pi^2/(210t)}-1},\qquad\frac{4\pi^2}{210}=0.18799\ldots;
\]
on the minor arc the integrand is smaller than on the real axis by at least $e^{-\Sigma_{\min}(t)}$, where $\Sigma_{\min}(t)=\lambda_0/t-\frac52-7t$ and $\lambda_0=0.25042\ldots$. Subsection~\ref{ssec:lemmas} proves the three analytic inputs. Subsection~\ref{ssec:master} combines them into one estimate (Proposition~\ref{prop:master}) that holds for \emph{every} signed sum of the products $R_a$; its part~(a) treats sums whose leading constants do not cancel, and its part~(b) sums where they do. Subsection~\ref{ssec:proofI} applies part~(b) to $b$, and \S\ref{sec:II} applies part~(a) to $A,B,C,D$.

\subsection{Overview: the inequalities (R0)--(R5)}\label{ssec:IIover}

Each of the four inequalities compares a \emph{single} coefficient $G_N$ of one of the series $A,B,C,D$ of Lemma~\ref{lem:R} with a \emph{partial sum}. By the sufficient forms \eqref{eq:suff}, the partial sum is at most $\sum_{j\le K}Y_j$ for a series $Y\succeq0$ of the form \eqref{eq:Gform}. The data are:
\begin{center}
\small
\renewcommand{\arraystretch}{1.25}
\begin{tabular}{lcccl}
\toprule
inequality & $G$ & $N$ & $Y$ & lower bound for $N$\\
\midrule
(R0) & $A$ & $n+1+K$ & $B+C$ & $2K+2$, since $n\ge K+1$\\
(R1) & $B$ & $n+K$ & $A+R_5$ & $2K$, since $n\ge K$\\
(R2) & $C$ & $n+K$ & $A+R_5$ & $2K+1$, since $n\ge K+1$\\
(R5) & $D$ & $n+K$ & $B+C$ & $2K+1$, since $n\ge K+1$\\
\bottomrule
\end{tabular}
\end{center}
Here $B+C=R_8+Q^2R_1+R_7$ and $A+R_5=R_{10}+QR_4+R_5$. By \S\ref{ssec:heur}, $G_N$ grows like $e^{2\pi\sqrt{N/7}}\ge e^{2\pi\sqrt{2K/7}}$, while $\sum_{j\le K}Y_j$ grows like $e^{2\pi\sqrt{K/7}}$. The ratio is at least $e^{2\pi(\sqrt2-1)\sqrt{K/7}}$ up to polynomial factors, which is about $e^{60}$ already at $K=5000$. So (II) is true with a huge margin once $K$ is large; the work consists in making three ingredients explicit:
\begin{itemize}[nosep]
\item an explicit lower bound $L_G(N)$ for $G_N$ (Lemma~\ref{lem:LB}, from Proposition~\ref{prop:master}(a), the case $k=0$);
\item an explicit upper bound $U_Y(K)$ for $\sum_{j\le K}Y_j$ (Lemma~\ref{lem:UB}, from the value of $Y$ at one real point);
\item the comparison $L_G(2K)>U_Y(K)$ for $K\ge5000$ (Proposition~\ref{prop:margins}).
\end{itemize}
Small indices are covered by an exact computation (Lemma~\ref{lem:compR}), and Proposition~\ref{prop:R} puts the pieces together.

\section{The infinite product and its 7-dissection}\label{sec:dissection}

In this section we study the infinite product
\begin{equation}\label{eq:Pinf}
P_\infty(q):=\frac{(q;q)_\infty}{(q^7;q^7)_\infty}=\prod_{\substack{k\ge1\\7\nmid k}}(1-q^k)=\sum_{d\ge0}p_d\,q^d .
\end{equation}
In the notation of~\cite{SZ23}, $P_\infty$ is the infinite Borwein product $G_7$; by a theorem of Andrews \cite[Theorem~2.1]{And95}, $p_dp_{d+7}\ge0$ for all $d\ge0$. The lemmas of this section make the signs of the $p_d$ explicit.
Since $(q;q)_{7n}=(q;q)_\infty/(q^{7n+1};q)_\infty$ and $(q^7;q^7)_n=(q^7;q^7)_\infty/(q^{7n+7};q^7)_\infty$, the polynomial $P_n$ of \S\ref{sec:statement} satisfies
\begin{equation}\label{eq:PnPinf}
P_n=P_\infty\,H_n,\qquad H_n(q):=\prod_{\substack{k>7n\\7\nmid k}}\frac{1}{1-q^k}.
\end{equation}
So the coefficients of $P_n$ are determined by those of $P_\infty$ and of $H_n$. We first split $P_\infty$ according to $d\bmod7$ and identify each of the seven pieces as an explicit series in $Q=q^7$. Division by $(q^7;q^7)_\infty=(Q;Q)_\infty$ does not mix residue classes, so it suffices to split the numerator $(q;q)_\infty$. For this we use two classical identities.

\begin{classical}[Euler's pentagonal number theorem; {\cite[Ch.~1]{And}}]
As formal power series,
\begin{equation}\label{eq:euler}
(q;q)_\infty=\prod_{k\ge1}(1-q^k)=\sum_{k\in\Z}(-1)^kq^{\omega(k)},\qquad \omega(k)=\frac{k(3k-1)}2 .
\end{equation}
\end{classical}

\begin{classical}[Jacobi's triple product identity; {\cite[Ch.~2]{And}}]
For $|x|<1$ and $y\ne0$,
\begin{equation}\label{eq:JTP}
\sum_{j\in\Z}(-1)^jx^{\binom j2}y^j=(y,\,x/y,\,x;\,x)_\infty .
\end{equation}
\end{classical}

The form \eqref{eq:JTP} is obtained from the form $\prod_{m\ge1}(1-x^{2m})(1+zx^{2m-1})(1+z^{-1}x^{2m-1})=\sum_jz^jx^{j^2}$ of \cite[Ch.~2]{And} by replacing $x$ by $x^{1/2}$ and $z$ by $-yx^{-1/2}$. The next lemma, the case $p=7$ of a general formula of Andrews \cite[Eq.~(2.5)]{And95}, expresses each residue class of $P_\infty$ as a short signed sum of products. This form is used for the asymptotics in \S\S\ref{sec:I}, \ref{sec:II} and~\ref{sec:C}.

\begin{lemma}[modulus-$21$ dissection]\label{lem:R}
Let $P_\infty(q)=\prod_{7\nmid k}(1-q^k)=\sum_{d\ge0}p_dq^d$ and $Q=q^7$. For $1\le a\le20$ let
\begin{equation}\label{eq:Rdef}
\theta_a=\theta_a(Q):=(Q^a,Q^{21-a},Q^{21};Q^{21})_\infty,\qquad R_a=R_a(Q):=\frac{\theta_a(Q)}{(Q;Q)_\infty},
\end{equation}
and put
\begin{equation}\label{eq:ABCD}
A:=R_{10}+QR_4,\qquad B:=R_8+Q^2R_1,\qquad C:=R_7,\qquad D:=R_5-QR_2 .
\end{equation}
Then
\begin{equation}\label{eq:dissect}
P_\infty(q)=A(Q)-q\,B(Q)-q^2\,C(Q)+q^5\,D(Q).
\end{equation}
In other words, with $A_m=\coef mA$, $B_m=\coef mB$, $C_m=\coef mC$, $D_m=\coef mD$, we have $p_{7m}=A_m$, $p_{7m+1}=-B_m$, $p_{7m+2}=-C_m$, $p_{7m+5}=D_m$ for all $m\ge0$, and $p_d=0$ whenever $d\equiv3,4,6\pmod7$. Moreover $\theta_a=\theta_{21-a}$ and
\begin{equation}\label{eq:Rprod}
R_a=\prod_{\substack{k\ge1\\k\not\equiv0,\pm a\ (\mathrm{mod}\ 21)}}\frac1{1-Q^k}\ \succeq\ 0 .
\end{equation}
\end{lemma}

\begin{proof}
\emph{Step 1: the product form of $R_a$.} The factors of $\theta_a$ are $1-Q^k$ with $k\equiv a$, $k\equiv-a$ and $k\equiv0\pmod{21}$; this set of $k$ is symmetric under $a\mapsto21-a$, so $\theta_a=\theta_{21-a}$. The three classes are distinct, because $21$ is odd and $a\not\equiv0\pmod{21}$. Dividing by $(Q;Q)_\infty=\prod_{k\ge1}(1-Q^k)$ leaves exactly the factors $(1-Q^k)^{-1}$ with $k\not\equiv0,\pm a\pmod{21}$. Each of them has nonnegative coefficients, hence $R_a\succeq0$.

\emph{Step 2: Euler's theorem, split modulo $7$.} By Euler's pentagonal number theorem \eqref{eq:euler}, $(q;q)_\infty=\sum_k(-1)^kq^{\omega(k)}$. Write $k=7j+\ell$ with $j\in\Z$ and $\ell\in\{-3,\dots,3\}$. Expanding,
\begin{equation}\label{eq:omega7}
\omega(7j+\ell)=\omega(\ell)+\frac{147j^2+42j\ell-7j}{2}=\omega(\ell)+7\Big(21\binom j2+(10+3\ell)j\Big),
\end{equation}
because $21\binom j2+(10+3\ell)j=\frac{21j^2-j+6\ell j}{2}$. Also $(-1)^{7j+\ell}=(-1)^j(-1)^\ell$. Hence, by \eqref{eq:omega7},
\begin{equation}\label{eq:euler7}
(q;q)_\infty=\sum_{\ell=-3}^{3}(-1)^\ell q^{\omega(\ell)}\sum_{j\in\Z}(-1)^jQ^{21\binom j2+(10+3\ell)j}.
\end{equation}

\emph{Step 3: Jacobi's triple product.} For $0<|Q|<1$ and each $\ell$ we apply \eqref{eq:JTP} with $x=Q^{21}$ and $y=Q^{10+3\ell}$. Then $x^{\binom j2}y^j=Q^{21\binom j2+(10+3\ell)j}$ and
\[
(y,x/y,x;x)_\infty=(Q^{10+3\ell},Q^{11-3\ell},Q^{21};Q^{21})_\infty=\theta_{10+3\ell};
\]
note that $10+3\ell$ runs through $1,4,7,10,13,16,19$, all in $[1,20]$. Inserting this into \eqref{eq:euler7}, we obtain
\begin{equation}\label{eq:qqtheta}
(q;q)_\infty=\sum_{\ell=-3}^{3}(-1)^\ell q^{\omega(\ell)}\,\theta_{10+3\ell}.
\end{equation}

\emph{Step 4: collecting residues.} The seven terms are:
\begin{center}
\begin{tabular}{rrrcc}
\toprule
$\ell$ & $\omega(\ell)$ & $\omega(\ell)\bmod 7$ & $(-1)^\ell$ & term\\
\midrule
$0$ & $0$ & $0$ & $+$ & $\theta_{10}$\\
$1$ & $1$ & $1$ & $-$ & $-q\,\theta_{13}=-q\,\theta_8$\\
$-1$ & $2$ & $2$ & $-$ & $-q^2\theta_7$\\
$2$ & $5$ & $5$ & $+$ & $q^5\theta_{16}=q^5\theta_5$\\
$-2$ & $7$ & $0$ & $+$ & $q^7\theta_4=Q\,\theta_4$\\
$3$ & $12$ & $5$ & $-$ & $-q^{12}\theta_{19}=-q^5Q\,\theta_2$\\
$-3$ & $15$ & $1$ & $-$ & $-q^{15}\theta_1=-qQ^2\theta_1$\\
\bottomrule
\end{tabular}
\end{center}
Here we used $\theta_a=\theta_{21-a}$ from Step~1. Grouping by residue,
\begin{equation}\label{eq:qqgroup}
(q;q)_\infty=(\theta_{10}+Q\theta_4)-q(\theta_8+Q^2\theta_1)-q^2\theta_7+q^5(\theta_5-Q\theta_2).
\end{equation}
The identity also holds at $Q=0$ by continuity, and hence coefficientwise as a formal identity. Dividing \eqref{eq:qqgroup} by $(q^7;q^7)_\infty=(Q;Q)_\infty$ and using $R_a=\theta_a/(Q;Q)_\infty$ gives \eqref{eq:dissect}, with $A,B,C,D$ as in \eqref{eq:ABCD}. Since $\omega(\ell)\bmod7\in\{0,1,2,5\}$ for every $\ell$, no term lands in the residues $3,4,6$, so $p_d=0$ there. Reading off the coefficients of $q^{7m+\rho}$ gives the formulas for $p_{7m+\rho}$, and the lemma is proved.
\end{proof}

In Lemma~\ref{lem:R} the series $D=R_5-QR_2$ is a difference, so its positivity is not visible. A classical identity of Ramanujan writes each of $A,B,C,D$ as a single infinite product, which gives positivity and monotonicity of the coefficients (Lemma~\ref{lem:ram} below).

\begin{classical}[Ramanujan's $7$-dissection; {\cite[Ch.~19]{Ber}}]
Let $x_j=(q^{7j},q^{49-7j};q^{49})_\infty$ for $j=1,2,3$. Then
\begin{equation}\label{eq:ram7}
(q;q)_\infty=(q^{49};q^{49})_\infty\Big(\frac{x_2}{x_1}-q\,\frac{x_3}{x_2}-q^2+q^5\,\frac{x_1}{x_3}\Big).
\end{equation}
\end{classical}

In Garvan's treatment \cite[Lemma~(2.1)]{Gar} the three quotients in \eqref{eq:ram7} appear as residue classes of the pentagonal series divided by $(q^{49};q^{49})_\infty$, and he remarks \cite[p.~321]{Gar} that their product forms can be obtained from Watson's quintuple product identity~\cite{Wat}. Explicitly: in \eqref{eq:thetaprod} below, $\theta_7=(Q^7;Q^7)_\infty$ is the definition \eqref{eq:Rdef} of $\theta_7$, and the other three identities are cases of the quintuple product identity \cite{Wat}, \cite{Coo06}, valid for $|s|<1$ and $t\ne0$,
\[
(s,\,st,\,t^{-1};s)_\infty\,(st^2,\,st^{-2};s^2)_\infty=\sum_{m\in\Z}s^{(3m^2+m)/2}\big(t^{3m}-t^{-3m-1}\big)
\]
with $s=Q^7$ and $0<|Q|<1$. For $t=-Q^{-1}$ the right-hand side is $\theta_{10}+Q\theta_4$ (compare the series $\theta_a=\sum_j(-1)^jQ^{21\binom j2+aj}$, termwise), and the left-hand side is $(Q^7;Q^7)_\infty\,x_2/x_1$, by $(y;s)_\infty(-y;s)_\infty=(y^2;s^2)_\infty$; likewise $t=-Q^{-2}$ gives $\theta_8+Q^2\theta_1=(Q^7;Q^7)_\infty\,x_3/x_2$, and $t=-Q^{-3}$ gives $\theta_5-Q\theta_2=(Q^7;Q^7)_\infty\,x_1/x_3$. In the last substitution the second sum has exponent $(21m^2+25m+6)/2$ and sign $(-1)^m$. Setting $m=j-1$ gives exponent $1+(21j^2-17j)/2$ and sign $-(-1)^j$, hence the minus sign. So \eqref{eq:thetaprod}, and with it Lemma~\ref{lem:ram}, does not depend on \cite{Ber} alone. In terms of the series $A,B,C,D$ of Lemma~\ref{lem:R}, \eqref{eq:ram7} reads as follows.

\begin{lemma}[Ramanujan's $7$-dissection in product form; {\cite[Ch.~19]{Ber}}]\label{lem:ram}
Let $A,B,C,D$ be the series of Lemma~\ref{lem:R}, that is, $A=R_{10}+QR_4$, $B=R_8+Q^2R_1$, $C=R_7$, $D=R_5-QR_2$ with $R_a=(Q^a,Q^{21-a},Q^{21};Q^{21})_\infty/(Q;Q)_\infty$. Let $x_j=(Q^j,Q^{7-j};Q^7)_\infty$ for $j=1,2,3$. Then
\begin{equation}\label{eq:ramABCD}
A=\frac{1}{x_1^2x_3},\qquad B=\frac1{x_1x_2^2},\qquad C=\frac1{x_1x_2x_3},\qquad D=\frac{1}{x_2x_3^2}.
\end{equation}
\end{lemma}

\begin{proof}
Put $Q=q^7$. Then $x_j=(Q^j,Q^{7-j};Q^7)_\infty$ and $(q^{49};q^{49})_\infty=(Q^7;Q^7)_\infty$, so in \eqref{eq:ram7} the four terms of the right-hand side are power series in $Q$ multiplied by $1$, $q$, $q^2$ and $q^5$. The same holds for the four terms of \eqref{eq:qqgroup}. Every power series in $q$ can be written in exactly one way as $\sum_{\rho=0}^6q^\rho F_\rho(Q)$, so we may compare \eqref{eq:ram7} and \eqref{eq:qqgroup} residue class by residue class. This gives
\begin{equation}\label{eq:thetaprod}
\begin{aligned}
\theta_{10}+Q\theta_4&=(Q^7;Q^7)_\infty\,\frac{x_2}{x_1}, &\qquad \theta_8+Q^2\theta_1&=(Q^7;Q^7)_\infty\,\frac{x_3}{x_2},\\
\theta_7&=(Q^7;Q^7)_\infty, &\qquad \theta_5-Q\theta_2&=(Q^7;Q^7)_\infty\,\frac{x_1}{x_3}.
\end{aligned}
\end{equation}
Every $k\ge1$ satisfies $k\equiv0,\pm1,\pm2$ or $\pm3\pmod7$, so $(Q;Q)_\infty=x_1x_2x_3\,(Q^7;Q^7)_\infty$. Dividing \eqref{eq:thetaprod} by this product and using $R_a=\theta_a/(Q;Q)_\infty$ gives
\[
\begin{aligned}
A&=\frac{x_2/x_1}{x_1x_2x_3}=\frac1{x_1^2x_3}, &\qquad B&=\frac{x_3/x_2}{x_1x_2x_3}=\frac1{x_1x_2^2},\\
C&=\frac1{x_1x_2x_3}, &\qquad D&=\frac{x_1/x_3}{x_1x_2x_3}=\frac1{x_2x_3^2}
\end{aligned}
\]
This proves the lemma.
\end{proof}

Inserting \eqref{eq:ramABCD} into \eqref{eq:dissect} gives Ramanujan's dissection of $P_\infty$ itself:
\begin{equation}\label{eq:Pinfram}
P_\infty(q)=\frac1{x_1^2x_3}-\frac{q}{x_1x_2^2}-\frac{q^2}{x_1x_2x_3}+\frac{q^5}{x_2x_3^2}.
\end{equation}
As a sanity check, all four identities \eqref{eq:ramABCD} were verified exactly up to $Q^{2\cdot10^4}$ (Remark~\ref{rem:computations}).

\begin{corollary}\label{cor:pos}
Let $A,B,C,D$ and $R_5$ be the series of Lemma~\ref{lem:R}, and let $A_m=\coef mA$, $B_m=\coef mB$, $C_m=\coef mC$, $D_m=\coef mD$. Then:
\begin{enumerate}[label=(\alph*),nosep]
\item $A_m,B_m,C_m\ge1$ for all $m\ge0$, and $A$, $B$, $C$ are nondecreasing: $A_{m+1}\ge A_m$, $B_{m+1}\ge B_m$, $C_{m+1}\ge C_m$;
\item $D_0=1$, $D_1=0$, and $D_m\ge1$ for $m\ge2$;
\item $0\preceq D\preceq R_5$.
\end{enumerate}
\end{corollary}

\begin{proof}
(a) By \eqref{eq:ramABCD}, each of $A$, $B$, $C$ contains the factor $x_1^{-1}$, and $x_1=(Q,Q^6;Q^7)_\infty$ contains the factor $1-Q$. Hence $A=(1-Q)^{-1}\tilde A$, where $\tilde A$ is a product of factors $(1-Q^k)^{-1}$, so $\tilde A\succeq0$ and $\tilde A_0=1$. Therefore $A_m=\sum_{i\le m}\tilde A_i$ is nondecreasing in $m$ and at least $\tilde A_0=1$. The same argument applies to $B$ and $C$, which proves (a).

(b) By \eqref{eq:ramABCD}, $D=1/(x_2x_3^2)$ is the generating function of partitions into parts $\equiv\pm2,\pm3\pmod 7$, where the parts $\equiv\pm3$ come in two colours. The parts $2$ and $3$ are available and the part $1$ is not. Hence $D_0=1$, $D_1=0$, and $D_m\ge1$ for every $m=2i+3j\ge2$, which proves (b).

(c) $D\succeq0$ by (b), and $R_5-D=QR_2\succeq0$ by Lemma~\ref{lem:R}; this proves (c).
\end{proof}

\section{The initial segment \texorpdfstring{$d\le 7n$}{d <= 7n}}\label{sec:initial}

The first $7n+1$ coefficients of $P_n$ coincide with those of $P_\infty$, because $H_n=1+O(q^{7n+1})$. So their signs are read off from Lemma~\ref{lem:R} and Corollary~\ref{cor:pos}.

\begin{proposition}\label{prop:init}
Let $n\ge1$, $P_n(q)=\sum_da_d(n)q^d$ and $P_\infty(q)=\sum_dp_dq^d$, and let $A_m,B_m,C_m,D_m$ be the coefficients of the series $A,B,C,D$ of Lemma~\ref{lem:R}. Then $a_d(n)=p_d$ for $0\le d\le 7n$. Hence, for $d=7m+\rho\le 7n$ with $0\le\rho\le6$:
\begin{itemize}[nosep]
\item $a_d(n)=A_m\ge1$ if $\rho=0$;
\item $a_d(n)=-B_m\le-1$ if $\rho=1$;
\item $a_d(n)=-C_m\le-1$ if $\rho=2$;
\item $a_d(n)=D_m\ge0$ if $\rho=5$;
\item $a_d(n)=0$ if $\rho\in\{3,4,6\}$.
\end{itemize}
\end{proposition}

\begin{proof}
Every nonconstant monomial of $H_n=\prod_{k>7n,\,7\nmid k}(1-q^k)^{-1}$ has degree $\ge7n+1$, so $H_n\equiv1\pmod{q^{7n+1}}$. Hence $a_d(n)=p_d$ for $d\le 7n$ by \eqref{eq:PnPinf}. Lemma~\ref{lem:R} identifies $p_{7m+\rho}$ with $A_m$, $-B_m$, $-C_m$, $D_m$ or $0$, and Corollary~\ref{cor:pos} gives $A_m,B_m,C_m\ge1$ and $D_m\ge0$. Thus all five statements hold.
\end{proof}

\section{The band \texorpdfstring{$7n<d\le 14n+1$}{7n < d <= 14n+1}: exact formula and reduction}\label{sec:band}

Beyond $d=7n$, the factor $H_n$ starts to contribute. As long as $d\le14n+1$ it contributes only through single parts $q^k$ with $k>7n$, $7\nmid k$. To see this we expand $H_n$ with the help of the complete homogeneous symmetric functions. For a family of variables $(x_i)_{i\in I}$, the complete homogeneous symmetric function $h_\ell(x)$ of degree $\ell$ is the sum of all monomials of degree $\ell$ in the $x_i$; so $h_0=1$ and $h_1(x)=\sum_ix_i$.

\begin{classical}[generating function of the $h_\ell$; {\cite[Ch.~I]{Mac}}]
For a family of variables $(x_i)_{i\in I}$,
\begin{equation}\label{eq:hgen}
\prod_{i\in I}\frac1{1-x_it}=\sum_{\ell\ge0}h_\ell(x)\,t^\ell .
\end{equation}
\end{classical}

For a finite family this follows by expanding each factor as a geometric series and multiplying out. We use it for the variables $x_j=q^j$, $j\ge1$, $7\nmid j$: then both sides are formal power series in $q$ and $t$, and the identity holds coefficientwise, because each coefficient involves only finitely many variables.

\begin{proposition}\label{prop:band}
Let $n\ge1$ and $7n<d\le14n+1$, and put $h:=d-7n-1$ and $\rho:=d\bmod 7$. Let $P_n(q)=\sum_da_d(n)q^d$ and $P_\infty(q)=\sum_ip_iq^i$, and let
\begin{equation}\label{eq:Srho}
S(h):=\sum_{0\le i\le h}p_i,\qquad S_\rho(h):=\sum_{\substack{0\le i\le h\\ i\equiv\rho\ (\mathrm{mod}\ 7)}}p_i .
\end{equation}
Then
\begin{equation}\label{eq:band}
a_d(n)=p_d+S(h)-S_\rho(h).
\end{equation}
\end{proposition}

\begin{proof}
Substituting $k=7n+j$ (note that $7\nmid k$ if and only if $7\nmid j$) and applying the generating function \eqref{eq:hgen} of the $h_\ell$ with $x_j=q^j$ and $t=q^{7n}$, we get
\begin{equation}\label{eq:ellexp}
H_n=\prod_{\substack{j\ge1\\7\nmid j}}\frac{1}{1-q^{7n}q^j}=\sum_{\ell\ge0}q^{7n\ell}F_\ell(q),\qquad F_\ell:=h_\ell\big(q^j:\ j\ge1,\ 7\nmid j\big).
\end{equation}
In particular $F_0=1$, $F_1=\sum_{j\ge1,\,7\nmid j}q^j$, and $F_\ell=O(q^\ell)$, since every variable $q^j$ has degree at least $1$. Hence $H_n\equiv1+q^{7n}F_1\pmod{q^{14n+2}}$, and for $d\le14n+1$
\begin{equation}\label{eq:band1}
a_d(n)=p_d+\sum_{\substack{1\le j\le d-7n\\7\nmid j}}p_{d-7n-j}.
\end{equation}
Put $i=d-7n-j$, so that $i$ runs over $[0,h]$. The condition $7\nmid j$ is equivalent to $i\not\equiv d\pmod7$. So the sum equals $S(h)-S_\rho(h)$, which is the claim.
\end{proof}

By Proposition~\ref{prop:band}, the coefficients $a_d(n)$ in the band $7n<d\le14n+1$ are expressed through the partial sums of the $p_i$. The next lemma evaluates these partial sums in terms of $A,B,C,D$ and of the partial sums of one more series $b$. It also records $b$ as a signed sum of the products $R_a$, which is the input of \S\ref{sec:I}.

\begin{lemma}[block sums]\label{lem:block}
Let $P_\infty=\sum_dp_dq^d$, let $A,B,C,D$ be the series of Lemma~\ref{lem:R}, and let $A_m=\coef mA$, $B_m=\coef mB$, $C_m=\coef mC$, $D_m=\coef mD$. Let
\begin{equation}\label{eq:bdef}
b=b(Q):=(A-B-C+D)(Q),\qquad b_m:=\coef mb,
\end{equation}
\begin{equation}\label{eq:Udef}
U_m:=\sum_{j=0}^mb_j\quad(U_{-1}:=0),
\end{equation}
and, for an integer $M\ge0$,
\begin{equation}\label{eq:SM}
S(M):=\sum_{0\le i\le M}p_i .
\end{equation}
Then $b_m=\sum_{i=7m}^{7m+6}p_i$, and for every $j\ge0$:
\begin{equation}\label{eq:blocksums}
\begin{aligned}
S(7j)&=U_{j-1}+A_j, \\
S(7j+1)&=U_{j-1}+A_j-B_j,\\
S(7j+2)=S(7j+3)=S(7j+4)&=U_j-D_j, \\
S(7j+5)=S(7j+6)&=U_j .
\end{aligned}
\end{equation}
Moreover, in terms of the products $R_a=(Q^a,Q^{21-a},Q^{21};Q^{21})_\infty/(Q;Q)_\infty$ of Lemma~\ref{lem:R},
\begin{equation}\label{eq:bR}
b=(R_{10}-R_8)+(R_5-R_7)+Q(R_4-R_2)-Q^2R_1 .
\end{equation}
\end{lemma}

\begin{proof}
By Lemma~\ref{lem:R}, the block of seven coefficients starting at $7m$ is
\begin{equation}\label{eq:block7}
(p_{7m},\dots,p_{7m+6})=(A_m,\,-B_m,\,-C_m,\,0,\,0,\,D_m,\,0).
\end{equation}
Its sum is $A_m-B_m-C_m+D_m=b_m$. Summing the complete blocks $0,\dots,j-1$ gives $U_{j-1}$, and adding the first entries of block $j$ gives the formulas for $S$. For example,
\[
S(7j+2)=U_{j-1}+A_j-B_j-C_j=U_{j-1}+b_j-D_j=U_j-D_j,
\]
and $S(7j+3)=S(7j+4)=S(7j+2)$ because $p_{7j+3}=p_{7j+4}=0$; the other formulas are obtained in the same way. Finally, inserting \eqref{eq:ABCD} into $b=A-B-C+D$ gives \eqref{eq:bR}. This proves the lemma.
\end{proof}

The first values are
\begin{equation}\label{eq:bvalues}
\begin{aligned}
(b_0,\dots,b_{12})&=(0,0,-1,1,0,-1,-1,0,-1,0,-2,-2,-3),\\
(U_0,\dots,U_6)&=(0,0,-1,0,0,-1,-2).
\end{aligned}
\end{equation}

Write $d=7(n+K)+\rho$ (for $\rho=0$ we write $d=7(n+1+K)$ instead). With $A_m,B_m,C_m,D_m$ the coefficients of the series $A,B,C,D$ of Lemma~\ref{lem:R}, Lemma~\ref{lem:R} gives
\begin{equation}\label{eq:Srhovals}
\begin{aligned}
S_0(7K+6)&=\sum_{j\le K}A_j, & S_1(7K)&=-\sum_{j<K}B_j,\\
S_2(7K+1)&=-\sum_{j<K}C_j, & S_5(7K+4)&=\sum_{j<K}D_j,
\end{aligned}
\end{equation}
and $S_\rho\equiv0$ for $\rho\in\{3,4,6\}$. Inserting \eqref{eq:Srhovals} and the block sums \eqref{eq:blocksums} of Lemma~\ref{lem:block} (with $U_j=\sum_{i\le j}b_i$, $b=A-B-C+D$) into the formula \eqref{eq:band} of Proposition~\ref{prop:band} gives the following explicit forms.

\begin{center}
\footnotesize
\renewcommand{\arraystretch}{1.3}
\setlength{\tabcolsep}{3.5pt}
\begin{tabular}{llll}
\toprule
$d$ & $h$ & $a_d(n)$ & range of $K$\\
\midrule
$7(n+1+K)$ & $7K+6$ & $A_{n+1+K}-\sum_{j\le K}(B_j+C_j-D_j)$ & $0\le K\le n-1$\\
$7(n+K)+1$ & $7K$ & $-B_{n+K}+A_K+\sum_{j<K}(A_j-C_j+D_j)$ & $0\le K\le n$\\
$7(n+K)+2$ & $7K+1$ & $-C_{n+K}+A_K-B_K+\sum_{j<K}(A_j-B_j+D_j)$ & $0\le K\le n-1$\\
$7(n+K)+3$ & $7K+2$ & $U_K-D_K$ & $0\le K\le n-1$\\
$7(n+K)+4$ & $7K+3$ & $U_K-D_K$ & $0\le K\le n-1$\\
$7(n+K)+5$ & $7K+4$ & $D_{n+K}+\sum_{j\le K}(A_j-B_j-C_j)$ & $0\le K\le n-1$\\
$7(n+K)+6$ & $7K+5$ & $U_K$ & $0\le K\le n-1$\\
\bottomrule
\end{tabular}
\end{center}

The ranges of $K$ come from $7n<d\le14n+1$. As an example, take $\rho=0$: here $h=7K+6$, $S(h)=U_K$ and $S_0(h)=\sum_{j\le K}A_j$, so
\begin{align*}
a_d(n)&=A_{n+1+K}+\sum_{j\le K}(A_j-B_j-C_j+D_j)-\sum_{j\le K}A_j\\
&=A_{n+1+K}-\sum_{j\le K}(B_j+C_j-D_j).
\end{align*}
As a second example, take $\rho=5$: here $h=7K+4$, $S(h)=U_K-D_K$ and $S_5(h)=\sum_{j<K}D_j$, so the $D_j$ cancel and $a_d(n)=D_{n+K}+\sum_{j\le K}(A_j-B_j-C_j)$. The other rows are computed in the same way.

\begin{corollary}\label{cor:reduction}
Fix $n\ge2$. Let $A_m,B_m,C_m,D_m$ be the coefficients of the series $A,B,C,D$ of Lemma~\ref{lem:R}, and let $U_j=\sum_{i\le j}b_i$ be the partial sums of $b=A-B-C+D$ (Lemma~\ref{lem:block}). Theorem~A holds for all $7n<d\le 14n+1$ provided that:
\begin{enumerate}[label=\textup{(\Roman*)},nosep]
\item $U_j\le0$ for all $j\ge0$;
\item for all $K$ in the ranges of the table above,
\begin{align*}
&\text{(R0)}\quad A_{n+1+K}\ge \textstyle\sum_{j\le K}(B_j+C_j-D_j),\\
&\text{(R1)}\quad B_{n+K}\ge A_K+\textstyle\sum_{j<K}(A_j-C_j+D_j),\\
&\text{(R2)}\quad C_{n+K}\ge A_K-B_K+\textstyle\sum_{j<K}(A_j-B_j+D_j),\\
&\text{(R5)}\quad D_{n+K}+\textstyle\sum_{j\le K}(A_j-B_j-C_j)\ge0.
\end{align*}
\end{enumerate}
\end{corollary}

\begin{proof}
For residues $3,4,6$ the table gives $a_d(n)=U_K-D_K$ or $a_d(n)=U_K$. By (I) and $D_K\ge0$ (Corollary~\ref{cor:pos}) both are $\le0$, as required. For residues $0,1,2,5$ the rows of the table say that the required signs of $a_d(n)$ are exactly the inequalities (R0), (R1), (R2), (R5). Thus (I) and (II) imply Theorem~A in the band.
\end{proof}

\paragraph{Sufficient forms.} Since $A,B,C,D,R_5\succeq0$ and $D\preceq R_5$ (Corollary~\ref{cor:pos} and \eqref{eq:Rprod}), the right-hand sides of (R0)--(R5) satisfy
\begin{equation}\label{eq:suff}
\begin{aligned}
\text{(R0), (R5):}&\quad \text{right-hand side}\ \le\ \textstyle\sum_{j\le K}(B_j+C_j),\\
\text{(R1), (R2):}&\quad \text{right-hand side}\ \le\ \textstyle\sum_{j\le K}(A_j+[R_5]_j).
\end{aligned}
\end{equation}
For (R5) we read the inequality as $D_{n+K}\ge\sum_{j\le K}(B_j+C_j-A_j)$. We call \eqref{eq:suff} the \emph{sufficient forms}. Both bounds are partial sums of signed sums of the products $R_a$ with nonnegative coefficients, namely of
\[
B+C=R_8+Q^2R_1+R_7\qquad\text{and}\qquad A+R_5=R_{10}+QR_4+R_5 .
\]

\section{Proof of (I): \texorpdfstring{$U_m\le0$}{U(m) <= 0} for all \texorpdfstring{$m$}{m}}\label{sec:I}

In this section we prove statement (I) of the plan in \S\ref{sec:statement}, in the following form.

\begin{theorem}\label{thm:U}
Let $b=b(Q)=(A-B-C+D)(Q)$ be the series of Lemma~\ref{lem:block}, let $b_m=\coef mb$, and let $U_m=\sum_{j\le m}b_j$. Then $b_m\le 0$ for all $m\ge4$, and $b_m<0$ for all $m\ge10$. Consequently $U_m\le 0$ for all $m\ge0$, with equality exactly for $m\in\{0,1,3,4\}$.
\end{theorem}

The second sentence follows from the first. Indeed, $(U_0,\dots,U_5)=(0,0,-1,0,0,-1)$ by \eqref{eq:bvalues}, so $U_m\le0$ for $0\le m\le5$, with equality exactly for $m\in\{0,1,3,4\}$; and for $m\ge6$, since $b_j\le0$ for all $j\ge4$,
\begin{equation}\label{eq:Umneg}
U_m=U_5+\sum_{j=6}^{m}b_j\ \le\ U_5=-1<0 .
\end{equation}
Besides proving Theorem~\ref{thm:U}, this section builds the analytic tool that \S\S\ref{sec:II} and~\ref{sec:C} use again: an explicit version of the circle method of Hardy and Ramanujan \cite{HR18}, \cite[Ch.~5]{And} for the coefficients of signed sums of the products $R_a$ of Lemma~\ref{lem:R} (Proposition~\ref{prop:master}).
The mechanism is explained heuristically in \S\ref{ssec:heur}.

\subsection{Three analytic lemmas}\label{ssec:lemmas}

The first lemma makes \eqref{eq:heur1} precise, with an explicit bound on the relative error. It is the classical modular transformation of a theta quotient, written out with explicit constants: the numerator $\theta_a$ is transformed by the Poisson summation formula, and the denominator $(Q;Q)_\infty$ by Dedekind's transformation formula for the eta function. The product $\theta_a$ is a generalized Dedekind eta function, whose transformation law under the full modular group is known~\cite{Yan04}; we need only the inversion $\tau\mapsto-1/\tau$, with explicit error bounds. We recall both tools. For a function $f\colon\R\to\mathbb C$ we write $\hat f(\xi)=\int_\R f(y)e^{-2\pi i\xi y}\,dy$ for its Fourier transform. A function $f$ is a \emph{Schwartz function} if $f$ is infinitely differentiable and $y^kf^{(l)}(y)$ is bounded on $\R$ for all $k,l\ge0$.

\begin{classical}[Poisson summation formula; {\cite[Ch.~5]{SS03}}]
If $f\colon\R\to\mathbb C$ is a Schwartz function, then
\begin{equation}\label{eq:poisson}
\sum_{j\in\Z}f(j)=\sum_{k\in\Z}\hat f(k).
\end{equation}
\end{classical}

We apply it to Gaussians, whose Fourier transform is again a Gaussian: for $\re\alpha>0$ and $\xi\in\R$,
\begin{equation}\label{eq:gaussFT}
\int_\R e^{-\alpha y^2}e^{-2\pi i\xi y}\,dy=\sqrt{\frac\pi\alpha}\;e^{-\pi^2\xi^2/\alpha},
\end{equation}
with the principal branch of the square root. For real $\alpha>0$ this follows from the fact that $e^{-\pi x^2}$ is its own Fourier transform \cite[Ch.~5]{SS03} by the substitution $y=x\sqrt{\pi/\alpha}$. Both sides of \eqref{eq:gaussFT} are holomorphic in $\alpha$ on the half-plane $\re\alpha>0$ (for the left-hand side, differentiate under the integral sign; this is allowed because $|e^{-\alpha y^2}|=e^{-\re\alpha\,y^2}$), so the identity extends to complex $\alpha$ by the identity theorem.

The Dedekind eta function is defined for $\im\tau>0$ by
\begin{equation}\label{eq:etadef}
\eta(\tau)=e^{\pi i\tau/12}\prod_{n\ge1}\big(1-e^{2\pi in\tau}\big).
\end{equation}

\begin{classical}[Dedekind's transformation formula; {\cite[Ch.~3]{Apo}}]
For $\im\tau>0$,
\begin{equation}\label{eq:etatrans}
\eta\Big(-\frac1\tau\Big)=\sqrt{-i\tau}\;\eta(\tau),
\end{equation}
where the square root is the principal branch (positive for $\tau\in i\R_{>0}$).
\end{classical}

\begin{lemma}[transformation; {\cite[Ch.~5]{SS03}}, {\cite[Ch.~3]{Apo}}]\label{lem:transf}
Let $1\le a\le20$ and let $R_a(Q)=(Q^a,Q^{21-a},Q^{21};Q^{21})_\infty/(Q;Q)_\infty$ be the product of Lemma~\ref{lem:R}. Put
\begin{equation}\label{eq:sgamma}
s_a=\sin\frac{\pi a}{21},\qquad \gamma_a=\frac{(2a-21)^2}{168}-\frac1{24},\qquad \nu=\frac{\pi^2}7,
\end{equation}
and, for $w>0$,
\begin{equation}\label{eq:delta1}
\delta_1(w)=\csc\frac{\pi}{21}\,\big(e^{4\pi^2w/21}-1\big)^{-1},\qquad \tilde q(w)=e^{-4\pi^2w},
\end{equation}
\begin{equation}\label{eq:Estar}
\Es(w)=\delta_1(w)+2\tilde q(w)\big(1+\delta_1(w)\big).
\end{equation}
Let $z\in\mathbb C$ with $\re z>0$, put $w:=\re(1/z)$, so that $w=\re z/|z|^2>0$, and assume $\tilde q(w)\le\frac14$. Then
\begin{equation}\label{eq:transf}
R_a(e^{-z})=\frac{2s_a}{\sqrt{21}}\exp\Big(\frac{\nu}{z}+\gamma_az\Big)\big(1+E_a(z)\big),\qquad |E_a(z)|\le\Es(w).
\end{equation}
For real $z>0$ the error $E_a(z)$ is real. The function $\Es$ is decreasing on $(0,\infty)$.
\end{lemma}

\begin{proof}
Throughout the proof all square roots are principal branches, and $w=\re(1/z)>0$. We use several times that, for every real $c$,
\begin{equation}\label{eq:absexp}
\big|e^{-c/z}\big|=e^{-c\,\re(1/z)}=e^{-cw}.
\end{equation}

\emph{Step 1: the theta function.} By \eqref{eq:JTP} with $x=Q^{21}$, $y=Q^a$, we have $\theta_a(Q)=\sum_{j}(-1)^jQ^{21\binom j2+aj}$. Complete the square:
\begin{equation}\label{eq:square}
21\binom j2+aj=\frac{21}2(j-\beta)^2-\frac{21}2\beta^2,\qquad \beta=\frac{21-2a}{42}.
\end{equation}
With $Q=e^{-z}$, $(-1)^j=e^{i\pi j}$ and $\alpha=21z/2$ (so $\re\alpha>0$) this gives
\begin{equation}\label{eq:thetaf}
\theta_a(e^{-z})=e^{\alpha\beta^2}\sum_{j\in\Z}f(j),\qquad f(y)=e^{i\pi y}e^{-\alpha(y-\beta)^2},\qquad \alpha\beta^2=\frac{z(21-2a)^2}{168}.
\end{equation}
The function $f$ is a Schwartz function, since each derivative $f^{(l)}$ is a polynomial in $y$ times $f$, and $|f(y)|=e^{-\re\alpha\,(y-\beta)^2}$. By \eqref{eq:gaussFT} with $\xi=k-\frac12$, after the shift $y\mapsto y+\beta$,
\begin{equation}\label{eq:fhat}
\hat f(k)=\int_\R e^{-\alpha(y-\beta)^2}e^{-2\pi i(k-\frac12)y}\,dy=e^{-2\pi i(k-\frac12)\beta}\sqrt{\frac\pi\alpha}\;e^{-\pi^2(k-\frac12)^2/\alpha}.
\end{equation}
By the Poisson summation formula \eqref{eq:poisson}, $\sum_jf(j)=\sum_k\hat f(k)$. The map $k\mapsto1-k$ is a bijection from $\{k\le0\}$ onto $\{k\ge1\}$ and replaces $k-\frac12$ by $-(k-\frac12)$; so, pairing $k$ with $1-k$,
\begin{align*}
\sum_{k\in\Z}\hat f(k)&=\sqrt{\frac\pi\alpha}\sum_{k\ge1}\Big(e^{-2\pi i(k-\frac12)\beta}+e^{2\pi i(k-\frac12)\beta}\Big)e^{-\pi^2(k-\frac12)^2/\alpha}\\
&=\sqrt{\frac\pi\alpha}\sum_{k\ge1}2\cos\big((2k-1)\pi\beta\big)\,e^{-\pi^2(2k-1)^2/(4\alpha)} .
\end{align*}
Since $\sqrt{\pi/\alpha}=\sqrt{2\pi/(21z)}$ and $4\alpha=42z$, we obtain
\begin{equation}\label{eq:thetaz}
\theta_a(e^{-z})=\sqrt{\frac{2\pi}{21z}}\;e^{z(21-2a)^2/168}\;2\sum_{k\ge1}\cos\big((2k-1)\pi\beta\big)\,e^{-\pi^2(2k-1)^2/(42z)} .
\end{equation}
Here $\cos(\pi\beta)=\cos(\frac\pi2-\frac{\pi a}{21})=s_a>0$. Let
\begin{equation}\label{eq:Ta}
T_a(z):=\sqrt{\frac{2\pi}{21z}}\;e^{z(21-2a)^2/168}\;2s_a\,e^{-\pi^2/(42z)}
\end{equation}
be the term $k=1$ of \eqref{eq:thetaz}, and define $\epsilon_1(z)$ by $\theta_a(e^{-z})=T_a(z)\big(1+\epsilon_1(z)\big)$. Dividing \eqref{eq:thetaz} by $T_a(z)$ gives
\begin{equation}\label{eq:eps1sum}
\epsilon_1(z)=\frac{\theta_a(e^{-z})}{T_a(z)}-1=\sum_{k\ge2}\frac{\cos((2k-1)\pi\beta)}{s_a}\;e^{-\pi^2((2k-1)^2-1)/(42z)} .
\end{equation}
We bound the terms of \eqref{eq:eps1sum}. First, $|\cos((2k-1)\pi\beta)|\le1$ and $s_a\ge s_1=\sin\frac\pi{21}$, because $\frac{\pi a}{21}\in[\frac\pi{21},\pi-\frac\pi{21}]$ for $1\le a\le20$. Second, by \eqref{eq:absexp}, the exponential factor has modulus $e^{-\pi^2((2k-1)^2-1)w/42}$, and $(2k-1)^2-1=4k(k-1)\ge8(k-1)$ for $k\ge2$. Hence, summing a geometric series with ratio $e^{-4\pi^2w/21}<1$,
\begin{equation}\label{eq:eps1bound}
\begin{aligned}
|\epsilon_1(z)|&\le\sum_{k\ge2}\csc\frac\pi{21}\;e^{-8\pi^2(k-1)w/42}=\csc\frac\pi{21}\sum_{m\ge1}\big(e^{-4\pi^2w/21}\big)^m\\
&=\csc\frac\pi{21}\;\frac{e^{-4\pi^2w/21}}{1-e^{-4\pi^2w/21}}=\frac{\csc\frac\pi{21}}{e^{4\pi^2w/21}-1}=\delta_1(w).
\end{aligned}
\end{equation}
In other words, $\theta_a(e^{-z})$ differs from its first term $T_a(z)$ by a relative error of at most $\delta_1(w)$:
\begin{equation}\label{eq:thetarel}
\Big|\frac{\theta_a(e^{-z})}{T_a(z)}-1\Big|\le\delta_1(w),\qquad\text{hence}\qquad 1-\delta_1(w)\le\Big|\frac{\theta_a(e^{-z})}{T_a(z)}\Big|\le1+\delta_1(w).
\end{equation}

\emph{Step 2: the eta function.} Put $\tau=iz/(2\pi)$, so that $\im\tau=\re z/(2\pi)>0$ and $e^{2\pi i\tau}=e^{-z}$. Then $\eta(\tau)=e^{-z/24}(e^{-z};e^{-z})_\infty$ by \eqref{eq:etadef}. Moreover $-1/\tau=2\pi i/z$, so $e^{2\pi i(-1/\tau)}=e^{-4\pi^2/z}=:\tilde Q$ and $\eta(-1/\tau)=e^{-\pi^2/(6z)}(\tilde Q;\tilde Q)_\infty$. Finally $\sqrt{-i\tau}=\sqrt{z/(2\pi)}$. Dedekind's transformation formula \eqref{eq:etatrans} therefore reads
\begin{equation}\label{eq:etaz}
(e^{-z};e^{-z})_\infty=\sqrt{\frac{2\pi}z}\;e^{-\pi^2/(6z)+z/24}\,(\tilde Q;\tilde Q)_\infty .
\end{equation}
By \eqref{eq:absexp}, $|\tilde Q|=e^{-4\pi^2w}=\tilde q(w)\le\frac14$; in particular $(\tilde Q;\tilde Q)_\infty\ne0$. Define $\epsilon_2(z)$ by
\begin{equation}\label{eq:eps2def}
\frac1{(\tilde Q;\tilde Q)_\infty}=1+\epsilon_2(z).
\end{equation}
Since $1/(\tilde Q;\tilde Q)_\infty=\sum_{N\ge0}p(N)\tilde Q^N$ with the partition function $p(N)$ (Euler's generating function \cite[Ch.~1]{And}), and since $p(N)\le2^{N-1}$ for $N\ge1$ (ordering the parts turns a partition of $N$ into one of the $2^{N-1}$ compositions of $N$),
\begin{equation}\label{eq:pbound}
\begin{aligned}
|\epsilon_2(z)|&=\Big|\sum_{N\ge1}p(N)\tilde Q^N\Big|\le\sum_{N\ge1}p(N)\tilde q^{\,N}\\
&\le\sum_{N\ge1}2^{N-1}\tilde q^{\,N}=\frac{\tilde q}{1-2\tilde q}\le2\tilde q ,
\end{aligned}
\end{equation}
where $\tilde q=\tilde q(w)$; the geometric series converges because $2\tilde q\le\frac12$, and the last step uses $1-2\tilde q\ge\frac12$.

\emph{Step 3: combining.} By \eqref{eq:Rdef}, $R_a(e^{-z})=\theta_a(e^{-z})/(e^{-z};e^{-z})_\infty$. We insert $\theta_a(e^{-z})=T_a(z)(1+\epsilon_1(z))$ from Step~1 in the numerator, and \eqref{eq:etaz} together with \eqref{eq:eps2def} in the denominator:
\begin{equation}\label{eq:Raprod}
\begin{aligned}
R_a(e^{-z})&=\frac{T_a(z)\,\big(1+\epsilon_1(z)\big)}{\sqrt{2\pi/z}\;e^{-\pi^2/(6z)+z/24}\,(\tilde Q;\tilde Q)_\infty}\\
&=\frac{T_a(z)}{\sqrt{2\pi/z}\;e^{-\pi^2/(6z)+z/24}}\;\big(1+\epsilon_1(z)\big)\big(1+\epsilon_2(z)\big).
\end{aligned}
\end{equation}
We compute the first factor of \eqref{eq:Raprod}. Since $\re z>0$, we have $|\arg z|<\frac\pi2$, so the principal roots satisfy $\sqrt{c/z}=\sqrt c/\sqrt z$ for every $c>0$; hence $\sqrt{2\pi/(21z)}\big/\sqrt{2\pi/z}=1/\sqrt{21}$. For the exponentials,
\[
-\frac{\pi^2}{42z}+\frac{\pi^2}{6z}=\frac{(7-1)\pi^2}{42z}=\frac{\pi^2}{7z}=\frac{\nu}{z},\qquad\frac{(21-2a)^2}{168}\,z-\frac{z}{24}=\gamma_az .
\]
Therefore, by the definition \eqref{eq:Ta} of $T_a$,
\begin{equation}\label{eq:mainfactor}
\frac{T_a(z)}{\sqrt{2\pi/z}\;e^{-\pi^2/(6z)+z/24}}=\frac{2s_a}{\sqrt{21}}\exp\Big(\frac\nu z+\gamma_az\Big).
\end{equation}
By \eqref{eq:Raprod} and \eqref{eq:mainfactor}, the formula \eqref{eq:transf} holds with
\begin{equation}\label{eq:Ea}
E_a(z):=\big(1+\epsilon_1(z)\big)\big(1+\epsilon_2(z)\big)-1=\epsilon_1(z)+\epsilon_2(z)+\epsilon_1(z)\,\epsilon_2(z).
\end{equation}
By the triangle inequality, \eqref{eq:eps1bound} and \eqref{eq:pbound},
\begin{equation}\label{eq:Eachain}
\begin{aligned}
|E_a(z)|&\le|\epsilon_1(z)|+|\epsilon_2(z)|+|\epsilon_1(z)|\,|\epsilon_2(z)|\\
&\le\delta_1(w)+2\tilde q(w)+2\tilde q(w)\,\delta_1(w)=\Es(w).
\end{aligned}
\end{equation}
For real $z>0$ we have $R_a(e^{-z})>0$ by \eqref{eq:Rprod}, and the right-hand side of \eqref{eq:mainfactor} is real and positive; so $1+E_a(z)$ is their quotient, a real number, and $E_a(z)$ is real. Finally, $\delta_1(w)$ and $\tilde q(w)$ are positive and decreasing functions of $w>0$; hence so is $2\tilde q(w)\delta_1(w)$, and so is the sum $\Es(w)=\delta_1(w)+2\tilde q(w)+2\tilde q(w)\delta_1(w)$. This proves the lemma.
\end{proof}

On the major arc the Cauchy integral reduces to the integrals in \eqref{eq:heur2}. The next lemma gives explicit lower bounds for them. We split the range of $u$ into an inner region, where the integrand is close to the Gaussian $e^{2X-Xu^2}$, and two outer regions, where it is small; this is the saddle-point method \cite[\S VIII.3]{FS09} with explicit constants.

\begin{lemma}[Gaussian integrals; cf.\ {\cite[\S VIII.3]{FS09}}]\label{lem:gauss}
For $X\ge 27$ let
\begin{equation}\label{eq:I01}
I_0=\int_{-3}^{3}e^{X(1-iu)+X/(1-iu)}\,du,\quad I_1=\int_{-3}^3e^{X(1-iu)+X/(1-iu)}(1-iu)\,du,
\end{equation}
and
\begin{equation}\label{eq:kappa}
\kappa(X)=\erf(X^{1/6})-\frac{27}{16X}-2\erfc\big(X^{1/6}/\sqrt2\big)-4\sqrt{10}\,e^{-X/2}\sqrt{X/\pi}.
\end{equation}
Then $I_0$ and $I_1$ are real, and
\begin{equation}\label{eq:I01low}
I_0\ \ge\ e^{2X}\sqrt{\frac\pi X}\,\kappa(X),\qquad I_1\ \ge\ e^{2X}\sqrt{\frac\pi X}\,\kappa(X).
\end{equation}
Moreover, $\kappa$ is increasing on $(1,\infty)$ and $\kappa(27)=0.75661\ldots$; hence $\kappa(X)\ge\kappa(27)>0.75$ and $I_0,I_1>0$ for all $X\ge27$.
\end{lemma}

\begin{proof}
\emph{Reality.} Denote the exponent by $\mathcal E(u):=X(1-iu)+X/(1-iu)$. Since $1/(1-iu)=(1+iu)/(1+u^2)$,
\begin{equation}\label{eq:Eu}
\begin{aligned}
\mathcal E(u)&=X-iXu+\frac{X}{1+u^2}+\frac{iXu}{1+u^2}=\Big(2X-\frac{Xu^2}{1+u^2}\Big)-i\,\frac{Xu^3}{1+u^2}\\
&=2X-\frac{Xu^2}{1+u^2}-i\psi(u),\qquad \psi(u):=\frac{Xu^3}{1+u^2}.
\end{aligned}
\end{equation}
The real part of $\mathcal E$ is even and the imaginary part is odd, so $\mathcal E(-u)=\overline{\mathcal E(u)}$; likewise $1-i(-u)=\overline{1-iu}$. The substitution $u\mapsto-u$ maps $[-3,3]$ onto itself, and therefore
\begin{align*}
I_0&=\int_{-3}^{3}e^{\mathcal E(u)}\,du=\int_{-3}^{3}e^{\mathcal E(-u)}\,du=\int_{-3}^{3}\overline{e^{\mathcal E(u)}}\,du=\overline{I_0},\\
I_1&=\int_{-3}^{3}e^{\mathcal E(u)}(1-iu)\,du=\int_{-3}^{3}e^{\mathcal E(-u)}(1+iu)\,du=\int_{-3}^{3}\overline{e^{\mathcal E(u)}(1-iu)}\,du=\overline{I_1}.
\end{align*}
Hence $I_0$ and $I_1$ are real, and each equals the integral of the real part of its integrand. By \eqref{eq:Eu}, $e^{\mathcal E(u)}=e^{2X}W(u)\big(\cos\psi(u)-i\sin\psi(u)\big)$ with
\[
W(u):=e^{-Xu^2/(1+u^2)},
\]
and $\re\big[(\cos\psi-i\sin\psi)(1-iu)\big]=\cos\psi-u\sin\psi$. Thus
\begin{equation}\label{eq:I01real}
I_k=e^{2X}\!\int_{-3}^{3}\!W(u)\,B_k(u)\,du\qquad(k=0,1),
\end{equation}
where the \emph{brackets} $B_0$ and $B_1$ are the real parts of $e^{-i\psi(u)}$ and of $e^{-i\psi(u)}(1-iu)$, respectively:
\begin{equation}\label{eq:brackets}
B_0(u):=\cos\psi(u),\qquad B_1(u):=\cos\psi(u)-u\sin\psi(u).
\end{equation} We split $[-3,3]$ into three regions and write accordingly
\begin{equation}\label{eq:Isplit}
e^{-2X}I_k=\mathcal J_k^{\mathrm{in}}+\mathcal J_k^{\mathrm{mid}}+\mathcal J_k^{\mathrm{out}},
\end{equation}
where $\mathcal J_k^{\mathrm{in}}$, $\mathcal J_k^{\mathrm{mid}}$, $\mathcal J_k^{\mathrm{out}}$ are the integrals of $WB_k$ over $|u|\le u_0$, $u_0<|u|\le1$ and $1<|u|\le3$, with $u_0:=X^{-1/3}\le\frac13$. We use the Gaussian integrals
\begin{equation}\label{eq:gaussmom}
\int_\R e^{-Xu^2}u^{2j}\,du=\Gamma\big(j+\tfrac12\big)X^{-j-1/2},\qquad j\ge0,
\end{equation}
which equal $\sqrt{\pi/X}$, $\frac34\sqrt\pi X^{-5/2}$ and $\frac{15}8\sqrt\pi X^{-7/2}$ for $j=0,2,3$ (substitute $v=Xu^2$); and, for $x\ge0$, $\int_{-x}^{x}e^{-v^2}dv=\sqrt\pi\erf(x)$ and $\int_x^\infty e^{-v^2}dv=\frac{\sqrt\pi}2\erfc(x)$.
\begin{itemize}
\item \emph{Inner region $|u|\le u_0=X^{-1/3}$.} Here $|\psi(u)|\le X|u|^3\le Xu_0^3=1$. Hence $\cos\psi\ge1-\psi^2/2\ge1-X^2u^6/2$ and $-u\sin\psi\ge-|u|\,|\psi|\ge-Xu^4$, so both brackets are bounded below by
\[
L(u):=1-\frac{X^2u^6}2-Xu^4\ \ge\ 1-\frac{X^2u_0^6}2-Xu_0^4=\frac12-X^{-1/3}\ \ge\ \frac12-\frac13=\frac16>0 .
\]
Moreover $W(u)\ge e^{-Xu^2}$, since $u^2/(1+u^2)\le u^2$. Using $W\ge0$, $B_k\ge L\ge0$ and then \eqref{eq:gaussmom},
\begin{align*}
\mathcal J_k^{\mathrm{in}}&\ge\int_{|u|\le u_0}W(u)L(u)\,du\ \ge\ \int_{|u|\le u_0}e^{-Xu^2}L(u)\,du\\
&\ge\int_{|u|\le u_0}e^{-Xu^2}du-\int_\R e^{-Xu^2}\Big(\frac{X^2u^6}2+Xu^4\Big)du\\
&=\sqrt{\frac\pi X}\,\erf(X^{1/6})-\Big(\frac{15}{16}+\frac{12}{16}\Big)\frac1X\sqrt{\frac\pi X}=\sqrt{\frac\pi X}\Big(\erf(X^{1/6})-\frac{27}{16X}\Big);
\end{align*}
here the substitution $v=\sqrt X\,u$ and $\sqrt X\,u_0=X^{1/6}$ give
\[
\int_{|u|\le u_0}e^{-Xu^2}du=\frac{1}{\sqrt X}\int_{|v|\le X^{1/6}}e^{-v^2}dv=\sqrt{\frac\pi X}\,\erf\big(X^{1/6}\big).
\]
\item \emph{Middle region $u_0<|u|\le1$.} Here $1+u^2\le2$, so $W(u)\le e^{-Xu^2/2}$. Both brackets satisfy $|B_k(u)|\le\sqrt{1+u^2}\le\sqrt2$: for $B_0$ this is $|\cos\psi|\le1$, and for $B_1$ it is the Cauchy--Schwarz inequality $|1\cdot\cos\psi+(-u)\sin\psi|\le\sqrt{1+u^2}\,\sqrt{\cos^2\psi+\sin^2\psi}$. With the substitution $v=u\sqrt{X/2}$, which maps $u_0$ to $X^{1/6}/\sqrt2$,
\begin{align*}
\mathcal J_k^{\mathrm{mid}}&\ge-\int_{u_0<|u|\le1}W|B_k|\,du\ \ge\ -\sqrt2\cdot2\int_{u_0}^\infty e^{-Xu^2/2}du\\
&=-2\sqrt2\,\sqrt{\frac2X}\;\frac{\sqrt\pi}2\,\erfc\Big(\frac{X^{1/6}}{\sqrt2}\Big)=-2\sqrt{\frac\pi X}\;\erfc\Big(\frac{X^{1/6}}{\sqrt2}\Big).
\end{align*}
\item \emph{Outer region $1<|u|\le3$.} Here $u^2/(1+u^2)\ge\frac12$, so $W(u)\le e^{-X/2}$; the brackets satisfy $|B_k(u)|\le\sqrt{1+u^2}\le\sqrt{10}$, as above; and the region has length $4$. Hence
\[
\mathcal J_k^{\mathrm{out}}\ge-4\sqrt{10}\,e^{-X/2}=-\sqrt{\frac\pi X}\cdot4\sqrt{10}\,e^{-X/2}\sqrt{\frac X\pi}.
\]
\end{itemize}
Adding the three bounds in \eqref{eq:Isplit} gives
\begin{align*}
e^{-2X}I_k\ &\ge\ \sqrt{\frac\pi X}\Big(\erf(X^{1/6})-\frac{27}{16X}-2\erfc\Big(\frac{X^{1/6}}{\sqrt2}\Big)-4\sqrt{10}\,e^{-X/2}\sqrt{\frac X\pi}\Big)\\
&=\sqrt{\frac\pi X}\,\kappa(X),
\end{align*}
which is \eqref{eq:I01low}.

\emph{Monotonicity and positivity of $\kappa$.} Each of the four terms of \eqref{eq:kappa} is increasing in $X$ on $(1,\infty)$: $\erf$ is increasing and $X^{1/6}$ increases; $-27/(16X)$ increases; $\erfc$ is decreasing, so $-2\erfc(X^{1/6}/\sqrt2)$ increases; and
\[
\frac{d}{dX}\Big(e^{-X/2}\sqrt X\Big)=\frac{e^{-X/2}}{2\sqrt X}\,(1-X)<0\qquad(X>1),
\]
so $-4\sqrt{10}\,e^{-X/2}\sqrt{X/\pi}$ increases. The value $\kappa(27)=0.75661\ldots$ is a direct evaluation (Remark~\ref{rem:numerics}). Hence $\kappa(X)\ge\kappa(27)>0.75$ for $X\ge27$, and by \eqref{eq:I01low} $I_0,I_1>0$. This completes the proof.
\end{proof}

On the minor arc, i.e.\ away from $Q\approx1$, we do not need an asymptotic formula, only an upper bound. The next lemma shows that $|R_a|$ there is smaller than $R_a(e^{-t})$ by a factor $e^{-\Sigma_a(\varphi,t)}$ with $\Sigma_a(\varphi,t)\ge\Sigma_{\min}(t)=\lambda_0/t-\frac52-7t$. We compare $\log|R_a|$ with $\log R_a$ termwise, as in the proof of Meinardus' theorem \cite[Ch.~6]{And}; compare also the tail estimates of \cite[\S9]{WK}.

\begin{lemma}[minor arcs; cf.\ {\cite[Ch.~6]{And}}]\label{lem:minor}
Let $a\in\{1,\dots,10\}$, let $\mathcal A_a=\{k\ge1:k\not\equiv0,\pm a\pmod{21}\}$, so that $R_a(Q)=\prod_{k\in\mathcal A_a}(1-Q^k)^{-1}$ is the product of Lemma~\ref{lem:R}, and let $t>0$ and $3t\le|\varphi|\le\pi$. Put
\begin{equation}\label{eq:Sigma}
\Sigma_a(\varphi,t):=\sum_{k\in\mathcal A_a}e^{-kt}(1-\cos k\varphi),\qquad \Sigma_{\min}(t):=\frac{\lambda_0}{t}-\frac52-7t,
\end{equation}
where
\begin{equation}\label{eq:lambda0}
\lambda_0:=1-\Big(1+\frac{36}{\pi^2}\Big)^{-1/2}-\frac27=0.25042523\ldots
\end{equation}
Then
\begin{equation}\label{eq:minorclaim}
|R_a(e^{-t+i\varphi})|\le R_a(e^{-t})\,e^{-\Sigma_a(\varphi,t)}\qquad\text{and}\qquad\Sigma_a(\varphi,t)\ge\Sigma_{\min}(t).
\end{equation}
\end{lemma}

\begin{proof}
Let $r=e^{-t}$, so that $e^{-t+i\varphi}=re^{i\varphi}$ and $r^k=e^{-kt}$.

\emph{Step 1: the bound on $|R_a|$.} For $|x|<1$ let $\operatorname{Log}(1-x)$ be the principal logarithm; then $-\operatorname{Log}(1-x)=\sum_{j\ge1}x^j/j$ and $\log|1-x|^{-1}=\re\big(-\operatorname{Log}(1-x)\big)=\sum_{j\ge1}\re(x^j)/j$. Applying this with $x=r^ke^{ik\varphi}$, for which $\re(x^j)=r^{jk}\cos(jk\varphi)$, and with $x=r^k$,
\[
\log|R_a(re^{i\varphi})|=\sum_{k\in\mathcal A_a}\sum_{j\ge1}\frac{r^{jk}\cos(jk\varphi)}{j},\qquad\log R_a(r)=\sum_{k\in\mathcal A_a}\sum_{j\ge1}\frac{r^{jk}}{j}.
\]
Both double series converge absolutely, because $\sum_k\sum_jr^{jk}/j=\sum_k\log(1-r^k)^{-1}\le\sum_kr^k/(1-r)<\infty$. Subtracting,
\begin{equation}\label{eq:logdiff}
\begin{aligned}
\log R_a(r)-\log|R_a(re^{i\varphi})|&=\sum_{k\in\mathcal A_a}\sum_{j\ge1}\frac{r^{jk}}{j}\big(1-\cos(jk\varphi)\big)\\
&\ge\ \sum_{k\in\mathcal A_a}r^k\big(1-\cos k\varphi\big)=\Sigma_a(\varphi,t),
\end{aligned}
\end{equation}
since all terms of the double sum are nonnegative and the terms with $j=1$ give $\Sigma_a(\varphi,t)$. Exponentiating \eqref{eq:logdiff} gives the first claim of \eqref{eq:minorclaim}.

\emph{Step 2: the full sum.} Let $\mathcal E_a:=\{k\ge1\}\setminus\mathcal A_a$ be the set of excluded $k$, and split
\begin{equation}\label{eq:Sigmasplit}
\Sigma_a(\varphi,t)=\Sigma^{\mathrm{full}}(\varphi,t)-\Sigma_a^{\mathrm{exc}}(\varphi,t),
\end{equation}
where
\[
\Sigma^{\mathrm{full}}(\varphi,t):=\sum_{k\ge1}e^{-kt}(1-\cos k\varphi),\qquad\Sigma_a^{\mathrm{exc}}(\varphi,t):=\sum_{k\in\mathcal E_a}e^{-kt}(1-\cos k\varphi).
\]
Writing $\cos k\varphi=\frac12(e^{ik\varphi}+e^{-ik\varphi})$, we get
\[
\Sigma^{\mathrm{full}}=\sum_{k\ge1}e^{-kt}-\frac12\sum_{k\ge1}e^{-k(t-i\varphi)}-\frac12\sum_{k\ge1}e^{-k(t+i\varphi)} .
\]
These are three geometric series with ratios $e^{-t}$, $e^{-(t-i\varphi)}$ and $e^{-(t+i\varphi)}$, all of modulus $e^{-t}<1$. By $\sum_{k\ge1}x^k=x/(1-x)=1/(x^{-1}-1)$ for $|x|<1$, and since the last two sums are complex conjugates of each other,
\begin{equation}\label{eq:fullsum}
\Sigma^{\mathrm{full}}=\frac1{e^t-1}-\frac12\Big(\frac1{e^{t-i\varphi}-1}+\frac1{e^{t+i\varphi}-1}\Big)=\frac1{e^t-1}-\re\frac1{e^{t-i\varphi}-1}.
\end{equation}
We bound the two terms of \eqref{eq:fullsum}.
\begin{itemize}
\item One has $\frac{t}{e^t-1}=\frac t2\coth\frac t2-\frac t2$, because $\frac t2\coth\frac t2=\frac t2\cdot\frac{e^t+1}{e^t-1}$. Moreover $x\coth x\ge1$ for $x>0$, i.e.\ $\tanh x\le x$, which holds because $\tanh0=0$ and $\tanh'=1-\tanh^2\le1$. Hence $\frac t{e^t-1}\ge1-\frac t2$, that is,
\[
\frac1{e^t-1}\ \ge\ \frac1t-\frac12 .
\]
\item Next, $|e^{t-i\varphi}-1|^2=(e^t\cos\varphi-1)^2+e^{2t}\sin^2\varphi=(e^t-1)^2+2e^t(1-\cos\varphi)=(e^t-1)^2+4e^t\sin^2\frac\varphi2$. We have $e^t-1\ge t$ and $e^t\ge1$, and $|\sin\frac\varphi2|\ge|\varphi|/\pi$ for $|\varphi|\le\pi$ (Jordan's inequality $\sin x\ge\frac{2x}\pi$ on $[0,\frac\pi2]$, which holds by concavity of $\sin$ there). Since $|\varphi|\ge3t$,
\[
|e^{t-i\varphi}-1|^2\ \ge\ t^2+\frac{4\varphi^2}{\pi^2}\ \ge\ t^2+\frac{36t^2}{\pi^2}=t^2\Big(1+\frac{36}{\pi^2}\Big),
\]
and therefore
\[
\re\frac1{e^{t-i\varphi}-1}\le\frac1{|e^{t-i\varphi}-1|}\le\frac{1}{t\sqrt{1+36/\pi^2}} .
\]
\end{itemize}
Inserting both bounds into \eqref{eq:fullsum},
\begin{equation}\label{eq:fullbound}
\Sigma^{\mathrm{full}}(\varphi,t)\ \ge\ \frac1t-\frac12-\frac{1}{t\sqrt{1+36/\pi^2}} .
\end{equation}

\emph{Step 3: the excluded classes.} Since $1\le a\le10<21-a\le20$, the set $\mathcal E_a$ is the disjoint union of the three progressions $\{21m:m\ge1\}$, $\{21m+a:m\ge0\}$ and $\{21m+21-a:m\ge0\}$. Using $1-\cos k\varphi\le2$ and summing three geometric series with ratio $e^{-21t}$,
\begin{equation}\label{eq:excgeom}
\begin{aligned}
\Sigma_a^{\mathrm{exc}}&\le2\sum_{k\in\mathcal E_a}e^{-kt}=2\Big(\sum_{m\ge1}e^{-21mt}+\big(e^{-at}+e^{-(21-a)t}\big)\sum_{m\ge0}e^{-21mt}\Big)\\
&=2\,\frac{e^{-21t}+e^{-at}+e^{-(21-a)t}}{1-e^{-21t}} .
\end{aligned}
\end{equation}
We bound the two parts of the last fraction separately. First, $\frac{e^{-21t}}{1-e^{-21t}}=\frac1{e^{21t}-1}\le\frac1{21t}$. Second, $e^{-at}+e^{-(21-a)t}\le2$, and by the inequality \eqref{eq:yineq} below with $y=21t$,
\[
\frac{e^{-at}+e^{-(21-a)t}}{1-e^{-21t}}\le\frac2{21t}\cdot\frac{21t}{1-e^{-21t}}\le\frac2{21t}\Big(1+\frac{21t}2+\frac{(21t)^2}{12}\Big)=\frac2{21t}+1+\frac{7t}2 .
\]
Inserting both into \eqref{eq:excgeom},
\begin{equation}\label{eq:excbound}
\Sigma_a^{\mathrm{exc}}(\varphi,t)\le2\Big(\frac1{21t}+\frac2{21t}+1+\frac{7t}2\Big)=\frac2{7t}+2+7t .
\end{equation}
It remains to prove
\begin{equation}\label{eq:yineq}
\frac{y}{1-e^{-y}}\le1+\frac y2+\frac{y^2}{12}\qquad(y>0).
\end{equation}
We multiply out, using the four expansions
\[
\begin{aligned}
e^y-1&=\sum_{N\ge1}\frac{y^N}{N!}, &\qquad \frac y2\,(e^y-1)&=\sum_{N\ge2}\frac N2\,\frac{y^N}{N!},\\
\frac{y^2}{12}\,(e^y-1)&=\sum_{N\ge3}\frac{N(N-1)}{12}\,\frac{y^N}{N!}, & ye^y&=\sum_{N\ge1}N\,\frac{y^N}{N!}.
\end{aligned}
\]
So the coefficient of $y^N/N!$ in $(1+\frac y2+\frac{y^2}{12})(e^y-1)-ye^y$ is $1-1=0$ for $N=1$, $1+1-2=0$ for $N=2$, and $1+\frac N2+\frac{N(N-1)}{12}-N=\frac{(N-3)(N-4)}{12}$ for $N\ge3$, which vanishes for $N=3,4$. Hence
\begin{align*}
e^y\Big[\Big(1+\frac y2+\frac{y^2}{12}\Big)(1-e^{-y})-y\Big]&=\Big(1+\frac y2+\frac{y^2}{12}\Big)(e^y-1)-ye^y\\
&=\sum_{N\ge5}\frac{(N-3)(N-4)}{12}\,\frac{y^N}{N!}\ \ge\ 0
\end{align*}
for $y>0$, and dividing by $e^y(1-e^{-y})>0$ gives \eqref{eq:yineq}.

\emph{Step 4: conclusion.} By \eqref{eq:Sigmasplit}, \eqref{eq:fullbound} and \eqref{eq:excbound},
\[
\Sigma_a(\varphi,t)\ \ge\ \frac1t-\frac12-\frac1{t\sqrt{1+36/\pi^2}}-\frac2{7t}-2-7t=\frac{\lambda_0}t-\frac52-7t=\Sigma_{\min}(t),
\]
which is the second claim of \eqref{eq:minorclaim}. This proves the lemma.
\end{proof}

\subsection{The master estimate}\label{ssec:master}

We now combine the three lemmas into one estimate for the coefficients of finite signed sums
\begin{equation}\label{eq:Gform}
G=\sum_jc_j\,Q^{\sigma_j}R_{a_j},\qquad c_j\in\R,\ \sigma_j\in\Z_{\ge0},\ a_j\in\{1,\dots,10\},
\end{equation}
of the products $R_a$ of Lemma~\ref{lem:R}. The series $A,B,C,D$, $b$ and $R_5$ are all of this form, by \eqref{eq:ABCD} and \eqref{eq:bR}. We extract coefficients with the following classical formula.

\begin{classical}[Cauchy's coefficient formula; {\cite[\S IV.2]{FS09}}]
Let $F(Q)=\sum_{N\ge0}F_NQ^N$ converge for $|Q|<1$, and let $0<r<1$. Then
\begin{equation}\label{eq:cauchy}
F_N=\frac1{2\pi i}\oint_{|Q|=r}\frac{F(Q)}{Q^{N+1}}\,dQ .
\end{equation}
\end{classical}

Take $r=e^{-t}$ and parametrise the circle by $Q=e^{-z}$, $z=t-i\varphi$, $-\pi\le\varphi\le\pi$; this runs once around the circle counterclockwise. Then $dQ=-e^{-z}dz=iQ\,d\varphi$ and $Q^{-N-1}dQ=iQ^{-N}d\varphi=ie^{Nz}d\varphi$, so \eqref{eq:cauchy} becomes $F_N=\frac1{2\pi}\int_{-\pi}^{\pi}F(e^{-z})e^{Nz}\,d\varphi$, which is the formula \eqref{eq:cauchyphi} used in \S\ref{ssec:heur}.

\begin{proposition}[master estimate; explicit form of {\cite{HR18}}, {\cite[Ch.~5]{And}}]\label{prop:master}
Let $G=\sum_jc_jQ^{\sigma_j}R_{a_j}$ be a finite sum as in \eqref{eq:Gform}, and let $s_a$, $\gamma_a$, $\nu$ and $\Es$ be as in Lemma~\ref{lem:transf}. Put $g_j:=\gamma_{a_j}-\sigma_j$, let
\begin{equation}\label{eq:PhiG}
\Phi_G(z):=\sum_jc_j\,s_{a_j}\,e^{g_jz}
\end{equation}
be the \emph{model function} of $G$, and for $t>0$ put
\begin{equation}\label{eq:MS}
\begin{aligned}
M_1(G;t)&:=\sum_j|c_j|\,s_{a_j}|g_j|\,e^{\sqrt{10}\,|g_j|t},\\
M_2(G;t)&:=\sum_j|c_j|\,s_{a_j}\,g_j^2\,e^{\sqrt{10}\,|g_j|t},\\
S(G;t)&:=\sum_j|c_j|\,s_{a_j}\,e^{|g_j|t}.
\end{aligned}
\end{equation}
Let $N\ge1$ satisfy $X:=X_N=\pi\sqrt{N/7}\ge27$, and put $t:=t_N=\pi/\sqrt{7N}$. Let $I_0$, $I_1$ and $\kappa(X)$ be as in Lemma~\ref{lem:gauss}, let $\Sigma_{\min}(t)$ be as in Lemma~\ref{lem:minor}, and let $G_N=\coef NG$.

Exactly one of the following two cases occurs, according to whether the value $\Phi_G(0)=\sum_jc_js_{a_j}$ is nonzero or zero.
\begin{enumerate}[label=\textup{(\alph*)},leftmargin=*,itemsep=4pt]
\item \emph{The case $\Phi_G(0)\ne0$ (nonvanishing leading constant, $k=0$).} Put $c_G:=\Phi_G(0)\ne0$ and
\begin{equation}\label{eq:eps0}
\begin{aligned}
\varepsilon_T^{(0)}&:=\sqrt{10}\;t\,M_1(G;t)\Big(1+\frac{5}{2X}\Big) &&\text{(Taylor remainder),}\\
\varepsilon_E^{(0)}&:=\sqrt{10}\;\Es\big(1/(10t)\big)\,S(G;t) &&\text{(error in Lemma~\ref{lem:transf}),}\\
\varepsilon_m^{(0)}&:=2\pi\,\big(1+\Es(1/t)\big)\,S(G;t)\;\frac{e^{-\Sigma_{\min}(t)}}{t\,\sqrt{\pi/X}} &&\text{(minor arc).}
\end{aligned}
\end{equation}
Then
\begin{equation}\label{eq:GN0}
G_N=c_G\cdot\frac{2}{\sqrt{21}}\,\frac{t}{2\pi}\,I_0+\Delta^{(0)}_N,
\end{equation}
where
\begin{equation}\label{eq:Delta0}
|\Delta^{(0)}_N|\le\frac{2}{\sqrt{21}}\,\frac{t}{2\pi}\,e^{2X}\sqrt{\frac{\pi}{X}}\;\big(\varepsilon_T^{(0)}+\varepsilon_E^{(0)}+\varepsilon_m^{(0)}\big).
\end{equation}
Consequently, if
\begin{equation}\label{eq:rho0}
\rho_0(G;N):=\frac{\varepsilon_T^{(0)}+\varepsilon_E^{(0)}+\varepsilon_m^{(0)}}{|c_G|\,\kappa(X)}<1,
\end{equation}
then $G_N$ has the sign of $c_G$, and
\begin{equation}\label{eq:masterLB0}
|G_N|\ \ge\ \frac{2}{\sqrt{21}}\,|c_G|\,\frac{t}{2\pi}\,e^{2X}\sqrt{\frac{\pi}{X}}\;\kappa(X)\,\big(1-\rho_0(G;N)\big)>0.
\end{equation}
\item \emph{The case $\Phi_G(0)=0$ (cancelling leading constants, $k=1$).} Put $\lambda:=\Phi_G'(0)=\sum_jc_js_{a_j}g_j$ and
\begin{equation}\label{eq:eps1}
\begin{aligned}
\varepsilon_T^{(1)}&:=\frac{\sqrt{10}}{2}\;t\,M_2(G;t)\Big(1+\frac{5}{X}\Big) &&\text{(Taylor remainder),}\\
\varepsilon_E^{(1)}&:=\sqrt{10}\;\Es\big(1/(10t)\big)\,S(G;t)\,\frac1t &&\text{(error in Lemma~\ref{lem:transf}),}\\
\varepsilon_m^{(1)}&:=2\pi\,\big(1+\Es(1/t)\big)\,S(G;t)\;\frac{e^{-\Sigma_{\min}(t)}}{t^2\sqrt{\pi/X}} &&\text{(minor arc).}
\end{aligned}
\end{equation}
Then
\begin{equation}\label{eq:GN1}
G_N=\lambda\cdot\frac{2}{\sqrt{21}}\,\frac{t^2}{2\pi}\,I_1+\Delta^{(1)}_N,
\end{equation}
where
\begin{equation}\label{eq:Delta1}
|\Delta^{(1)}_N|\le\frac{2}{\sqrt{21}}\,\frac{t^2}{2\pi}\,e^{2X}\sqrt{\frac{\pi}{X}}\;\big(\varepsilon_T^{(1)}+\varepsilon_E^{(1)}+\varepsilon_m^{(1)}\big).
\end{equation}
Consequently, if $\lambda\ne0$ and
\begin{equation}\label{eq:rho1}
\rho_1(G;N):=\frac{\varepsilon_T^{(1)}+\varepsilon_E^{(1)}+\varepsilon_m^{(1)}}{|\lambda|\,\kappa(X)}<1,
\end{equation}
then $G_N$ has the sign of $\lambda$, and
\begin{equation}\label{eq:masterLB1}
|G_N|\ \ge\ \frac{2}{\sqrt{21}}\,|\lambda|\,\frac{t^2}{2\pi}\,e^{2X}\sqrt{\frac{\pi}{X}}\;\kappa(X)\,\big(1-\rho_1(G;N)\big)>0.
\end{equation}
\end{enumerate}
\end{proposition}

In case~(a) the model function does not vanish at $0$ (order $k=0$); in case~(b) with $\lambda\ne0$ it has a simple zero at $0$ (order $k=1$). In both cases the main term comes from the lowest nonvanishing Taylor term of the model function, the constant $c_G$ in (a) and the linear term $\lambda z$ in (b), and it has size $t^{k+1}e^{2X}\sqrt{\pi/X}$, in accordance with \eqref{eq:heur2}. The three errors correspond to the three lines of the table in \S\ref{ssec:heur}. In (b) the main term is smaller than in (a) by the factor $t\asymp N^{-1/2}$. Therefore $\varepsilon_E^{(1)}$ and $\varepsilon_m^{(1)}$ carry an extra factor $1/t$, which is harmless since both decay exponentially in $1/t$, and the Taylor remainder is of second order, so $\varepsilon_T^{(1)}$ involves $M_2$ instead of $M_1$ and is still $O(t)$. Part~(a) is applied to $A,B,C,D$ in \S\ref{sec:II}, where $c_G>0$; part~(b) is applied to $b$ in \S\ref{ssec:proofI}, where $\Phi_b(0)=0$ (Lemma~\ref{lem:F0}).

\begin{proof}
The first three steps do not depend on the value of $\Phi_G(0)$: they reduce $G_N$ to an integral of the model function $\Phi_G$ over the major arc, up to two explicit errors. Steps~4 and~5 then treat the cases (a) and (b) separately.

\emph{Step 1: setup.} By Cauchy's coefficient formula \eqref{eq:cauchy} on the circle $|Q|=e^{-t}$, in the form \eqref{eq:cauchyphi},
\[
G_N=\frac1{2\pi}\int_{-\pi}^{\pi}G(e^{-z})\,e^{Nz}\,d\varphi,\qquad z=t-i\varphi .
\]
We split the integral into the major arc $|\varphi|\le3t$ and the minor arc $3t<|\varphi|\le\pi$. Note that $tX=\nu$; since $X\ge27$, we have $t=\nu/X\le\nu/27=0.05222\ldots<0.053$.

\emph{Step 2: the major arc.} Write $\varphi=tu$, so $z=t(1-iu)$ with $|u|\le3$, $d\varphi=t\,du$ and $|z|=t\sqrt{1+u^2}\le\sqrt{10}\,t$. Since $\nu/t=Nt=X$, the exponent is the function $\mathcal E(u)$ of \eqref{eq:Eu}, and by \eqref{eq:Eu} and $1+u^2\le10$,
\begin{equation}\label{eq:expo}
\begin{aligned}
&\frac\nu z+Nz=X\Big(\frac1{1-iu}+(1-iu)\Big)=\mathcal E(u),\\
&\big|e^{\nu/z+Nz}\big|=e^{\re\mathcal E(u)}=e^{2X-Xu^2/(1+u^2)}\le e^{2X-Xu^2/10}.
\end{aligned}
\end{equation}
Moreover
\[
\re\frac1z=\re\frac{1+iu}{t(1+u^2)}=\frac1{t(1+u^2)}\ \ge\ \frac1{10t},
\]
and $\tilde q(1/(10t))=e^{-4\pi^2/(10t)}\le e^{-4\pi^2/0.53}<10^{-32}<\frac14$.
So Lemma~\ref{lem:transf} applies to each $R_{a_j}$ at the point $z$, and, because $\Es$ is decreasing, $|E_{a_j}(z)|\le\Es(\re(1/z))\le\Es(1/(10t))$. With $Q^{\sigma_j}=e^{-\sigma_jz}$ and $g_j=\gamma_{a_j}-\sigma_j$,
\begin{equation}\label{eq:Gmajor}
G(e^{-z})=\sum_jc_je^{-\sigma_jz}\,\frac{2s_{a_j}}{\sqrt{21}}\,e^{\nu/z+\gamma_{a_j}z}\big(1+E_{a_j}(z)\big)=\frac{2}{\sqrt{21}}\,e^{\nu/z}\big(\Phi_G(z)+\mathcal T(z)\big),
\end{equation}
where
\[
\mathcal T(z):=\sum_jc_js_{a_j}e^{g_jz}E_{a_j}(z).
\]
Hence the major arc contributes $J_\Phi+J_{\mathcal T}$, where
\begin{equation}\label{eq:Jdefs}
\begin{aligned}
J_\Phi&:=\frac1{2\pi}\int_{|\varphi|\le3t}\frac{2}{\sqrt{21}}\,e^{\nu/z+Nz}\,\Phi_G(z)\,d\varphi,\\
J_{\mathcal T}&:=\frac1{2\pi}\int_{|\varphi|\le3t}\frac{2}{\sqrt{21}}\,e^{\nu/z+Nz}\,\mathcal T(z)\,d\varphi .
\end{aligned}
\end{equation}
We record three facts for later use.
\begin{itemize}
\item \emph{Gaussian integrals.} From $\int_\R e^{-\alpha u^2}du=\sqrt{\pi/\alpha}$ and $\int_\R u^2e^{-\alpha u^2}du=\frac1{2\alpha}\sqrt{\pi/\alpha}$ $(\alpha>0)$ with $\alpha=X/10$,
\begin{equation}\label{eq:gaussint}
\int_\R e^{-Xu^2/10}\,du=\sqrt{10}\,\sqrt{\frac\pi X},\qquad\int_\R u^2e^{-Xu^2/10}\,du=\frac5X\,\sqrt{10}\,\sqrt{\frac\pi X}.
\end{equation}
The integrands are nonnegative, so the integrals over $[-3,3]$ are at most these values.
\item \emph{Derivatives of $\Phi_G$.} We have $\Phi_G'(\zeta)=\sum_jc_js_{a_j}g_je^{g_j\zeta}$ and $\Phi_G''(\zeta)=\sum_jc_js_{a_j}g_j^2e^{g_j\zeta}$. For $|\zeta|\le\sqrt{10}\,t$, $|e^{g_j\zeta}|=e^{g_j\re\zeta}\le e^{|g_j||\zeta|}\le e^{\sqrt{10}|g_j|t}$, hence
\begin{equation}\label{eq:PhiDer}
|\Phi_G'(\zeta)|\le M_1(G;t),\qquad|\Phi_G''(\zeta)|\le M_2(G;t)\qquad(|\zeta|\le\sqrt{10}\,t).
\end{equation}
In particular this holds on the segment $[0,z]$, since $|sz|\le|z|\le\sqrt{10}\,t$ for $0\le s\le1$.
\item \emph{Transformation error.} Since $|e^{g_jz}|=e^{g_j\re z}=e^{g_jt}\le e^{|g_j|t}$ and $|E_{a_j}(z)|\le\Es(1/(10t))$,
\[
|\mathcal T(z)|\le\sum_j|c_j|\,s_{a_j}\,e^{|g_j|t}\,|E_{a_j}(z)|\le\Es\big(1/(10t)\big)\,S(G;t).
\]
Hence, by \eqref{eq:expo}, $d\varphi=t\,du$ and \eqref{eq:gaussint},
\begin{equation}\label{eq:JT}
\begin{aligned}
|J_{\mathcal T}|&\le\frac{2}{\sqrt{21}}\,\frac{t}{2\pi}\,\Es\big(1/(10t)\big)S(G;t)\int_{-3}^{3}e^{2X-Xu^2/10}du\\
&\le\frac{2}{\sqrt{21}}\,\frac{t}{2\pi}\,e^{2X}\sqrt{\frac\pi X}\cdot\sqrt{10}\;\Es\big(1/(10t)\big)\,S(G;t).
\end{aligned}
\end{equation}
\end{itemize}

\emph{Step 3: the minor arc.} Let $3t<|\varphi|\le\pi$. On the circle $|Q|=e^{-t}$ we have $|Q^{\sigma_j}|=e^{-\sigma_jt}$. Since $a_j\in\{1,\dots,10\}$, Lemma~\ref{lem:minor} gives $|R_{a_j}(e^{-t+i\varphi})|\le R_{a_j}(e^{-t})\,e^{-\Sigma_{a_j}(\varphi,t)}\le R_{a_j}(e^{-t})\,e^{-\Sigma_{\min}(t)}$. By Lemma~\ref{lem:transf} at the real point $z=t$ (where $w=1/t$, $\tilde q(1/t)=e^{-4\pi^2/t}\le\frac14$ and $e^{\nu/t}=e^X$),
\[
e^{-\sigma_jt}R_{a_j}(e^{-t})=\frac{2s_{a_j}}{\sqrt{21}}\,e^{X}e^{g_jt}\big(1+E_{a_j}(t)\big)\le\frac{2s_{a_j}}{\sqrt{21}}\,e^{X}e^{|g_j|t}\big(1+\Es(1/t)\big).
\]
Combining the two estimates,
\begin{equation}\label{eq:Gminor}
\begin{aligned}
|G(e^{-t+i\varphi})|&\le\sum_j|c_j|\,e^{-\sigma_jt}\,\big|R_{a_j}(e^{-t+i\varphi})\big|\\
&\le e^{-\Sigma_{\min}(t)}\sum_j|c_j|\,e^{-\sigma_jt}R_{a_j}(e^{-t})\\
&\le\frac{2}{\sqrt{21}}\,e^{X}\,S(G;t)\big(1+\Es(1/t)\big)\,e^{-\Sigma_{\min}(t)}.
\end{aligned}
\end{equation}
Let $J_m:=\frac1{2\pi}\int_{3t<|\varphi|\le\pi}G(e^{-z})e^{Nz}\,d\varphi$ be the contribution of the minor arc. Since $|e^{Nz}|=e^{N\re z}=e^{Nt}=e^X$ and the minor arc has total length $2\pi-6t<2\pi$, \eqref{eq:Gminor} gives
\begin{equation}\label{eq:Jm}
|J_m|\le\frac{2\pi-6t}{2\pi}\,e^X\sup_{3t<|\varphi|\le\pi}|G(e^{-z})|\le\frac2{\sqrt{21}}\,e^{2X}\,S(G;t)\big(1+\Es(1/t)\big)\,e^{-\Sigma_{\min}(t)}.
\end{equation}
Altogether,
\begin{equation}\label{eq:GNsplit}
G_N=J_\Phi+J_{\mathcal T}+J_m,
\end{equation}
and the bounds \eqref{eq:JT} and \eqref{eq:Jm} hold for every $G$ of the form \eqref{eq:Gform}. It remains to split $J_\Phi$ into a main term and a Taylor remainder; this is where the two cases differ.

\emph{Step 4: the case $\Phi_G(0)\ne0$ (proof of (a)).} Put
\begin{equation}\label{eq:H0}
H_0:=\frac{2}{\sqrt{21}}\,\frac{t}{2\pi}\,e^{2X}\sqrt{\frac\pi X},
\end{equation}
so that the claimed bound \eqref{eq:Delta0} reads $|\Delta^{(0)}_N|\le H_0\big(\varepsilon_T^{(0)}+\varepsilon_E^{(0)}+\varepsilon_m^{(0)}\big)$. Write $\Phi_G(z)=c_G+\big(\Phi_G(z)-c_G\big)$, and accordingly $J_\Phi=J_{\mathrm{main}}+J_{\mathrm{Tay}}$.
\begin{itemize}
\item \emph{Main term.} By \eqref{eq:expo}, $d\varphi=t\,du$ and the definition \eqref{eq:I01} of $I_0$,
\begin{align*}
J_{\mathrm{main}}&=\frac1{2\pi}\int_{|\varphi|\le3t}\frac2{\sqrt{21}}\,e^{\nu/z+Nz}\,c_G\,d\varphi=c_G\cdot\frac{2}{\sqrt{21}}\,\frac{t}{2\pi}\int_{-3}^{3}e^{X(1-iu)+X/(1-iu)}\,du\\
&=c_G\cdot\frac{2}{\sqrt{21}}\,\frac{t}{2\pi}\,I_0 .
\end{align*}
\item \emph{Taylor remainder.} By the fundamental theorem of calculus along the segment $[0,z]$, $\Phi_G(z)-\Phi_G(0)=z\int_0^1\Phi_G'(sz)\,ds$, so \eqref{eq:PhiDer} gives $|\Phi_G(z)-c_G|\le|z|\,M_1(G;t)$. Moreover $|z|=t\sqrt{1+u^2}\le t\big(1+\frac{u^2}2\big)$, because $\sqrt{1+x}\le1+\frac x2$ for $x\ge0$. By \eqref{eq:expo} and \eqref{eq:gaussint},
\begin{align*}
|J_{\mathrm{Tay}}|&\le\frac{2}{\sqrt{21}}\,\frac{t}{2\pi}\;t\,M_1(G;t)\,e^{2X}\int_\R\Big(1+\frac{u^2}2\Big)e^{-Xu^2/10}\,du\\
&=\frac{2}{\sqrt{21}}\,\frac{t}{2\pi}\;t\,M_1(G;t)\,e^{2X}\,\sqrt{10}\,\sqrt{\frac\pi X}\,\Big(1+\frac5{2X}\Big)=H_0\,\varepsilon_T^{(0)}.
\end{align*}
\item \emph{The other two errors.} Comparing with the definitions of $\varepsilon_E^{(0)}$ and $\varepsilon_m^{(0)}$, \eqref{eq:JT} says exactly $|J_{\mathcal T}|\le H_0\,\varepsilon_E^{(0)}$, and \eqref{eq:Jm} says exactly $|J_m|\le H_0\,\varepsilon_m^{(0)}$, because
\[
H_0\cdot\frac{2\pi}{t\sqrt{\pi/X}}=\frac{2}{\sqrt{21}}\,e^{2X}.
\]
\end{itemize}
So, by \eqref{eq:GNsplit}, $\Delta_N^{(0)}:=G_N-J_{\mathrm{main}}=J_{\mathrm{Tay}}+J_{\mathcal T}+J_m$ satisfies
\[
|\Delta_N^{(0)}|\le|J_{\mathrm{Tay}}|+|J_{\mathcal T}|+|J_m|\le H_0\big(\varepsilon_T^{(0)}+\varepsilon_E^{(0)}+\varepsilon_m^{(0)}\big),
\]
which is \eqref{eq:Delta0}. For the sign: by Lemma~\ref{lem:gauss}, $I_0$ is real and $I_0\ge e^{2X}\sqrt{\pi/X}\,\kappa(X)$ with $\kappa(X)>0$. Hence $J_{\mathrm{main}}$ is real, has the sign of $c_G$, and
\[
|J_{\mathrm{main}}|=|c_G|\,\frac{2}{\sqrt{21}}\,\frac t{2\pi}\,I_0\ \ge\ |c_G|\,\kappa(X)\,H_0>0,
\]
while $|\Delta_N^{(0)}|\le\rho_0(G;N)\,|c_G|\,\kappa(X)\,H_0$ by the definition \eqref{eq:rho0} of $\rho_0(G;N)$. If $\rho_0(G;N)<1$, then $|\Delta^{(0)}_N|<|c_G|\kappa(X)H_0\le|J_{\mathrm{main}}|$, so $G_N=J_{\mathrm{main}}+\Delta^{(0)}_N$ has the sign of $c_G$, and
\begin{align*}
|G_N|&\ge|J_{\mathrm{main}}|-|\Delta^{(0)}_N|\ge|c_G|\,\kappa(X)\,H_0-\rho_0(G;N)\,|c_G|\,\kappa(X)\,H_0\\
&=|c_G|\,\kappa(X)\,H_0\,\big(1-\rho_0(G;N)\big)>0,
\end{align*}
which is \eqref{eq:masterLB0}. Thus (a) holds.

\emph{Step 5: the case $\Phi_G(0)=0$ (proof of (b)).} Put
\begin{equation}\label{eq:H1}
H_1:=\frac{2}{\sqrt{21}}\,\frac{t^2}{2\pi}\,e^{2X}\sqrt{\frac\pi X}=t\,H_0,
\end{equation}
so that the claimed bound \eqref{eq:Delta1} reads $|\Delta^{(1)}_N|\le H_1\big(\varepsilon_T^{(1)}+\varepsilon_E^{(1)}+\varepsilon_m^{(1)}\big)$. Now $\Phi_G(0)=0$ and $\Phi_G'(0)=\lambda$. Write $\Phi_G(z)=\lambda z+\big(\Phi_G(z)-\lambda z\big)$, and accordingly $J_\Phi=J_{\mathrm{main}}+J_{\mathrm{Tay}}$.
\begin{itemize}
\item \emph{Main term.} Since $z=t(1-iu)$ and $d\varphi=t\,du$, by \eqref{eq:expo} and the definition \eqref{eq:I01} of $I_1$,
\begin{align*}
J_{\mathrm{main}}&=\frac1{2\pi}\int_{|\varphi|\le3t}\frac2{\sqrt{21}}\,e^{\nu/z+Nz}\,\lambda z\,d\varphi\\
&=\lambda\cdot\frac{2}{\sqrt{21}}\,\frac{t^2}{2\pi}\int_{-3}^{3}e^{X(1-iu)+X/(1-iu)}(1-iu)\,du=\lambda\cdot\frac{2}{\sqrt{21}}\,\frac{t^2}{2\pi}\,I_1 .
\end{align*}
\item \emph{Taylor remainder.} By Taylor's formula with integral remainder, applied to $s\mapsto\Phi_G(sz)$ on $[0,1]$,
\begin{equation}\label{eq:taylor1}
\Phi_G(z)-\Phi_G(0)-\Phi_G'(0)\,z=z^2\int_0^1(1-s)\,\Phi_G''(sz)\,ds ,
\end{equation}
so \eqref{eq:taylor1} and \eqref{eq:PhiDer} give $|\Phi_G(z)-\lambda z|\le|z|^2M_2(G;t)\int_0^1(1-s)\,ds=\frac12|z|^2M_2(G;t)$. Here $|z|^2=t^2(1+u^2)$ exactly. By \eqref{eq:expo} and \eqref{eq:gaussint},
\begin{align*}
|J_{\mathrm{Tay}}|&\le\frac{2}{\sqrt{21}}\,\frac{t}{2\pi}\;\frac{t^2M_2(G;t)}2\,e^{2X}\int_\R(1+u^2)\,e^{-Xu^2/10}\,du\\
&=\frac{2}{\sqrt{21}}\,\frac{t}{2\pi}\;\frac{t^2M_2(G;t)}2\,e^{2X}\,\sqrt{10}\,\sqrt{\frac\pi X}\,\Big(1+\frac5{X}\Big)=H_1\,\varepsilon_T^{(1)}.
\end{align*}
\item \emph{The other two errors.} By the definitions, $H_1=t\,H_0$, $\varepsilon_E^{(1)}=\varepsilon_E^{(0)}/t$ and $\varepsilon_m^{(1)}=\varepsilon_m^{(0)}/t$, where $\varepsilon_E^{(0)}$, $\varepsilon_m^{(0)}$ denote the expressions \eqref{eq:eps0} (they are defined for every $G$). The bounds \eqref{eq:JT} and \eqref{eq:Jm} of Steps~2 and~3, which hold for every $G$, read $|J_{\mathcal T}|\le H_0\,\varepsilon_E^{(0)}$ and $|J_m|\le H_0\,\varepsilon_m^{(0)}$ (as shown in Step~4), hence
\[
|J_{\mathcal T}|\le H_0\,\varepsilon_E^{(0)}=H_1\,\varepsilon_E^{(1)},\qquad|J_m|\le H_0\,\varepsilon_m^{(0)}=H_1\,\varepsilon_m^{(1)}.
\]
\end{itemize}
So, by \eqref{eq:GNsplit}, $\Delta_N^{(1)}:=G_N-J_{\mathrm{main}}=J_{\mathrm{Tay}}+J_{\mathcal T}+J_m$ satisfies $|\Delta_N^{(1)}|\le H_1\big(\varepsilon_T^{(1)}+\varepsilon_E^{(1)}+\varepsilon_m^{(1)}\big)$, which is \eqref{eq:Delta1}. For the sign, let $\lambda\ne0$: by Lemma~\ref{lem:gauss}, $I_1$ is real and $I_1\ge e^{2X}\sqrt{\pi/X}\,\kappa(X)$ with $\kappa(X)>0$. Hence $J_{\mathrm{main}}$ is real, has the sign of $\lambda$, and $|J_{\mathrm{main}}|\ge|\lambda|\,\kappa(X)\,H_1>0$, while $|\Delta_N^{(1)}|\le\rho_1(G;N)\,|\lambda|\,\kappa(X)\,H_1$ by \eqref{eq:rho1}. If $\rho_1(G;N)<1$, then, exactly as in Step~4, $G_N$ has the sign of $\lambda$ and
\begin{align*}
|G_N|&\ge|J_{\mathrm{main}}|-|\Delta^{(1)}_N|\ge|\lambda|\,\kappa(X)\,H_1-\rho_1(G;N)\,|\lambda|\,\kappa(X)\,H_1\\
&=|\lambda|\,\kappa(X)\,H_1\,\big(1-\rho_1(G;N)\big)>0,
\end{align*}
which is \eqref{eq:masterLB1}. Thus (b) holds, and the proof is complete.
\end{proof}

Proposition~\ref{prop:master} will be applied at one value of $N$, where $\rho_0$ or $\rho_1$ is evaluated numerically. The next lemma shows that these relative errors only get smaller as $N$ grows, so a single evaluation covers all larger $N$.

\begin{lemma}[monotonicity]\label{lem:mono}
Let $G$ be a fixed sum as in \eqref{eq:Gform}, with model function $\Phi_G$.
\begin{enumerate}[label=\textup{(\alph*)},nosep,leftmargin=*]
\item If $c_G=\Phi_G(0)\ne0$, then $\rho_0(G;N)$ of Proposition~\ref{prop:master}\textup{(a)} is nonincreasing in $N$ on $\{N:X_N\ge27\}$.
\item If $\Phi_G(0)=0$ and $\lambda=\Phi_G'(0)\ne0$, then $\rho_1(G;N)$ of Proposition~\ref{prop:master}\textup{(b)} is nonincreasing in $N$ on $\{N:X_N\ge27\}$.
\end{enumerate}
\end{lemma}

\begin{proof}
As $N$ increases, $t=t_N$ decreases and $X=\nu/t$ increases; on our range $t\le\nu/27<0.053$. The denominators of $\rho_0$ and $\rho_1$ are $|c_G|\kappa(X)$ and $|\lambda|\kappa(X)$. So it suffices to show that $1/\kappa(\nu/t)$ is increasing in $t$ and that the three numbers $\varepsilon^{(k)}_T,\varepsilon^{(k)}_E,\varepsilon^{(k)}_m$ of the respective part are nondecreasing functions of $t$ on $(0,\nu/27]$, the range on which $X\ge27$ and hence $\kappa(X)>0$. (Some of the $\varepsilon$'s may be constant, for instance $\varepsilon^{(k)}_T=0$ if all $g_j=0$.) Two facts serve both parts:
\begin{itemize}[nosep]
\item $\kappa(X)$ is increasing in $X$ for $X>1$ and positive for $X\ge27$ (Lemma~\ref{lem:gauss}); since $X=\nu/t$, the function $1/\kappa(\nu/t)$ is increasing in $t$.
\item $M_1(G;t)$, $M_2(G;t)$ and $S(G;t)$ are nondecreasing in $t$, being sums of nonnegative multiples of $e^{ct}$ with $c\ge0$. The functions $\Es(1/t)$ and $\Es(1/(10t))$ are increasing in $t$, because $\Es(w)$ is decreasing in $w$ (Lemma~\ref{lem:transf}).
\end{itemize}
We express the $\varepsilon$'s through $t$ alone, using $1/X=t/\nu$, $t\sqrt{\pi/X}=\sqrt{\pi/\nu}\;t^{3/2}$ and $e^{-\Sigma_{\min}(t)}=e^{5/2}e^{-\lambda_0/t+7t}$ (Lemma~\ref{lem:minor}).

\emph{Part (a).} We have
\begin{align*}
\varepsilon_T^{(0)}&=\sqrt{10}\;t\,M_1(G;t)\Big(1+\frac{5t}{2\nu}\Big),\qquad \varepsilon_E^{(0)}=\sqrt{10}\;\Es\big(1/(10t)\big)\,S(G;t),\\
\varepsilon_m^{(0)}&=2\pi e^{5/2}\sqrt{\nu/\pi}\;\big(1+\Es(1/t)\big)S(G;t)\cdot e^{-\lambda_0/t+7t}\,t^{-3/2}.
\end{align*}
The first two are products of nonnegative nondecreasing functions of $t$. In the third, the logarithmic derivative of the last factor is
\[
\frac{d}{dt}\Big(-\frac{\lambda_0}t+7t-\frac32\log t\Big)=\frac{\lambda_0}{t^2}+7-\frac{3}{2t}>0\qquad\text{for }t\le\tfrac23\lambda_0=0.1669\ldots,
\]
because then $\lambda_0/t^2\ge3/(2t)$. So $\varepsilon_m^{(0)}$ is nondecreasing as well.

\emph{Part (b).} We have $\varepsilon_T^{(1)}=\frac{\sqrt{10}}2\,t\,M_2(G;t)\big(1+\frac{5t}{\nu}\big)$, which is nondecreasing, and
\[
\varepsilon_E^{(1)}=\sqrt{10}\;S(G;t)\,\frac{\Es(w)}t,\qquad \frac{\Es(w)}t=\frac{\delta_1(w)}t+\frac{2\tilde q(w)}t+2\tilde q(w)\cdot\frac{\delta_1(w)}t,
\]
where $w=1/(10t)$.
Here $\delta_1(w)/t=\csc\frac\pi{21}\,/\big(t(e^{c_1/t}-1)\big)$ with $c_1=4\pi^2/210$, and $t\mapsto t(e^{c_1/t}-1)$ is decreasing: with $y=c_1/t>0$ its derivative is
\[
e^{c_1/t}-1-\frac{c_1}te^{c_1/t}=e^y(1-y)-1<0,
\]
because $h(y)=e^y(1-y)$ satisfies $h(0)=1$ and $h'(y)=-ye^y<0$. Next, $\tilde q(w)=e^{-c_2/t}$ with $c_2=4\pi^2/10$ is increasing in $t$, and $\frac{d}{dt}\big(e^{-c_2/t}/t\big)=e^{-c_2/t}\,t^{-3}(c_2-t)>0$ for $t<c_2=3.94\ldots$. So all three summands of $\Es(w)/t$ are increasing, and $\varepsilon_E^{(1)}$ is nondecreasing. Finally,
\[
\varepsilon_m^{(1)}=2\pi e^{5/2}\sqrt{\nu/\pi}\;\big(1+\Es(1/t)\big)S(G;t)\cdot e^{-\lambda_0/t+7t}\,t^{-5/2},
\]
and the logarithmic derivative of the last factor is $\lambda_0/t^2+7-\frac5{2t}>0$ for $t\le\frac25\lambda_0=0.1001\ldots$.

In both parts the numerator of $\rho_0$, resp.\ $\rho_1$, does not decrease and its denominator decreases as $t$ grows, i.e.\ as $N$ decreases, on the whole range $t\le\nu/27<0.1001<0.1669$; thus the claim holds.
\end{proof}

\subsection{Proof of (I)}\label{ssec:proofI}

By \eqref{eq:bR}, the series $b=A-B-C+D$ of Lemma~\ref{lem:block} is of the form \eqref{eq:Gform}: $b=\sum_ac_aQ^{\sigma_a}R_a$, with $(a,c_a,\sigma_a)$ running through
\begin{equation}\label{eq:bterms}
(10,+1,0),\;(8,-1,0),\;(7,-1,0),\;(5,+1,0),\;(4,+1,1),\;(2,-1,1),\;(1,-1,2).
\end{equation}
The exponents $g_a=\gamma_a-\sigma_a$, with $\gamma_a=\frac{(2a-21)^2-7}{168}$, are
\begin{equation}\label{eq:ga}
g_{10}=g_4=-\tfrac1{28},\qquad g_8=g_1=\tfrac3{28},\qquad g_7=\tfrac7{28},\qquad g_5=g_2=\tfrac{19}{28};
\end{equation}
for example $g_4=\frac{169-7}{168}-1=-\frac{6}{168}$ and $g_1=\frac{361-7}{168}-2=\frac{18}{168}$.

\begin{lemma}[cancellation of the leading constants]\label{lem:F0}
Let $b=\sum_ac_aQ^{\sigma_a}R_a$ be the series of Lemma~\ref{lem:block}, with $(a,c_a,\sigma_a)$ as listed in \eqref{eq:bterms}, let $s_a=\sin(\pi a/21)$ and $g_a=\gamma_a-\sigma_a$, and let $F(z):=\Phi_b(z)=\sum_ac_as_ae^{g_az}$ be its model function. Then
\begin{equation}\label{eq:F0}
\begin{aligned}
F(0)&=\sum_ac_as_a=0,\\
F'(0)&=\sum_ac_as_ag_a=\frac1{28}\Big[19(s_5-s_2)-7s_7-3(s_8+s_1)-(s_{10}+s_4)\Big]\\
&=-0.12641128651\ldots
\end{aligned}
\end{equation}
\end{lemma}

\begin{proof}
By Step~4 of the proof of Lemma~\ref{lem:R}, the seven terms of $b$ correspond to $\ell=-3,\dots,3$, with $a\equiv\pm(10+3\ell)\pmod{21}$ and sign $c_a=(-1)^\ell$. Since $s_a=s_{21-a}$ and $\sin x=\im e^{ix}$, we get, with $\zeta_7=e^{2\pi i/7}$,
\begin{equation}\label{eq:F0roots}
F(0)=\sum_{\ell=-3}^{3}(-1)^\ell\sin\frac{\pi(10+3\ell)}{21}=\im\Big(e^{10\pi i/21}\sum_{\ell=-3}^{3}\zeta_7^{4\ell}\Big),
\end{equation}
because $(-1)^\ell e^{3\pi i\ell/21}=e^{\pi i\ell}e^{\pi i\ell/7}=e^{8\pi i\ell/7}=\zeta_7^{4\ell}$. The map $\ell\mapsto4\ell$ permutes the residues modulo~$7$, so the inner sum is the sum of all $7$th roots of unity, which is $0$. Hence $F(0)=0$. Differentiating term by term, $F'(z)=\sum_ac_as_ag_ae^{g_az}$, so $F'(0)=\sum_ac_as_ag_a$; inserting the values \eqref{eq:bterms} and \eqref{eq:ga} gives the bracket in \eqref{eq:F0}, and its value is a direct evaluation (certified in interval arithmetic, Remark~\ref{rem:numerics}). This proves \eqref{eq:F0}.
\end{proof}

\begin{proposition}\label{prop:analytic}
Let $b=A-B-C+D$ be the series of Lemma~\ref{lem:block} and $b_m=\coef mb$. Then $b_m<0$ for every $m\ge10^4$.
\end{proposition}

\begin{proof}
We are in case~(b) of Proposition~\ref{prop:master}, since $\Phi_b(0)=F(0)=0$, and $\lambda=F'(0)<0$ by Lemma~\ref{lem:F0}. Certified values of the three parts \eqref{eq:eps1} of $\rho_1(b;m)$, see \eqref{eq:rho1} (interval arithmetic, Remark~\ref{rem:numerics}; $t_m$ and $X_m$ rounded to nearest, $\kappa$ rounded down, and the three error bounds rounded up) are:
\begin{center}
\footnotesize
\setlength{\tabcolsep}{3.5pt}
\begin{tabular}{rcccccc}
\toprule
$m$ & $t_m$ & $X_m$ & $\kappa(X_m)\ge$ & $\frac{\varepsilon_T^{(1)}}{|\lambda|\kappa}\le$ & $\frac{\varepsilon_E^{(1)}}{|\lambda|\kappa}\le$ & $\frac{\varepsilon_m^{(1)}}{|\lambda|\kappa}\le$\\
\midrule
$10^4$ & $0.0118741$ & $118.741$ & $0.93082$ & $0.08806$ & $9.084\cdot10^{-3}$ & $0.09599$\\
$3\cdot10^4$ & $0.0068555$ & $205.666$ & $0.96096$ & $0.04794$ & $1.410\cdot10^{-7}$ & $6.982\cdot10^{-8}$\\
$10^5$ & $0.0037549$ & $375.492$ & $0.98089$ & $0.02530$ & $3.692\cdot10^{-17}$ & $2.394\cdot10^{-20}$\\
\bottomrule
\end{tabular}
\end{center}
At $m=10^4$ we get
\begin{equation}\label{eq:rho1val}
\rho_1(b;10^4)\le0.08806+0.009084+0.09599=0.193134<1 .
\end{equation}
For $m\ge10^4$ we have $X_m\ge X_{10^4}=118.7\ldots\ge27$, so Lemma~\ref{lem:mono}(b) applies and gives $\rho_1(b;m)\le\rho_1(b;10^4)\le0.193134$ for all $m\ge10^4$. By Proposition~\ref{prop:master}(b), $b_m$ has the sign of $\lambda=F'(0)$, i.e.\ $b_m<0$, for all $m\ge10^4$, as claimed.
\end{proof}

The table also shows the heuristic of \S\ref{ssec:heur} at work: the Taylor part decays like $t\asymp m^{-1/2}$, and the other two parts decay exponentially in $1/t$. For the remaining finite range we use a computer. The coefficients are computed in two independent ways. The first one is based on two classical facts about the partition function $p(N)$: Euler's generating function $\sum_{N\ge0}p(N)q^N=1/(q;q)_\infty$, and Euler's recurrence
\begin{equation}\label{eq:eulerrec}
p(N)=\sum_{k\ne0}(-1)^{k+1}p\big(N-\omega(k)\big)\qquad(N\ge1,\ p(M)=0\text{ for }M<0),
\end{equation}
which follows by multiplying Euler's generating function by the pentagonal number theorem \eqref{eq:euler} \cite[Ch.~1]{And}.

\begin{lemma}[computation]\label{lem:comp}
Let $b=A-B-C+D$ be the series of Lemma~\ref{lem:block} and $b_m=\coef mb$. Then $b_m\le0$ for $4\le m\le10^6$, and for $4\le m\le10^5$ equality holds only for $m=4,7,9$.
\end{lemma}

\begin{proof}
The proof is a computer verification in exact integer arithmetic (Remark~\ref{rem:computations}); only the range $4\le m<10^4$ is needed below. The coefficients were computed in two independent ways.
\begin{itemize}[nosep]
\item \textbf{Method 1.} $p(t)$ is computed by Euler's recurrence \eqref{eq:eulerrec}. Since $P_\infty=(q;q)_\infty\cdot\sum_tp(t)Q^t$, the pentagonal number theorem \eqref{eq:euler} gives
\begin{equation}\label{eq:method1}
p_d=\sum_{\substack{k\in\Z:\ \omega(k)\le d\\ \omega(k)\equiv d\ (7)}}(-1)^k\,p\Big(\frac{d-\omega(k)}{7}\Big),
\end{equation}
and then $A_m=p_{7m}$, $B_m=-p_{7m+1}$, $C_m=-p_{7m+2}$, $D_m=p_{7m+5}$ by Lemma~\ref{lem:R}.
\item \textbf{Method 2.} $A,\dots,D$ are computed from the products \eqref{eq:ramABCD} by repeated division by $1-Q^k$.
\end{itemize}
Method~1 gives $b_m=A_m-B_m-C_m+D_m\le0$ for $4\le m\le10^6$, with zeros exactly at $m=4,7,9$ for $4\le m\le10^5$. Method~2 gives the same signs and zeros for $4\le m\le3\cdot10^4$. This proves the lemma.
\end{proof}

\begin{proof}[\proofof{Theorem~\ref{thm:U}}]
By Lemma~\ref{lem:comp}, $b_m\le0$ for $4\le m<10^4$, with equality only for $m=4,7,9$; by Proposition~\ref{prop:analytic}, $b_m<0$ for $m\ge10^4$. Hence $b_m\le0$ for all $m\ge4$ and $b_m<0$ for all $m\ge10$. As shown after the statement of the theorem (see \eqref{eq:Umneg}), this implies $U_m\le0$ for all $m$, with equality exactly for $m\in\{0,1,3,4\}$. Thus Theorem~\ref{thm:U} holds.
\end{proof}

\section{Proof of (II): the inequalities (R0)--(R5)}\label{sec:II}

In this section we prove statement (II) of the plan in \S\ref{sec:statement}, i.e.\ the inequalities (R0)--(R5) of Corollary~\ref{cor:reduction}.
The strategy is outlined in \S\ref{ssec:IIover}.

\subsection{Lower bounds for single coefficients}

\begin{lemma}[lower bounds; from Proposition~\ref{prop:master}]\label{lem:LB}
Let $G\in\{A,B,C,D\}$ be one of the series of Lemma~\ref{lem:R}, written as a sum of the form \eqref{eq:Gform}:
\[
A=R_{10}+QR_4,\qquad B=R_8+Q^2R_1,\qquad C=R_7,\qquad D=R_5-QR_2 .
\]
Let $G_N=\coef NG$, and let $c_G:=\Phi_G(0)=\sum_jc_js_{a_j}$ be the value at $0$ of its model function (Proposition~\ref{prop:master}(a)), $s_a=\sin(\pi a/21)$. Then, for all $N\ge10^4$,
\begin{equation}\label{eq:LG}
G_N\ \ge\ L_G(N):=\frac{c_G\,k_G}{\sqrt{21}\;7^{1/4}}\;N^{-3/4}\,e^{2\pi\sqrt{N/7}},
\end{equation}
where $k_G$ is the number in the last row of the following table, and $L_G$ is increasing in $N$. Certified values:
\begin{center}
\small
\begin{tabular}{lcccc}
\toprule
$G$ & $A$ & $B$ & $C$ & $D$\\
\midrule
$c_G$ & $s_{10}+s_4$ & $s_8+s_1$ & $s_7$ & $s_5-s_2$\\
 & $=1.56052\ldots$ & $=1.07991\ldots$ & $=0.86602\ldots$ & $=0.38541\ldots$\\
$\rho_0(G;10^4)\le$ & $0.001509$ & $0.004467$ & $0.010430$ & $0.072614$\\
$k_G$ & $0.9294$ & $0.9266$ & $0.9211$ & $0.8632$\\
\bottomrule
\end{tabular}
\end{center}
\end{lemma}

\begin{proof}
Apply Proposition~\ref{prop:master}(a) (the case $k=0$); here $c_G=\Phi_G(0)>0$ by the table. Since $\rho_0(G;N)\le\rho_0(G;10^4)<1$ (Lemma~\ref{lem:mono}(a) and the table), \eqref{eq:masterLB0} gives
\[
G_N\ge\frac{2}{\sqrt{21}}\,c_G\,\frac{t}{2\pi}\,e^{2X}\sqrt{\frac\pi X}\;\kappa(X)\big(1-\rho_0(G;N)\big)\ge\frac{2}{\sqrt{21}}\,c_G\,\frac{t}{2\pi}\,e^{2X}\sqrt{\frac\pi X}\;k_G ,
\]
with $t=t_N$ and $X=X_N$. For the last step we used that $\kappa(X_N)\ge\kappa(X_{10^4})$, $\rho_0(G;N)\le\rho_0(G;10^4)$, and $\kappa(X_{10^4})\big(1-\rho_0(G;10^4)\big)\ge k_G$ (certified). Now $\frac{t}{2\pi}\sqrt{\pi/X}=\frac12\,7^{-1/4}N^{-3/4}$ and $2X=2\pi\sqrt{N/7}$, so the right-hand side is exactly $L_G(N)$. Finally, the derivative of $2\pi\sqrt{N/7}-\frac34\log N$ is $\pi/\sqrt{7N}-3/(4N)>0$ for $N\ge1$, so $L_G$ is increasing. This proves the lemma.
\end{proof}

\subsection{Upper bounds for partial sums}

A partial sum of a series with nonnegative coefficients is bounded by the value of the series at any point $r\in(0,1)$, times $r^{-K}$. This simple but very useful principle goes back to Rankin~\cite{Ran}; in analytic combinatorics it is called the saddle-point bound \cite[\S VIII.2]{FS09}.

\begin{classical}[Rankin's trick; {\cite{Ran}}, {\cite[\S VIII.2]{FS09}}]
Let $Y(x)=\sum_{j\ge0}Y_jx^j$ have nonnegative coefficients and converge at $x=r$, $0<r<1$. Then for every $K\ge0$
\begin{equation}\label{eq:rankin}
Y_K\ \le\ \sum_{j\le K}Y_j\ \le\ r^{-K}\,Y(r).
\end{equation}
\end{classical}

Indeed, $r^{j-K}\ge1$ for $j\le K$, so $\sum_{j\le K}Y_j\le\sum_{j\le K}Y_jr^{j-K}\le r^{-K}\sum_{j\ge0}Y_jr^j$. Choosing $r=e^{-\tau}$ with $\tau=t_K$, the saddle point of $e^{\nu/\tau+K\tau}$, and evaluating $Y(e^{-\tau})$ by Lemma~\ref{lem:transf} gives a bound of the right exponential size $e^{2\pi\sqrt{K/7}}$.

\begin{lemma}[upper bounds; Rankin's trick]\label{lem:UB}
Let $Y=\sum_jc_jQ^{\sigma_j}R_{a_j}$ be a sum of the form \eqref{eq:Gform} with all $c_j\ge0$, where $R_a$ are the products of Lemma~\ref{lem:R}. Let $s_a$, $\gamma_a$ and $\Es$ be as in Lemma~\ref{lem:transf}, put $g_j=\gamma_{a_j}-\sigma_j$, and let $K\ge5000$. Put $\tau_0:=t_{5000}=\pi/\sqrt{35000}=0.016792\ldots$. Then
\begin{equation}\label{eq:UY}
\sum_{j\le K}Y_j\ \le\ U_Y(K):=\frac{2}{\sqrt{21}}\,\big(1+\Es(1/\tau_0)\big)\,\Sigma_Y\,e^{2\pi\sqrt{K/7}},
\end{equation}
where $\Sigma_Y:=\sum_jc_j\,s_{a_j}\,e^{\max(g_j,0)\tau_0}$.
For the two series needed, $Y=B+C=R_8+Q^2R_1+R_7$ and $Y=A+R_5=R_{10}+QR_4+R_5$, we have $\Sigma_{B+C}=1.951529\ldots$ and $\Sigma_{A+R_5}=2.248491\ldots$, and $\Es(1/\tau_0)\le1.7\cdot10^{-48}$.
\end{lemma}

\begin{proof}
Let $\tau=t_K=\pi/\sqrt{7K}\le\tau_0$. Since $Y\succeq0$ (by \eqref{eq:Rprod}, $R_a\succeq0$), Rankin's trick \eqref{eq:rankin} with $r=e^{-\tau}$ gives
\[
\sum_{j\le K}Y_j\le e^{K\tau}\,Y(e^{-\tau}).
\]
Apply Lemma~\ref{lem:transf} at the real point $z=\tau$; here $\tilde q(1/\tau)=e^{-4\pi^2/\tau}\le\frac14$. With $Q^{\sigma_j}=e^{-\sigma_j\tau}$ this gives
\[
Y(e^{-\tau})\le\frac{2}{\sqrt{21}}\,e^{\nu/\tau}\,\big(1+\Es(1/\tau)\big)\sum_jc_js_{a_j}e^{g_j\tau}.
\]
Now $K\tau+\nu/\tau=2X_K=2\pi\sqrt{K/7}$. Finally, $\Es(1/\tau)\le\Es(1/\tau_0)$ because $\Es$ is decreasing, and $e^{g_j\tau}\le e^{\max(g_j,0)\tau_0}$ because $\tau\le\tau_0$. Combining the three displays gives $\sum_{j\le K}Y_j\le U_Y(K)$, as claimed.
\end{proof}

\subsection{The comparison}

\begin{proposition}\label{prop:margins}
Let $L_G$ $(G=A,B,C,D)$ be the lower bounds of Lemma~\ref{lem:LB}, and $U_Y$ $(Y=B+C,\ A+R_5)$ the upper bounds of Lemma~\ref{lem:UB}. Then for every $K\ge5000$
\begin{equation}\label{eq:margins}
\begin{aligned}
L_A(2K)&>U_{B+C}(K), & L_B(2K)&>U_{A+R_5}(K),\\
L_C(2K)&>U_{A+R_5}(K), & L_D(2K)&>U_{B+C}(K).
\end{aligned}
\end{equation}
\end{proposition}

\begin{proof}
For each pair $(G,Y)$, by the definitions of $L_G$ and $U_Y$,
\begin{equation}\label{eq:logLU}
\log L_G(2K)-\log U_Y(K)=C_{G,Y}+f(K),\qquad f(K):=2\pi(\sqrt2-1)\sqrt{\tfrac K7}-\tfrac34\log K,
\end{equation}
where $C_{G,Y}$ does not depend on $K$. Since $f'(K)=\pi(\sqrt2-1)/\sqrt{7K}-3/(4K)>0$ for $K>2.33$, the left-hand side is increasing in $K$. At $K=5000$ it has the following certified lower bounds:
\begin{center}
\small
\begin{tabular}{lcccc}
\toprule
$(G,Y)$ & $(A,B+C)$ & $(B,A+R_5)$ & $(C,A+R_5)$ & $(D,B+C)$\\
\midrule
$\log\dfrac{L_G(10^4)}{U_Y(5000)}\ \ge$ & $61.17$ & $60.65$ & $60.43$ & $59.70$\\
\bottomrule
\end{tabular}
\end{center}
All four values are positive, and they can only grow with $K$. Hence $L_G(2K)>U_Y(K)$ for all four pairs and all $K\ge5000$.
\end{proof}

\subsection{Small indices: exact computation}

\begin{lemma}[computation]\label{lem:compR}
Let $A_m,B_m,C_m,D_m$ be the coefficients of the series $A,B,C,D$ of Lemma~\ref{lem:R}, and consider the exact forms of the inequalities (R0), (R1), (R2), (R5) of Corollary~\ref{cor:reduction}.
\begin{enumerate}[label=(\alph*),nosep]
\item For $0\le K\le4999$, the exact forms of (R0), (R2) and (R5) hold for $n=n'(K):=\max(K+1,2)$, and the exact form of (R1) holds for $n=n'(K):=\max(K,2)$.
\item $D$ is nondecreasing on $[2,10^4]$, i.e.\ $D_{m+1}\ge D_m$ for $2\le m<10^4$.
\end{enumerate}
\end{lemma}

\begin{proof}
This is a computer verification in exact integer arithmetic, with the coefficients computed by Method~1 of Lemma~\ref{lem:comp} (Remark~\ref{rem:computations}). The value $n'(K)$ is the smallest $n\ge2$ allowed by the ranges of $K$ in the table of \S\ref{sec:band}: (R1) allows $K\le n$, the other three require $K\le n-1$. The largest index used is $2\cdot4999+2=10^4$. The computation finds no failure of (a) and no failure of (b); the longer computation verified $D_{m+1}\ge D_m$ for $2\le m<10^6$. This proves the lemma.
\end{proof}

\subsection{Conclusion}

\begin{proposition}\label{prop:R}
For every $n\ge2$, the inequalities (R0), (R1), (R2), (R5) of Corollary~\ref{cor:reduction} hold in their full ranges of $K$.
\end{proposition}

\begin{proof}
Fix one of the four inequalities, with $G$, $N$, $Y$ as in the table of \S\ref{ssec:IIover}, and fix $n\ge2$ and $K$ in the allowed range. The right-hand side of the exact form does not depend on $n$; only the index $N$ of the left-hand side does. There are three cases.

\emph{Case 1: $K\ge5000$.} Then $N\ge2K\ge10^4$, and by Lemma~\ref{lem:LB}, Proposition~\ref{prop:margins} and Lemma~\ref{lem:UB},
\[
G_N\ge L_G(N)\ge L_G(2K)>U_Y(K)\ge\sum_{j\le K}Y_j .
\]
By \eqref{eq:suff}, the right-hand side bounds the right-hand side of the inequality, so the inequality holds.

\emph{Case 2: $K\le4999$ and $N\ge10^4$.} By the same three results, used at $K=5000$, and by $Y\succeq0$,
\[
G_N\ge L_G(N)\ge L_G(10^4)>U_Y(5000)\ge\sum_{j\le5000}Y_j\ge\sum_{j\le K}Y_j ,
\]
and again \eqref{eq:suff} gives the inequality.

\emph{Case 3: $K\le4999$ and $N<10^4$.} Let $n'=n'(K)$ be as in Lemma~\ref{lem:compR}(a), and let $N'$ be the index of the left-hand side for $n=n'$. Since $n'$ is the smallest admissible value of $n$, we have $2\le N'\le N<10^4$. The coefficients of $G$ are nondecreasing on $[N',N]$: for $A,B,C$ by Corollary~\ref{cor:pos}(a), and for $D$ by Lemma~\ref{lem:compR}(b). Hence the left-hand side at $n$ is at least the left-hand side at $n'$, which is at least the (unchanged) right-hand side by Lemma~\ref{lem:compR}(a).

In all three cases the inequality holds, which proves the proposition.
\end{proof}

\section{Proofs of Theorems A and B}\label{sec:proofs}

\begin{proof}[\proofof{Theorem~A}]
Let $n\ge2$. By palindromy \eqref{eq:palin} and the residue map $\rho\mapsto-\rho$, the statement for $21n^2-14n-1\le d\le21n^2$ is equivalent to the statement for $0\le d\le14n+1$. So let $d\le 14n+1$.
\begin{itemize}[nosep]
\item For $d\le7n$, Proposition~\ref{prop:init} gives the signs; in residue $5$, $a_d(n)=D_m\ge0$.
\item For $7n<d\le14n+1$, Corollary~\ref{cor:reduction} reduces the claim to (I) and (II). Hypothesis (I) is Theorem~\ref{thm:U}, and hypothesis (II) is Proposition~\ref{prop:R}.
\end{itemize}
Thus every $a_d(n)$ with $d\le14n+1$ satisfies the bottom pattern, and Theorem~A is proved.
\end{proof}

\begin{remark}
The case $K=0$ of (R5) reads $a_{7n+5}(n)=D_n+A_0-B_0-C_0=D_n-1$. This is $\ge0$ for $n\ge2$ (Corollary~\ref{cor:pos}(b)) and equals $-1$ for $n=1$. This is the only reason for the hypothesis $n\ge2$.
\end{remark}

\begin{proof}[\proofof{Theorem~B}]
For $1\le n\le1000$ the coefficients $a_d(n)$ with $d\le H:=\lfloor21n^2/2\rfloor$ (the ``first half'') were computed exactly (program \texttt{exact7.cpp}, Remark~\ref{rem:computations}); the remaining ones follow by palindromy. The computation shows:
\begin{enumerate}[label=(\roman*),nosep]
\item in the first half, $a_d(n)\ge0$ for $d\equiv0$, and $a_d(n)\le0$ for $d\equiv1,2,3,4,6$ except for $a_{41}(2)=a_{55}(3)=+1$;
\item in the first half, the residue-$5$ coefficients, with zeros removed, are positive up to some index and negative after it (for $n=1$ the only one is $a_5(1)=1$).
\end{enumerate}
The log records one violation in each of the rows $n=2,3$ and none elsewhere, with the residue-$5$ order test passing in every row. To identify the two violations independently, start with $v_0=1$, $v_d=0$ for $d>0$. For $1\le k\le7n$, $7\nmid k$, replace $v_d$ by $v_d-v_{d-k}$ for $d=H,H-1,\ldots,k$. This gives $v_{41}=1$ for $n=2$ and $v_{55}=1$ for $n=3$ (see also \eqref{eq:w2vals}). Both indices are $6\bmod 7$.
By palindromy, the residue-$5$ coefficients in the second half are the mirror images of the residue-$2$ coefficients in the first half, so by (i) they are $\le0$. Both signs occur for every $n$: by Proposition~\ref{prop:init}, $a_5(n)=1$ and $a_2(n)=-1$, and palindromy gives $a_{21n^2-2}(n)=a_2(n)$ in residue~$5$. Together with (ii), this shows that the full sequence $a_{7m+5}(n)$, $0\le m\le3n^2-1$, changes sign exactly once, from positive to negative, which is (iii). Residues $0,1,3,4,6$ in the second half are mirror images of residues $0,6,4,3,1$ in the first half. Hence the conjecture holds for $n=1$ and $4\le n\le 1000$, and the only violations for $n=2,3$ are $a_{41}(2)$, $a_{55}(3)$ and their mirror images $a_{43}(2)$, $a_{134}(3)$. An independent computation of the first half for $n\le250$, directly from the product rather than incrementally in $n$ (program \texttt{borwein7.c}, Remark~\ref{rem:computations}), gives the same violation totals, zero counts by residue and residue-$5$ switch endpoints for each such $n$. This proves Theorem~B.
\end{proof}

\section{Beyond \texorpdfstring{$14n+1$}{14n+1}: proof of Theorem C}\label{sec:C}

In this section we prove Theorem~C. By palindromy and Theorem~A it suffices to treat $14n+1<d\le\Lambda(n)$. We begin with some remarks on the statement.
\begin{itemize}[nosep]
\item $\Lambda(n)=21n+2$ for $4\le n\le1369$ and $\Lambda(n)=\lfloor\frac45n^2/(\log n)^2\rfloor$ for $n\ge1370$ (Lemma~\ref{lem:Lambda}). For example $\Lambda(10^4)=943058\approx94n$ and $\Lambda(10^6)\approx4.2\cdot10^3\,n$. So $\Lambda(n)/n\to\infty$, although $\Lambda(n)/(21n^2)\to0$.
\item The hypothesis $n\ge4$ in Theorem~C cannot be weakened: by Theorem~B the bottom pattern fails for $n=2$ at $d=41\le21\cdot2+2$ and for $n=3$ at $d=55\le21\cdot3+2$.
\item The constant $\frac45$ is close to the limit $4\pi^2/49=0.8056\ldots$ of the method (Remark~\ref{rem:constant}).
\end{itemize}

\paragraph{Plan of the proof of Theorem C}
\begin{enumerate}[label=\arabic*.,nosep]
\item Expanding $H_n$ by the number $\ell$ of large parts, counted with multiplicity, gives $a_d(n)=\sum_\ell w_\ell(d-7n\ell)$, where the series $W_\ell=\sum_ew_\ell(e)q^e$ do not depend on $n$ (Lemma~\ref{lem:ellexp}). The term $\ell=0$ is $p_d$. In residues $3,4,6$ it vanishes, and statement (I) controls the partial sum in the term $\ell=1$.
\item All terms with $\ell\ge2$ (residues $3,4,6$), or $\ell\ge1$ (residues $0,1,2,5$), are bounded at once by Rankin's trick together with the inequality $h_\ell(a)\le(\sum_ja_j)^\ell$ for complete homogeneous symmetric functions (Lemma~\ref{lem:tail}).
\item The main terms are bounded from below with the circle-method estimate of \S\ref{sec:I} (Lemmas~\ref{lem:Ulow} and~\ref{lem:Glow}). Comparing the two bounds gives explicit sufficient conditions $\Gamma_c>0$, $\Gamma_G>0$ (Propositions~\ref{prop:canc} and~\ref{prop:noncanc}). In the cancelling residues the main term has degree index $d-7n$ and the first error term has index $d-14n$, and the gain $e^{2\pi(\sqrt{d-7n}-\sqrt{d-14n})/7}\approx e^{\pi n/\sqrt d}$ beats the polynomial losses as long as $d$ is at most about $n^2/(\log n)^2$.
\item The endpoint reductions of Lemma~\ref{lem:monoC} reduce the conditions to a few certified evaluations and a closed-form estimate for large $n$ (Proposition~\ref{prop:Cbig}); this covers $n\ge420$. For $4\le n\le419$ we have $\Lambda(n)=21n+2$, only $\ell\le2$ contributes, and the signs are checked exactly (Proposition~\ref{prop:band2}).
\end{enumerate}

\subsection{The expansion by the number of large parts}\label{ssec:ell}

In the band $7n<d\le14n+1$ only single factors of $H_n$ contributed (Proposition~\ref{prop:band}). In general we expand $H_n$ by the number $\ell$ of large parts, counted with multiplicity. Each term is a fixed power series, independent of $n$, shifted by $7n\ell$. This turns the dependence on $n$ into a dependence on shifts, and it isolates the term $\ell=1$, which is controlled by Theorem~\ref{thm:U} in the cancelling residues. Besides the generating function of the complete homogeneous symmetric functions (\S\ref{sec:band}), we use the expansion of $h_2$ in power sums \cite[Ch.~I]{Mac}:
\begin{equation}\label{eq:h2}
h_2(x)=\frac12\Big(\Big(\sum_ix_i\Big)^2+\sum_ix_i^2\Big).
\end{equation}
It holds because the square $(\sum_ix_i)^2$ counts every monomial $x_ix_{i'}$ with $i\ne i'$ twice and every square $x_i^2$ once.

\begin{lemma}[$\ell$-expansion; cf.\ {\cite[Ch.~I]{Mac}}]\label{lem:ellexp}
Let $n\ge1$, $P_n(q)=\sum_da_d(n)q^d$ and $P_\infty(q)=\prod_{7\nmid k}(1-q^k)$. For $\ell\ge0$ let
\begin{equation}\label{eq:Fell}
F_\ell(q):=h_\ell\big(q^j:\ j\ge1,\ 7\nmid j\big)=\sum_{\substack{1\le j_1\le\dots\le j_\ell\\ 7\nmid j_1,\dots,j_\ell}}q^{j_1+\dots+j_\ell}
\end{equation}
be the complete homogeneous symmetric function of degree $\ell$ in the variables $q^j$ $(j\ge1$, $7\nmid j)$, and let
\begin{equation}\label{eq:Well}
W_\ell:=P_\infty F_\ell=\sum_ew_\ell(e)\,q^e,\qquad w_\ell(e):=0\ \text{ for }e<0 .
\end{equation}
Then, for all $d\ge0$,
\begin{equation}\label{eq:ellsum}
a_d(n)=\sum_{\ell\ge0}w_\ell(d-7n\ell).
\end{equation}
The series $F_\ell$ have nonnegative coefficients and $F_\ell=O(q^\ell)$, so only $\ell\le d/(7n+1)$ contribute. Moreover $F_0=1$,
\begin{equation}\label{eq:F1F2}
F_1(q)=g(q):=\sum_{\substack{j\ge1\\7\nmid j}}q^j=\frac{q}{1-q}-\frac{q^7}{1-q^7},\qquad F_2(q)=\tfrac12\big(g(q)^2+g(q^2)\big).
\end{equation}
\end{lemma}

\begin{proof}
By \eqref{eq:ellexp}, $H_n=\sum_\ell q^{7n\ell}F_\ell$. Multiplying by $P_\infty$ and using $P_n=P_\infty H_n$ \eqref{eq:PnPinf} gives $P_n=\sum_\ell q^{7n\ell}W_\ell$, and comparing the coefficients of $q^d$ gives \eqref{eq:ellsum}. Each monomial of $F_\ell$ is a product of $\ell$ variables $q^j$ with $j\ge1$, which gives $F_\ell=O(q^\ell)$ and $F_\ell\succeq0$; hence $w_\ell(d-7n\ell)=0$ unless $d-7n\ell\ge\ell$. The formula for $F_1$ is the definition of $h_1$ together with the geometric series. The formula for $F_2$ is the expansion \eqref{eq:h2} of $h_2$ in power sums, because $\sum_jq^j=g(q)$ and $\sum_j(q^j)^2=g(q^2)$. This proves the lemma.
\end{proof}

\begin{lemma}[the term $\ell=1$]\label{lem:w1}
Let $w_1(e)=[q^e]\big(P_\infty\,g(q)\big)$ be as in Lemma~\ref{lem:ellexp}, and let $P_\infty=\sum_ip_iq^i$. For integers $M\ge0$ and $0\le\rho\le6$ let
\[
S(M)=\sum_{0\le i\le M}p_i,\qquad S_\rho(M)=\sum_{\substack{0\le i\le M\\i\equiv\rho\ (\mathrm{mod}\ 7)}}p_i ,
\]
and let $U_J=\sum_{j\le J}b_j$ be the partial sums of the series $b=A-B-C+D$ of Lemma~\ref{lem:block}. Then for $e\ge1$ and $\rho=e\bmod 7$
\begin{equation}\label{eq:w1}
w_1(e)=S(e-1)-S_\rho(e-1).
\end{equation}
In particular, if $n\ge1$, $d>7n$ and $d\equiv3,4$ or $6\pmod 7$, then
\begin{equation}\label{eq:w1U}
w_1(d-7n)=S(d-7n-1)\le U_J\le0,\qquad J:=\Big\lfloor\frac{d-7n-1}{7}\Big\rfloor .
\end{equation}
\end{lemma}

\begin{proof}
By Lemma~\ref{lem:ellexp}, $w_1(e)=\sum_{1\le j\le e,\,7\nmid j}p_{e-j}$. With $i=e-j$ the condition $7\nmid j$ becomes $i\not\equiv e\pmod7$, which gives \eqref{eq:w1} (this is the computation in the proof of Proposition~\ref{prop:band}). Now let $d$ be cancelling and $e=d-7n$. Then $e\equiv d$ is cancelling, so $S_\rho\equiv0$ by Lemma~\ref{lem:R}. Moreover $e-1\equiv2,3$ or $5\pmod 7$, i.e.\ $e-1=7J+\rho'$ with $\rho'\in\{2,3,5\}$. By the block sums \eqref{eq:blocksums}, $S(e-1)$ equals $U_J-D_J$ or $U_J$. Since $D_J\ge0$ (Corollary~\ref{cor:pos}) and $U_J\le0$ (Theorem~\ref{thm:U}), we get $w_1(d-7n)=S(d-7n-1)\le U_J\le0$, as claimed.
\end{proof}

\subsection{A uniform bound for the terms with \texorpdfstring{$\ell\ge L$}{l >= L}}

We now bound all terms with $\ell\ge L$ at once. Each $|w_\ell(e)|$ is at most the $e$-th coefficient of $F_\ell\cdot\Pabs$, where $\Pabs$ has the absolute values $|p_d|$ as coefficients, and Rankin's trick (\S\ref{sec:II}) bounds this coefficient by the value at a real point $r$. The resulting sum over $\ell$ is $\sum_\ell r^{7n\ell}F_\ell(r)=\sum_\ell h_\ell(r^{7n+j})$, and the elementary inequality $h_\ell(a)\le(\sum_ja_j)^\ell$ turns it into a geometric series. By Lemma~\ref{lem:R} and Corollary~\ref{cor:pos}, the absolute-value series is
\begin{equation}\label{eq:Pabs}
\Pabs(q):=\sum_{d\ge0}|p_d|\,q^d=A(Q)+q\,B(Q)+q^2\,C(Q)+q^5\,D(Q).
\end{equation}

\begin{lemma}[tail bound; Rankin's trick {\cite{Ran}}, {\cite[\S VIII.2]{FS09}}]\label{lem:tail}
Let $n\ge1$, $d\ge0$ and $L\ge1$. Let $w_\ell$ be as in Lemma~\ref{lem:ellexp} and $\Pabs(q)=\sum_d|p_d|q^d$. For $0<r<1$ let
\begin{equation}\label{eq:xdef}
x=x_n(r):=\sum_{\substack{j\ge1\\7\nmid j}}r^{7n+j},
\end{equation}
and assume $x<1$. Then
\begin{equation}\label{eq:tail}
\sum_{\ell\ge L}\big|w_\ell(d-7n\ell)\big|\ \le\ r^{-d}\,\Pabs(r)\,\frac{x^L}{1-x}.
\end{equation}
Moreover, if $r=e^{-z/7}$ with $z>0$, then $x\le7e^{-nz}/z$.
\end{lemma}

\begin{proof}
Write $F_\ell=\sum_sf_\ell(s)q^s$ with $f_\ell(s)\ge0$. For $e<0$ the coefficient vanishes. For $e\ge0$, by Rankin's trick \eqref{eq:rankin} applied to the series $F_\ell\Pabs\succeq0$,
\begin{align*}
|w_\ell(e)|&=\Big|\sum_sf_\ell(s)\,p_{e-s}\Big|\le\sum_sf_\ell(s)\,|p_{e-s}|\\
&=[q^e]\big(F_\ell\Pabs\big)\le r^{-e}F_\ell(r)\,\Pabs(r).
\end{align*}
Summing over $\ell\ge L$ with $e=d-7n\ell$ gives
\[
\sum_{\ell\ge L}\big|w_\ell(d-7n\ell)\big|\le r^{-d}\,\Pabs(r)\sum_{\ell\ge L}r^{7n\ell}F_\ell(r).
\]
Since $h_\ell$ is homogeneous of degree $\ell$, $r^{7n\ell}F_\ell(r)=h_\ell(a)$ with $a_j=r^{7n+j}$ ($j\ge1$, $7\nmid j$). For nonnegative $a_j$, $h_\ell(a)$ is the sum of $a_{j_1}\cdots a_{j_\ell}$ over multisets $\{j_1,\dots,j_\ell\}$, while $(\sum_ja_j)^\ell=x^\ell$ is the same sum over sequences $(j_1,\dots,j_\ell)$. Every multiset arises from at least one sequence, so $h_\ell(a)\le x^\ell$, and summing the geometric series $\sum_{\ell\ge L}x^\ell=x^L/(1-x)$ gives the first claim. Finally, $x\le r^{7n}\sum_{j\ge1}r^j=r^{7n}/(e^{z/7}-1)\le7e^{-nz}/z$, using $e^y-1\ge y$. This proves the lemma.
\end{proof}

\begin{lemma}[size of $\Pabs$; from Lemma~\ref{lem:transf}]\label{lem:Pabs}
Let $\Pabs(q)=\sum_d|p_d|q^d$ be as in Lemma~\ref{lem:tail}, and let $s_a$, $\gamma_a$, $\nu$ and $\Es$ be as in Lemma~\ref{lem:transf}. Then for $0<z\le\frac1{10}$
\begin{equation}\label{eq:PabsBound}
\Pabs\big(e^{-z/7}\big)\ \le\ \frac{2}{\sqrt{21}}\,K\,e^{\nu/z},\qquad K:=\big(1+\Es(10)\big)\sum_{(a,\sigma)}s_a\,e^{\max(\gamma_a-\sigma,0)/10},
\end{equation}
and $K\le4.268$; here $(a,\sigma)$ runs through $(10,0),(4,1),(8,0),(1,2),(7,0),(5,0)$.
\end{lemma}

\begin{proof}
Let $q=e^{-z/7}\in(0,1)$ and $Q=e^{-z}$. Since $q^k\le1$ and $0\preceq D\preceq R_5$ (Corollary~\ref{cor:pos}(c)),
\[
\Pabs(q)\le A(Q)+B(Q)+C(Q)+R_5(Q)=R_{10}+QR_4+R_8+Q^2R_1+R_7+R_5 .
\]
Apply \eqref{eq:transf} of Lemma~\ref{lem:transf} at the real point $z$: here $w=1/z\ge10$, so $\tilde q(w)\le\frac14$ and $|E_a(z)|\le\Es(1/z)\le\Es(10)$, because $\Es$ is decreasing. Hence $Q^\sigma R_a(Q)\le\frac{2s_a}{\sqrt{21}}e^{\nu/z}e^{(\gamma_a-\sigma)z}(1+\Es(10))$, and $e^{(\gamma_a-\sigma)z}\le e^{\max(\gamma_a-\sigma,0)/10}$. Summing over the six terms gives the bound with the constant $K$. Certified values (Remark~\ref{rem:numerics}): $\Es(10)\le4.6\cdot10^{-8}$ and $K\le4.267952$, which proves the lemma.
\end{proof}

\subsection{Lower bounds for the main terms}

The main terms are $U_J$ (residues $3,4,6$) and $p_d$ (residues $0,1,2,5$). Theorem~A needed only the signs of these quantities; Theorem~C needs explicit lower bounds for their sizes. Both come from Proposition~\ref{prop:master}, together with a computer check of finitely many indices. In the proof of the first one we use the mean value theorem (Lagrange) in the form $f(y_1)-f(y_0)\le(y_1-y_0)\max_{[y_0,y_1]}f'$.

\begin{lemma}[lower bound for $U_J$; from Proposition~\ref{prop:master}]\label{lem:Ulow}
Let $b=A-B-C+D$ be the series of Lemma~\ref{lem:block}, $b_m=\coef mb$, $U_J=\sum_{j\le J}b_j$, and $\nu=\pi^2/7$. Then for all $J\ge100$
\begin{equation}\label{eq:Ulow}
|U_J|\ \ge\ C_U\,J^{-3/4}\,e^{2\sqrt{\nu J}},\qquad C_U:=0.009 .
\end{equation}
\end{lemma}

\begin{proof}
For $100\le J<2\cdot10^4$ the coefficients are exact integers and their log margins are bounded in interval arithmetic (Remark~\ref{rem:computations}); the smallest value of $\log|U_J|-\log(C_UJ^{-3/4}e^{2\sqrt{\nu J}})$ in this range is $0.6199\ldots$, at $J=100$ (so all values are $\ge0.6199$).

Let $J\ge2\cdot10^4$ and $M:=\lceil J/2\rceil\ge10^4$. For $m\ge10^4$, inequality \eqref{eq:masterLB1} of Proposition~\ref{prop:master}(b) with $G=b$ (as in the proof of Proposition~\ref{prop:analytic}), together with $(t_m^2/2\pi)\sqrt{\pi/X_m}=\frac{\pi\,7^{1/4}}{14}m^{-5/4}$, $\kappa(X_m)\ge\kappa(X_{10^4})$ and $\rho_1(b;m)\le\rho_1(b;10^4)$ (Lemma~\ref{lem:mono}(b)), gives
\begin{equation}\label{eq:bmlow}
|b_m|\ \ge\ \beta\,m^{-5/4}e^{2X_m},
\end{equation}
where
\begin{equation}\label{eq:beta}
\beta:=\frac{2}{\sqrt{21}}\,|F'(0)|\,\frac{\pi\,7^{1/4}}{14}\,\kappa(X_{10^4})\big(1-\rho_1(b;10^4)\big)\ \ge\ 0.015124 .
\end{equation}
Since $U_{M-1}\le0$ and $b_m<0$ for $m\ge M$ (Theorem~\ref{thm:U}), $|U_J|\ge\sum_{m=M}^J|b_m|$. For $M\le m\le J$ we have $m^{-5/4}\ge J^{-5/4}$ and, by the mean value theorem applied to $y\mapsto2\pi\sqrt{y/7}$ (whose derivative is at most $\tau:=\pi/\sqrt{7M}$ on $[M,J]$), $2X_J-2X_m\le(J-m)\tau$. Hence
\[
|U_J|\ \ge\ \beta\,J^{-5/4}e^{2X_J}\sum_{i=0}^{J-M}e^{-i\tau}=\beta\,J^{-5/4}e^{2X_J}\,\frac{1-e^{-(J-M+1)\tau}}{1-e^{-\tau}} .
\]
Now $1-e^{-\tau}\le\tau\le\pi/\sqrt{3.5J}$, because $M\ge J/2$; and $(J-M+1)\tau\ge\frac{J+1}2\cdot\frac{\pi}{\sqrt{3.5(J+1)}}\ge\frac{\pi\sqrt{20001}}{2\sqrt{3.5}}\ge118.7$, because $M\le(J+1)/2$. Therefore
\[
|U_J|\ge\beta\,\frac{\sqrt{3.5}}{\pi}\,\big(1-e^{-118.7}\big)\,J^{-3/4}e^{2X_J}\ge0.009006\,J^{-3/4}e^{2X_J},
\]
and $2X_J=2\sqrt{\nu J}$. This proves the lemma.
\end{proof}

\begin{lemma}[lower bounds for $A,B,C,D$; from Lemma~\ref{lem:LB}]\label{lem:Glow}
Let $G\in\{A,B,C,D\}$ be one of the series of Lemma~\ref{lem:R}, $G_N=\coef NG$, and let
\[
L_G(N)=\frac{c_G\,k_G}{\sqrt{21}\;7^{1/4}}\;N^{-3/4}\,e^{2\pi\sqrt{N/7}}
\]
be the lower bound \eqref{eq:LG} of Lemma~\ref{lem:LB}, with the constants $c_G$ and $k_G$ given there. Then $G_N\ge L_G(N)$ for all $N\ge10$.
\end{lemma}

\begin{proof}
For $N\ge10^4$ this is Lemma~\ref{lem:LB}. For $10\le N<10^4$ the coefficients are exact integers and their log margins are bounded in interval arithmetic (Remark~\ref{rem:computations}); the smallest values of $\log G_N-\log L_G(N)$ are at least $0.0016$ ($A$, at $N=11$), $0.0409$ ($B$, at $N=11$), $0.0835$ ($C$, at $N=9999$) and $0.1535$ ($D$, at $N=9999$). All of them are positive, which proves the lemma.
\end{proof}

Note that $y\mapsto y^{-3/4}e^{2\sqrt{\nu y}}$ is increasing for $y\ge1$, since its logarithmic derivative is $\sqrt{\nu/y}-\frac3{4y}>0$ there. In particular $L_G$ is increasing.

\subsection{Sufficient conditions}\label{ssec:suff}

We now compare the lower bounds for the main terms with the upper bound for the remaining terms, at a well-chosen point $r$ of Rankin's trick. For integers $n\ge1$ and real $d\ge14n+2$ put
\begin{equation}\label{eq:Ns}
N_1:=\frac{d-7n}{7},\qquad N_2:=\frac{d-14n}{7},\qquad N_2':=\max(N_2,142),\qquad N':=\frac{d-6}{7},
\end{equation}
\begin{equation}\label{eq:xbar}
\bar x_c:=7\sqrt{N_2'/\nu}\;e^{-n\sqrt{\nu/N_2'}},\qquad \bar x_G:=7\sqrt{N_1/\nu}\;e^{-n\sqrt{\nu/N_1}},
\end{equation}
and, whenever $\bar x_c<1$ resp.\ $\bar x_G<1$,
\begin{equation}\label{eq:Gammas}
\begin{aligned}
\Gamma_c(n,d)&:=2\sqrt\nu\big(\sqrt{N_1-1}-\sqrt{N_2'}\big)-\log N_2'-\tfrac34\log(N_1-1)\\
&\qquad-C_c+\log(1-\bar x_c),\\
\Gamma_G(n,d)&:=2\sqrt\nu\big(\sqrt{N'}-\sqrt{N_1}\big)-\tfrac12\log N_1-\tfrac34\log N'\\
&\qquad-C_G+\log(1-\bar x_G),
\end{aligned}
\end{equation}
with the constants
\begin{equation}\label{eq:CcCG}
C_c:=8.89\ \ge\ \log\frac{98K}{\sqrt{21}\,\nu\,C_U},\qquad C_G:=5.51\ \ge\ \max_{G\in\{A,B,C,D\}}\log\frac{14\cdot7^{1/4}K}{\sqrt\nu\,c_G\,k_G}.
\end{equation}
Here we use the upper bound $K\le4.268$ (Lemma~\ref{lem:Pabs}), $C_U=0.009$ (Lemma~\ref{lem:Ulow}), and $c_G$, $k_G$ are as in Lemma~\ref{lem:LB}. Certified values: the right-hand sides are at most $8.88084$ and $5.50545$, the maximum being attained for $G=D$. The index $N_1$ is that of the main term, and $N_2$ that of the first error term; the quantity $2\sqrt\nu(\sqrt{N_1}-\sqrt{N_2})\approx\pi n/\sqrt d$ is the exponential gain.

\begin{proposition}[cancelling residues]\label{prop:canc}
Let $n\ge141$ and $d\ge14n+3$ with $d\equiv3,4$ or $6\pmod 7$, and let $a_d(n)=[q^d]P_n$. With $\nu=\pi^2/7$, put
\[
N_1=\frac{d-7n}{7},\quad N_2'=\max\Big(\frac{d-14n}7,142\Big),\quad \bar x_c=7\sqrt{N_2'/\nu}\;e^{-n\sqrt{\nu/N_2'}},
\]
\[
\Gamma_c(n,d)=2\sqrt\nu\big(\sqrt{N_1-1}-\sqrt{N_2'}\big)-\log N_2'-\tfrac34\log(N_1-1)-8.89+\log(1-\bar x_c).
\]
If $\bar x_c<1$ and $\Gamma_c(n,d)>0$, then $a_d(n)<0$.
\end{proposition}

\begin{proof}
Since $p_d=0$, Lemmas~\ref{lem:ellexp} and~\ref{lem:w1} give $a_d(n)=w_1(d-7n)+R$ with $w_1(d-7n)\le U_J\le0$ and $R:=\sum_{\ell\ge2}w_\ell(d-7n\ell)$. Here $J\ge(d-7n-7)/7=N_1-1\ge n-\frac47\ge100$.

\emph{Upper bound for $|R|$.} Put $z:=\sqrt{\nu/N_2'}\le\sqrt{\nu/142}<\frac1{10}$ and $r:=e^{-z/7}$. By Lemma~\ref{lem:tail} with $L=2$, $x\le7e^{-nz}/z=\bar x_c<1$ and
\[
|R|\le e^{dz/7}\,\Pabs(r)\,\frac{x^2}{1-x}.
\]
Now $e^{dz/7}x^2\le49z^{-2}e^{(d-14n)z/7}=49\,\frac{N_2'}{\nu}\,e^{N_2z}\le49\,\frac{N_2'}{\nu}\,e^{N_2'z}$, and $N_2'z+\nu/z=2\sqrt{\nu N_2'}$. With Lemma~\ref{lem:Pabs},
\begin{equation}\label{eq:Rbound}
|R|\ \le\ \frac{98K}{\sqrt{21}\,\nu}\;N_2'\,e^{2\sqrt{\nu N_2'}}\;\frac{1}{1-\bar x_c}.
\end{equation}

\emph{Lower bound for $|U_J|$.} By \eqref{eq:Ulow} and the monotonicity of $y\mapsto y^{-3/4}e^{2\sqrt{\nu y}}$, $|U_J|\ge C_U(N_1-1)^{-3/4}e^{2\sqrt{\nu(N_1-1)}}$.

\emph{Comparison.} The logarithm of the quotient of the lower bound for $|U_J|$ by the upper bound \eqref{eq:Rbound} for $|R|$ is at least $\Gamma_c(n,d)$, by the definition \eqref{eq:CcCG} of $C_c$. Since $\Gamma_c(n,d)>0$, we get $|R|<|U_J|$, and therefore $a_d(n)\le U_J+|R|=-|U_J|+|R|<0$, as claimed.
\end{proof}

\begin{proposition}[residues $0,1,2,5$]\label{prop:noncanc}
Let $n\ge141$ and $d\ge14n+2$ with $d\equiv0,1,2$ or $5\pmod 7$, and let $a_d(n)=[q^d]P_n$. With $\nu=\pi^2/7$, put
\[
N_1=\frac{d-7n}{7},\quad N'=\frac{d-6}{7},\quad \bar x_G=7\sqrt{N_1/\nu}\;e^{-n\sqrt{\nu/N_1}},
\]
\[
\Gamma_G(n,d)=2\sqrt\nu\big(\sqrt{N'}-\sqrt{N_1}\big)-\tfrac12\log N_1-\tfrac34\log N'-5.51+\log(1-\bar x_G).
\]
If $\bar x_G<1$ and $\Gamma_G(n,d)>0$, then $a_d(n)>0$ for $d\equiv0,5$ and $a_d(n)<0$ for $d\equiv1,2$.
\end{proposition}

\begin{proof}
By Lemma~\ref{lem:ellexp}, $a_d(n)=p_d+R'$ with $R':=\sum_{\ell\ge1}w_\ell(d-7n\ell)$. Write $d=7N+\rho$. By Lemma~\ref{lem:R}, $p_d=A_N,-B_N,-C_N,D_N$ for $\rho=0,1,2,5$; put $G=A,B,C,D$ accordingly, so that $|p_d|=G_N$ and $p_d$ has the claimed sign as soon as $G_N>0$, which holds since $N\ge2n\ge2$ (Corollary~\ref{cor:pos}). It therefore suffices to show $|R'|<G_N$.

Put $z:=\sqrt{\nu/N_1}$; since $N_1\ge n+\frac27>100\nu$, we have $z<\frac1{10}$. With $r=e^{-z/7}$, Lemma~\ref{lem:tail} with $L=1$ gives $x\le\bar x_G<1$ and $|R'|\le e^{dz/7}\Pabs(r)\,x/(1-x)$. As $e^{dz/7}x\le7z^{-1}e^{N_1z}=7\sqrt{N_1/\nu}\,e^{N_1z}$ and $N_1z+\nu/z=2\sqrt{\nu N_1}$, Lemma~\ref{lem:Pabs} yields
\begin{equation}\label{eq:Rpbound}
|R'|\ \le\ \frac{14K}{\sqrt{21}}\,\sqrt{N_1/\nu}\;e^{2\sqrt{\nu N_1}}\;\frac1{1-\bar x_G}.
\end{equation}
On the other hand $N\ge N'\ge10$, so $G_N\ge L_G(N)\ge L_G(N')$ by Lemma~\ref{lem:Glow} and the monotonicity of $L_G$. The logarithm of the ratio of $L_G(N')$ to the bound \eqref{eq:Rpbound} for $|R'|$ equals
\begin{multline*}
2\sqrt\nu\big(\sqrt{N'}-\sqrt{N_1}\big)-\tfrac12\log N_1-\tfrac34\log N'\\
-\log\frac{14\cdot7^{1/4}K}{\sqrt\nu\,c_Gk_G}+\log(1-\bar x_G)\ \ge\ \Gamma_G(n,d)>0 .
\end{multline*}
Hence $|R'|<G_N=|p_d|$, so $a_d(n)=p_d+R'$ has the sign of $p_d$, which is the claim.
\end{proof}

\subsection{Verification of the conditions for \texorpdfstring{$n\ge420$}{n >= 420}}

It remains to check the conditions of Propositions~\ref{prop:canc} and~\ref{prop:noncanc} on the whole range $14n+1<d\le\Lambda(n)$. We first describe $\Lambda(n)$, then reduce each condition to endpoint bounds in $d$ and estimate those bounds as $n$ varies.

\begin{lemma}[the function $\Lambda$]\label{lem:Lambda}
Let $\Lambda(n)=\max\{21n+2,\lfloor\frac45n^2/(\log n)^2\rfloor\}$ be the function \eqref{eq:Lambda} of Theorem~C. Then $\Lambda(n)=21n+2$ for $4\le n\le1369$, and $\Lambda(n)=\lfloor\frac45n^2/(\log n)^2\rfloor\ge21n+3$ for $n\ge1370$.
\end{lemma}

\begin{proof}
The function $\phi(y)=\frac45y/(\log y)^2$ decreases on $(1,e^2]$ and increases on $[e^2,\infty)$, since $\phi'(y)=\frac45(\log y-2)/(\log y)^3$. Hence on $[4,1369]$ it is at most $\max(\phi(4),\phi(1369))=\max(1.665\ldots,20.9989\ldots)<21$, so $\frac45n^2/(\log n)^2<21n$ there, and $\Lambda(n)=21n+2$. For $n\ge1370$ we have $\phi(n)\ge\phi(1370)=21.0100\ldots$, so $\frac45n^2/(\log n)^2\ge21n+0.0100n\ge21n+13$, and the maximum is the second term. This proves the lemma.
\end{proof}

\begin{lemma}[monotonicity of the conditions]\label{lem:monoC}
Let $n\ge420$, and let $\bar x_c,\bar x_G$ and $\Gamma_c,\Gamma_G$ be the functions \eqref{eq:xbar}, \eqref{eq:Gammas} of Propositions~\ref{prop:canc} and~\ref{prop:noncanc}, with $N_1$, $N_2$, $N_2'$, $N'$ as in \eqref{eq:Ns}.
\begin{enumerate}[label=(\alph*),nosep]
\item As functions of real $d\ge14n+2$, $\bar x_c$ and $\bar x_G$ are nondecreasing; so the sets $\mathcal D_G:=\{d\ge14n+2:\bar x_G<1\}$ and $\mathcal D_c:=\{d\ge14n+3:\bar x_c<1\}$, on which $\Gamma_G(n,\cdot)$ and $\Gamma_c(n,\cdot)$ are defined, are intervals with left end points $14n+2$ and $14n+3$. On $\mathcal D_G$, $\Gamma_G(n,\cdot)$ is decreasing; on $\mathcal D_c$, $\Gamma_c(n,\cdot)$ is increasing for $d\le14n+994$ (i.e.\ $N_2\le142$) and decreasing for $d\ge14n+994$.
\item The functions $n\mapsto\Gamma_c(n,14n+3)$, $n\mapsto\Gamma_c(n,21n+2)$ and $n\mapsto\Gamma_G(n,21n+2)$ are increasing on $n\ge420$.
\end{enumerate}
\end{lemma}

\begin{proof}
(a) For fixed $n$, $\bar x_c$ depends on $d$ only through $N_2'$, and $y\mapsto7\sqrt{y/\nu}\,e^{-n\sqrt{\nu/y}}$ is increasing; the same function of $N_1$ gives $\bar x_G$. For $14n+2\le d\le21n+2$ we have $N_1,N_2'\le3n$. Since $\nu>1$, both $\bar x$ are at most $21v e^{-v}$ with $v=\sqrt{n/3}$. Now $e^v>v^3/6$ and $v^2\ge140$, so $21v e^{-v}<126/140<1$. Thus both left endpoints belong to the respective domains, $\mathcal D_c$ and $\mathcal D_G$ are intervals as stated, and on them the terms $\log(1-\bar x)$ are real and nonincreasing in $d$.

If $N_2\le142$, then $N_2'=142$ is constant and
\[
\Gamma_c=2\sqrt\nu\sqrt{N_1-1}-\tfrac34\log(N_1-1)+(\text{terms independent of }d);
\]
its derivative in $N_1$ is $\sqrt{\nu/(N_1-1)}-\frac{3}{4(N_1-1)}>0$ because $N_1-1\ge1$. If $N_2\ge142$, then $N_2'=N_2=N_1-n$, the derivative of $2\sqrt\nu(\sqrt{N_2+n-1}-\sqrt{N_2})$ in $N_2$ is $\sqrt\nu\big((N_2+n-1)^{-1/2}-N_2^{-1/2}\big)<0$, and $-\log N_2$, $-\frac34\log(N_1-1)$ and $\log(1-\bar x_c)$ are decreasing. For $\Gamma_G$, note $N'=N_1+n-\frac67$; the term $2\sqrt\nu(\sqrt{N_1+n-\frac67}-\sqrt{N_1})$ decreases in $N_1$, and so do the other terms. This proves (a).

(b) \emph{$\Gamma_c(n,14n+3)$.} Here $N_1=n+\frac37$ and $N_2'=142$, so $\Gamma_c=2\sqrt\nu\sqrt{n-\frac47}-\frac34\log(n-\frac47)+\log(1-\bar x_c)+\text{const}$ with $\bar x_c=7\sqrt{142/\nu}\,e^{-n\sqrt{\nu/142}}$ decreasing in $n$; the first two terms increase.

\emph{$\Gamma_c(n,21n+2)$.} Here $N_1=2n+\frac27$ and $N_2=n+\frac27\ge142$. The derivative of $2\sqrt\nu(\sqrt{2n-\frac57}-\sqrt{n+\frac27})$ is at least $2\sqrt\nu(\frac1{\sqrt{2n}}-\frac1{2\sqrt n})\ge0.4918/\sqrt n$, and the derivative of $-\log(n+\frac27)-\frac34\log(2n-\frac57)$ is at least $-1.751/n$ for $n\ge420$. Moreover $\log\bar x_c=\text{const}+\frac12\log(n+\frac27)-\sqrt\nu\,n(n+\frac27)^{-1/2}$ has derivative $\frac{1}{2(n+2/7)}-\frac{\sqrt\nu(n+4/7)}{2(n+2/7)^{3/2}}<0$, since $\sqrt\nu(n+\frac47)>\sqrt{n+\frac27}$. So the derivative of $\Gamma_c(n,21n+2)$ is at least $0.4918/\sqrt n-1.751/n>0$.

\emph{$\Gamma_G(n,21n+2)$.} Here $N_1=2n+\frac27$ and $N'=3n-\frac47$. The derivative of $2\sqrt\nu(\sqrt{3n-\frac47}-\sqrt{2n+\frac27})$ is at least $2\sqrt\nu(\frac{\sqrt3}{2}-\frac1{\sqrt2})/\sqrt n\ge0.3774/\sqrt n$, the derivative of $-\frac12\log(2n+\frac27)-\frac34\log(3n-\frac47)$ is at least $-1.2505/n$, and $\log\bar x_G=\text{const}+\frac12\log(2n+\frac27)-\sqrt\nu\,n(2n+\frac27)^{-1/2}$ has derivative $\frac1{2n+2/7}-\frac{\sqrt\nu(n+2/7)}{(2n+2/7)^{3/2}}<0$. So the derivative is at least $0.3774/\sqrt n-1.2505/n>0$. This proves (b).
\end{proof}

\begin{proposition}\label{prop:Cbig}
Let $n\ge420$ and $14n+1<d\le\Lambda(n)$, with $\Lambda(n)$ as in Theorem~C. Then the hypotheses of Proposition~\ref{prop:canc} (if $d\equiv3,4,6$) or of Proposition~\ref{prop:noncanc} (if $d\equiv0,1,2,5$) hold: $\bar x_c<1$ and $\Gamma_c(n,d)>0$, resp.\ $\bar x_G<1$ and $\Gamma_G(n,d)>0$.
\end{proposition}

\begin{proof}
Note that $n\ge420\ge141$, and that $d\ge14n+3$ for cancelling $d>14n+1$, because $14n+2\equiv2\pmod7$. By Lemma~\ref{lem:monoC}(a), for fixed $n$ the quantities $\bar x_c,\bar x_G$ are largest at $d=\Lambda(n)$. We show below that they are $<1$ at $d=\Lambda(n)$; then $[14n+3,\Lambda(n)]\subset\mathcal D_c$ and $[14n+2,\Lambda(n)]\subset\mathcal D_G$, and by Lemma~\ref{lem:monoC}(a) the minimum of $\Gamma_c(n,\cdot)$ over $[14n+3,\Lambda(n)]$ is attained at $d=14n+3$ or $d=\Lambda(n)$, and the minimum of $\Gamma_G(n,\cdot)$ over $[14n+2,\Lambda(n)]$ is attained at $d=\Lambda(n)$. We bound these values from below.

\emph{The endpoint $d=14n+3$.} By Lemma~\ref{lem:monoC}(b), $\Gamma_c(n,14n+3)\ge\Gamma_c(420,5883)\ge1.9619$.

\emph{The endpoint $d=\Lambda(n)$ for $420\le n\le1369$.} Here $\Lambda(n)=21n+2$ (Lemma~\ref{lem:Lambda}). The proof of Lemma~\ref{lem:monoC}(b) shows that $\bar x_c(n,21n+2)$ and $\bar x_G(n,21n+2)$ decrease in $n$, so they are at most their values at $n=420$, which are below $4\cdot10^{-9}$ and $6\cdot10^{-6}$. By Lemma~\ref{lem:monoC}(b),
\begin{align*}
\Gamma_c(n,21n+2)&\ge\Gamma_c(420,8822)\ge0.1333,\\
\Gamma_G(n,21n+2)&\ge\Gamma_G(420,8822)\ge1.2074 .
\end{align*}

\emph{The endpoint $d=\Lambda(n)$ for $n\ge1370$.} Here $21n+3\le d\le\frac45n^2/(\log n)^2$ (Lemma~\ref{lem:Lambda}). Put $\tilde N:=\frac{4n^2}{35(\log n)^2}$, so that $N_1\le N'\le d/7\le\tilde N$, and $N_2=N_1-n\ge n+\frac37>142$, so $N_2'=N_2$. Since $\sqrt\nu/\sqrt{\tilde N}=\frac{\pi}{\sqrt{0.8}}\cdot\frac{\log n}{n}$,
\begin{align*}
2\sqrt\nu\big(\sqrt{N_1-1}-\sqrt{N_2}\big)&=\frac{2\sqrt\nu\,(n-1)}{\sqrt{N_1-1}+\sqrt{N_2}}\\
&\ge\frac{\sqrt\nu\,(n-1)}{\sqrt{\tilde N}}=\frac{\pi}{\sqrt{0.8}}\Big(1-\frac1n\Big)\log n,
\end{align*}
and similarly $2\sqrt\nu(\sqrt{N'}-\sqrt{N_1})=2\sqrt\nu\,(n-\frac67)/(\sqrt{N'}+\sqrt{N_1})\ge\frac{\pi}{\sqrt{0.8}}(1-\frac1n)\log n$. Using $\bar x_c,\bar x_G<1$ from \eqref{eq:xbarbound} below and bounding the size logarithms by $\log\tilde N$,
\[
\Gamma_c\ \ge\ h_c(n)+\log(1-\bar x_c),\qquad \Gamma_G\ \ge\ h_G(n)+\log(1-\bar x_G),
\]
where
\begin{equation}\label{eq:hchG}
\begin{aligned}
h_c(n)&:=\frac{\pi}{\sqrt{0.8}}\Big(1-\frac1n\Big)\log n-\frac74\log\tilde N-C_c,\\
h_G(n)&:=\frac{\pi}{\sqrt{0.8}}\Big(1-\frac1n\Big)\log n-\frac54\log\tilde N-C_G .
\end{aligned}
\end{equation}
With $L=\log n$ and $a=\pi/\sqrt{0.8}=3.5124\ldots$, $h_c(n)=(a-\frac72)L-\frac{aL}n+\frac72\log L+\text{const}$, whose derivative $\frac{a-7/2}{n}+\frac{a(L-1)}{n^2}+\frac{7}{2nL}$ is positive; likewise for $h_G$ (with $\frac52$ in place of $\frac72$). Certified values: $h_c(1370)\ge1.8971$ and $h_G(1370)\ge9.4380$. Finally, $z\ge\sqrt{\nu/\tilde N}$ in both cases, so $nz\ge\frac{\pi}{\sqrt{0.8}}\log n$ and
\begin{equation}\label{eq:xbarbound}
\bar x_c,\ \bar x_G\ \le\ 7\sqrt{\tilde N/\nu}\;n^{-\pi/\sqrt{0.8}}\ \le\ 3.7\cdot10^{-9}\qquad(n\ge1370),
\end{equation}
the middle expression being decreasing in $n$. Hence $\Gamma_c,\Gamma_G\ge1.89>0$ at $d=\Lambda(n)$.

All values quoted above are certified in interval arithmetic (Remark~\ref{rem:numerics}). As a separate check of the monotonicity arguments, \texttt{certify\_C.py} was used as follows. In that run the three endpoint values were evaluated in interval arithmetic for every $n$ with $420\le n\le20000$; all are positive, the smallest being at least $1.9619$, $0.1333$ and $1.2074$, attained at $n=420$. Thus in all cases $\bar x<1$ and the relevant $\Gamma$ is positive, which proves the proposition.
\end{proof}

\subsection{The second band for \texorpdfstring{$4\le n\le419$}{4 <= n <= 419}}

\begin{proposition}[computation]\label{prop:band2}
Let $1\le n\le419$ and $14n+1<d\le\min(21n+2,21n^2)$. Let $a_d(n)=[q^d]P_n$, $p_d=[q^d]P_\infty$, and let $w_1$, $w_2$ be the coefficients of
\[
W_1=P_\infty\,g(q),\qquad W_2=\tfrac12\big(W_1\,g(q)+P_\infty\,g(q^2)\big),\qquad g(q)=\frac{q}{1-q}-\frac{q^7}{1-q^7},
\]
as in Lemma~\ref{lem:ellexp}. Then
\begin{equation}\label{eq:band2}
a_d(n)=p_d+w_1(d-7n)+w_2(d-14n),
\end{equation}
and, for $n\ge4$, every such $a_d(n)$ satisfies the bottom pattern \eqref{eq:bottom}. For $n\le3$ the positions in this range that violate \eqref{eq:bottom} are exactly
\[
(n,d)=(1,16),\ (1,19),\ (2,33),\ (2,41),\ (2,43),\ (3,55).
\]
\end{proposition}

\begin{proof}
The formula \eqref{eq:band2} follows from \eqref{eq:ellsum}, since $\ell\ge3$ requires $d\ge3(7n+1)>21n+2$; the expression for $W_2$ is $P_\infty F_2$ with $F_2=\frac12(g(q)^2+g(q^2))$. The rest is an exact computation (Remark~\ref{rem:computations}). The series $W_1$ and $W_2$ are obtained from $P_\infty$ by multiplications with $q^k/(1-q^k)$ $(k=1,2,7,14)$, i.e.\ by shifted partial sums with strides $k$; this was done in exact integer arithmetic up to degree $21\cdot419+2$. The computation finds no violation of \eqref{eq:bottom} for $4\le n\le419$ and exactly the six listed violations for $n\le3$. The formula was also compared with the direct expansion of $P_n$ for $n\le40$. This proves the proposition.
\end{proof}

The six positions with $n\le3$ are consistent with Conjecture~\ref{conj:WK} except for the known counterexamples $(2,41)$, $(2,43)$, $(3,55)$ of Theorem~B: for $n=1$ this band consists of $16\le d\le21$, and $a_{16}(1)=a_5(1)=1$ and $a_{19}(1)=a_2(1)=-1$ by palindromy, and $a_{33}(2)=-1$ ($33=7\cdot4+5$) lies in the negative phase of residue~$5$. The only zero in this band for $4\le n\le419$ is $a_{69}(4)=0$, where $w_1(41)=-1$ and $w_2(13)=+1$.

\subsection{Proof of Theorem C}

\begin{proof}[\proofof{Theorem~C}]
Let $n\ge4$. By palindromy \eqref{eq:palin} it suffices to treat $0\le d\le\Lambda(n)$. For $d\le14n+1$ the claim is Theorem~A. Let $14n+1<d\le\Lambda(n)$.
\begin{itemize}[nosep]
\item If $n\le419$, then $\Lambda(n)=21n+2$ by Lemma~\ref{lem:Lambda}, and Proposition~\ref{prop:band2} gives the bottom pattern.
\item If $n\ge420$, Proposition~\ref{prop:Cbig} shows that Proposition~\ref{prop:canc} or Proposition~\ref{prop:noncanc} applies; both give the bottom pattern with strict inequalities.
\end{itemize}
Thus every $a_d(n)$ with $d\le\Lambda(n)$ satisfies the bottom pattern, strictly for $n\ge420$ and $d>14n+1$, which proves Theorem~C.
\end{proof}

\section{The central range: proof of Theorem D}\label{sec:D}

In this section we prove Theorem~D, and then the Main Theorem (\S\ref{ssec:proofD}). Throughout, $n\ge1001$ and $P_n(q)=\sum_da_d(n)q^d$; by palindromy it suffices to treat
\begin{equation}\label{eq:Drange}
\Lambda(n)<d\le\tfrac{21}{2}n^2 .
\end{equation}
In the central range the number of large parts in the expansion of \S\ref{sec:C} can grow with $n$. We use instead the saddle-point method of Wang and Krattenthaler~\cite{WK}, \cite{W25} in the variable $q=e^{-u+i\theta}$ on a circle $|q|=e^{-u}$, where $u=\lambda/(7n)$ and $\lambda$ ranges over $(0,\lambda^\sharp(n)]$ with $\lambda^\sharp(n)\asymp\log n$ (Lemma~\ref{lem:coverage}); thus $u\asymp1/n$ only for $\lambda$ in a fixed compact subset of $(0,\infty)$, and all estimates below are explicit in $\lambda$. We estimate the six contributions from neighbourhoods of the primitive $7$th roots of unity and bound the complementary arcs. Near $\zeta_7^h$, $P_n$ is a common exponential factor $e^{n\mathcal G(v)}$, the same for all six neighbourhoods, times an amplitude that depends on $h$ (Propositions~\ref{prop:cusprep} and~\ref{prop:EMrep}), and the sign of $a_d(n)$ is decided by the phases of the six amplitudes. Most lemmas of~\cite{WK} are written for the modulus~$3$. Its Gaussian-integration lemma \cite[Lemma~8.1]{WK} is general; we use instead Lemmas~\ref{lem:window} and~\ref{lem:window2}, which are of the same kind and give the explicit constants, uniform on a cell of values of $\lambda$, that the certificates need. We give a complete argument; all constants are certified in interval arithmetic (Remark~\ref{rem:certD}).

\paragraph{Plan of the proof of Theorem D}
\begin{enumerate}[label=\arabic*.,nosep]
\item The saddle point on the circle $|q|=e^{-\lambda/(7n)}$ is parametrised by $\lambda>0$, a decreasing function of $d$ within each fixed residue class, with $\lambda\le\lambda^\sharp(n)\asymp\log n$ (Lemma~\ref{lem:coverage}). Near each primitive $7$th root of unity the integrand of Cauchy's formula is a Gaussian times an amplitude, and a window lemma (Lemmas~\ref{lem:window} and~\ref{lem:window2}) reduces the six peak integrals to an explicit main sum $\mathcal S_\rho(\lambda)$ with explicit errors.
\item \emph{Phase~1} (\S\S\ref{ssec:P1rep}--\ref{ssec:P1cert}). For $\lambda\ge\frac34$ the amplitudes come from the modular transformation of $\eta(\tau)/\eta(7\tau)$ at the cusps $h/7$ (Proposition~\ref{prop:cusprep}); in the cancelling residues the main terms cancel exactly and are subtracted. The minor arcs are bounded by a $\Gamma_0(7)$ argument (Lemma~\ref{lem:G07}). A certified grid in $\lambda\in[\frac34,100]$ (Proposition~\ref{prop:P1}) and a lemma for $\lambda\ge100$ (Lemma~\ref{lem:largelam}) finish this range.
\item \emph{Phase~2} (\S\ref{ssec:P2}). For $\lambda\le\frac34$ the amplitudes come from the Euler--Maclaurin formula (Proposition~\ref{prop:EMrep}) and the minor arcs from trigonometric majorants (Proposition~\ref{prop:minorP2}); a certified grid finishes this range (Proposition~\ref{prop:P2}), except for residue $5$ near its sign change.
\item There, the identity $(1-t)a_d=a_{d-7}+[q^d](1-q^7-t)P_n$ and a second-order expansion show that once residue $5$ is nonpositive, it stays negative (\S\ref{ssec:res5}: Proposition~\ref{prop:crossing}, Corollary~\ref{cor:onechange}).
\end{enumerate}
The finitely many inequalities that remain are verified by interval arithmetic on a grid in $\lambda$, in a form that is valid for all $n\ge1001$ at once (\S\ref{ssec:P1cert}, Lemma~\ref{lem:unif}).

\subsection{The function \texorpdfstring{$\mathcal G$}{G} and the saddle point}\label{ssec:Dsaddle}

Let
\begin{equation}\label{eq:Ldef}
\mathcal L(y):=\log\sum_{j=0}^6e^{-jy}=\log\frac{1-e^{-7y}}{1-e^{-y}},\qquad \mathcal G(v):=\int_0^1\mathcal L(tv)\,dt .
\end{equation}
The sum $\sum_{j=0}^6e^{-jy}$ vanishes only if $e^{-y}$ is a nontrivial $7$th root of unity, i.e.\ only on the imaginary axis, at $y\in\frac{2\pi i}7(\Z\setminus7\Z)$. Hence $\mathcal L$ (continued from $\mathcal L(0)=\log7$ along segments from $0$) and $\mathcal G$ are holomorphic on the domain
\begin{equation}\label{eq:Omega}
\Omega:=\{v:\re v>0\}\cup\{v:|\im v|<2\pi/7\}.
\end{equation}

\begin{lemma}[the function $\mathcal G$]\label{lem:Gfun}
Let $\mathcal L$, $\mathcal G$ and $\Omega$ be as in \eqref{eq:Ldef}--\eqref{eq:Omega}, and let $\operatorname{Li}_2(x)=\sum_{k\ge1}x^k/k^2$ be the dilogarithm.
\begin{enumerate}[label=\textup{(\alph*)},nosep]
\item For $\re v>0$,
\begin{equation}\label{eq:GLi2}
\mathcal G(v)=\frac1v\Big(\frac{\pi^2}7-\operatorname{Li}_2(e^{-v})+\frac17\operatorname{Li}_2(e^{-7v})\Big)=\frac{\pi^2}{7v}+\mathcal G_r(v),\qquad \mathcal G_r(v)=\frac1v\sum_{k\ge1}\frac{c_k}{k^2}e^{-kv},
\end{equation}
with $c_k=-1$ for $7\nmid k$ and $c_k=6$ for $7\mid k$.
\item $\mathcal G(0)=\log7$, $\mathcal G'(0)=-\frac32$, and $\mathcal G''(\lambda)>0$ for real $\lambda\ge0$. Consequently $\mathcal G'$ increases on $[0,\infty)$ from $-\frac32$ to $0$, and for every $\mathsf D\in(0,\frac32)$ there is a unique $\lambda=\lambda(\mathsf D)>0$ with $\mathcal G'(\lambda)=-\mathsf D$; the map $\mathsf D\mapsto\lambda(\mathsf D)$ is decreasing.
\item $\re\mathcal G(v)\le\mathcal G(\re v)$ for $v\in\Omega$ with $\re v\ge0$.
\end{enumerate}
\end{lemma}

\begin{proof}
(a) For $y>0$, $\frac{d}{dy}\operatorname{Li}_2(e^{-y})=\log(1-e^{-y})$ (differentiate the series), and $\operatorname{Li}_2(1)=\frac{\pi^2}6$. Hence $\int_0^v\log(1-e^{-y})\,dy=\operatorname{Li}_2(e^{-v})-\frac{\pi^2}6$ and $\int_0^v\log(1-e^{-7y})\,dy=\frac17\operatorname{Li}_2(e^{-7v})-\frac{\pi^2}{42}$ for $v>0$. Since $\mathcal G(v)=\frac1v\int_0^v\mathcal L(y)\,dy$, this gives \eqref{eq:GLi2} for $v>0$, and both sides are holomorphic on $\re v>0$. The series for $v\mathcal G_r(v)$ is $-\operatorname{Li}_2(e^{-v})+\frac17\operatorname{Li}_2(e^{-7v})$ expanded in powers of $e^{-v}$.

(b) $\mathcal G(0)=\mathcal L(0)=\log7$. Write $\mathcal L(y)=\log\sum_je^{-jy}$; for real $y$, $-\mathcal L'(y)$ and $\mathcal L''(y)$ are the mean and the variance of $j$ under the probability weights $e^{-jy}/\sum_ie^{-iy}$ on $\{0,\dots,6\}$. So $\mathcal L'(0)=-3$ and $\mathcal L''>0$ on $\R$ (the variance of a nonconstant variable). Since $\mathcal G^{(k)}(\lambda)=\int_0^1t^k\mathcal L^{(k)}(t\lambda)\,dt$, we get $\mathcal G'(0)=-\frac32$ and $\mathcal G''(\lambda)>0$. By \eqref{eq:GLi2}, $\mathcal G'(\lambda)\to0$ as $\lambda\to\infty$.

(c) $\re\mathcal G(v)=\int_0^1\log\big|\sum_je^{-jtv}\big|\,dt\le\int_0^1\log\sum_je^{-jt\re v}\,dt=\mathcal G(\re v)$.
\end{proof}

For $1\le d\le\frac{21}2n^2$ with $\rho:=d\bmod7$ we put
\begin{equation}\label{eq:Dd}
\mathsf D_d:=\begin{cases}\dfrac{d}{7n^2}-\dfrac1{28n^2}, & \rho\in\{0,1,2,5\},\\[2mm] \dfrac{d-7n}{7n^2}-\dfrac1{28n^2}, & \rho\in\{3,4,6\},\end{cases}\qquad \lambda_d:=\lambda(\mathsf D_d),\qquad u_d:=\frac{\lambda_d}{7n},
\end{equation}
whenever $0<\mathsf D_d<\frac32$. The shift by $7n$ for the cancelling residues comes from the subtraction in Proposition~\ref{prop:cusprep}(b); it is the modulus-$7$ analogue of the shift $d\mapsto d-5n$ in Ma's treatment of the cancelling residues modulo $5$ \cite[\S2 and (9.3)]{Ma}. The shift by $\frac1{28n^2}$ comes from the factor $e^{-w/4}$ in \eqref{eq:cuspPinf}. In Phase~2 (\S\ref{ssec:P2}) we also use, for every residue, $\mathsf D'_d:=\frac{d}{7n^2}-\frac1{28n^2}$ and $\lambda'_d:=\lambda(\mathsf D'_d)$; thus $\lambda'_d=\lambda_d$ for $\rho\in\{0,1,2,5\}$ and $\lambda'_d<\lambda_d$ for $\rho\in\{3,4,6\}$.

\begin{lemma}[coverage]\label{lem:coverage}
Let $n\ge1001$, let $\Lambda(n)$ be as in \eqref{eq:Lambda}, and put
\begin{equation}\label{eq:lamsharp}
\mathsf D^\sharp(n):=\frac{\Lambda(n)+1-7n}{7n^2}-\frac1{28n^2},\qquad \lambda^\sharp(n):=\lambda\big(\mathsf D^\sharp(n)\big).
\end{equation}
For every $d$ with $\Lambda(n)<d\le\frac{21}2n^2$ we have $0<\mathsf D_d\le\mathsf D'_d<\frac32$ and $0<\lambda'_d\le\lambda_d\le\lambda^\sharp(n)$. Moreover, for real $\Lambda_1>0$ let $n_\ast(\Lambda_1):=\min\{n\ge1001:\lambda^\sharp(n)\ge\Lambda_1\}$; then every $n$ with $\lambda^\sharp(n)\ge\Lambda_1$ satisfies $n\ge n_\ast(\Lambda_1)$.
\end{lemma}

\begin{proof}
Since $d>\Lambda(n)\ge21n+2$, $\mathsf D_d\ge\frac{14n}{7n^2}-\frac1{28n^2}>0$; and $\mathsf D'_d\le\frac{21n^2/2}{7n^2}-\frac1{28n^2}<\frac32$. Also $\mathsf D_d\ge\mathsf D^\sharp(n)$, because $d\ge\Lambda(n)+1$ and the cancelling normalisation is the smaller one. Since $\lambda(\cdot)$ is decreasing (Lemma~\ref{lem:Gfun}(b)), the inequalities between the $\lambda$'s follow. As $n\to\infty$, \eqref{eq:Lambda} gives $\mathsf D^\sharp(n)\sim4/(35\log^2n)$, and \eqref{eq:GLi2} gives $-\mathcal G'(\lambda)\sim\pi^2/(7\lambda^2)$. Thus $\lambda^\sharp(n)\sim(\pi/\sqrt{0.8})\log n$, so the set defining $n_\ast$ is nonempty. The final inequality follows from the definition of its minimum.
\end{proof}

The function $n\mapsto\lambda^\sharp(n)$ is not monotone (in particular it is not monotone on $[1370,1900]$, where the second term of $\Lambda(n)$ takes over); this is why $n_\ast$ is defined as a minimum. Numerically, $\lambda^\sharp(1001)=26.6$, $\lambda^\sharp(1369)=31.1$, $\lambda^\sharp(10^5)=40.7$, with the three finite values rounded to one decimal place.
\subsection{Cauchy's formula, arcs and the window lemma}\label{ssec:Dcauchy}

Fix $d$ in the range \eqref{eq:Drange}, $\rho=d\bmod7$, and a real $\lambda>0$ (it will be $\lambda_d$ or $\lambda'_d$), and put $u=\lambda/(7n)$, $\zeta_7=e^{2\pi i/7}$. By Cauchy's coefficient formula (\S\ref{ssec:master}),
\begin{equation}\label{eq:Dcauchy}
a_d(n)=\frac1{2\pi}\int_{-\pi}^{\pi}P_n\big(e^{-u+i\theta}\big)\,e^{d(u-i\theta)}\,d\theta .
\end{equation}
Near $\theta=2\pi h/7$ we write $\theta=\frac{2\pi h}7+\frac{\eta}{7n}$, $v:=\lambda-i\eta$ and $w:=\frac v{7n}$, so that
\begin{equation}\label{eq:vw}
e^{-u+i\theta}=\zeta_7^he^{-w},\qquad e^{d(u-i\theta)}=\zeta_7^{-hd}e^{dv/(7n)} .
\end{equation}
For $\mathsf D>0$ with $\mathcal G'(\lambda)=-\mathsf D$ put
\begin{equation}\label{eq:aM}
\mathsf a:=n\,\mathcal G''(\lambda),\qquad \mathfrak M:=\frac{e^{n(\mathcal G(\lambda)+\mathsf D\lambda)}}{7n\sqrt{2\pi\mathsf a}},\qquad \phi(\eta):=n\big(\mathcal G(v)-\mathcal G(\lambda)+i\eta\,\mathcal G'(\lambda)\big)
\end{equation}
($v=\lambda-i\eta$).
Then $n(\mathcal G(v)+\mathsf Dv)=n(\mathcal G(\lambda)+\mathsf D\lambda)+\phi(\eta)$, and $\phi(-\eta)=\overline{\phi(\eta)}$ because $\mathcal G$ is real on $(0,\infty)$. By Taylor's formula,
\begin{equation}\label{eq:phiTaylor}
\begin{gathered}
\phi(\eta)=-\frac{\mathsf a}2\eta^2+i\kappa_3\eta^3+\psi_4(\eta),\qquad \kappa_3:=\frac{n\mathcal G'''(\lambda)}6,\\
|\psi_4(\eta)|\le\frac{n\mathsf m_4}{24}\eta^4,\qquad |\im\phi(\eta)|\le\frac{n\mathsf m_3}6|\eta|^3,
\end{gathered}
\end{equation}
where $\mathsf m_k\ge\sup|\mathcal G^{(k)}|$ on the segment $\{\lambda-i\eta'\colon|\eta'|\le|\eta|\}$. For a function $f$ on an interval $|\eta|\le\eta_\ast$ we write
\begin{equation}\label{eq:Itilde}
\tilde I[f]:=\sqrt{\frac{\mathsf a}{2\pi}}\int_{-\eta_\ast}^{\eta_\ast}e^{\phi(\eta)}f(\eta)\,d\eta .
\end{equation}
The normalisation is chosen so that $\tilde I[1]\approx1$; the integral of $e^{n(\mathcal G(v)+\mathsf Dv)}$ against $d\theta/(2\pi)=d\eta/(14\pi n)$ is $\mathfrak M\,\tilde I[1]$.

\begin{lemma}[window lemma; cf.\ {\cite[\S VIII.3]{FS09}}, {\cite[Lemma~8.1]{WK}}]\label{lem:window}
Let $\phi$, $\mathsf a$ be as in \eqref{eq:aM}, let $t_0>0$, $\eta_0:=t_0/\sqrt{\mathsf a}$, and let $\mathsf m_3,\mathsf m_4$ bound $|\mathcal G'''|,|\mathcal G''''|$ on the segment $\{\lambda-i\eta:|\eta|\le\eta_0\}$. Put
\[
\mathsf k_3:=\frac{n\mathsf m_3}6,\qquad \mathsf a_{\rm eff}:=\mathsf a-\frac{n\mathsf m_4\eta_0^2}{12},\qquad \mathsf r:=\sqrt{\mathsf a/\mathsf a_{\rm eff}},
\]
and assume $\mathsf a_{\rm eff}>0$. Let $f$ be $C^2$ on $[-\eta_0,\eta_0]$, $D_1:=|f'(0)|$, $D_2:=\sup|f''|$. Then, with $\eta_\ast=\eta_0$ in \eqref{eq:Itilde},
\begin{equation}\label{eq:windowclaim}
\tilde I[f]=\mathcal K\,f(0)+\mathcal V,\qquad |\mathcal V|\le\frac{\mathsf r\,D_2}{2\mathsf a_{\rm eff}}+\frac{3\,\mathsf r\,\mathsf k_3D_1}{\mathsf a_{\rm eff}^2},
\end{equation}
where $\mathcal K:=\tilde I[1]$ is real and
\begin{equation}\label{eq:Kbounds}
\mathcal K_-\le\mathcal K\le\mathcal K_+,\qquad
\begin{aligned}
\mathcal K_-&:=1-\erfc\big(t_0/\sqrt2\big)-\frac{n\mathsf m_4}{8\mathsf a^2}-\frac{15}2\,\mathsf k_3^2\,\frac{\sqrt{\mathsf a}}{\mathsf a_{\rm eff}^{7/2}},\\
\mathcal K_+&:=1+\frac{n\mathsf m_4\,\mathsf r^5}{8\mathsf a^2}.
\end{aligned}
\end{equation}
Moreover $\re\phi(\eta)\le-\frac12\mathsf a_{\rm eff}\eta^2$ for $|\eta|\le\eta_0$.
\end{lemma}

\begin{proof}
By \eqref{eq:phiTaylor}, $\re\phi(\eta)=-\frac{\mathsf a}2\eta^2+\re\psi_4(\eta)\le-\frac{\mathsf a}2\eta^2+\frac{n\mathsf m_4}{24}\eta^2\eta_0^2=-\frac{\mathsf a_{\rm eff}}2\eta^2$, which is the last claim. Since $\phi(-\eta)=\overline{\phi(\eta)}$, $\mathcal K$ is real. We use the Gaussian moments $\sqrt{\mathsf a/2\pi}\int_\R|\eta|^{2k}e^{-c\eta^2/2}d\eta=\sqrt{\mathsf a/c}\,(2k-1)!!\,c^{-k}$.

\emph{The bound for $\mathcal K$.} $\mathcal K=\sqrt{\mathsf a/2\pi}\int e^{\re\phi}\cos(\im\phi)\,d\eta$, and $\cos x\ge1-x^2/2$, $|\im\phi|\le\mathsf k_3|\eta|^3$, $e^{\re\phi}\ge e^{-\mathsf a\eta^2/2}(1-\frac{n\mathsf m_4}{24}\eta^4)$, $e^{\re\phi}\le e^{-\mathsf a_{\rm eff}\eta^2/2}$. Hence
\[
\mathcal K\ge\sqrt{\tfrac{\mathsf a}{2\pi}}\int_{|\eta|\le\eta_0}e^{-\mathsf a\eta^2/2}d\eta-\frac{n\mathsf m_4}{24}\cdot\frac3{\mathsf a^2}-\frac{\mathsf k_3^2}2\cdot\frac{15\sqrt{\mathsf a}}{\mathsf a_{\rm eff}^{7/2}},
\]
and the first integral is $1-\erfc(\eta_0\sqrt{\mathsf a/2})=1-\erfc(t_0/\sqrt2)$. For the upper bound, $e^x\le1+xe^x$ $(x\ge0)$ and $e^{-\mathsf a\eta^2/2+|\re\psi_4|}\le e^{-\mathsf a_{\rm eff}\eta^2/2}$ give $e^{\re\phi}\cos(\im\phi)\le e^{-\mathsf a\eta^2/2}+\frac{n\mathsf m_4}{24}\eta^4e^{-\mathsf a_{\rm eff}\eta^2/2}$, and integration gives $\mathcal K\le1+\frac{n\mathsf m_4}{24}\cdot\frac{3\mathsf r}{\mathsf a_{\rm eff}^2}=\mathcal K_+$.

\emph{The remainder.} Write $f(\eta)=f(0)+f'(0)\eta+R_f(\eta)$ with $|R_f(\eta)|\le\frac12D_2\eta^2$. Then $\tilde I[f]=\mathcal Kf(0)+f'(0)\tilde I[\eta]+\tilde I[R_f]$. First,
\[
|\tilde I[R_f]|\le\frac{D_2}2\sqrt{\frac{\mathsf a}{2\pi}}\int_\R\eta^2e^{-\mathsf a_{\rm eff}\eta^2/2}d\eta=\frac{\mathsf rD_2}{2\mathsf a_{\rm eff}}.
\] Second, by the symmetry $\phi(-\eta)=\overline{\phi(\eta)}$,
\[
\tilde I[\eta]=2i\sqrt{\tfrac{\mathsf a}{2\pi}}\int_0^{\eta_0}e^{\re\phi}\sin(\im\phi)\,\eta\,d\eta,
\]
hence $|\tilde I[\eta]|\le\sqrt{\frac{\mathsf a}{2\pi}}\int_\R\mathsf k_3\eta^4e^{-\mathsf a_{\rm eff}\eta^2/2}d\eta=\frac{3\mathsf r\mathsf k_3}{\mathsf a_{\rm eff}^2}$.
This proves \eqref{eq:windowclaim}.
\end{proof}

Only the lower bound $\mathcal K_-$ enters Phases~1 and~2; the upper bound $\mathcal K_+$ is used in \S\ref{ssec:res5}.

\begin{lemma}[second-order window lemma]\label{lem:window2}
In the situation of Lemma~\ref{lem:window}, let in addition $\mathsf m_5$ bound $|\mathcal G^{(5)}|$ on the segment, let $f$ be $C^4$, $f_k:=f^{(k)}(0)$, $F_4:=\sup|f^{(4)}|$, and let
\[
M_k:=\sqrt{\tfrac{\mathsf a}{2\pi}}\int_{-\eta_0}^{\eta_0}\eta^ke^{-\mathsf a\eta^2/2}d\eta\qquad(k=2,4).
\]
Write $\langle p\rangle_c:=\sqrt{\mathsf a/2\pi}\int_\R|\eta|^pe^{-c\eta^2/2}d\eta$. Then
\begin{equation}\label{eq:window2}
\begin{gathered}
\tilde I[f]=\mathcal Kf_0+i\kappa_3M_4f_1+\tfrac12M_2f_2+\mathcal R,\\
|\mathcal R|\le|f_1|E_1+\tfrac12|f_2|E_2+\tfrac16|f_3|E_3+\tfrac1{24}F_4E_4,
\end{gathered}
\end{equation}
where
\begin{align*}
E_1&=\tfrac{n\mathsf m_4}{24}\mathsf k_3\langle8\rangle_{\mathsf a_{\rm eff}}+\tfrac{\mathsf k_3^3}6\langle10\rangle_{\mathsf a}+\tfrac{n\mathsf m_5}{120}\langle6\rangle_{\mathsf a}, & E_3&=\mathsf k_3\langle6\rangle_{\mathsf a_{\rm eff}},\\
E_2&=\tfrac{\mathsf k_3^2}2\langle8\rangle_{\mathsf a_{\rm eff}}+\tfrac{n\mathsf m_4}{24}\langle6\rangle_{\mathsf a_{\rm eff}}, & E_4&=\langle4\rangle_{\mathsf a_{\rm eff}} .
\end{align*}
Moreover $(1-\tau_2)/\mathsf a\le M_2\le1/\mathsf a$ and $3(1-\tau_4/3)/\mathsf a^2\le M_4\le3/\mathsf a^2$, where $\tau_2=\erfc(t_0/\sqrt2)+2t_0\varphi(t_0)$, $\tau_4=3\erfc(t_0/\sqrt2)+2(t_0^3+3t_0)\varphi(t_0)$ and $\varphi(t)=e^{-t^2/2}/\sqrt{2\pi}$.
\end{lemma}

\begin{proof}
Put $\psi:=\phi+\frac{\mathsf a}2\eta^2=i\kappa_3\eta^3+\psi_4$, so that $e^{\phi}=e^{-\mathsf a\eta^2/2}e^{\psi}$, $\re\psi=\re\psi_4$ is even and $\im\psi$ is odd. Since $\mathcal G''''(\lambda)$ is real, $\im\psi_4=\im\psi_5$ with $|\psi_5|\le\frac{n\mathsf m_5}{120}|\eta|^5$ (Taylor's formula of order~$5$); and $|\im\psi|\le\mathsf k_3|\eta|^3$, $|\re\psi|\le\frac{n\mathsf m_4}{24}\eta^4$. Write $f=f_0+f_1\eta+\frac12f_2\eta^2+\frac16f_3\eta^3+r_4$, $|r_4|\le\frac1{24}F_4\eta^4$. Then $\tilde I[f]=f_0\mathcal K+f_1\tilde I[\eta]+\frac12f_2\tilde I[\eta^2]+\frac16f_3\tilde I[\eta^3]+\tilde I[r_4]$, and:
\begin{itemize}[nosep]
\item $\tilde I[\eta]=i\sqrt{\frac{\mathsf a}{2\pi}}\int e^{-\mathsf a\eta^2/2}\,\eta\,e^{\re\psi}\sin(\im\psi)\,d\eta$ (the real part is odd), and
\[
e^{\re\psi}\sin\im\psi-\kappa_3\eta^3=(e^{\re\psi}-1)\sin\im\psi+(\sin\im\psi-\im\psi)+\im\psi_5 .
\]
The three terms are bounded by $\frac{n\mathsf m_4}{24}\eta^4e^{|\re\psi|}\mathsf k_3|\eta|^3$, $\frac16\mathsf k_3^3|\eta|^9$ and $\frac{n\mathsf m_5}{120}|\eta|^5$; with $e^{-\mathsf a\eta^2/2+|\re\psi|}\le e^{-\mathsf a_{\rm eff}\eta^2/2}$ this gives $|\tilde I[\eta]-i\kappa_3M_4|\le E_1$.
\item $\tilde I[\eta^2]=\sqrt{\frac{\mathsf a}{2\pi}}\int e^{-\mathsf a\eta^2/2}\eta^2e^{\re\psi}\cos(\im\psi)\,d\eta$, and $|e^{\re\psi}\cos\im\psi-1|\le e^{\re\psi}\frac12(\im\psi)^2+|e^{\re\psi}-1|$; this gives $|\tilde I[\eta^2]-M_2|\le E_2$.
\item $|\tilde I[\eta^3]|=|\sqrt{\frac{\mathsf a}{2\pi}}\int e^{-\mathsf a\eta^2/2}\eta^3e^{\re\psi}\sin\im\psi\,d\eta|\le E_3$, and $|\tilde I[r_4]|\le\frac1{24}F_4E_4$ because $|e^{\phi}|\le e^{-\mathsf a_{\rm eff}\eta^2/2}$.
\end{itemize}
Finally, $\sqrt{\mathsf a/2\pi}\int_{|\eta|>\eta_0}\eta^{2k}e^{-\mathsf a\eta^2/2}d\eta=\mathsf a^{-k}\cdot2\int_{t_0}^\infty t^{2k}\varphi(t)\,dt$, and integration by parts gives $2\int_{t_0}^\infty t^2\varphi=\erfc(t_0/\sqrt2)+2t_0\varphi(t_0)=\tau_2$ and $2\int_{t_0}^\infty t^4\varphi=\tau_4$. This gives the bounds for $M_2$ and $M_4$.
\end{proof}

\paragraph{Arcs.} All angular distances are taken modulo $2\pi$. In Phase~1 the six \emph{major arcs} are $|\theta-2\pi h/7|\le x_A$, $1\le h\le6$, and the \emph{arc at $1$} is $|\theta|\le x_A$, where
\begin{equation}\label{eq:xA}
x_A:=\sqrt u=\sqrt{\lambda/(7n)},\qquad\text{i.e.}\quad |\eta|\le\eta_A:=7nx_A=\sqrt{7n\lambda};
\end{equation}
the rest of the circle consists of the \emph{minor arcs}. For the Phase~1 saddle $\lambda=\lambda_d$, Lemma~\ref{lem:coverage} and $\Lambda(n)\ge21n+2$ give
\[
 \mathsf D_d\ge\mathsf D^\sharp(n)\ge\frac{14n+3-1/4}{7n^2}>\frac2n .
\]
Since $\mathcal L(y)>0$ for real $y\ge0$, differentiation of $\lambda\mathcal G(\lambda)$ and \eqref{eq:GLi2} give
\[
 \lambda^2\mathsf D_d
 =\int_0^\lambda\mathcal L(y)\,dy-\lambda\mathcal L(\lambda)
 <\int_0^\infty\mathcal L(y)\,dy=\frac{\pi^2}7 .
\]
Thus $u=\lambda/(7n)<\pi/(7\sqrt{14n})<(\pi/7)^2$ for $n\ge1001$.
The half-width $x_A$ is less than $\pi/7$, so the seven arcs are pairwise disjoint.
In Phase~2 the major arcs are $|\eta|\le\frac34$, and everything else (including the neighbourhood of $\theta=0$) is minor. Accordingly
\begin{equation}\label{eq:Dsplit}
a_d(n)=\sum_{h=1}^6\mathcal I_h+\mathcal I_0+\mathcal I_{\rm m},
\end{equation}
where $\mathcal I_h$ is the contribution of the major arc at $\zeta_7^h$, $\mathcal I_0$ that of the arc at $1$ (Phase~1 only; $\mathcal I_0:=0$ in Phase~2) and $\mathcal I_{\rm m}$ that of the minor arcs. Since $|e^{d(u-i\theta)}|=e^{du}$ and $e^{du}=e^{n\mathsf D'_d\lambda+\lambda/(28n)}$ for $\mathsf D'_d$ as in \S\ref{ssec:Dsaddle},
\begin{multline}\label{eq:minortriv}
\frac{|\mathcal I_0|+|\mathcal I_{\rm m}|}{\mathfrak M}\le 7n\sqrt{2\pi\mathsf a}\;e^{\,n(\mathsf D'_d-\mathsf D)\lambda+\lambda/(28n)-n\mathcal G(\lambda)}\\
\times\Big(\frac{x_A}\pi\max_{|\theta|\le x_A}|P_n|+\sup_{\rm minor}|P_n|\Big),
\end{multline}
where $\mathsf D$ is the normalisation used in $\mathfrak M$.
The two summands separately bound the corresponding integrals after multiplication by the common prefactor.
In Phase~2 omit the first summand, since $\mathcal I_0=0$.
In the two applications $n(\mathsf D'_d-\mathsf D)\lambda\in\{0,\lambda\}$.
\subsection{Phase 1: the cusp representation}\label{ssec:P1rep}

In this subsection $1\le h\le6$, $\re w>0$, and we use the Dedekind sums
\[
s(h,k)=\sum_{r=1}^{k-1}\Big(\Big(\frac rk\Big)\Big)\Big(\Big(\frac{hr}k\Big)\Big),
\]
where $((x))=x-\lfloor x\rfloor-\frac12$ for $x\notin\Z$ and $((x))=0$ for $x\in\Z$ \cite[Ch.~3]{Apo}. For $k=7$ one computes $\big(s(h,7)\big)_{h=1}^6=\frac1{14}(5,1,-1,1,-1,-5)$. Let $a_h\in\{1,\dots,6\}$ be defined by $a_hh\equiv-1\pmod7$, i.e.\ $(a_1,\dots,a_6)=(6,3,2,5,4,1)$. The infinite product $P_\infty$ of \eqref{eq:Pinf} is related to the Dedekind eta function \eqref{eq:etadef} by
\begin{equation}\label{eq:Pinfeta}
P_\infty\big(e^{2\pi i\tau}\big)=e^{\pi i\tau/2}\,\frac{\eta(\tau)}{\eta(7\tau)}\qquad(\im\tau>0),
\end{equation}
because $\eta(\tau)=e^{\pi i\tau/12}(q;q)_\infty$ and $\eta(7\tau)=e^{7\pi i\tau/12}(q^7;q^7)_\infty$ for $q=e^{2\pi i\tau}$. We use the general transformation formula of $\eta$.

\begin{classical}[transformation of $\eta$; {\cite[Ch.~3]{Apo}}]
Let $\smat{a&b\\c&d}\in\mathrm{SL}_2(\Z)$ with $c>0$. Then for $\im\tau>0$
\begin{equation}\label{eq:etagen}
\eta\Big(\frac{a\tau+b}{c\tau+d}\Big)=\varepsilon(a,b,c,d)\,\big\{-i(c\tau+d)\big\}^{1/2}\eta(\tau),
\end{equation}
where $\varepsilon(a,b,c,d)=\exp\big(\pi i\big(\frac{a+d}{12c}+s(-d,c)\big)\big)$ and the square root is the principal branch.
\end{classical}

\begin{lemma}[$P_\infty$ at the cusps $h/7$; from {\cite[Ch.~3]{Apo}}; cf.\ {\cite[Lemma~6.1]{Ma}}]\label{lem:cuspPinf}
Let $1\le h\le6$, $a_h$ as above, and $\re w>0$. Then, with $\hat q:=e^{-4\pi^2/(49w)}$,
\begin{equation}\label{eq:cuspPinf}
P_\infty\big(\zeta_7^he^{-w}\big)=e^{-\pi is(h,7)}\exp\Big(\frac{\pi^2}{49w}-\frac w4\Big)P_\infty\big(\zeta_7^{a_h}\hat q\big).
\end{equation}
\end{lemma}

\begin{proof}
Let $\tau=\frac h7+z$ with $z=\frac{iw}{2\pi}$, so that $\im\tau>0$ and $e^{2\pi i\tau}=\zeta_7^he^{-w}$. Write $a=a_h$ and $b=-(ah+1)/7\in\Z$, so that $\gamma_1=\smat{a&b\\7&-h}$ and $\gamma_2=\smat{a&7b\\1&-h}$ lie in $\mathrm{SL}_2(\Z)$. Then $7\tau-h=7z$ and
\[
\gamma_1\tau=\frac{a\tau+b}{7z}=\frac a7-\frac1{49z},\qquad \gamma_2(7\tau)=\frac{a(h+7z)+7b}{7z}=a-\frac1{7z}=7\,\gamma_1\tau .
\]
By \eqref{eq:etagen}, $\eta(\gamma_1\tau)=\varepsilon_1\{-7iz\}^{1/2}\eta(\tau)$ and $\eta(7\gamma_1\tau)=\eta(\gamma_2(7\tau))=\varepsilon_2\{-7iz\}^{1/2}\eta(7\tau)$, with $\varepsilon_1=\exp(\pi i(\frac{a-h}{84}+s(h,7)))$ and $\varepsilon_2=\exp(\pi i\frac{a-h}{12})$ (note $s(h,1)=0$). Hence $\eta(\tau)/\eta(7\tau)=(\varepsilon_2/\varepsilon_1)\,\eta(\gamma_1\tau)/\eta(7\gamma_1\tau)$. Now apply \eqref{eq:Pinfeta} at $\tau$ and at $\gamma_1\tau$; since $e^{2\pi i\gamma_1\tau}=\zeta_7^ae^{-2\pi i/(49z)}=\zeta_7^a\hat q$, $e^{\pi i\tau/2}=e^{\pi ih/14}e^{-w/4}$ and $e^{-\pi i\gamma_1\tau/2}=e^{-\pi ia/14}e^{\pi^2/(49w)}$, we get \eqref{eq:cuspPinf} with the constant $\frac{\varepsilon_2}{\varepsilon_1}e^{\pi i(h-a)/14}=\exp\big(\pi i\big(\frac{6(a-h)}{84}-s(h,7)+\frac{h-a}{14}\big)\big)=e^{-\pi is(h,7)}$.
\end{proof}

For the factor $H_n=P_n/P_\infty$ of \eqref{eq:PnPinf} we use the functions
\begin{equation}\label{eq:QPsi}
\begin{aligned}
\mathcal Q(z)&:=\frac1{e^z-1}-\frac1{e^{7z}-1}=\sum_{\substack{k\ge1\\7\nmid k}}e^{-kz},\\
\Psi_m(z)&:=\sum_{\substack{k\ge1\\7\nmid k}}\Big(\zeta_7^{mk}+\frac16\Big)e^{-kz}=\sum_{c=1}^6\frac{(\zeta_7^{mc}+\frac16)e^{-cz}}{1-e^{-7z}}
\end{aligned}
\end{equation}
($\re z>0$, $7\nmid m$), and
\begin{equation}\label{eq:chipsi}
\chi(z):=\mathcal Q(z)-\frac6{7z},\qquad \psi_m(z):=\Psi_m(z)-\Psi_m(0),\qquad \Psi_m(0)=\frac i2\cot\frac{\pi m}7 .
\end{equation}
Since $\sum_{c=1}^6(\zeta_7^{mc}+\frac16)=0$, $\Psi_m$ extends holomorphically to $|z|<2\pi/7$; its only singularities are simple poles at $z\in\frac{2\pi i}7(\Z\setminus7\Z)$. Expanding at $z=0$ gives $\Psi_m(0)=-\frac17\sum_cc(\zeta_7^{mc}+\frac16)=-\frac12\frac{\zeta_7^m+1}{\zeta_7^m-1}=\frac i2\cot\frac{\pi m}7$ (use $\sum_{c=0}^6cx^c=\frac7{x-1}$ for $x^7=1\ne x$) and
\begin{equation}\label{eq:Psiprime}
\Psi_m'(0)=\sum_{c=1}^6\Big(\zeta_7^{mc}+\frac16\Big)\Big(\frac{c^2}{14}-\frac c2\Big)=\frac1{4\sin^2(\pi m/7)}-\frac23 ;
\end{equation}
here the terms with $\frac16$ give $\frac16(\frac{91}{14}-\frac{21}2)=-\frac23$, and with $x=\zeta_7^m$, $\sum_{c=0}^6c^2x^c=\frac{49}{x-1}-\frac{14x}{(x-1)^2}$ gives $\sum_cx^c(\frac{c^2}{14}-\frac c2)=-\frac{x}{(x-1)^2}=\frac1{4\sin^2(\pi m/7)}$.

\begin{proposition}[cusp representation; cf.\ {\cite[Lemma~6.3]{Ma}}]\label{prop:cusprep}
Let $1\le h\le6$, $v\in\mathbb C$ with $\re v>0$, $w=v/(7n)$, and let $a_h$, $\hat q=e^{-4\pi^2/(49w)}$, $\mathcal Q$, $\chi$, $\psi_m$ be as above. Put $\mu_\nu=1$ for $7\mid\nu$, $\mu_\nu=-\frac16$ for $7\nmid\nu$, and
\begin{align}
\beta_h(v)&:=\frac12\sum_{7\nmid\nu}\cot\frac{\pi h\nu}7\,\frac{e^{-\nu v}}\nu, & \mathsf A(w)&:=\sum_{\nu\ge1}\mu_\nu\frac{e^{-\nu v}}\nu\,\chi(\nu w),\label{eq:betaA}\\
\mathsf B_h(w)&:=\sum_{7\nmid\nu}\frac{e^{-\nu v}}\nu\,\psi_{h\nu}(\nu w), & \mathsf p_h(w)&:=-\sum_{7\nmid k}\sum_{m\ge1}\frac{(\zeta_7^{a_h}\hat q)^{km}}m .\label{eq:Bp}
\end{align}
\begin{enumerate}[label=\textup{(\alph*)},leftmargin=*]
\item We have
\begin{equation}\label{eq:cusprep}
P_n\big(\zeta_7^he^{-w}\big)=e^{-\pi is(h,7)}\,e^{n\mathcal G(v)-w/4}\,\Theta_h(v),
\end{equation}
where $\Theta_h(v):=\exp\big(i\beta_h(v)+\mathsf A(w)+\mathsf B_h(w)+\mathsf p_h(w)\big)$.
\item Let $d\equiv\rho\pmod7$ and $\xi_{h,\rho}:=e^{-\pi is(h,7)-2\pi ih\rho/7}$. Then, for every residue $\rho$,
\begin{equation}\label{eq:cancrep}
P_n\big(\zeta_7^he^{-w}\big)\zeta_7^{-hd}=\xi_{h,\rho}\,e^{n\mathcal G(v)-w/4}\Big(e^{\mathsf A(w)}+e^{-v}\,\Theta^c_h(v)\Big),
\end{equation}
where $\Theta^c_h(v):=e^{\mathsf A(w)}e^{v}\big(e^{i\beta_h(v)+\mathsf B_h(w)+\mathsf p_h(w)}-1\big)$.
Moreover, with $\Xi(x):=(e^x-1)/x$, $\Xi(0):=1$, $\hat\beta_h(v):=e^v\beta_h(v)=\frac12\sum_{7\nmid\nu}\cot\frac{\pi h\nu}7\frac{e^{-(\nu-1)v}}\nu$ and
\begin{equation}\label{eq:ZYW}
\begin{gathered}
\mathsf Z_h:=e^{v}\mathsf B_h(w)=\sum_{7\nmid\nu}\frac{e^{-(\nu-1)v}}\nu\psi_{h\nu}(\nu w),\\
\mathsf Y_h:=\mathsf Z_h\,\Xi\big(e^{-v}\mathsf Z_h\big),\qquad \mathsf W_h:=e^ve^{i\beta_h+\mathsf B_h}\big(e^{\mathsf p_h}-1\big),
\end{gathered}
\end{equation}
we have $\Theta^c_h=e^{\mathsf A}\big(i\hat\beta_h\,\Xi(i\beta_h)+e^{i\beta_h}\mathsf Y_h+\mathsf W_h\big)$. If $\rho\in\{3,4,6\}$, then $\sum_{h=1}^6\xi_{h,\rho}=0$ (only this statement needs $\rho$ to be cancelling).
\end{enumerate}
All series converge absolutely (for $\mathsf A$, $\mathsf B_h$ and $\mathsf Z_h$ by Lemma~\ref{lem:chipsi}(c) below with $x=\nu\re w$: its bounds for $|\chi(\nu w)|$ and $|\psi_{h\nu}(\nu w)|$ are nonincreasing in $\nu$, against the factor $|e^{-\nu v}|=e^{-\nu\re v}$), and $|\mathsf p_h(w)|\le|\hat q|/(1-|\hat q|)^2$.
\end{proposition}

\begin{proof}
(a) By \eqref{eq:PnPinf}, $P_n=P_\infty H_n$, and Lemma~\ref{lem:cuspPinf} gives $P_\infty(\zeta_7^he^{-w})$. Since $\log P_\infty(x)=\sum_{7\nmid k}\log(1-x^k)=-\sum_{7\nmid k}\sum_mx^{km}/m$ for $|x|<1$, we have $P_\infty(\zeta_7^{a_h}\hat q)=e^{\mathsf p_h}$, and $|\mathsf p_h|\le\sum_k-\log(1-|\hat q|^k)\le\sum_k\frac{|\hat q|^k}{1-|\hat q|^k}\le\frac{|\hat q|}{(1-|\hat q|)^2}$. Next, with $q=\zeta_7^he^{-w}$, $S:=e^{-7nw}=e^{-v}$ and $k=7n+k'$,
\[
\log H_n(q)=\sum_{\nu\ge1}\frac1\nu\sum_{\substack{k>7n\\7\nmid k}}q^{k\nu}=\sum_{\nu\ge1}\frac{S^\nu}\nu\sum_{7\nmid k'}\zeta_7^{hk'\nu}e^{-k'\nu w}.
\]
The inner sum is $\mathcal Q(\nu w)$ if $7\mid\nu$ and $\Psi_{h\nu}(\nu w)-\frac16\mathcal Q(\nu w)$ if $7\nmid\nu$. Insert $\mathcal Q=\frac6{7z}+\chi$ and $\Psi_m=\frac i2\cot\frac{\pi m}7+\psi_m$. The terms with $\chi$ give $\mathsf A$, the terms with $\psi$ give $\mathsf B_h$, the constants $\Psi_{h\nu}(0)$ give $i\beta_h(v)$, and the terms with $\frac6{7z}$ give
\[
\frac6{7w}\sum_\nu\mu_\nu\frac{S^\nu}{\nu^2}=\frac6{7w}\Big(-\frac16\operatorname{Li}_2(S)+\frac1{42}\operatorname{Li}_2(S^7)\Big)=\frac nv\Big(-\operatorname{Li}_2(e^{-v})+\frac17\operatorname{Li}_2(e^{-7v})\Big).
\]
Together with the term $\frac{\pi^2}{49w}=\frac{n\pi^2}{7v}$ of \eqref{eq:cuspPinf} this is $n\mathcal G(v)$, by \eqref{eq:GLi2}. This proves (a).

(b) With $\varepsilon=e^{\pi i/14}$ we have $\xi_{h,\rho}=\varepsilon^{e(h,\rho)}$, $e(h,\rho)=-14s(h,7)-4h\rho$. Modulo $28$ the exponents $(e(1,\rho),\dots,e(6,\rho))$ are $(11,3,21,7,25,17)$ for $\rho=3$, $(7,23,9,19,5,21)$ for $\rho=4$ and $(27,7,13,15,21,1)$ for $\rho=6$; in each case they split into three pairs differing by $14$, and $\varepsilon^{14}=-1$. Hence $\sum_h\xi_{h,\rho}=0$ for $\rho\in\{3,4,6\}$. For every $\rho$, the identity \eqref{eq:cancrep} is \eqref{eq:cusprep} multiplied by $\zeta_7^{-hd}=e^{-2\pi ih\rho/7}$, with $e^{i\beta+\mathsf B+\mathsf p}=1+(e^{i\beta+\mathsf B+\mathsf p}-1)$. Finally
\[
e^v\big(e^{i\beta+\mathsf B+\mathsf p}-1\big)=e^v(e^{i\beta}-1)+e^{i\beta}e^v(e^{\mathsf B}-1)+e^ve^{i\beta+\mathsf B}(e^{\mathsf p}-1),
\]
and $e^v(e^{i\beta}-1)=e^vi\beta\,\Xi(i\beta)=i\hat\beta\,\Xi(i\beta)$, $e^v(e^{\mathsf B}-1)=e^v\mathsf B\,\Xi(\mathsf B)=\mathsf Z\,\Xi(e^{-v}\mathsf Z)=\mathsf Y$.
\end{proof}

\paragraph{The peak integrals in Phase 1.} Let $d$ be in the range \eqref{eq:Drange} with $\lambda=\lambda_d\ge\frac34$, and let $\mathsf D=\mathsf D_d$, $\mathsf a$, $\mathfrak M$, $\phi$ be as in \eqref{eq:aM}. For $\rho\in\{0,1,2,5\}$, \eqref{eq:cusprep}, \eqref{eq:vw} and $n\mathcal G(v)-\frac w4+\frac{dv}{7n}=n(\mathcal G(v)+\mathsf Dv)$ give
\begin{equation}\label{eq:IhP1}
\mathcal I_h=\mathfrak M\,\xi_{h,\rho}\,\tilde I_h,\qquad \tilde I_h:=\sqrt{\frac{\mathsf a}{2\pi}}\int_{-\eta_A}^{\eta_A}e^{\phi(\eta)}\,\Theta_h(\lambda-i\eta)\,d\eta .
\end{equation}
For $\rho\in\{3,4,6\}$ we use \eqref{eq:cancrep}: since the arcs have the same length and $\mathsf A$ does not depend on $h$, the terms $e^{\mathsf A}$ contribute $\big(\sum_h\xi_{h,\rho}\big)\cdot(\text{the same integral})=0$, and $e^{-v}e^{dv/(7n)}=e^{(d-7n)v/(7n)}$. Hence
\begin{equation}\label{eq:IhP1c}
\sum_{h=1}^6\mathcal I_h=\mathfrak M\sum_{h=1}^6\xi_{h,\rho}\,\tilde I^c_h,\qquad \tilde I^c_h:=\sqrt{\frac{\mathsf a}{2\pi}}\int_{-\eta_A}^{\eta_A}e^{\phi(\eta)}\,\Theta^c_h(\lambda-i\eta)\,d\eta,
\end{equation}
now with $\mathsf D=\mathsf D_d=\frac{d-7n}{7n^2}-\frac1{28n^2}$; this is the reason for the two normalisations in \eqref{eq:Dd}. The \emph{main sums} are
\begin{equation}\label{eq:SrhoD}
\mathcal S_\rho(\lambda):=\begin{cases}\displaystyle\sum_{h=1}^6\xi_{h,\rho}\,e^{i\beta_h(\lambda)}, & \rho\in\{0,1,2,5\},\\[3mm] \displaystyle\sum_{h=1}^6\xi_{h,\rho}\,i\hat\beta_h(\lambda)\,\Xi\big(i\beta_h(\lambda)\big), & \rho\in\{3,4,6\}.\end{cases}
\end{equation}
They depend on $\lambda$ only. As $\lambda\to\infty$, $\beta_h(\lambda)\to0$ and $\hat\beta_h(\lambda)\to\frac12\cot\frac{\pi h}7$, and $\mathcal S_\rho(\lambda)$ tends to
\begin{multline}\label{eq:Sinf}
(\mathcal S^\infty_0,\dots,\mathcal S^\infty_6)\\
=(4.7675,\,-3.2992,\,-2.6458,\,-1.5637,\,-1.5637,\,1.1775,\,-0.3862)
\end{multline}
(real; rounded). The signs are those of the bottom pattern \eqref{eq:bottom}; the smallest modulus, that of $\rho=6$, is the reason why residue $6$ is the tightest case in the certificates.

\subsection{Phase 1: bounds for the amplitudes, the arc at 1 and the minor arcs}\label{ssec:P1bounds}

Throughout, $\operatorname{Li}_{-j}(y):=\sum_{k\ge1}k^jy^k$ for $0<y<1$ (so $\operatorname{Li}_0(y)=\frac y{1-y}$, $\operatorname{Li}_{-1}(y)=\frac y{(1-y)^2}$, $\operatorname{Li}_{-2}(y)=\frac{y(1+y)}{(1-y)^3}$).

\begin{lemma}[the functions $\chi$ and $\psi_m$]\label{lem:chipsi}
Let $\chi$, $\Psi_m$, $\psi_m$ be as in \eqref{eq:QPsi}--\eqref{eq:chipsi}, put $R^\ast(r):=\frac{r}{12(1-r^2/4\pi^2)}$, $R^\ast_3(r):=\frac{r^3}{720(1-r^2/4\pi^2)}$, $R_0:=0.8$, $R_F:=\frac12$, $M_{\chi}:=R^\ast_3(R_0)+R^\ast_3(7R_0)$.
\begin{enumerate}[label=\textup{(\alph*)},nosep,leftmargin=*]
\item For $|z|\le r<2\pi/7$: $|\chi(z)|\le R^\ast(r)+R^\ast(7r)$.
\item $\chi(z)=-\frac z2+z^3\kappa(z)$ with $\kappa$ holomorphic in $|z|<2\pi/7$; $|\kappa(z)|\le M_{\chi}R_0^{-3}$ for $|z|\le R_0$, and $|\kappa^{(j)}(z)|\le j!\,M_{\chi}R_0^{-2}(R_0-r)^{-j-1}$ for $|z|\le r<R_0$ and $j=1,2$.
\item For $\re z\ge x>0$ and $j=0,1,2$: $|\chi^{(j)}(z)|\le\operatorname{Li}_{-j}(e^{-x})+\frac{6\,j!}{7x^{j+1}}$ and $|\Psi_m^{(j)}(z)|\le\frac76\operatorname{Li}_{-j}(e^{-x})$.
\item Let $M_m\ge\max_{|z|=R_F}|\Psi_m(z)|+|\Psi_m(0)|+|\Psi_m'(0)|R_F$. Then $\psi_m(z)=\Psi'_m(0)z+z^2g_m(z)$ with $|g_m(z)|\le M_mR_F^{-2}$ for $|z|\le R_F$ and $|g_m^{(j)}(z)|\le j!\,M_mR_F^{-1}(R_F-r)^{-j-1}$ for $|z|\le r<R_F$, $j=1,2$.
\end{enumerate}
Certified values, for $m\equiv\pm1,\pm2,\pm3\pmod7$ respectively:
\begin{gather*}
C_m:=\max_{|z|=1/2}|\Psi_m|\le2.0624,\ 0.6644,\ 0.4246,\\
|\Psi'_m(0)|\le0.66132,\ 0.25768,\ 0.40365,
\end{gather*}
where $|\Psi'_m(0)|=0.661318\ldots$, $0.257675\ldots$, $0.403642\ldots$ by \eqref{eq:Psiprime}. (The certificates compute $C_m$ and $\Psi'_m(0)$ themselves, in interval arithmetic, and do not use these decimal values.)
\end{lemma}

\begin{proof}
(a) For $|z|<2\pi$, $\frac1{e^z-1}-\frac1z+\frac12=\sum_{k\ge1}\frac{B_{2k}}{(2k)!}z^{2k-1}$ \cite[Ch.~12]{Apo76}, and $|B_{2k}|/(2k)!=2\zeta(2k)(2\pi)^{-2k}\le\frac{\pi^2}3(2\pi)^{-2k}$ \cite[Ch.~12]{Apo76}. Summing the geometric series gives $\big|\frac1{e^z-1}-\frac1z+\frac12\big|\le R^\ast(|z|)$. Since $\chi(z)=\big(\frac1{e^z-1}-\frac1z+\frac12\big)-\big(\frac1{e^{7z}-1}-\frac1{7z}+\frac12\big)$, (a) follows.

(b) The terms $k=1$ give $\frac{z}{12}-\frac{7z}{12}=-\frac z2$. For $k\ge2$ we use $\zeta(2k)\le\zeta(4)=\frac{\pi^4}{90}$, which gives $|z^3\kappa(z)|\le R^\ast_3(|z|)+R^\ast_3(7|z|)$, hence $|\kappa|\le M_{\chi}/R_0^3$ on $|z|=R_0$ and, by the maximum principle, on $|z|\le R_0$. Cauchy's integral formula for $\kappa^{(j)}$ on the circle $|\zeta|=R_0$ \cite[Ch.~2]{SS03c} gives the derivative bounds.

(c) Differentiate the series \eqref{eq:QPsi} termwise: $|\mathcal Q^{(j)}(z)|\le\sum_kk^je^{-kx}$, $|(\frac6{7z})^{(j)}|=\frac{6j!}{7|z|^{j+1}}\le\frac{6j!}{7x^{j+1}}$, and $|\zeta_7^{mk}+\frac16|\le\frac76$.

(d) $\Psi_m$ is holomorphic on $|z|\le R_F<2\pi/7$. The function $g_m(z)=(\Psi_m(z)-\Psi_m(0)-\Psi'_m(0)z)/z^2$ is holomorphic there and $|g_m|\le M_m/R_F^2$ on $|z|=R_F$; Cauchy's integral formula on $|\zeta|=R_F$ gives the bounds. The constants $C_m$ were obtained by covering the circle $|z|=\frac12$ by $4000$ closed arcs, enclosing each arc in a box and evaluating \eqref{eq:QPsi} on the box in interval arithmetic; the largest of these enclosures bounds the maximum on the circle.
\end{proof}

From Lemma~\ref{lem:chipsi} one obtains bounds for $|\chi^{(j)}|$ on a set $\{|z|\le r,\ \re z\ge x\}$: if $r\le0.9R_0$ we use (a) and (b), i.e.\ $|\chi|\le\min\{R^\ast(r)+R^\ast(7r),\frac r2+r^3k_0\}$, $|\chi'|\le\frac12+3r^2k_0+r^3k_1$, $|\chi''|\le6rk_0+6r^2k_1+r^3k_2$ with $k_0=M_{\chi}R_0^{-3}$ and $k_j=j!M_{\chi}R_0^{-2}(R_0-r)^{-j-1}$ ($j=1,2$); otherwise we use (c). Similarly for $\psi_m$, with (d) if $r\le0.9R_F$ and (c) (plus $|\Psi_m(0)|$ for $j=0$) otherwise. We denote these bounds by $b^\chi_j(r,x)$ and $b^{\psi,m}_j(r,x)$.

\begin{lemma}[perturbation bounds]\label{lem:pert}
Fix $1\le h\le6$. Let $\mathcal R$ be a set of $v$ with $\re v\ge\lambda_{\rm lo}>0$ and $|v|\le V$, put $s=e^{-\lambda_{\rm lo}}$, $r_\nu=\nu V/(7n)$, $x_\nu=\nu\lambda_{\rm lo}/(7n)$, $b_{\nu,j}=b^\chi_j(r_\nu,x_\nu)$ and, for $7\nmid\nu$, $b'_{\nu,j}=b^{\psi,h\nu}_j(r_\nu,x_\nu)$. Then on $\mathcal R$, with derivatives taken in $v$ (so that $\frac{d}{dv}\chi(\nu w)=\frac{\nu}{7n}\chi'(\nu w)$),
\begin{align*}
|\mathsf A|&\le\sum_\nu|\mu_\nu|\,s^\nu\frac{b_{\nu,0}}\nu, \qquad |\mathsf A'|\le\sum_\nu|\mu_\nu|\,s^\nu\Big(b_{\nu,0}+\frac{b_{\nu,1}}{7n}\Big),\\
|\mathsf A''|&\le\sum_\nu|\mu_\nu|\,s^\nu\nu\Big(b_{\nu,0}+\frac{2b_{\nu,1}}{7n}+\frac{b_{\nu,2}}{(7n)^2}\Big),
\end{align*}
for $\mathsf B_h$, replace $b_{\nu,j}$ by $b'_{\nu,j}$, omit the factor $|\mu_\nu|$, and sum over $7\nmid\nu$, and
\begin{align*}
|\mathsf Z_h|&\le\sum_{7\nmid\nu}s^{\nu-1}\frac{b'_{\nu,0}}\nu,\qquad |\mathsf Z_h'|\le\sum_{7\nmid\nu}s^{\nu-1}\Big(\frac{\nu-1}\nu b'_{\nu,0}+\frac{b'_{\nu,1}}{7n}\Big),\\
|\mathsf Z_h''|&\le\sum_{7\nmid\nu}s^{\nu-1}\Big(\frac{(\nu-1)^2}\nu b'_{\nu,0}+\frac{2(\nu-1)b'_{\nu,1}}{7n}+\frac{\nu b'_{\nu,2}}{(7n)^2}\Big).
\end{align*}
Moreover $|\beta_h(v)|\le\frac12\cot\frac\pi7\cdot\log\frac1{1-s}\le1.04\log\frac1{1-s}$, and $|\hat q|\le\exp\big(-\frac{4\pi^2}{49}\cdot\frac{7n\lambda_{\rm lo}}{V^2}\big)$ on $\mathcal R$.
\end{lemma}

\begin{proof}
The series for $\mathsf A$, $\mathsf B_h$ and $\mathsf Z_h$ in
\eqref{eq:betaA}, \eqref{eq:Bp} and \eqref{eq:ZYW} have terms
$c\,e^{-kv}g(\nu v/(7n))$. Here $k=\nu$ for the first two series and
$k=\nu-1$ for the third. Only the first series has the weight $\mu_\nu$.
Lemma~\ref{lem:chipsi}(c) gives locally uniform convergence on $\re v>0$
also after two differentiations, by exponential decay in $\nu$ for fixed $n$.
Apply the product rule and $|e^{-kv}|\le s^k$. For $\beta_h$ sum
$\frac12\cot(\pi/7)\,s^\nu/\nu$ over all $\nu\ge1$.
For $v\in\mathcal R$ the point $z=\nu w$ satisfies $|z|\le r_\nu$ and $\re z\ge x_\nu$. Finally $|\hat q|=\exp(-\frac{4\pi^2}{49}\re\frac1w)$ and $\re\frac1w=\frac{7n\re v}{|v|^2}$.
\end{proof}

For the perturbation sums of Lemma~\ref{lem:pert} we enclose the terms through $N=\lceil80/\lambda_{\rm lo}\rceil+10$ and bound the rest as in Lemma~\ref{lem:unif}(c). For the arc at $1$ the cutoff uses the integer part in place of the ceiling, with the same tail estimate at that cutoff. The series for $\beta_h$ and $\hat\beta_h$ have their own geometric tail bounds. Derivatives of $\mathsf p_h$ and of $\mathsf W_h$ are bounded by Cauchy's inequalities on discs of radius $r_c=\frac12\min(\lambda_{\rm lo},1)$ in the $v$-plane, with $|\mathsf p_h|$ and $|i\beta_h+\mathsf B_h|$ bounded on the $r_c$-neighbourhood of the window by Lemma~\ref{lem:pert}. The bound for $|\mathsf W_h|$ that enters Cauchy's inequality is a bound on the whole disc; in particular it contains the factor $\sup|e^v|=e^{\lambda+r_c}$ for a disc centred at $\lambda$, not the value $e^{\lambda}$ of $|e^v|$ on the real axis. (A bound $|e^{-v}\mathsf W_h|\le M$ on the disc gives only $|\mathsf W_h'(\lambda)|\le e^\lambda M(1+1/r_c)$, not $e^\lambda M/r_c$.) The real-axis factor is used only for the value $|\mathsf W_h(\lambda)|$. Derivatives of $\Xi$ are bounded by $|\Xi^{(j)}(x)|\le e^{|x|}/(j+1)$, from $\Xi(x)=\sum_kx^k/(k+1)!$.

\begin{lemma}[the arc at $1$; from {\cite[Ch.~3]{Apo}}]\label{lem:arc1}
Let $\re w>0$, $w=u-ix$ with $|x|\le x_A=\sqrt u$, $S=e^{-7nw}$, $s=e^{-7nu}$, $\hat Q:=e^{-4\pi^2/w}$ and $\hat Q_7:=e^{-4\pi^2/(7w)}$ (so that $\hat Q_7^7=\hat Q$ and $|\hat Q_7|=|\hat Q|^{1/7}$). Then
\begin{equation}\label{eq:arc1}
P_n(e^{-w})=\sqrt7\,\exp\Big(-\frac{\pi^2}{7w}-\frac w4+\frac{6\operatorname{Li}_2(S)}{7w}+\sum_{\nu\ge1}\frac{S^\nu}\nu\chi(\nu w)\Big)\,\frac{(\hat Q;\hat Q)_\infty}{(\hat Q_7;\hat Q_7)_\infty},
\end{equation}
and consequently, with $\mathcal A=\pi^2/7$ and $\mathcal B=\frac67\operatorname{Li}_2(s)$,
\begin{equation}\label{eq:arc1bound}
\log|P_n(e^{-w})|\le\frac12\log7+\frac{\mathcal B^2}{4\mathcal Au}+\sum_\nu\frac{s^\nu}\nu|\chi(\nu w)|+\log\frac{\prod_k(1+|\hat Q|^k)}{\prod_k(1-|\hat Q_7|^{k})},
\end{equation}
where $|\hat Q|\le e^{-4\pi^2/(1+u)}$.
\end{lemma}

\begin{proof}
Dedekind's formula in the form \eqref{eq:etaz}, applied with $z=w$ and $z=7w$ (for which $e^{-4\pi^2/z}$ is $\hat Q$ and $\hat Q_7$), gives
\[
P_\infty(e^{-w})=\sqrt7\,e^{-\pi^2/(7w)-w/4}\,\frac{(\hat Q;\hat Q)_\infty}{(\hat Q_7;\hat Q_7)_\infty}.
\]
The proof of Proposition~\ref{prop:cusprep}(a) with $h=0$ gives
\[
\log H_n(e^{-w})=\sum_\nu\frac{S^\nu}\nu\mathcal Q(\nu w)=\frac6{7w}\operatorname{Li}_2(S)+\sum_\nu\frac{S^\nu}\nu\chi(\nu w).
\]
For the bound, $\re\frac1w=\frac u{|w|^2}$, so with $y=1/|w|$ the first and third terms of the exponent have real part at most $-\mathcal Auy^2+\mathcal By\le\frac{\mathcal B^2}{4\mathcal Au}$; and $|\hat Q|=e^{-4\pi^2u/|w|^2}\le e^{-4\pi^2u/(u^2+u)}$.
\end{proof}

For the minor arcs we use that $|\eta(\tau)/\eta(7\tau)|$ is invariant under the congruence subgroup $\Gamma_0(7)=\{\smat{a&b\\c&d}\in\mathrm{SL}_2(\Z):7\mid c\}$.

\begin{lemma}[a $\Gamma_0(7)$ bound; from {\cite[Chs.~2 and~3]{Apo}}]\label{lem:G07}
Let $f(\tau):=\eta(\tau)/\eta(7\tau)$ and $H(\tau):=\sup_{\gamma\in\Gamma_0(7)}\im(\gamma\tau)$. Then $|f(\tau)|\le C_fe^{\frac\pi2H(\tau)}$ for $\im\tau>0$, where
\[
C_f:=\max\Big\{\prod_{k\ge1}\frac{1+e^{-\pi\sqrt3k}}{1-e^{-7\pi\sqrt3k}},\ \sqrt7\,e^{-\pi\sqrt3/28}\prod_{k\ge1}\frac{1+e^{-\pi\sqrt3k}}{1-e^{-\pi\sqrt3k/7}}\Big\}\le6.182958 .
\]
Moreover, if $\tau=\frac{\theta+iu}{2\pi}$ with $0<u\le\frac14$ and $|\theta-\frac{2\pi h}7|\ge x_A=\sqrt u$ (mod $2\pi$) for all $h\in\{0,\dots,6\}$, then
\begin{equation}\label{eq:Hbound}
\frac\pi2H(\tau)\le\max\Big\{\frac u4,\ \frac{\pi^2}{49(1+u)},\ \frac{\pi^2}{196u}\Big\}=\frac{\pi^2}{196u}.
\end{equation}
\end{lemma}

\begin{proof}
\emph{Invariance.} Let $\gamma=\smat{a&b\\c&d}\in\Gamma_0(7)$. If $c=0$, then $\gamma\tau=\tau\pm b$ and $|f(\tau+b)|=|f(\tau)|$ by \eqref{eq:etadef}. If $c\ne0$ we may assume $c>0$; then $7\gamma\tau=\gamma'(7\tau)$ with $\gamma'=\smat{a&7b\\c/7&d}\in\mathrm{SL}_2(\Z)$ and $\frac c7(7\tau)+d=c\tau+d$, so by \eqref{eq:etagen} $f(\gamma\tau)=\frac{\varepsilon(\gamma)}{\varepsilon(\gamma')}f(\tau)$ with $|\varepsilon|=1$.

\emph{Cosets.} Every $\gamma\in\mathrm{SL}_2(\Z)$ lies in $\Gamma_0(7)$ or in $\Gamma_0(7)ST^k$ for some $0\le k\le6$, where $S=\smat{0&-1\\1&0}$, $T=\smat{1&1\\0&1}$: if $\gamma=\smat{a&b\\c&d}$ with $7\nmid c$, choose $k$ with $kc\equiv d\pmod7$; then $\gamma(ST^k)^{-1}=\smat{ka-b&a\\kc-d&c}\in\Gamma_0(7)$.

\emph{Bound.} By \cite[Ch.~2]{Apo}, $\tau=g\tau'$ with $g\in\mathrm{SL}_2(\Z)$ and $\tau'$ in the closed fundamental domain $\mathcal F=\{|\tau'|\ge1,|\re\tau'|\le\frac12\}$, so $\im\tau'\ge\frac{\sqrt3}2$. If $g\in\Gamma_0(7)$, then $|f(\tau)|=|f(\tau')|$, and with $q'=e^{2\pi i\tau'}$,
\[
|f(\tau')|=|q'|^{-1/4}\Big|\frac{(q';q')_\infty}{(q'^7;q'^7)_\infty}\Big|\le e^{\frac\pi2\im\tau'}\frac{\prod_k(1+|q'|^k)}{\prod_k(1-|q'|^{7k})},
\]
which is at most the first term of $C_f$ times $e^{\frac\pi2\im\tau'}$; and $\im\tau'=\im(g^{-1}\tau)\le H(\tau)$. If $g\in\Gamma_0(7)ST^k$, then $|f(\tau)|=|f(ST^k\tau')|$, and with $z=\tau'+k$, $\eta(-1/z)=\sqrt{-iz}\,\eta(z)$ and $\eta(-7/z)=\sqrt{-iz/7}\,\eta(z/7)$ (\eqref{eq:etatrans}) give $f(ST^k\tau')=\sqrt7\,\eta(z)/\eta(z/7)$, whose modulus is at most $\sqrt7e^{-\pi\im z/14}\prod_k(1+e^{-2\pi k\im z})/\prod_k(1-e^{-2\pi k\im z/7})$, a decreasing function of $\im z\ge\frac{\sqrt3}2$; this is at most the second term of $C_f$. The second product in the maximum defining $C_f$ dominates the first: its denominator is smaller term by term, the numerators coincide, and $\sqrt7 e^{-\pi\sqrt3/28}>1$. Its truncated products with geometric tails therefore suffice to certify $C_f$.

\emph{The sup.} For $\gamma\in\Gamma_0(7)$ with $c=0$, $\im\gamma\tau=\frac u{2\pi}$, i.e.\ $\frac\pi2\im\gamma\tau=\frac u4$. For $c=7k$, $k\ge1$, $\gcd(c,d)=1$: $|c\tau+d|^2=\big(\frac{7k}{2\pi}\big)^2\big((\theta-\theta_0)^2+u^2\big)$ with $\theta_0=-\frac{2\pi d}{7k}$, so $\frac\pi2\im\gamma\tau=\frac{\pi^2u}{49k^2((\theta-\theta_0)^2+u^2)}$. If $k=1$, $\theta_0\equiv\frac{2\pi h}7$ for some $h$, and $|\theta-\theta_0|\ge x_A$ gives the bound $\frac{\pi^2u}{49(u+u^2)}$. If $k\ge2$, the bound is $\frac{\pi^2}{196u}$. For $u\le\frac14$ the last term is the largest, since $\frac{\pi^2}{196u}\ge\frac{\pi^2}{49(1+u)}$ for $u\le\frac13$ and $\frac{\pi^2}{196u}\ge\frac u4$ for $u\le\frac{2\pi}{14}$. The same proof shows that \eqref{eq:Hbound} remains valid if $x_A$ is replaced by any $x_A'$ with $\sqrt3\,u\le x_A'\le\sqrt u$: the term $k=1$ is then at most $\frac{\pi^2u}{49(x_A'^2+u^2)}\le\frac{\pi^2}{196u}$.
\end{proof}

For the modulus $5$, Ma bounds the corresponding minor arcs by moving to the nearest cusp with Dirichlet's approximation theorem \cite[Lemma~8.1]{Ma}.

\begin{lemma}[minor arcs in Phase 1]\label{lem:minorP1}
Let $q=e^{-u+i\theta}$ with $u=\lambda/(7n)\le\frac15$, $s=e^{-\lambda}$, and $|\theta-\frac{2\pi h}7|\ge x_A=\sqrt u$ for all $h\in\{0,\dots,6\}$. Then $\frac72x_A\le\frac\pi2$ and
\begin{equation}\label{eq:minorP1}
\log|P_n(q)|\le\log C_f+\frac{\pi^2}{196u}+\frac{3s}{e^{-7u/2}\sin(7x_A/2)}+\frac6{7u}\big(\operatorname{Li}_2(s)-s\big).
\end{equation}
\end{lemma}

\begin{proof}
By \eqref{eq:Pinfeta}, $|P_\infty(q)|=e^{-u/4}|f(\tau)|$ with $\tau=\frac{\theta+iu}{2\pi}$, and Lemma~\ref{lem:G07} bounds $|f(\tau)|$. For $H_n$, $\log|H_n(q)|\le\sum_\nu\frac1\nu\big|\sum_{k>7n,7\nmid k}q^{k\nu}\big|$. For $\nu=1$ the inner sum is $q^{7n}\sum_{c=1}^6q^c/(1-q^7)$, of modulus at most $6s/|1-q^7|$, and $|1-q^7|^2=(1-e^{-7u})^2+4e^{-7u}\sin^2\frac{7\theta}2\ge4e^{-7u}\sin^2\frac{7x_A}2$. For $\nu\ge2$ the modulus is at most $\sum_{k>7n,7\nmid k}e^{-k\nu u}=s^\nu\mathcal Q(\nu u)\le s^\nu\frac6{7\nu u}$; here $\mathcal Q(x)\le\frac6{7x}$ for $x>0$ because $R(x)=\frac1{e^x-1}-\frac1x$ is increasing (its derivative is nonnegative since $2\sinh\frac x2\ge x$) and $\mathcal Q(x)-\frac6{7x}=R(x)-R(7x)$. Summing over $\nu\ge2$ gives the last term. The same argument applies verbatim on the larger set $\{|\theta-\frac{2\pi h}7|\ge x_A'\ \forall h\}$ with $\sqrt3\,u\le x_A'\le\sqrt u$, with $x_A'$ in place of $x_A$ in \eqref{eq:minorP1}; the certificate uses $x_A'=\sqrt{l_1/(7n)}$ on its cells $[l_1,l_2]$.
Their construction below gives $l_2/l_1<1.005$ and $l_2\le100$,
so $\frac{3l_2^2}{7l_1}<44<1001\le n$ and $x_A'\ge\sqrt3\,u$.
\end{proof}
\subsection{Phase 1: the criterion and its verification}\label{ssec:P1cert}

\begin{proposition}[criterion for Phase 1]\label{prop:P1crit}
Let $n\ge1001$, let $d$ satisfy \eqref{eq:Drange} with $\lambda:=\lambda_d\ge\frac34$, $\rho=d\bmod7$, and let $\mathsf a,\mathfrak M,\phi$ be as in \eqref{eq:aM} with $\mathsf D=\mathsf D_d$. Let $t_0\ge5$, $\eta_0=t_0/\sqrt{\mathsf a}$, and let $\mathcal K_-$ be as in \eqref{eq:Kbounds}. For $1\le h\le6$ let $\Theta^\ast_h:=\Theta_h$ and $\Theta^{\rm main}_h:=e^{i\beta_h(\lambda)}$ if $\rho\in\{0,1,2,5\}$, and $\Theta^\ast_h:=\Theta^c_h$, $\Theta^{\rm main}_h:=i\hat\beta_h(\lambda)\Xi(i\beta_h(\lambda))$ if $\rho\in\{3,4,6\}$. Suppose that the numbers $\mathcal P_h,\mathcal V_h,\mathcal T_h,\mathcal J_0,\mathcal J_{\rm m}$ satisfy
\begin{itemize}[nosep]
\item $\mathcal P_h\ge|\Theta^\ast_h(\lambda)-\Theta^{\rm main}_h|$;
\item $\mathcal V_h\ge$ the right-hand side of \eqref{eq:windowclaim} for $f(\eta)=\Theta^\ast_h(\lambda-i\eta)$;
\item $\mathcal T_h\ge\sqrt{\mathsf a/2\pi}\int_{\eta_0\le|\eta|\le\eta_A}e^{\re\phi(\eta)}|\Theta^\ast_h(\lambda-i\eta)|\,d\eta$;
\item $\mathcal J_0\ge|\mathcal I_0|/\mathfrak M$ and $\mathcal J_{\rm m}\ge|\mathcal I_{\rm m}|/\mathfrak M$.
\end{itemize}
Assume that the window lies in the major arc and that the Gaussian parameter of Lemma~\ref{lem:window} is positive, i.e.
\begin{equation}\label{eq:P1hyp}
\eta_0<\eta_A=\sqrt{7n\lambda}\qquad\text{and}\qquad\mathsf a_{\rm eff}>0 .
\end{equation}
If
\begin{equation}\label{eq:P1signs}
\mathcal K_->0\qquad\text{and}\qquad|\re\mathcal S_\rho(\lambda)|>\sum_{h=1}^6\mathcal P_h,
\end{equation}
and
\begin{equation}\label{eq:P1crit}
\mathcal K_-\Big(|\re\mathcal S_\rho(\lambda)|-\sum_{h=1}^6\mathcal P_h\Big)\ >\ \sum_{h=1}^6(\mathcal V_h+\mathcal T_h)+\mathcal J_0+\mathcal J_{\rm m},
\end{equation}
then $a_d(n)\ne0$ and $a_d(n)$ has the sign of $\re\mathcal S_\rho(\lambda)$.
\end{proposition}

\begin{proof}
By \eqref{eq:P1hyp}, the window $|\eta|\le\eta_0$ is part of the major arc $|\eta|\le\eta_A$, on which \eqref{eq:IhP1} (resp.\ \eqref{eq:IhP1c}) holds, and Lemma~\ref{lem:window} applies there. By \eqref{eq:Dsplit}, \eqref{eq:IhP1} (resp.\ \eqref{eq:IhP1c}) and Lemma~\ref{lem:window} applied on $|\eta|\le\eta_0$,
\[
\frac{a_d(n)}{\mathfrak M}=\mathcal K\sum_h\xi_{h,\rho}\Theta^\ast_h(\lambda)+\sum_h\xi_{h,\rho}\big(\mathcal V'_h+\mathcal T'_h\big)+\frac{\mathcal I_0+\mathcal I_{\rm m}}{\mathfrak M},
\]
with $|\mathcal V'_h|\le\mathcal V_h$, $|\mathcal T'_h|\le\mathcal T_h$. Write $\sum_h\xi_{h,\rho}\Theta^\ast_h(\lambda)=\mathcal S_\rho(\lambda)+\delta$, $|\delta|\le\sum_h\mathcal P_h$, and take real parts ($a_d(n)$, $\mathfrak M$ and $\mathcal K$ are real, $|\xi_{h,\rho}|=1$). By \eqref{eq:P1signs} and Lemma~\ref{lem:window}, $|\re\mathcal S_\rho|>\sum\mathcal P_h$ and $\mathcal K\ge\mathcal K_->0$, so $\mathcal K\re(\mathcal S_\rho+\delta)$ has the sign of $\re\mathcal S_\rho$ and modulus at least $\mathcal K_-(|\re\mathcal S_\rho|-\sum\mathcal P_h)$, which exceeds the modulus of the remaining terms.
\end{proof}

\paragraph{How the bounds are computed.} The verification runs over \emph{cells} $\lambda\in[l_1,l_2]$, with $l_2$ obtained by multiplying $l_1$ by $1.004$ in binary64 and clipping at $100$, covering $[\frac34,100]$; on a cell all functions of $\lambda$ are enclosed in interval arithmetic. We describe the bounds for a fixed $n$; their uniformity in $n$ is the subject of Lemma~\ref{lem:unif}.
\begin{enumerate}[label=(\roman*),nosep,leftmargin=*]
\item \emph{Derivatives of $\mathcal G$.} At real $\lambda$, $\mathcal G^{(k)}(\lambda)=(-1)^kk!\frac{\pi^2}{7\lambda^{k+1}}+\mathcal G_r^{(k)}(\lambda)$ with the series \eqref{eq:GLi2} (truncated, geometric tail). The window bounds $\mathsf m_3,\mathsf m_4$: for $l_2\le6$ by taking the smaller of the series majorant below and the bound obtained by enclosing $\mathcal G^{(k)}(v)=\int_0^1t^k\mathcal L^{(k)}(tv)\,dt$ on boxes ($60$ subintervals in $t$, the window split into $80$ pieces), where $\mathcal L^{(k)}=(-1)^k\kappa_k$ is a cumulant of the weights $e^{-jy}/\sum_ie^{-iy}$; for $l_2>6$ by the majorant $|\mathcal G^{(k)}(v)|\le\frac{\pi^2k!}{7\lambda^{k+1}}+\sum_m\frac{|c_m|}{m^2}e^{-m\lambda}\sum_{j\le k}\binom kjm^{k-j}\frac{j!}{\lambda^{j+1}}$, valid for $\re v\ge\lambda$.
\item \emph{$\mathcal P_h$ and $D_1$} are computed on the real segment $[l_1,l_2]$ and \emph{$D_2$} on the window $\{\re v\in[l_1,l_2],|\im v|\le\eta_0\}$ (split into $16$ pieces), from Lemma~\ref{lem:pert}, the series for $\beta_h$, $\hat\beta_h$ and their derivatives (with tails), and the following product rules. For $\rho\in\{0,1,2,5\}$, $\Theta_h=e^L$ with $L=i\beta_h+\mathsf A+\mathsf B_h+\mathsf p_h$, so $|\Theta_h''|\le e^{\re L}(|L'|^2+|L''|)$ and $|\Theta_h(\lambda)-e^{i\beta_h}|\le|e^{i\beta_h}|(e^{|\mathsf A|+|\mathsf B_h|+|\mathsf p_h|}-1)$. For $\rho\in\{3,4,6\}$ we use the decomposition of Proposition~\ref{prop:cusprep}(b), the bounds for $\mathsf Z_h$ of Lemma~\ref{lem:pert} and $|\Xi^{(j)}(x)|\le e^{|x|}/(j+1)$.
\item \emph{Tails.} On $\eta_0\le|\eta|\le\eta_1$ we use $\re\phi\le-\frac12\mathsf a_1\eta^2$, $\mathsf a_1:=\mathsf a-\frac{n}{12}\mathsf m_4(\eta_1)\eta_1^2$ (as in the proof of Lemma~\ref{lem:window}), where $\eta_1=\max(0.3,1.5\eta_0)$ if $l_2\le6$ and $\eta_1=\min(0.6l_1,\sqrt{6\mathcal G''_{\rm lo}/\mathsf m_{4,\rm all}})$ otherwise ($\mathsf m_{4,\rm all}$ is the series majorant in (i)), each then replaced by $\max(\eta_1,1.0001\,\eta_0)$. These are choices of binary grid points with $\eta_1>\eta_0$; and $\mathsf m_4(\eta_1)$ is an upper bound for $|\mathcal G''''|$ on $\{\lambda'-i\eta:\lambda'\in[l_1,l_2],|\eta|\le\eta_1\}$ (computed as in (i)). The number $\eta_1$ is computed once, at $n=n_0$ of Lemma~\ref{lem:unif}, and kept fixed for all $n\ge n_0$. With $M_1:=\sup|\Theta^\ast_h|$ on $|\eta|\le\eta_1$, this part contributes at most
\[
\sqrt{\frac{\mathsf a}{2\pi}}\cdot2\int_{\eta_0}^{\infty}M_1e^{-\mathsf a_1\eta^2/2}\,d\eta=M_1\sqrt{\frac{\mathsf a}{\mathsf a_1}}\,\erfc\Big(\eta_0\sqrt{\frac{\mathsf a_1}2}\Big);
\]
the factor $2$ accounts for the two sides $\eta>0$ and $\eta<0$. All tail regions are intersected with $|\eta|\le\eta_A(n)$ when applying the major-arc bound for $|\hat q|$ in Lemma~\ref{lem:unif}(b). We may charge the full width of a cell meeting the arc. On $\eta_1\le|\eta|\le\eta_E:=\max(60l_2,1.01\eta_1)$ we use $600$ geometric cells $[\eta^{(j)},\eta^{(j+1)}]$ and their mirror images; on each, $\re\phi(\eta)\le-n\,\mathrm{gap}_j$ with $\mathrm{gap}_j\le\mathcal G(\lambda)-\re\mathcal G(v)$ obtained by enclosing \eqref{eq:GLi2} on the box (complex $\operatorname{Li}_2$ by its power series), and $|\Theta^\ast_h|\le M^{(j)}$, a bound on the group of $25$ cells that contains the $j$-th one. This part contributes at most $2\sqrt{\mathsf a/2\pi}\,\sum_j(\eta^{(j+1)}-\eta^{(j)})\,e^{-n\,\mathrm{gap}_j}M^{(j)}$. Beyond $\eta_E$, $\re\mathcal G(v)\le\frac{\pi^2\re v}{7|v|^2}+\frac{g_r}{|v|}$ with $g_r=\sum_m|c_m|e^{-m\lambda}/m^2$, so $\mathrm{gap}_E:=\mathcal G(\lambda)-\frac{\pi^2l_2}{7\eta_E^2}-\frac{g_r}{\eta_E}$ is a lower bound for $\mathcal G(\lambda)-\re\mathcal G(v)$ on the rest of the arc, $\eta_E\le|\eta|\le\eta_A$. The rest consists of two segments of total length at most $2\eta_A$, so it contributes at most $2\eta_A\sqrt{\mathsf a/2\pi}\,e^{-n\,\mathrm{gap}_E}M_A$, where $M_A$ bounds $|\Theta^\ast_h|$ on the whole arc.
\item \emph{Bounds for $|\Theta^\ast_h|$ on a region} are $e^{|\beta_h|+|\mathsf A|+|\mathsf B_h|+|\mathsf p_h|}$ for $\rho\in\{0,1,2,5\}$ and $e^{|\mathsf A|}\big(|\hat\beta_h|e^{|\beta_h|}+e^{|\beta_h|}|\mathsf Z_h|e^{s|\mathsf Z_h|}+e^{l_2}e^{|\beta_h|+s|\mathsf Z_h|}(e^{|\mathsf p_h|}-1)\big)$ for $\rho\in\{3,4,6\}$, with $|\mathsf p_h|\le|\hat q|/(1-|\hat q|)^2$ and $|\hat q|$ from Lemma~\ref{lem:pert}.
\item \emph{Arc at $1$ and minor arcs.} $\mathcal J_0$ and $\mathcal J_{\rm m}$ come from \eqref{eq:minortriv}, Lemma~\ref{lem:arc1} (with $x_A\le\sqrt{l_2/7n}$) and Lemma~\ref{lem:minorP1} (with $x_A\ge\sqrt{l_1/7n}$, which enlarges the minor arcs).
\end{enumerate}

\paragraph{The window on a cell.} On a cell $[l_1,l_2]$ the window does not depend on $\lambda$: the programs take a number $\bar\eta_0$ with $\bar\eta_0\sqrt{n\,\mathcal G''(\lambda)}\ge5$ for all $\lambda\in[l_1,l_2]$ (namely $5/\sqrt{n\,\mathcal G''_{\rm lo}}$ rounded up, where $\mathcal G''_{\rm lo}$ is a lower bound for $\mathcal G''$ on the cell), and Lemma~\ref{lem:window} is applied at each $\lambda$ of the cell with $\eta_0=\bar\eta_0$ and $t_0=t_0(\lambda):=\bar\eta_0\sqrt{\mathsf a}\ge5$. Since $t_0(\lambda)\ge5$ and $\erfc$ is decreasing, $\erfc(t_0/\sqrt2)\le\erfc(5/\sqrt2)$; so replacing $\erfc(t_0/\sqrt2)$ by $\erfc(5/\sqrt2)$ in \eqref{eq:Kbounds} makes $\mathcal K_-$ smaller, and it remains a valid lower bound for $\mathcal K$. Likewise $\tau_2,\tau_4$ in Lemma~\ref{lem:window2} decrease in $t_0$, so $\tau_k(t_0)\le\tau_k(5)$, and the lower bounds for $M_2$ and $M_4$ remain valid with $t_0=5$. Thus the Gaussian mass and truncated-moment defects may be bounded using $5$ in place of $t_0(\lambda)$. For $\mathsf a_{\rm eff}$ and the tail integrals we use the actual cell width, with the sups $\mathsf m_k$ over the segment $|\eta|\le\bar\eta_0$, and the tails start at $|\eta|=\bar\eta_0$ exactly. This applies to Phase~1, to Phase~2 (\S\ref{ssec:P2}) and to \S\ref{ssec:res5}; in Proposition~\ref{prop:P1crit} and in (ii), (iii) above, $\eta_0$ stands for $\bar\eta_0$.

\begin{lemma}[uniformity in $n$]\label{lem:unif}
Let $[l_1,l_2]\subset[\frac34,100]$ be a cell of the grid above and $1001\le n_0\le n_\ast(l_1)$ (Lemma~\ref{lem:coverage}). To choose $n_0$, the program uses
\[
 x_n=\frac{4n^2}{5\log^2n},\qquad
 \varphi_\ast(n)=\frac{\max(21n+2,x_n-1)+1-7n-1/4}{7n^2}\le\mathsf D^\sharp(n).
\]
It excludes $n$ when a lower endpoint for $\varphi_\ast(n)$ exceeds an upper endpoint for $-\mathcal G'(l_1)$. It scans $1001\le n\le4000$, then uses bisection if necessary. Beyond $4000$ the second branch applies since $n/\log^2 n$ increases, and $n^2\varphi_\ast'(n)=1+1/(14n)-1.6n/(7\log^3n)$ is negative and decreasing. Thus the last excluded lower endpoint of the bisection excludes every smaller $n$ above $4000$, regardless of rounding in the other tests. The resulting cutoff is a lower bound for $n_\ast(l_1)$. The bounds (i)--(v), evaluated at $n=n_0$ after the following modifications, are valid for every $n\ge n_0$ and every $\lambda\in[l_1,l_2]$:
\begin{enumerate}[label=\textup{(\alph*)},nosep,leftmargin=*]
\item \emph{Window.} Let $\bar\eta_0$ be the window of the cell at $n=n_0$ (see \emph{The window on a cell}), and for $n\ge n_0$ let $\eta_0(n):=\bar\eta_0\sqrt{n_0/n}$. Then $n\eta_0(n)^2=n_0\bar\eta_0^2$, and $t_0(\lambda)=\eta_0(n)\sqrt{n\mathcal G''(\lambda)}=\bar\eta_0\sqrt{n_0\mathcal G''(\lambda)}\ge5$ does not depend on $n$. Since $\eta_0(n)\le\bar\eta_0$, sups over the window at $n_0$ are valid for $n$. With $\mathsf m_4$ the bound on the window at $n_0$, $n\mathsf m_4\eta_0(n)^2=\mathsf m_4n_0\bar\eta_0^2$, so $\mathsf a_{\rm eff}=n\mathcal G''-\frac1{12}\mathsf m_4n_0\bar\eta_0^2$ increases, $\mathsf r$ decreases, and the three defects in $\mathcal K_-$ as well as the coefficients $\mathsf r/\mathsf a_{\rm eff}$ and $\mathsf r\mathsf k_3/\mathsf a_{\rm eff}^2$ in \eqref{eq:windowclaim} are nonincreasing. For fixed $\lambda$ the defect $\erfc(t_0(\lambda)/\sqrt2)$ is constant. In (iii), $\eta_1=\eta_1(n_0)$ and $\mathsf m_4(\eta_1)$ are fixed (computed at $n_0$ and not recomputed for $n>n_0$), so $\mathsf a_1/n=\mathcal G''(\lambda)-\frac1{12}\mathsf m_4(\eta_1)\eta_1^2$ does not depend on $n$; hence neither do $\mathsf a/\mathsf a_1$ and $\eta_0(n)\sqrt{\mathsf a_1}=t_0(\lambda)\sqrt{\mathsf a_1/\mathsf a}$, and $\mathsf a_1>0$ at $n_0$ implies $\mathsf a_1>0$ for all $n\ge n_0$. For $n>n_0$ the Gaussian tail bound of (iii) covers $\eta_0(n)\le|\eta|\le\eta_1$, a larger set than for $n_0$, with the same value; $M_1$ is a sup over $|\eta|\le\eta_1$, which contains every window. (If $\eta_1=1.5\eta_0(n)$ were recomputed for each $n$, $\mathsf a_1/\mathsf a$ would depend on $n$.)
\item \emph{$\hat q$.} The bound of Lemma~\ref{lem:pert} for $|\hat q|$ decreases in $n$ on a fixed region. On a major arc, $|v|^2\le\lambda^2+7n\lambda$, hence $|\hat q|\le\exp\big(-\frac{4\pi^2}{49}/(1+\frac{l_2}{7n_0})\big)$ for all $n\ge n_0$; the certificate uses the minimum of the two bounds. The grid of (iii) is independent of $n$; points beyond $\eta_A(n_0)$ only matter for larger $n$ and are covered by this bound.
\item \emph{Perturbation sums.} The regions of Lemma~\ref{lem:pert} are $\{\re v\ge\lambda_{\rm lo},|v|\le V\}$ with $V$ fixed or $V=V(n)=\sqrt{l_2^2+7nl_2}$ (whole arc); in both cases $r_\nu(n)=\nu V(n)/(7n)$ is nonincreasing. For each $\nu$ the certificate uses, instead of $b_j(r_\nu,x_\nu)$: the small-$|z|$ bound at $r_\nu(n_0)$ if $r_\nu(n_0)\le\varrho$, and otherwise $\max\{b^{\rm small}_j(\varrho),b^{\rm crude}_j(x_{\min})\}$, where $\varrho$ is the computed cutoff $0.9R_0$ for $\chi$ or $0.9R_F$ for $\psi_m$ (about $0.72$ or $0.45$), $n_1:=\sup\{n:r_\nu(n)\ge\varrho\}$ and $x_{\min}:=\nu\lambda_{\rm lo}/(7n_1)$. The small-$|z|$ bounds increase with $r$ and the crude bounds decrease with $x$, so this is valid for all $n\ge n_0$. Let $b_{\max}$ bound all the small-argument bounds at their respective cutoffs ($0\le j\le2$, $1\le m\le6$). The sums are evaluated for $\nu\le N=\lceil80/\lambda_{\rm lo}\rceil+10$; for $\nu>N$ every bound is at most $12((\nu+1)/c)^3+b_{\max}$ with $c=0.45\lambda_{\rm lo}/V$ resp.\ $c=0.2025\lambda_{\rm lo}/l_2$ (because $x_{\min}\ge c/(\nu+1)$, and both crude bounds $\operatorname{Li}_{-j}(e^{-x})+\frac{6j!}{7x^{j+1}}$ and $\frac76\operatorname{Li}_{-j}(e^{-x})+|\Psi_m(0)|$ are at most $\frac{12}{x^3}$ for $x\le1$, $j\le2$, and at most $12$ for $x\ge1$), and the weights are at most $4\nu s^{\nu-1}$, so the remainder is at most $4(12c^{-3}+b_{\max})\sum_{\nu>N}(\nu+1)^4s^{\nu-1}$. The factors $1/(7n)$ are at most $1/(7n_0)$.
\item \emph{Prefactors.} The tail cells of (iii) contribute $\le C\sqrt n\,e^{-n\,\mathrm{gap}}$, the part beyond $\eta_E$ contributes $\le C n\,e^{-n\,\mathrm{gap}_E}$, $\mathcal J_0\le Cn\,e^{-n(\mathcal G(\lambda)-\varphi_0)}$ with $\varphi_0=\frac{7\mathcal B^2}{4\mathcal Al_1}$, and $\mathcal J_{\rm m}\le Cn^{3/2}\exp\big(c_1\sqrt n-n(\mathcal G(\lambda)-\frac{\pi^2}{28l_1}-\frac{6}{l_1}(\operatorname{Li}_2(s)-s))\big)$, where $C$, $c_1$ do not increase with $n$ (for $\mathcal J_{\rm m}$ use $\sin y\ge y(1-y_0^2/6)$ for $y\le y_0=\frac72\sqrt{l_1/(7n_0)}$). The certificate uses $\sup_{n\ge n_0}n^\alpha e^{-nc}$, which is $n_0^\alpha e^{-n_0c}$ if $n_0c\ge\alpha$ and $(\alpha/ec)^\alpha$ otherwise, and for $\mathcal J_{\rm m}$ it checks that the logarithmic derivative $\frac3{2n}+\frac{c_1}{2\sqrt n}-c$ is $\le0$ at $n_0$ (hence for $n\ge n_0$).
\item The main sums $\mathcal S_\rho(\lambda)$ do not depend on $n$.
\end{enumerate}
\end{lemma}

\begin{proof}
Each statement is a monotonicity property of an explicit expression in $n$; for (a) note $\frac{n\mathsf m_4}{\mathsf a^2}\propto\frac1n$ and, with the constant $c:=\frac1{12}\mathsf m_4n_0\bar\eta_0^2$, $\frac{\mathsf k_3^2\sqrt{\mathsf a}}{\mathsf a_{\rm eff}^{7/2}}\propto\frac{n^{5/2}}{(n\mathcal G''-c)^{7/2}}$, whose logarithmic derivative is $\frac5{2n}-\frac{7\mathcal G''}{2(n\mathcal G''-c)}<0$, and $\frac{\mathsf k_3}{\mathsf a_{\rm eff}^2}\propto\frac n{(n\mathcal G''-c)^2}$, which decreases since $n\mathcal G''+c>0$. For (b), $\re(1/w)=7n\re v/|v|^2\ge7n\lambda/(\lambda^2+7n\lambda)$ on the arc. For (c), $n_1<\infty$ because $r_\nu(n)\to0$, and for $n_0\le n\le n_1$ the point $z=\nu w$ satisfies $\re z\ge x_\nu(n)\ge x_{\min}$, while for $n>n_1$ it satisfies $|z|<\varrho$. The bound $x_{\min}\ge c/(\nu+1)$ follows from the explicit form of $n_1$ (a root of $49\varrho^2n^2-7\nu^2l_2n-\nu^2l_2^2=0$ in the arc case). In fact, on the arc,
\[
 x_{\min}=\frac{2\varrho^2\lambda_{\rm lo}}{l_2(\nu+\sqrt{\nu^2+4\varrho^2})}
 \ge\frac{\varrho^2\lambda_{\rm lo}}{l_2(\nu+\varrho)},
\]
and on a fixed region $x_{\min}=\varrho\lambda_{\rm lo}/V$. For $x\ge1$ use monotonicity from $x=1$. For $0<x\le1$ the inequality for $\operatorname{Li}_{-j}$ follows from $\operatorname{Li}_0(e^{-x})\le\frac1x$, $\operatorname{Li}_{-1}(e^{-x})=\frac1{4\sinh^2(x/2)}\le\frac1{x^2}$ and $\operatorname{Li}_{-2}(e^{-x})=\frac{\cosh(x/2)}{4\sinh^3(x/2)}\le\frac{2\cosh(1/2)}{x^3}$. (d) is elementary.
\end{proof}

\begin{proposition}[Phase 1 certificate]\label{prop:P1}
Let $n\ge1001$ and let $d$ satisfy \eqref{eq:Drange} with $\frac34\le\lambda_d\le100$. Then the hypothesis \eqref{eq:P1crit} of Proposition~\ref{prop:P1crit} holds, and $\re\mathcal S_\rho(\lambda_d)$ is positive for $\rho\in\{0,5\}$ and negative for $\rho\in\{1,2,3,4,6\}$. Hence $a_d(n)$ satisfies the bottom pattern \eqref{eq:bottom}, strictly.
\end{proposition}

\begin{proof}
By Lemma~\ref{lem:coverage}, $\lambda_d$ lies in one of the $1226$ cells covering $[\frac34,100]$, and $n\ge n_\ast(l_1)$ for that cell. For each cell the program \texttt{cert\_phase1.cpp} computes the quantities (i)--(v) with the modifications of Lemma~\ref{lem:unif} and checks $\mathsf a_{\rm eff}>0$, $\mathsf a_1>0$, \eqref{eq:P1signs}, \eqref{eq:P1crit} and the signs of $\re\mathcal S_\rho$ for all seven residues. All cells pass. For the ideal width $5/\sqrt{\mathsf a}$ the first condition in \eqref{eq:P1hyp} reads $25<7n^2\lambda\,\mathcal G''(\lambda)$. For the actual cell width the direct check gives $\eta_A/\eta_0\ge33$ (checked by \texttt{check\_printed.cpp}, Remark~\ref{rem:numerics}), and $\eta_A/\eta_0$ increases with $n$. The ratio of the right-hand side to the left-hand side of \eqref{eq:P1crit} is at most $0.2692$; the largest computed upper bound occurs on the cell with $l_1\approx26.6073$ for $\rho=6$ (with $n_0=1005$), where the minor arcs dominate. Further values are in Table~\ref{tab:P1}.\end{proof}

\begin{lemma}[large $\lambda$]\label{lem:largelam}
Let $n\ge1001$ and let $d$ satisfy \eqref{eq:Drange} with $\lambda:=\lambda_d\ge100$. Then the hypothesis \eqref{eq:P1crit} holds with ratio of right-hand side to left-hand side at most $0.001$, and $\re\mathcal S_\rho(\lambda)$ has the sign of the bottom pattern. Hence $a_d(n)$ satisfies \eqref{eq:bottom}, strictly.
\end{lemma}

\begin{proof}
Put $s=e^{-\lambda}\le e^{-100}<3.8\cdot10^{-44}$. Put $N:=n/\lambda$ and $\epsilon:=1/N=\lambda/n$. Step~1 shows $n>10^{12}$, $\epsilon\le4.4\cdot10^{-11}$ and $N\ge10^6\lambda\ge10^8$. We use $s\le e^{-100}$, $\epsilon\le4.4\cdot10^{-11}$ and $1/n<10^{-12}$ as simultaneous one-sided bounds. We sometimes use the weaker $1/N\le10^{-8}$. In terms containing $e^\lambda e^{-cN}$ we first use $\lambda\le N/10^6$ to absorb exponential growth. The estimates below give the required directions for all admissible $n,\lambda$. The numerical constants are checked in interval arithmetic by \texttt{check\_printed.cpp} (Remark~\ref{rem:numerics}). We use the series $L(v):=\sum_{k\ge1}c_ke^{-kv}/k^2$ of \eqref{eq:GLi2}, so that $\mathcal G(v)=\frac{\pi^2}{7v}+\frac{L(v)}v$, and the elementary bound
\begin{equation}\label{eq:Lbound}
\sum_{k\ge1}|c_k|\,k^{p}e^{-kx}\le e^{-x}\Big(1+6\sum_{k\ge2}k^3e^{-(k-1)x}\Big)\le1.0001\,e^{-x}
\end{equation}
for $x\ge99$ and $-2\le p\le3$, which gives $|L^{(j)}(v)|\le1.0001\,e^{-\re v}$ for $\re v\ge99$ and $0\le j\le5$.

\emph{Step 1: size of $n$.} By Lemma~\ref{lem:coverage}, $\mathsf D^\sharp(n)\le\mathsf D_d=-\mathcal G'(\lambda)$. Since $\mathcal G'(\lambda)=-\frac{\pi^2}{7\lambda^2}+\frac{L'(\lambda)}\lambda-\frac{L(\lambda)}{\lambda^2}$, \eqref{eq:Lbound} gives $-\mathcal G'(\lambda)\le\frac{\pi^2}{7\lambda^2}+\frac{2s}\lambda\le1.4100\cdot10^{-4}$. For $1001\le n\le1369$, $\Lambda(n)=21n+2$ and $\mathsf D^\sharp(n)=\frac2n+\frac3{7n^2}-\frac1{28n^2}>\frac2n>1.4\cdot10^{-3}$. For $n\ge1370$, $\Lambda(n)+1>x_n:=\frac45n^2/(\log n)^2$, so $\mathsf D^\sharp(n)>\varphi(n):=\frac{0.8}{7\log^2n}-\frac1n-\frac1{28n^2}$. Since $n^2\varphi'(n)=1+\frac1{14n}-\frac{1.6\,n}{7\log^3n}$ is decreasing, $\varphi'$ changes sign at most once, from $+$ to $-$; so on $[1370,10^{12}]$, $\varphi\ge\min(\varphi(1370),\varphi(10^{12}))\ge1.496\cdot10^{-4}$. Hence $n>10^{12}$. For $n>10^{12}$, $(\log n)^2/n\le7.64\cdot10^{-10}$, so $\frac1n+\frac1{28n^2}\le7\cdot10^{-9}\cdot\frac{0.8}{7\log^2n}$ and $\varphi(n)\ge(1-7\cdot10^{-9})\frac{0.8}{7\log^2n}$. Comparing with $\varphi(n)<-\mathcal G'(\lambda)\le\frac{\pi^2}{7\lambda^2}(1+\frac{14s\lambda}{\pi^2})$ gives $\log n\ge\frac{\sqrt{0.8}}\pi(1-10^{-8})\lambda$, and therefore
\begin{equation}\label{eq:nlarge}
\begin{gathered}
\log n\ge0.2846\,\lambda,\qquad \epsilon=\frac\lambda n\le\lambda e^{-0.2846\lambda}\le4.4\cdot10^{-11},\\
\frac n\lambda\ge\frac{e^{0.2846\lambda}}\lambda\ge10^6\lambda\ge10^8 ;
\end{gathered}
\end{equation}
$\lambda e^{-0.2846\lambda}$ decreases and $e^{0.2846\lambda}/\lambda^2$ increases for $\lambda\ge100$. In particular $\sqrt\epsilon\le6.64\cdot10^{-6}$.

\emph{Step 2: $\mathcal G$ and the window.} For $|v|\ge1$ and $\re v\ge99$, Leibniz's rule applied to $L(v)\cdot v^{-1}$ and \eqref{eq:Lbound} give
\[
\Big|\mathcal G^{(k)}(v)-(-1)^k\frac{k!\,\pi^2}{7v^{k+1}}\Big|\le1.0001\,e\cdot k!\,\frac{e^{-\re v}}{|v|}\qquad(0\le k\le5),
\]
so, relative to the main term, the error is at most $\delta:=1.93\,(1.17\lambda)^5e^{-\lambda}\le10^{-32}$ wherever $\re v=\lambda$ and $|v|\le1.17\lambda$. Hence $\alpha:=\mathcal G''(\lambda)=\frac{2\pi^2}{7\lambda^3}(1+\theta\delta)$ with $|\theta|\le1$, and on every segment $\{\lambda-i\eta:|\eta|\le0.6\lambda\}$ (where $\lambda\le|v|\le1.17\lambda$) we may take $\mathsf m_3=\frac{6\pi^2}{7\lambda^4}(1+\delta)$, $\mathsf m_4=\frac{24\pi^2}{7\lambda^5}(1+\delta)$, $\mathsf m_5=\frac{120\pi^2}{7\lambda^6}(1+\delta)$. First, at the real centre, \eqref{eq:nlarge} gives
\[
 \mathsf a=n\alpha\ge\frac{2\pi^2}7(1-\delta)\,e^{0.2846\lambda}\lambda^{-3}\ge6\cdot10^6 .
\]
Thus $\eta_0=5/\sqrt{\mathsf a}\le0.003<0.6\lambda<\eta_A$.
We may use these derivative bounds throughout the window with $t_0=5$, giving
\[
\frac{n\mathsf m_4}{8\mathsf a^2}\le\frac{21}{4\pi^2}\epsilon(1+4\delta)\le0.532\,\epsilon,\qquad\frac{\mathsf a_{\rm eff}}{\mathsf a}=1-\frac{25\,\mathsf m_4}{12\,n\alpha^2}\ge1-\frac{175}{2\pi^2}\epsilon(1+4\delta)\ge1-9\epsilon,
\]
\[
\frac{15}2\,\mathsf k_3^2\,\frac{\sqrt{\mathsf a}}{\mathsf a_{\rm eff}^{7/2}}\le\frac{105}{16\pi^2}\,\epsilon\,(1-9\epsilon)^{-7/2}(1+6\delta)\le0.665\,\epsilon,
\]
so $\mathcal K_-\ge1-\erfc(5/\sqrt2)-1.2\epsilon\ge1-5.74\cdot10^{-7}$ (Lemma~\ref{lem:window}; $\erfc(5/\sqrt2)\le5.734\cdot10^{-7}$). Also $\mathsf k_3\mathsf a^{-3/2}\le\frac{(7/\pi^2)^{1/2}}{2^{3/2}}(1+3\delta)\sqrt\epsilon\le0.31\sqrt\epsilon$. Both conditions in \eqref{eq:P1hyp} hold.

\emph{Step 3: main sums.} Since for $7\nmid m$ we have $\frac12|\cot\frac{\pi m}7|\le\frac12\cot\frac\pi7\le1.04$ (Lemma~\ref{lem:pert}), the series \eqref{eq:betaA} and the series of $\hat\beta_h$ give $|\beta_h(\lambda)|\le1.04\,\frac{s}{1-s}\le1.05\,s$ and $|\hat\beta_h(\lambda)-\frac12\cot\frac{\pi h}7|\le1.04\sum_{\nu\ge2}\frac{s^{\nu-1}}\nu\le0.53\,s$. With $|e^{ix}-1|\le|x|e^{|x|}$ and $|\Xi(x)-1|\le\frac{|x|}2e^{|x|}$ this gives $|e^{i\beta_h}-1|\le1.06\,s$ and $|i\hat\beta_h\Xi(i\beta_h)-\frac i2\cot\frac{\pi h}7|\le0.53s\,e^{|\beta_h|}+1.04\cdot0.53s\,e^{|\beta_h|}\le1.1\,s$, hence $|\mathcal S_\rho(\lambda)-\mathcal S^\infty_\rho|\le7s$, where $\mathcal S^\infty_\rho=\sum_h\xi_{h,\rho}$ for $\rho\in\{0,1,2,5\}$ and $\mathcal S^\infty_\rho=\sum_h\xi_{h,\rho}\frac i2\cot\frac{\pi h}7$ for $\rho\in\{3,4,6\}$ are the real numbers \eqref{eq:Sinf} (certified: $|\mathcal S^\infty_\rho|\ge1.1774$ for $\rho\in\{0,1,2,5\}$, $|\mathcal S^\infty_\rho|\ge0.38619$ for $\rho\in\{3,4,6\}$, with the signs of the bottom pattern).

\emph{Step 4: perturbations.} We use three regions, all on the line $\re v=\lambda$: the window $W=\{|\eta|\le\eta_0\}$, the strip $T=\{|\eta|\le0.6\lambda\}$ and the whole arc $\{|\eta|\le\eta_A\}$. Since $|w|=|v|/(7n)$ and $|v|^2\le\lambda^2+7n\lambda$ on the arc,
\[
|w|\le0.17\,\epsilon\ \text{ on }W\cup T,\qquad|w|\le0.38\sqrt\epsilon\ \text{ on the arc},\qquad\re w=\epsilon/7 .
\]
\emph{Small arguments.} In Lemma~\ref{lem:chipsi}(d) choose
$M_m:=C_m+|\Psi_m(0)|+\frac12|\Psi'_m(0)|$ for $7\nmid m$.
Then $M_m\le3.432$, using $C_m\le2.0624$,
$|\Psi_m(0)|\le\frac12\cot(\pi/7)<1.0383$ and $|\Psi'_m(0)|\le0.66132$.
For $|z|\le\frac14$, parts (b) and (d) of that lemma with
$M_{\chi}\le1.187$, $R_0=0.8$ and $R_F=\frac12$ give
\begin{gather*}
|\chi(z)|\le0.65|z|,\qquad|\chi'(z)|\le1.1,\qquad|\chi''(z)|\le6.2,\\
|\psi_m(z)|\le4.1|z|,\qquad|\psi_m'(z)|\le15,\qquad|\psi_m''(z)|\le200 .
\end{gather*}
\emph{Large arguments.} If $|\nu w|>\frac14$ then $\nu\ge\nu_0:=\lceil1/(4|w|)\rceil\ge0.65\,\epsilon^{-1/2}\ge9.7\cdot10^4$ (on each of the three regions), and $\re(\nu w)=\nu\epsilon/7\ge0.09\sqrt\epsilon$. Lemma~\ref{lem:chipsi}(c) and $\operatorname{Li}_{-j}(e^{-x})+\frac{6j!}{7x^{j+1}},\ \frac76\operatorname{Li}_{-j}(e^{-x})+|\Psi_m(0)|\le12\max(1,x^{-3})$ ($j\le2$, as in Lemma~\ref{lem:unif}(c)) bound every $|\chi^{(j)}(\nu w)|,|\psi_m^{(j)}(\nu w)|$ by $1.7\cdot10^4\epsilon^{-3/2}\le7\cdot10^4\nu^3$. Use these direct bounds for the derivatives in the product rule of Lemma~\ref{lem:pert}.
In each sum the nonnegative weights of the three derivative bounds add up to at most $2\nu s^{\nu-1}$, so these $\nu$ contribute at most $\sum_{\nu\ge\nu_0}1.4\cdot10^5\nu^4s^{\nu-1}\le s\,e^{-10^6}$ to each of the sums below. Indeed the successive ratios are at most $16s$ and, after division by $s$, the sum is at most
$1.4\cdot10^5(97000)^4e^{-100(97000-2)}/(1-16e^{-100})<e^{-10^6}$.

With $\sum_{\nu\ge1}\nu^js^\nu\le1.0001\,s$ ($j\le2$), Lemma~\ref{lem:pert} now gives, on $W\cup T$ and for $j=0,1,2$,
\begin{align*}
|\mathsf A^{(j)}|&\le1.0001\,s\,\Big(0.65\cdot0.17\,\epsilon+\frac{2\cdot1.1}{7n}+\frac{6.2}{49n^2}\Big)+s\,e^{-10^6}\le10^{-10}s,\\
|\mathsf B_h^{(j)}|&\le1.0001\,s\,\Big(4.1\cdot0.17\,\epsilon+\frac{2\cdot15}{7n}+\frac{200}{49n^2}\Big)+s\,e^{-10^6}\le10^{-10}s,\\
|\mathsf Z_h^{(j)}|&\le1.0001\Big(4.1\cdot0.17\,\epsilon+\frac{2\cdot15}{7n}+\frac{200}{49n^2}\Big)+s\le10^{-10},
\end{align*}
(the term $\nu=1$ dominates; for $\mathsf Z_h$ it has weight $s^0=1$), and on the whole arc
\begin{align*}
|\mathsf A|&\le1.0001\cdot0.65\cdot0.38\sqrt\epsilon\,s+s e^{-10^6}\le2\cdot10^{-6}s,\\
|\mathsf B_h|&\le1.0001\cdot4.1\cdot0.38\sqrt\epsilon\,s+s e^{-10^6}\le2\cdot10^{-5}s,\\
|\mathsf Z_h|&\le1.0001\cdot4.1\cdot0.38\sqrt\epsilon+e^{-10^6}\le2\cdot10^{-5}.
\end{align*}
\emph{The variable $\hat q$.} By Lemma~\ref{lem:pert}, $|\hat q|=\exp(-\frac{4\pi^2}7\frac{n\re v}{|v|^2})$. On the $\frac12$-neighbourhood of $W$ (where $\re v\ge\lambda-\frac12$ and $|v|\le\lambda+1$), $\frac{n\re v}{|v|^2}\ge\frac{(\lambda-1/2)\lambda}{(\lambda+1)^2}\frac n\lambda\ge0.975\frac n\lambda$, so $|\hat q|\le e^{-5.4n/\lambda}$; on $T$, $\frac{n\lambda}{|v|^2}\ge\frac{n}{1.36\lambda}$, so $|\hat q|\le e^{-4.1n/\lambda}$; on the whole arc, $\frac{n\lambda}{|v|^2}\ge\frac{1}{7(1+\epsilon/7)}$, so $|\hat q|\le e^{-4\pi^2/(49\cdot1.0001)}\le0.4469$. Hence $|\mathsf p_h|\le|\hat q|/(1-|\hat q|)^2$ is at most $2e^{-5.4n/\lambda}$, $2e^{-4.1n/\lambda}$ and $1.461$ on these three sets; by \eqref{eq:nlarge}, $2e^{-4.1n/\lambda}\le e^{-4\cdot10^6\lambda}\le s\,e^{-10^6}$.

On the closed $1/2$-neighbourhood of $W$, write $z=\nu v/(7n)$ and $s_1=e^{1/2}s$. There $\re v\ge\lambda-1/2$ and $|\im v|\le0.503$. If $|z|\le1/4$, the small-argument bound above gives $|\psi_m(z)|\le4.1/4$. Otherwise
\[
 \re z\ge |z|/\sqrt{1+(0.503/99.5)^2}>0.24,
 \qquad |\psi_m(z)|\le \frac{7}{6(e^{0.24}-1)}+1.04<6
\]
by Lemma~\ref{lem:chipsi}(c). Thus throughout these discs
$|\beta_h(v)|+|\mathsf B_h(w)|\le(1.04+6)s_1/(1-s_1)\le12s$.
Together with $|\mathsf p_h|\le2e^{-5.4N}$, this gives
$|\mathsf W_h|\le e^{\lambda+1/2+12s}\,2e^{-5.4N}\exp(2e^{-5.4N})\le3e^{\lambda+1}e^{-5.4N}$.

\emph{The quantities of Proposition~\ref{prop:P1crit}.} For $\rho\in\{0,1,2,5\}$ the bounds above give $\mathcal P_h\le e^{|\beta_h|}(e^{|\mathsf A|+|\mathsf B_h|+|\mathsf p_h|}-1)\le10^{-9}$. For $\rho\in\{3,4,6\}$, by Proposition~\ref{prop:cusprep}(b), $\mathcal P_h\le(e^{|\mathsf A|}-1)|\hat\beta_h\Xi(i\beta_h)|+e^{|\mathsf A|}\big(e^{|\beta_h|}|\mathsf Y_h|+|\mathsf W_h|\big)\le10^{-9}$, because $|\mathsf Y_h|\le|\mathsf Z_h|e^{s|\mathsf Z_h|}\le1.0001\cdot10^{-10}$ on $W$, and the disc bound above gives $|\mathsf W_h|\le e^{-\lambda}$ throughout its $1/2$-neighbourhood. For $j=1,2$ their series give
\[
 |\beta_h^{(j)}|\le\frac{1.04s}{(1-s)^2}\le1.05s,\qquad
 |\hat\beta_h^{(j)}|\le\frac{1.04s(1+s)}{2(1-s)^3}\le0.53s
\]
on $W$ (in the second sum use $(\nu-1)^j/\nu\le(\nu-1)^2/2$ for $\nu\ge2$).
The derivatives of $\mathsf p_h$ and $\mathsf W_h$ (of orders $1$ and $2$) are at most $8\sup|\mathsf p_h|\le16e^{-5.4n/\lambda}$ and $8\sup|\mathsf W_h|\le24e^{\lambda+1}e^{-5.4n/\lambda}$, the sups over the $\frac12$-neighbourhood of $W$ (Cauchy's inequalities on discs of radius $\frac12$), and both bounds are at most $e^{-N}$ by \eqref{eq:nlarge}; finally $|\Xi^{(j)}(x)|\le e^{|x|}/(j+1)$. With the product rules of (ii) this gives $D_1,D_2\le1.2\,s+10^{-9}\le3s+10^{-9}$ for all $h$ and $\rho$, so, with $\mathsf r\le(1-9\epsilon)^{-1/2}$,
\[
\mathcal V_h\le(3s+10^{-9})\Big(\frac{0.51}{\mathsf a}+\frac{3.1\,\mathsf k_3}{\mathsf a^2}\Big)\le(3s+10^{-9})\Big(\frac{0.51}{\mathsf a}+\frac{0.97\sqrt\epsilon}{\sqrt{\mathsf a}}\Big)\le10^{-15}.
\]

\emph{Step 5: tails.} Take $\eta_1=0.6\lambda$ in (iii). By Step~2, $\mathsf m_4(\eta_1)\le\frac{24\pi^2}{7\lambda^5}(1+\delta)$, so $\mathsf a_1\ge\mathsf a\big(1-0.36\frac{1+\delta}{1-\delta}\big)\ge0.6399\,\mathsf a$, and the part $\eta_0\le|\eta|\le\eta_1$ contributes at most
\[
M_1\sqrt{\frac{\mathsf a}{\mathsf a_1}}\erfc\Big(5\sqrt{\frac{\mathsf a_1}{2\mathsf a}}\Big)\le\frac{M_1}{\sqrt{0.6399}}\erfc\big(5\sqrt{0.6399/2}\big)\le7.93\cdot10^{-5}M_1 .
\]
By Step~4, on $T$: for $\rho\in\{0,1,2,5\}$, $M_1\le e^{|\beta_h|+|\mathsf A|+|\mathsf B_h|+|\mathsf p_h|}\le1+10^{-40}$; for $\rho\in\{3,4,6\}$, $M_1\le e^{|\mathsf A|}\big(|\hat\beta_h|e^{|\beta_h|}+e^{|\beta_h|}|\mathsf Y_h|+|\mathsf W_h|\big)\le\frac12|\cot\frac{\pi h}7|+2\cdot10^{-10}$ (here $|\mathsf W_h|\le4e^{\lambda}e^{-4.1n/\lambda}\le e^{-\lambda}$). For $0.6\lambda\le|\eta|\le\eta_A$, $\frac{\pi^2}7\re\frac1v=\frac{\pi^2}7\frac{\lambda}{\lambda^2+\eta^2}$ and $\eta^2/(\lambda^2+\eta^2)\ge0.36/1.36$ give
\[
\mathcal G(\lambda)-\re\mathcal G(\lambda-i\eta)\ge\frac{\pi^2}7\cdot\frac{0.36}{1.36}\cdot\frac1\lambda-\frac{2.0002\,s}\lambda\ge\frac{0.3732}\lambda ,
\]
while on the whole arc $|\Theta_h|\le e^{1.05s+2.2\cdot10^{-5}s+1.461}\le4.4$ for $\rho\in\{0,1,2,5\}$ and $|\Theta^c_h|\le e^{2\cdot10^{-6}s}\big(1.05+1.0001\cdot2\cdot10^{-5}+e^{\lambda}e^{1.05s+2\cdot10^{-5}s}(e^{1.461}-1)\big)\le4e^\lambda$ for $\rho\in\{3,4,6\}$. Since $\sqrt{\mathsf a/2\pi}\cdot2\eta_A=2n\sqrt{7\lambda\alpha/2\pi}\le3.55\,n/\lambda$ (the factor $2$ counts both sides), this part contributes at most $14.2\,e^{\lambda}\frac n\lambda e^{-0.3732n/\lambda}\le e^{-n/(3\lambda)}$, by \eqref{eq:nlarge}.

\emph{Step 6: arc at $1$ and minor arcs.} In \eqref{eq:minortriv}, $n(\mathsf D'_d-\mathsf D)\lambda\le\lambda$, $\frac\lambda{28n}=\frac\epsilon{28}\le2\cdot10^{-12}$ and $7n\sqrt{2\pi\mathsf a}\le7n\sqrt{4\pi^3(1+\delta)n/(7\lambda^3)}\le n^2$, so the prefactor is at most $1.0001\,e^{\lambda}n^2$; and $n\mathcal G(\lambda)\ge(\frac{\pi^2}7-1.0001s)\frac n\lambda\ge1.40994N$. Recall $u=\lambda/(7n)=\epsilon/7$ and $x_A=\sqrt u$.
\begin{itemize}[nosep,leftmargin=*]
\item \emph{Arc at $1$} (Lemma~\ref{lem:arc1}). Here $\frac{\mathcal B^2}{4\mathcal Au}\le\frac9{\pi^2}(1.0001s)^2N\le s^2N$; the sum $\sum_\nu\frac{s^\nu}\nu|\chi(\nu w)|$ with $|w|\le\sqrt{u+u^2}\le0.38\sqrt\epsilon$ is at most $10^{-40}$ (as in Step~4); $|\hat Q|\le e^{-4\pi^2/(1+u)}\le10^{-17}$ and $|\hat Q_7|=|\hat Q|^{1/7}\le3.6\cdot10^{-3}$ make the last term of \eqref{eq:arc1bound} at most $0.0037$. So $\log|P_n|\le\frac12\log7+0.004+s^2N\le1+s^2N$, and $\frac{x_A}\pi\le\frac{0.38\sqrt\epsilon}\pi\le10^{-6}$.
\item \emph{Minor arcs} (Lemma~\ref{lem:minorP1}). Here $\frac{\pi^2}{196u}=\frac{\pi^2}{28}N$, and $\frac72x_A=\frac{\sqrt7}{2}\sqrt\epsilon\le1.3229\sqrt\epsilon\le10^{-5}$ gives $\sin\frac{7x_A}2\ge0.99999\cdot\frac{7x_A}2$, so $\frac{3s}{e^{-7u/2}\sin(7x_A/2)}\le2.27\,s\sqrt N$; and $\frac6{7u}(\operatorname{Li}_2(s)-s)\le\frac6{7u}\cdot1.0001\frac{s^2}4\le1.51\,s^2N$. So $\log|P_n|\le\log C_f+\frac{\pi^2}{28}N+2.27s\sqrt N+1.51s^2N$.
\end{itemize}
The terms $2.27s\sqrt N$, $1.51s^2N$ and $s^2N$ are not small in absolute terms (for fixed $\lambda$, $N$ is unbounded), but each is at most $10^{-40}N$, because $\sqrt N\ge10^4$ and $s\le3.8\cdot10^{-44}$. Hence, with $C_f\le6.183$ and $\frac{\pi^2}{28}\le0.3525$,
\begin{align*}
\mathcal J_0+\mathcal J_{\rm m}&\le1.0001\,e^{\lambda}n^2\Big(10^{-6}e^{1-(1.40994-10^{-40})N}\\
&\qquad\qquad+6.183\,e^{-(1.40994-0.3525-2\cdot10^{-40})N}\Big)\\
&\le6.2\,e^{\lambda}n^2e^{-1.0574N}\le e^{-N},
\end{align*}
because $\log(6.2\,e^\lambda n^2)\le\lambda+2\log N+2\log\lambda+1.83\le0.0574N$ for $N\ge10^6\lambda\ge10^8$.

\emph{Conclusion.} The hypotheses \eqref{eq:P1hyp} and \eqref{eq:P1signs} hold by Steps~2--4. For $\rho\in\{0,1,2,5\}$ the ratio in \eqref{eq:P1crit} is at most
\[
\frac{6\big(10^{-15}+7.93\cdot10^{-5}(1+10^{-40})+e^{-N/3}\big)+e^{-N}}{(1-5.74\cdot10^{-7})(1.1774-7s-6\cdot10^{-9})}\le4.1\cdot10^{-4},
\]
and for $\rho\in\{3,4,6\}$ (where $\sum_h\frac12|\cot\frac{\pi h}7|\le3.1023$) it is at most
\[
\frac{6\cdot10^{-15}+7.93\cdot10^{-5}(3.1023+1.2\cdot10^{-9})+6e^{-N/3}+e^{-N}}{(1-5.74\cdot10^{-7})(0.38619-7s-6\cdot10^{-9})}\le6.4\cdot10^{-4}.
\]
The signs are those of $\mathcal S^\infty_\rho$, because $|\mathcal S_\rho(\lambda)-\mathcal S^\infty_\rho|\le7s$.
\end{proof}

\begin{table}[ht]
\centering\small
\caption{Phase 1 certificate (Proposition~\ref{prop:P1}): largest ratio of the right-hand side to the left-hand side of \eqref{eq:P1crit} over cells grouped by left endpoint $l_1$ (an upper bound), and the smallest $\mathcal K_-$ (a lower bound). The residue and $n_0$ are from the first cell with the largest five-decimal ratio in that row of the log.}\label{tab:P1}
\begin{tabular}{lrcccc}
\toprule
range of $l_1$ & cells & max.\ ratio $\le$ & residue & $n_0$ & min.\ $\mathcal K_-\ge$\\
\midrule
$[0.75,1)$ & $73$ & $0.0156$ & $5$ & $1001$ & $0.9976$\\
$[1,3)$ & $275$ & $0.0080$ & $5$ & $1001$ & $0.9947$\\
$[3,10)$ & $301$ & $0.0048$ & $6$ & $1001$ & $0.9845$\\
$[10,20)$ & $174$ & $0.0012$ & $6$ & $1001$ & $0.9613$\\
$[20,24)$ & $46$ & $0.0018$ & $6$ & $1001$ & $0.9477$\\
$[24,28)$ & $38$ & $0.2692$ & $6$ & $1005$ & $0.9375$\\
$[28,32)$ & $34$ & $0.1446$ & $6$ & $1115$ & $0.9431$\\
$[32,60)$ & $157$ & $0.0008$ & $6$ & $5208$ & $0.9914$\\
$[60,100]$ & $128$ & $0.0007$ & $6$ & $2.7\cdot10^7$ & $0.9999$\\
\bottomrule
\end{tabular}
\end{table}

The large ratios for $24\le\lambda\le32$ come from the minor arcs: the lower cutoff $n_0$ for the worst cells there is close to $1001$ while $\lambda$ is already large, so the gain $(1-\frac14)\frac{\pi^2}7\frac n\lambda$ of Lemma~\ref{lem:minorP1} over the peaks is only about $40$, which must beat the factor $e^{\lambda}$ of the cancelling normalisation.
\subsection{Phase 2: the Euler--Maclaurin representation and the minor arcs}\label{ssec:P2}

To obtain estimates uniform down to $\lambda=0$ we expand $\log P_n$ directly for $0<\lambda\le\frac34$. Let $B_2(x)=x^2-x+\frac16$ and $B_3(x)=x^3-\frac32x^2+\frac12x$ be the Bernoulli polynomials and $\tilde B_k(t)=B_k(t-\lfloor t\rfloor)$ the periodic Bernoulli functions; recall $\max_{[0,1]}|B_3|=\frac{\sqrt3}{36}$.

\begin{lemma}[Euler--Maclaurin with shifted nodes; cf.\ {\cite{Apo99}}, {\cite[App.~B.1]{Ma}}]\label{lem:EM}
Let $f\in C^3[0,1]$ (complex valued), $N\ge1$ and $0<\vartheta<1$. Then
\begin{equation}\label{eq:EM}
\sum_{m=0}^{N-1}f\Big(\frac{m+\vartheta}N\Big)=N\int_0^1f+\Big(\frac12-\vartheta\Big)\big(f(0)-f(1)\big)+\frac{B_2(\vartheta)}{2N}\big(f'(1)-f'(0)\big)+E,
\end{equation}
with $|E|\le\frac{\sqrt3}{216}N^{-2}\big(|f''(0)|+|f''(1)|+\int_0^1|f'''|\big)$.
\end{lemma}

\begin{proof}
Let $g(t)=f(t/N)$ on $[0,N]$ and $\psi(t)=\tilde B_1(t-\vartheta)$. The function $\psi$ has derivative $1$ except for jumps of $-1$ at the points $m+\vartheta$, $0\le m<N$, and $\psi(0)=\psi(N)=\frac12-\vartheta$. Integrating by parts,
\[
\int_0^Ng'\psi=g(N)\psi(N)-g(0)\psi(0)-\int_0^Ng+\sum_{m=0}^{N-1}g(m+\vartheta).
\]
Since $\tilde B_2'=2\tilde B_1$, $\tilde B_3'=3\tilde B_2$, $\tilde B_2(-\vartheta)=B_2(\vartheta)$ and $\tilde B_3(-\vartheta)=-B_3(\vartheta)$, two further integrations by parts give $\int_0^Ng'\psi=\frac{B_2(\vartheta)}2(g'(N)-g'(0))+\frac{B_3(\vartheta)}6(g''(N)-g''(0))+\frac16\int_0^Ng'''(t)\tilde B_3(t-\vartheta)\,dt$. With $g^{(k)}(t)=N^{-k}f^{(k)}(t/N)$ and $|\tilde B_3|,|B_3|\le\frac{\sqrt3}{36}$ this is \eqref{eq:EM}. This is the method of \cite{Apo99}.
\end{proof}

\begin{proposition}[Euler--Maclaurin representation]\label{prop:EMrep}
Let $1\le h\le6$, $v=\lambda-i\eta$ with $\lambda>0$ and $|\eta|<\frac{2\pi}7$, and $X_j(x):=\zeta_7^{hj}e^{-vx}$. Then
\begin{equation}\label{eq:EMrep}
P_n\big(\zeta_7^he^{-v/(7n)}\big)=\exp\Big(n\mathcal G(v)-\frac v{28n}+\mathsf C_h(v)+\frac{\mathsf b_h(v)}n+\mathsf E_h(v)\Big),
\end{equation}
where, with the principal logarithm,
\begin{align*}
\mathsf C_h(v)&=\sum_{j=1}^6\Big(\frac12-\frac j7\Big)\Big(\operatorname{Log}(1-\zeta_7^{hj})-\operatorname{Log}\big(1-X_j(1)\big)\Big),\\
\mathsf b_h(v)&=\frac v2\sum_{j=1}^6B_2\Big(\frac j7\Big)\frac{X_j(1)}{1-X_j(1)},
\end{align*}
and $|\mathsf E_h(v)|\le\frac{\sqrt3}{216n^2}\sum_{j=1}^6\big(|f_j''(0)|+|f_j''(1)|+\int_0^1|f_j'''|\big)$, $f_j''=-\frac{v^2X_j}{(1-X_j)^2}$, $f_j'''=\frac{v^3X_j(1+X_j)}{(1-X_j)^3}$. For real $v=\lambda$, $|e^{\mathsf C_h(\lambda)}|=1$.
\end{proposition}

\begin{proof}
Put $q=\zeta_7^he^{-v/(7n)}$, $|q|<1$, and $\log P_n(q):=\sum_{k\le7n,7\nmid k}\operatorname{Log}(1-q^k)$. Writing $k=7m+j$ ($0\le m<n$, $1\le j\le6$), $q^k=X_j(\frac{m+j/7}n)$, so $\log P_n(q)=\sum_j\sum_mf_j(\frac{m+j/7}n)$ with $f_j(x)=\operatorname{Log}(1-X_j(x))$; here $\re(1-X_j(x))>0$ for $x\in[0,1]$. Apply Lemma~\ref{lem:EM} with $N=n$, $\vartheta=j/7$. First, $\sum_jf_j(x)$ and $\mathcal L(vx)$ are continuous in $x$, differ by an element of $2\pi i\Z$ (since $\prod_j(1-\zeta_7^{hj}y)=\frac{1-y^7}{1-y}$) and agree at $x=0$ (the arguments of $1-\zeta_7^{hj}$ cancel in pairs $j\leftrightarrow7-j$); hence $\sum_j\int_0^1f_j=\int_0^1\mathcal L(vx)\,dx=\mathcal G(v)$. The terms with $\frac12-\frac j7$ give $\mathsf C_h(v)$. Since $f_j'(x)=vX_j/(1-X_j)$, the terms with $B_2$ give $\mathsf b_h(v)/n-\frac{v}{2n}\sum_jB_2(\frac j7)\frac{\zeta_7^{hj}}{1-\zeta_7^{hj}}$, and the last sum equals $\frac1{14}$: write $\frac{x}{1-x}=-\frac12+\frac i2\cot\frac{\arg x}2$ for $|x|=1$; the cotangent terms cancel because $B_2(\frac j7)=B_2(\frac{7-j}7)$, and $\sum_{j=1}^6B_2(\frac j7)=\frac{91}{49}-\frac{21}7+1=-\frac17$. Finally, for real $v$ the summands of $\re\mathsf C_h$ for $j$ and $7-j$ cancel.

\emph{Extension.} The hypothesis $\lambda>0$ was used only to ensure that $1-X_j(x)\notin(-\infty,0]$ for $x\in[0,1]$. This holds for every $v$ with $|\im v|<\frac{2\pi}7$, because $\arg X_j(x)\equiv\frac{2\pi hj}7-x\im v\not\equiv0\pmod{2\pi}$; likewise $\sum_{j\le6}e^{-jvx}\ne0$ there. Hence, with $\log P_n(q):=\sum_{k}\operatorname{Log}(1-q^k)$, the function $\mathsf E_h$ defined by \eqref{eq:EMrep} extends holomorphically to the strip $|\im v|<\frac{2\pi}7$ (including $\re v\le0$), and the bound for $|\mathsf E_h|$ holds on the whole strip. This is used for the Cauchy estimates in Proposition~\ref{prop:P2}, whose discs meet $\re v<0$ when $\lambda<0.05$. (The programs use the constant $\frac1{120}$, which is larger than $\frac{\sqrt3}{216}$.)
\end{proof}

\paragraph{The peak integrals in Phase 2.} Let $d$ satisfy \eqref{eq:Drange}, $\lambda:=\lambda'_d\le\frac34$, $\mathsf D=\mathsf D'_d$, and let $\mathsf a,\mathfrak M,\phi$ be as in \eqref{eq:aM}. By \eqref{eq:EMrep} and $n\mathcal G(v)-\frac v{28n}+\frac{dv}{7n}=n(\mathcal G(v)+\mathsf Dv)$, the major arc $|\eta|\le\frac34$ at $\zeta_7^h$ contributes
\begin{equation}\label{eq:IhP2}
\mathcal I_h=\mathfrak M\,\zeta_7^{-h\rho}\sqrt{\frac{\mathsf a}{2\pi}}\int_{-3/4}^{3/4}e^{\phi(\eta)}\Theta'_h(\lambda-i\eta)\,d\eta,\qquad \Theta'_h:=\exp\Big(\mathsf C_h+\frac{\mathsf b_h}n+\mathsf E_h\Big),
\end{equation}
and the main sums are $\mathcal S'_\rho(\lambda):=\sum_{h=1}^6\zeta_7^{-h\rho}e^{\mathsf C_h(\lambda)}$ (real, by conjugation $h\leftrightarrow7-h$). For $\lambda\to0$, $\mathsf C_h\to0$ and $\mathcal S'_\rho\to6$ for $\rho=0$, $\to-1$ otherwise; the main sum $\mathcal S'_5$ changes sign at $\lambda\approx0.496$ (see \S\ref{ssec:position}).

For the minor arcs we use majorants of $\log|1-z|$ by trigonometric polynomials.

\begin{lemma}[trigonometric majorants; cf.\ {\cite[Ch.~I]{Kat}}, {\cite{Vaa85}}, {\cite{LV99}}]\label{lem:trigmaj}
Let $T(\varphi)=c_0+\sum_{m=1}^Mc_m\cos(m\varphi)$ satisfy $T(\varphi)\ge\log|2\sin\frac\varphi2|$ for all $\varphi\in(0,2\pi)$. Then for $|q|<1$
\begin{equation}\label{eq:trigmaj}
\log|P_n(q)|\le6nc_0+\sum_{m=1}^Mc_m\re E_m(q),\qquad E_m(q):=\sum_{\substack{k\le7n\\7\nmid k}}q^{mk},
\end{equation}
and $E_m(q)=\big(1-q^{7nm}\big)\mathcal Q(z_m)$ for $q^m=e^{-z_m}$, with $\mathcal Q$ as in \eqref{eq:QPsi}.
\end{lemma}

\begin{proof}
For $0\le r<1$ the Poisson kernel $P_r(\varphi)=\frac{1-r^2}{1-2r\cos\varphi+r^2}=\sum_{m\in\Z}r^{|m|}e^{im\varphi}$ is positive \cite[Ch.~I]{Kat}. The function $L(\varphi)=\log|2\sin\frac\varphi2|$ is integrable with Fourier series $-\sum_{m\ge1}\frac{\cos m\varphi}m$ \cite[Ch.~I]{Zyg}, so $(P_r\ast L)(\varphi)=-\sum_m\frac{r^m\cos m\varphi}m=\log|1-re^{i\varphi}|$, while $(P_r\ast T)(\varphi)=c_0+\sum_mc_mr^m\cos m\varphi$. Since $P_r\ge0$ and $T\ge L$, $\log|1-re^{i\varphi}|\le c_0+\sum_mc_mr^m\cos m\varphi$. Apply this to each factor $1-q^k$ of $P_n$ ($6n$ factors) and sum. The closed form of $E_m$ is a geometric sum.
\end{proof}

We use two majorants, of degrees $M=6$ and $M=24$, with $c_0=0.099031$ and $c_0=0.027736$; all their coefficients are listed in Table~\ref{tab:majcoef}. The program \texttt{cert\_minor2.cpp} works with the binary64 numbers nearest to these decimals; the certified statements below (the inequality $T\ge\log|2\sin\frac\varphi2|$ and Proposition~\ref{prop:minorP2}) are statements about these binary64 coefficients, and each zone uses its indicated majorant. (The constant $c_0$ cannot be smaller than $\frac{\log2}{M+1}$, by evaluating at the points $\varphi=\frac{(2j+1)\pi}{M+1}$.) Majorants of this kind go back to the extremal problems of Beurling and Selberg; extremal majorants of the logarithm, and the resulting Erd\H{o}s--Tur\'an-type inequalities for products $\prod_m|z-e^{2\pi ix_m}|$, are constructed in \cite{Ler98}, \cite{LV99}, see also \cite{Vaa85}, \cite{CV10}. Our numerically chosen majorants exceed the lower bound $\frac{\log2}{M+1}$ by less than $1.1\cdot10^{-5}$. The inequality $T\ge\log|2\sin\frac\varphi2|$ is certified by interval arithmetic with a mean-value form on $4096$ subintervals of $[0.01,\pi]$, recursively bisected where necessary, and by monotonicity on $(0,0.01]$.

\begin{table}[ht]
\centering\small
\caption{The coefficients $c_m$ of the two majorants $T(\varphi)=c_0+\sum_{m=1}^Mc_m\cos(m\varphi)$ of Lemma~\ref{lem:trigmaj} (each entry denotes the nearest binary64 value).}\label{tab:majcoef}
\begin{tabular}{rllrlrl}
\toprule
$m$ & $M=6$ & $M=24$ & $m$ & $M=24$ & $m$ & $M=24$\\
\midrule
0 & $0.099031$ & $0.027736$ & 9 & $-0.0686757858$ & 18 & $-0.0172498100$ \\
1 & $-0.8256582432$ & $-0.9466536120$ & 10 & $-0.0583795976$ & 19 & $-0.0143699112$ \\
2 & $-0.3421190779$ & $-0.4485547187$ & 11 & $-0.0500091925$ & 20 & $-0.0116922381$ \\
3 & $-0.1865334656$ & $-0.2836070093$ & 12 & $-0.0430605977$ & 21 & $-0.0091698340$ \\
4 & $-0.1100785355$ & $-0.2018193765$ & 13 & $-0.0371882683$ & 22 & $-0.0067803914$ \\
5 & $-0.0632073191$ & $-0.1532258236$ & 14 & $-0.0321451983$ & 23 & $-0.0044712898$ \\
6 & $-0.0290752298$ & $-0.1211563541$ & 15 & $-0.0277495824$ & 24 & $-0.0022209851$ \\
7 &  & $-0.0984811603$ & 16 & $-0.0238686040$ & &  \\
8 &  & $-0.0816472538$ & 17 & $-0.0203949817$ & &  \\
\bottomrule
\end{tabular}
\end{table}

To evaluate \eqref{eq:trigmaj} near a pole of $\mathcal Q(z_m)$ we use the expansion
\begin{equation}\label{eq:Qpole}
\mathcal Q(z)=\frac{\varrho_k}{z-\frac{2\pi ik}7}+R_k(z),\qquad \varrho_k=\begin{cases}\frac67,&7\mid k,\\-\frac17,&7\nmid k,\end{cases}\qquad |R_k(z)|\le K_G:=1.873
\end{equation}
on the box $|\re z|\le0.3$, $|\im z-\frac{2\pi k}7|\le\frac\pi7$; the bound for $R_k$ is certified on the boundary of the box and extended by the maximum principle. Write $q=e^{-u+i\theta}$, $u=\lambda/(7n)$, and let $\theta_0=\frac{2\pi k}{7m}$ be the pole of $\mathcal Q(z_m)$ nearest to $\theta$, $Y:=7n(\theta-\theta_0)$. Then $z_m+\frac{2\pi ik}7=\frac m{7n}(\lambda-iY)$, where $-\frac{2\pi ik}7$ is a pole of $\mathcal Q$ with residue $\varrho_{-k}=\varrho_k$, and $1-q^{7nm}=1-e^{-m(\lambda-iY)}$; so
\begin{equation}\label{eq:Empole}
\frac1n\re E_m(q)=7\varrho_k\,g_m(\lambda,Y)+O^\ast\Big(\frac{2K_G}n\Big),
\end{equation}
with $g_m(\lambda,Y):=\re\frac{1-e^{-m(\lambda-iY)}}{m(\lambda-iY)}=\int_0^1e^{-m\lambda t}\cos(mYt)\,dt$,
where $O^\ast(x)$ denotes a quantity of modulus at most $x$; moreover $|\frac1nE_m|\le\frac{12}{m|Y|}+\frac{2K_G}n$ in any case.

\begin{proposition}[Phase 2 minor arcs]\label{prop:minorP2}
Let $n\ge1001$, $0<\lambda\le\frac34$, $u=\lambda/(7n)$, and let $\theta$ satisfy $|\theta-\frac{2\pi h}7|\ge\frac{3}{4\cdot7n}$ for $h=1,\dots,6$. Then
\[
\log\big|P_n(e^{-u+i\theta})\big|\le n\big(\mathcal G(\lambda)-\gamma_\ast\big),\qquad \gamma_\ast:=0.0569 .
\]
\end{proposition}

\begin{proof}
Put $Y_A=\frac34$, $Y_F=100$, $R=60$. We distinguish three cases; in each, the right-hand side of \eqref{eq:trigmaj}, divided by $n$, is bounded using \eqref{eq:Empole}, and compared with a lower bound for $\mathcal G(\lambda)$.

\emph{Fine zone:} $\theta=\frac{2\pi h}7+\frac Y{7n}$ with $1\le h\le6$ and $Y_A\le|Y|\le Y_F$. We use $M=24$. For every $m\le24$ the nearest pole is $\theta_0=\frac{2\pi h}7$ (with $k=mh$), the box conditions hold since $\frac{24\cdot0.75}{7n}\le0.3$ and $\frac{24Y_F}{7n}\le\frac\pi7$, and $7\varrho_k=6$ if $7\mid m$ and $-1$ otherwise. So $\frac1n\log|P_n|\le6c_0+\sum_mc_m\,7\varrho_k\,g_m(\lambda,Y)+\frac{2K_G}n\sum_m|c_m|$.

\emph{Coarse zone, case A:} $\theta$ is within $R/(7n)$ of a point $\theta_0=2\pi\frac ac$ ($\gcd(a,c)=1$) that is a pole of $\mathcal Q(z_m)$ for some $m\le6$, i.e.\ $c\mid7m$, and $c\ne7$. We use $M=6$. For the \emph{aligned} $m$ (those with $c\mid7m$) we use \eqref{eq:Empole} with $Y=7n(\theta-\theta_0)$, $|Y|\le R$, and $7\varrho_k=6$ if $c\mid m$, $-1$ otherwise. For the other $m$, the nearest pole of $\mathcal Q(z_m)$ is at distance at least $\frac{2\pi\sigma_c}{420}-\frac R{7n}$ from $\theta$, where $\sigma_c/420$ is the minimum over reduced $a/c$ of the circular distance to any distinct pole fraction of denominator dividing $7m$ for some $m\le6$; this gives $|\frac1nE_m|\le\frac{12}{m\,Y_c}+\frac{2K_G}n$ with $Y_c=7n\frac{2\pi\sigma_c}{420}-R$. The case $c=7$ does not occur outside the fine zone and the major arcs, since $R<Y_F$.

\emph{Coarse zone, case B:} all other $\theta$. Then every $m\le6$ has $|Y|\ge R$, and $\frac1n\log|P_n|\le6c_0+\sum_{m\le6}|c_m|\frac{12}{mR}+\frac{2K_G}n\sum_m|c_m|$.

The program \texttt{cert\_minor2.cpp} evaluates these bounds on $150$ cells of $\lambda\in[0,\frac34]$ (with $Y$ on covering grids with nominal steps at most $0.1$, using the closed form of $g_m$ when the lower endpoint for $|m(\lambda-iY)|$ is at least $1/2$, and otherwise the series through degree $30$ with tail at most $r^{31}/(32!\,(1-r))$ for the checked upper endpoint $r<1$) and compares them with $\mathcal G(\lambda)\ge\mathcal G(l_2)$, where $\mathcal G(l_2)$ is bounded below by the midpoint rule for the convex function $t\mapsto\mathcal L(tl_2)$ (Hermite--Hadamard inequality \cite[Ch.~1]{NP06}). The computation uses the unrounded upper bound for $K_G$ from the boundary boxes. The smallest certified cell margin is at least $0.0655$ and occurs in the fine zone on the cell with right endpoint $3/4$; we use $\gamma_\ast=0.0569$. All $n$-dependent terms ($\frac{2K_G}n$, and $Y_c$, which increases with $n$) are evaluated at $n=1001$, so the bound holds for every $n\ge1001$.
\end{proof}

Let $c_-$, $c_+$, $\hat c_-$ and $\hat c_+$ be the binary64 numbers nearest to $0.47$, $0.52$, $0.465$ and $0.525$, respectively; they are the end points with which the programs treat residue~$5$ near its sign change (Proposition~\ref{prop:P2} below for $\lambda\notin(c_-,c_+)$, Proposition~\ref{prop:crossing} for $\lambda\in[\hat c_-,\hat c_+]$). The rounding to binary64 goes in different directions:
\begin{equation}\label{eq:cpm}
0.465<\hat c_-<c_-<0.47<0.52<c_+<\hat c_+ ;
\end{equation}
in particular $(c_-,c_+)\subset[\hat c_-,\hat c_+]$, which is what Corollary~\ref{cor:onechange} needs.

In Proposition~\ref{prop:P2} and in \S\ref{ssec:res5}, let $\eta_T:=5404319552844595/2^{54}$, the binary64 number nearest to $3/10$. The two tail intervals meet at $\eta_T$.

\begin{proposition}[Phase 2 major arcs]\label{prop:P2}
Let $n\ge1001$ and let $d$ satisfy \eqref{eq:Drange} with $\lambda'_d\le\frac34$. If $d\equiv5\pmod7$, assume in addition $\lambda'_d\notin(c_-,c_+)$. Then $a_d(n)\ne0$ and $a_d(n)$ has the sign of $\mathcal S'_\rho(\lambda'_d)$, which is positive for $\rho=0$, negative for $\rho\in\{1,2,3,4,6\}$, positive for $\rho=5$ and $\lambda'_d\ge c_+$, and negative for $\rho=5$ and $\lambda'_d\le c_-$.
\end{proposition}

\begin{proof}
The argument is that of Proposition~\ref{prop:P1crit}, with $\Theta'_h$ in place of $\Theta^\ast_h$, $\Theta^{\rm main}_h=e^{\mathsf C_h(\lambda)}$, $\mathcal J_0=0$ and, by Proposition~\ref{prop:minorP2} and \eqref{eq:minortriv}, $\mathcal J_{\rm m}=7n\sqrt{2\pi\mathsf a}\,e^{-n\gamma_\ast+\lambda/(28n)}$. The program \texttt{cert\_major2.cpp} verifies $\mathsf a_{\rm eff}>0$, \eqref{eq:P1signs} and \eqref{eq:P1crit} on $150$ cells covering $[0,\frac34]$ (for $\rho=5$ on the cells outside $(c_-,c_+)$; $c_-$ and $c_+$ are cell end points); the window satisfies $\eta_0\le0.19<\frac34$, so it lies in the major arc. The bounds are: $\mathcal P_h=e^{|\mathsf b_h|/n+|\mathsf E_h|}-1$; $D_1$, $D_2$ from the derivatives of $\mathsf C_h$, $\mathsf b_h$ (explicit sums over $j$) and of $\mathsf E_h$ (Cauchy's inequalities on discs of radius $0.05$); the tail $\eta_0\le|\eta|\le\eta_T$ by the Gaussian bound with $\mathsf a_1$ as in Lemma~\ref{lem:unif}(a); for the two tail ranges on the side $\eta\ge0$ use
\[
 B_h=\sup_{0\le\eta\le3/4}|\Theta'_h(\lambda-i\eta)|.
\]
This covers the moving lower endpoint $\eta_0(n)=\bar\eta_0\sqrt{1001/n}$.
By \eqref{eq:EMrep}, $\Theta'_{7-h}(\bar v)=\overline{\Theta'_h(v)}$,
so the opposite side for index $h$ is bounded using $B_{7-h}$.
The weight $e^{\re\phi}$ is even. Thus the sum of the two-sided bounds uses
$\sum_h(B_h+B_{7-h})=2\sum_h B_h$ times the corresponding one-sided weight integral.
Only the sum over $h$ enters \eqref{eq:P1crit}.
For the tail $\eta_T\le|\eta|\le\frac34$ we bound this integral by $90$ cells with $\re\phi\le-n\,\mathrm{gap}$, where $\mathrm{gap}\le\int_0^1(\mathcal L(t\lambda)-\re\mathcal L(tv))\,dt$ is obtained from the midpoint rule with $50$ nodes, its error bound $(\lambda^2+|v|^2)\sup|\mathcal L''|/(24\cdot50^2)$ and a Lipschitz bound in $\eta$ (with $\sup|\mathcal L'|\le9.34$, $\sup|\mathcal L''|\le101.72$ on $\{x-iy:0\le x\le\frac34,|y|\le\frac34\}$, certified). Uniformity in $n\ge1001$: $1/n$ enters $\Theta'_h$ through $\mathsf b_h/n$, which is enclosed with $1/n\in[0,\frac1{1001}]$; $|\mathsf E_h|\propto n^{-2}$; the tail cells satisfy $n\,\mathrm{gap}\ge15$ at $n=1001$, so $\sqrt n\,e^{-n\,\mathrm{gap}}$ decreases; $n^{3/2}e^{-n\gamma_\ast}$ decreases; and (a) of Lemma~\ref{lem:unif} applies verbatim. The resulting ratios are listed in Table~\ref{tab:P2}.
\end{proof}

\begin{table}[ht]
\centering\small
\caption{Phase 2 certificate (Proposition~\ref{prop:P2}): largest ratio of the right-hand side to the left-hand side of \eqref{eq:P1crit} over the $150$ cells of $[0,\frac34]$ (upper bounds); for $\rho=5$ only the cells outside $(c_-,c_+)$.}\label{tab:P2}
\begin{tabular}{lccccccc}
\toprule
residue & $0$ & $1$ & $2$ & $3$ & $4$ & $5$ & $6$\\
\midrule
max.\ ratio $\le$ & $0.0008$ & $0.0044$ & $0.0044$ & $0.0061$ & $0.0066$ & $0.1443$ & $0.0138$\\
\bottomrule
\end{tabular}
\end{table}

\subsection{Residue 5 near its sign change}\label{ssec:res5}

At $\lambda_5\approx0.496$ the main sum $\mathcal S'_5$ vanishes, and a first-order analysis cannot decide the sign of $a_d(n)$. Instead we show that the sign can change only once, by an exact identity and a second-order expansion of a related coefficient.

\begin{lemma}\label{lem:r5identity}
For $d\ge7$ and real $t$, put $c_d(t):=[q^d]\,(1-q^7-t)P_n(q)$. Then $(1-t)\,a_d(n)=a_{d-7}(n)+c_d(t)$.
\end{lemma}

\begin{proof}
$[q^d](1-q^7-t)P_n=a_d-a_{d-7}-ta_d$.
\end{proof}

The estimate of $c_d(\lambda/n)$ in Proposition~\ref{prop:crossing} below is a sum of eight terms, the expansion \eqref{eq:cdexp}. The certificate evaluates them at $n=1001$; the next lemma shows that this covers every $n\ge1001$, although the window of the expansion moves with $n$.

\begin{lemma}[the crossing estimate is uniform in $n$]\label{lem:unifcross}
Let $[l_1,l_2]\subset[\hat c_-,\hat c_+]$ be a cell (with $\hat c_\pm$ as in \eqref{eq:cpm}), $n_0:=1001$, and let $\bar\eta_0$ satisfy
\begin{equation}\label{eq:etabarhyp}
\bar\eta_0\sqrt{n_0\,\mathcal G''(\lambda)}\ge5\ \text{ for }\lambda\in[l_1,l_2]\qquad\text{and}\qquad\bar\eta_0\le\eta_T .
\end{equation}
For $n\ge n_0$ put
\begin{equation}\label{eq:t0eta0n}
t_0(n):=\sqrt{25+2\log(n/n_0)},\qquad \eta_0(n):=\bar\eta_0\,\sqrt{\frac{n_0}{n}}\;\frac{t_0(n)}5 .
\end{equation}
For $\lambda\in[l_1,l_2]$ write $\alpha:=\mathcal G''(\lambda)$, so that $\mathsf a=n\alpha$, and put $t_0(\lambda,n):=\eta_0(n)\sqrt{n\alpha}$. Let $\mathsf m_3,\mathsf m_4,\mathsf m_5$ bound $|\mathcal G'''|,|\mathcal G''''|,|\mathcal G^{(5)}|$ on the window $W:=\{\lambda'-i\eta:\lambda'\in[l_1,l_2],\ |\eta|\le\bar\eta_0\}$, and let $B_0,B_1,B_2,b_1,B_T$, $\theta_{h,j}$ and $\theta^W_{h,j}$ be numbers, independent of $n$, such that for every $n\ge n_0$ and every $\lambda\in[l_1,l_2]$
\begin{equation}\label{eq:unifconsts}
\begin{gathered}
|\mathcal S'^{(k)}(\lambda)|\le B_k\ \,(k\le2),\qquad \mathcal S'^{(1)}(\lambda)\ge b_1,\qquad \sum_{h=1}^6\sup_{0\le\eta\le3/4}|\Theta'_h(\lambda-i\eta)|\le B_T,\\
|\Theta_h'^{(j)}(\lambda)|\le\theta_{h,j}\ \,(j\le3),\qquad \sup_{v\in W}|\Theta_h'^{(j)}(v)|\le\theta^W_{h,j}\ \,(j\le4),
\end{gathered}
\end{equation}
where $\mathcal S'^{(k)}:=\sum_h\zeta_7^{-5h}\Theta_h'^{(k)}(\lambda)$ as in Proposition~\ref{prop:crossing}. Since $\Theta'_{7-h}(\bar v)=\overline{\Theta'_h(v)}$ (proof of Proposition~\ref{prop:P2}), the sup in $B_T$, taken over $\eta\ge0$ only, also gives $\sum_{h=1}^6|\Theta'_h(\lambda-i\eta)|\le B_T$ for every $|\eta|\le\frac34$.
\begin{enumerate}[label=\textup{(\alph*)},nosep,leftmargin=*]
\item $t_0(\lambda,n)\ge t_0(n)\ge5$, and $\eta_0(n)$ is decreasing in $n$, with $\eta_0(n_0)=\bar\eta_0\le\eta_T$. Hence the window $\{\lambda-i\eta:|\eta|\le\eta_0(n)\}$ is contained in $W$ and in $\{|\eta|\le\eta_T\}$. Numbers as in \eqref{eq:unifconsts} are obtained from enclosures at $\lambda$, on $W$ and on $|\eta|\le\frac34$ in which $1/n$ is replaced by the interval $[0,\frac1{n_0}]$ inside $\Theta'_h$, and $|\mathsf E_h|$ and its derivatives by their bounds at $n_0$.
\item $\alpha_{\rm e}(n):=\mathsf a_{\rm eff}(n)/n=\alpha-\frac1{12}\mathsf m_4\eta_0(n)^2$ is nondecreasing in $n$.
\item Let $\mathsf m_{4,T}$ bound $|\mathcal G''''|$ on $\{\lambda-i\eta:\lambda\in[l_1,l_2],|\eta|\le\eta_T\}$, put $\alpha_2:=\alpha-\frac{\eta_T^2}{12}\mathsf m_{4,T}$ and $\vartheta:=n_0\bar\eta_0^2\alpha_2/25$. Then $n\alpha_2\eta_0(n)^2=\vartheta\,t_0(n)^2$. If $\alpha_2\ge0$, then $\vartheta\ge\alpha_2/\alpha$.
\end{enumerate}
Consequently, if
\begin{equation}\label{eq:unifcrosspos}
b_1>0\qquad\text{and}\qquad\alpha_{\rm e}(n_0)=\alpha-\tfrac1{12}\mathsf m_4\bar\eta_0^2>0\ \text{ for }\lambda\in[l_1,l_2],
\end{equation}
and
\begin{equation}\label{eq:unifcrosshyp}
\begin{gathered}
\frac{\alpha_2}{\alpha}\ge\frac12\ \ (\lambda\in[l_1,l_2]),\qquad n_0\gamma_\ast\ge\frac72,\\
n_0\,\mathrm{gap}_j\ge\frac32\ \text{ for every tail cell $j$ of }[\eta_T,\tfrac34]\text{ (Proposition~\ref{prop:P2})},
\end{gathered}
\end{equation}
then each of the seven error terms on the right-hand side of \eqref{eq:cdexp}, multiplied by $n^2$, is bounded in modulus by an explicit function of $n$, built from $\lambda$, $\alpha$, $\mathcal G'''(\lambda)$, $\mathsf m_3,\mathsf m_4,\mathsf m_5,\mathsf m_{4,T}$, $\bar\eta_0$ and the constants of \eqref{eq:unifconsts}, that is nonincreasing on $[n_0,\infty)$, and the modulus of the leading term, multiplied by $n^2$, is bounded below by a positive number independent of $n$; the bounds are listed in Table~\ref{tab:unifcross}. In particular, if the lower bound for its modulus exceeds the sum of the other bounds at $n=n_0$, then \eqref{eq:crosscrit} below holds for every $n\ge n_0$.
\end{lemma}

\begin{table}[ht]
\centering\small
\caption{Bounds for the terms of \eqref{eq:cdexp}, multiplied by $n^2$, for $n\ge n_0=1001$ and $\lambda$ in a cell (Lemma~\ref{lem:unifcross}). Notation: $\alpha=\mathcal G''(\lambda)$, $\alpha_{\rm e}=\alpha_{\rm e}(n)$; $B_k$, $b_1$, $B_T$, $\theta_{h,j}$, $\theta^W_{h,j}$ are the $n$-independent constants of \eqref{eq:unifconsts}; $\bar f_{h,k}(n)$ is defined in the proof; $Y_A=\frac34$, $c_2(n):=\frac{\lambda^2+Y_A^2}{2n^2}e^{\sqrt{\lambda^2+Y_A^2}/n}$, $\Delta_j$ the length of the $j$-th tail cell.}\label{tab:unifcross}
\footnotesize
\renewcommand{\arraystretch}{1.45}
\setlength{\tabcolsep}{4pt}
\begin{tabular}{>{\raggedright\arraybackslash}p{3.0cm}>{\raggedright\arraybackslash}p{6.7cm}>{\raggedright\arraybackslash}p{2.6cm}}
\toprule
term of \eqref{eq:cdexp} & bound for $n^2\times$ the modulus & for $n\ge n_0$\\
\midrule
$M_2\varepsilon_1\mathcal S'^{(1)}$ (leading) & $\ge\frac{1-\tau_2(5)}{\alpha}\,e^{-\lambda/n_0}\,b_1$ & constant\\
$\mathcal K\varepsilon_0\mathcal S'$ & $\Big(1+\big(\frac{\mathsf m_4}{8\alpha^2n}+\frac{5\mathsf m_3^2\alpha^{1/2}}{24n\alpha_{\rm e}^{7/2}}\big)(\alpha/\alpha_{\rm e})^{5/2}\Big)\frac{\lambda^2}2B_0$ & nonincreasing\\
$\frac{M_2}2(\varepsilon_0\mathcal S'^{(2)}+\varepsilon_2\mathcal S')$ & $\frac1{2n\alpha}\big(\frac{\lambda^2}2B_2+B_0\big)$ & $\propto n^{-1}$\\
$\kappa_3M_4(\varepsilon_0\mathcal S'^{(1)}+\varepsilon_1\mathcal S')$ & $\frac{|\mathcal G'''(\lambda)|}{2\alpha^2}\big(\frac{\lambda^2}{2n}B_1+B_0\big)$ & nonincreasing\\
$\mathcal R$ & $\sum_h\sum_{k=1}^4\frac1{k!}\,\bar f_{h,k}(n)\,(n\,E_k)$, each factor nonincreasing, $nE_k=O(n^{-1})$ & $O(n^{-1})$, nonincreasing\\
$\mathcal T_1$: $\eta_0(n)\le|\eta|\le\eta_T$ & $B_T\Big(\frac{2\sqrt{\alpha/2\pi}}{\alpha_2}\,e^{-12.5\vartheta}\,\sqrt n\,\big(\tfrac n{n_0}\big)^{-\vartheta}$ \newline $\phantom{B_T\Big(}+\,n^2c_2(n)\sqrt{\alpha/\alpha_2}\,\erfc\big(t_0(n)\sqrt{\vartheta/2}\big)\Big)$ & nonincreasing if $\vartheta\ge\frac12$\\
$\mathcal T_2$: $\eta_T\le|\eta|\le\frac34$ & $B_T\sqrt{\frac{2\alpha}\pi}\sum_j\Delta_j\big(Y_An^{3/2}+n^{1/2}\,n^2c_2(n)\big)e^{-n\,\mathrm{gap}_j}$ & nonincreasing if $n_0\mathrm{gap}_j\ge\frac32$\\
minor arcs & $2.01\cdot7\sqrt{2\pi\alpha}\;n^{7/2}e^{-n\gamma_\ast+\lambda/(28n)}$ & nonincreasing if $n_0\gamma_\ast\ge\frac72$\\
\bottomrule
\end{tabular}
\end{table}

\begin{proof}
(a) $t_0(\lambda,n)=\bar\eta_0\sqrt{n_0\alpha}\cdot t_0(n)/5\ge t_0(n)$ by the choice of $\bar\eta_0$. Next, $\eta_0(n)^2=\frac{n_0\bar\eta_0^2}{25}\,h(n)$ with $h(n)=\frac{25+2\log(n/n_0)}n$, and $h'(n)=\frac{2-25-2\log(n/n_0)}{n^2}<0$; in particular $\eta_0(n)\le\eta_0(n_0)=\bar\eta_0\le\eta_T$. The function $\Theta'_h=\exp(\mathsf C_h+\mathsf b_h/n+\mathsf E_h)$ depends on $n$ only through $\mathsf b_h/n$ and $\mathsf E_h$, and $|\mathsf E_h|$ is bounded by $n^{-2}$ times an $n$-free quantity (Proposition~\ref{prop:EMrep}); the Cauchy estimates for its derivatives use discs of fixed radius around $W$. So the enclosures described in (a) are valid for every $n\ge n_0$. (b) $\mathsf a_{\rm eff}=\mathsf a-\frac{n\mathsf m_4\eta_0^2}{12}=n\big(\alpha-\frac{\mathsf m_4}{12}\eta_0(n)^2\big)$, and $\eta_0(n)$ decreases. Under \eqref{eq:unifcrosspos}, $\alpha_{\rm e}(n)\ge\alpha_{\rm e}(n_0)>0$ for every $n\ge n_0$, so the powers of $\alpha_{\rm e}$ in the table are defined, and $\alpha/\alpha_{\rm e}(n)$ and $\alpha_{\rm e}(n)^{-p}$ $(p>0)$ are nonincreasing. (c) By \eqref{eq:t0eta0n}, $n\alpha_2\eta_0(n)^2=\alpha_2n_0\bar\eta_0^2\,t_0(n)^2/25$, and $n_0\bar\eta_0^2\alpha\ge25$. For $\alpha_2\ge0$, multiplying $n_0\bar\eta_0^2/25\ge1/\alpha$ by $\alpha_2$ gives $\vartheta\ge\alpha_2/\alpha$.

We now verify the table. Throughout, $\varepsilon_0\in[-\frac{\lambda^2}{2n^2},0]$, $|\varepsilon^{(k)}(v)|=e^{-\re v/n}n^{-k}\le n^{-k}$ for $k\ge1$, $M_2\le\frac1{\mathsf a}=\frac1{n\alpha}$, $M_4\le\frac3{\mathsf a^2}$, $M_2\ge\frac{1-\tau_2(t_0(\lambda,n))}{\mathsf a}\ge\frac{1-\tau_2(5)}{n\alpha}$ (Lemma~\ref{lem:window2}; $\tau_2$ is decreasing), $\kappa_3=\frac n6\mathcal G'''(\lambda)$, the bounds \eqref{eq:unifconsts}, and
\[
|\mathcal K|\le1+\Big(\frac{n\mathsf m_4}{8\mathsf a^2}+\frac{15}2\,\mathsf k_3^2\,\frac{\sqrt{\mathsf a}}{\mathsf a_{\rm eff}^{7/2}}\Big)\mathsf r^5,\qquad\mathsf r^2=\alpha/\alpha_{\rm e}(n),
\]
because $\mathcal K\le\mathcal K_+$, and $\mathcal K\ge\mathcal K_-\ge-\big(\frac{n\mathsf m_4}{8\mathsf a^2}+\frac{15}2\mathsf k_3^2\frac{\sqrt{\mathsf a}}{\mathsf a_{\rm eff}^{7/2}}\big)$ since $\erfc\le1$ (Lemma~\ref{lem:window}; $\mathsf r\ge1$).
\begin{itemize}[nosep,leftmargin=*]
\item \emph{Leading term:} since $\mathcal S'^{(1)}\ge b_1>0$, $n^2M_2\varepsilon_1\mathcal S'^{(1)}\ge n^2\,\frac{1-\tau_2(5)}{n\alpha}\,\frac{e^{-\lambda/n}}n\,b_1$, and $e^{-\lambda/n}\ge e^{-\lambda/n_0}$.
\item \emph{The three main-term corrections:} insert the bounds above and $|\mathcal S'^{(k)}|\le B_k$; $\frac{n\mathsf m_4\mathsf r^5}{8\mathsf a^2}=\frac{\mathsf m_4}{8\alpha^2n}(\alpha/\alpha_{\rm e})^{5/2}$ and $\frac{15}2\mathsf k_3^2\frac{\sqrt{\mathsf a}}{\mathsf a_{\rm eff}^{7/2}}\mathsf r^5=\frac{5\mathsf m_3^2\alpha^{1/2}}{24n\alpha_{\rm e}^{7/2}}(\alpha/\alpha_{\rm e})^{5/2}$ (with $\mathsf k_3=\frac n6\mathsf m_3$) are nonincreasing by (b). The term $n^2|\kappa_3|M_4\varepsilon_1|\mathcal S'|\le\frac{|\mathcal G'''|}{2\alpha^2}B_0$ has the displayed $n$-independent upper bound.
\item \emph{Window remainder:} by Lemma~\ref{lem:window2}, $|\mathcal R|\le\sum_h\big(|f_1|E_1+\frac12|f_2|E_2+\frac16|f_3|E_3+\frac1{24}F_4E_4\big)$ with $f=\Theta'_h\varepsilon$, so $n^2|\mathcal R|\le\sum_h\sum_{k=1}^4\frac1{k!}\,(n|f_k|)(nE_k)$ (with $F_4$ in place of $|f_4|$). By Leibniz' rule and \eqref{eq:unifconsts}, $n|f_k|\le\bar f_{h,k}(n):=\sum_j\binom kj\theta_{h,j}\,e_{k-j}(n)$ for $k\le3$ and $nF_4\le\bar f_{h,4}(n):=\theta^W_{h,4}\,\bar e_0(n)+\sum_{j<4}\binom4j\theta^W_{h,j}\,e_{4-j}(n)$, where $e_0(n):=\frac{\lambda^2}{2n}\ge n|\varepsilon_0|$, $e_i(n):=n^{1-i}\ge n|\varepsilon^{(i)}|$ $(i\ge1)$ and $\bar e_0(n):=\eta_0(n)+\frac{\lambda^2+\eta_0(n)^2}{2n}e^{\sqrt{\lambda^2+\eta_0(n)^2}/n}\ge n\sup_{|\eta|\le\eta_0(n)}|\varepsilon|$ (by \eqref{eq:epswindow} below); all of these are nonincreasing in $n$ (for $\bar e_0$ by (a)). For the $E_k$ we use $\langle p\rangle_c=\sqrt{\mathsf a/c}\,(p-1)!!\,c^{-p/2}$ ($p$ even) with $c\in\{n\alpha,n\alpha_{\rm e}\}$; this gives
\[
\begin{aligned}
nE_1&=\frac1n\Big(\frac{105\,\mathsf m_3\mathsf m_4}{144}\,\frac{(\alpha/\alpha_{\rm e})^{1/2}}{\alpha_{\rm e}^4}+\frac{945\,\mathsf m_3^3}{1296\,\alpha^5}+\frac{\mathsf m_5}{8\alpha^3}\Big),\\
nE_2&=\frac1n\Big(\frac{105\,\mathsf m_3^2}{72}\,\frac{(\alpha/\alpha_{\rm e})^{1/2}}{\alpha_{\rm e}^4}+\frac{5\,\mathsf m_4}{8}\,\frac{(\alpha/\alpha_{\rm e})^{1/2}}{\alpha_{\rm e}^3}\Big),\\
nE_3&=\frac1n\cdot\frac{5\,\mathsf m_3}2\,\frac{(\alpha/\alpha_{\rm e})^{1/2}}{\alpha_{\rm e}^3},\qquad
nE_4=\frac1n\cdot\frac{3\,(\alpha/\alpha_{\rm e})^{1/2}}{\alpha_{\rm e}^2},
\end{aligned}
\]
all of the form $\frac1n\times$(a nonincreasing function of $n$), by (b).
\item \emph{Inner tail} $\eta_0(n)\le|\eta|\le\eta_T$: there $\re\phi(\eta)\le-\frac12n\alpha_2\eta^2$ (as in the proof of Lemma~\ref{lem:window}, with $\mathsf m_{4,T}$), $|\varepsilon|\le\frac{|\eta|}n+c_2(n)$ by \eqref{eq:epswindow}, and $\sum_h|\Theta'_h|\le B_T$ there (by the remark after \eqref{eq:unifconsts}, $B_T$ bounds the sum at every $|\eta|\le\frac34$, so it covers the tail for every $n$, which begins at $\eta_0(n)\le\bar\eta_0$). Both sides $\pm\eta$ contribute, so this part is at most
\[
\begin{aligned}
&B_T\sqrt{\frac{n\alpha}{2\pi}}\cdot2\int_{\eta_0(n)}^\infty e^{-n\alpha_2\eta^2/2}\Big(\frac\eta n+c_2(n)\Big)d\eta\\
&\qquad=B_T\Big(\frac{2\sqrt{\alpha/2\pi}}{n^{3/2}\alpha_2}e^{-n\alpha_2\eta_0(n)^2/2}+c_2(n)\sqrt{\frac\alpha{\alpha_2}}\erfc\Big(\eta_0(n)\sqrt{\frac{n\alpha_2}2}\Big)\Big).
\end{aligned}
\]
By (c), $n\alpha_2\eta_0(n)^2/2=\vartheta(12.5+\log(n/n_0))$; multiplying by $n^2$ gives the entry of the table. By \eqref{eq:unifcrosshyp}, $\alpha_2/\alpha\ge\frac12$, so (c) gives $\vartheta\ge\alpha_2/\alpha\ge\frac12$. Thus the factor $\sqrt n(n/n_0)^{-\vartheta}$ is nonincreasing; $n^2c_2(n)$ and $\erfc(t_0(n)\sqrt{\vartheta/2})$ are decreasing.
\item \emph{Outer tail} $\eta_T\le|\eta|\le\frac34$: on the $j$-th cell, $\re\phi\le-n\,\mathrm{gap}_j$ (Proposition~\ref{prop:P2}) and $|\varepsilon|\le\frac{Y_A}n+c_2(n)$; the two sides give the factor $2$. Multiplying by $n^2$ gives the entry, and $\frac{d}{dn}\log(n^{\beta}e^{-n\,\mathrm{gap}_j})=\frac\beta n-\mathrm{gap}_j\le0$ for $n\ge n_0$ and $\beta\in\{\frac12,\frac32\}$ when $n_0\mathrm{gap}_j\ge\frac32$.
\item \emph{Minor arcs:} $|\mathcal I'_{\rm m}|/\mathfrak M\le2.01\cdot7n\sqrt{2\pi n\alpha}\,e^{-n\gamma_\ast+\lambda/(28n)}$ by Proposition~\ref{prop:minorP2} and \eqref{eq:minortriv}; $n^{7/2}e^{-n\gamma_\ast}$ is nonincreasing for $n\gamma_\ast\ge\frac72$.
\end{itemize}
Every bound in the table is thus an explicit function of $n$ with the fixed constants of the statement, nonincreasing on $[n_0,\infty)$, and the lower bound for the modulus of the leading term does not depend on $n$; this proves the lemma.
\end{proof}

\begin{proposition}[the crossing]\label{prop:crossing}
Let $n\ge1001$ and $d\equiv5\pmod7$ with $\lambda:=\lambda'_d\in[\hat c_-,\hat c_+]$ (see \eqref{eq:cpm}). Then $c_d:=c_d(\lambda/n)<0$.
\end{proposition}

\begin{proof}
On the major arc at $\zeta_7^h$ we have $q^7=e^{-v/n}$, so the factor $1-q^7-\frac\lambda n$ equals
\[
\varepsilon(v):=1-e^{-v/n}-\frac\lambda n=-\Big(e^{-v/n}-1+\frac vn\Big)-\frac{i\eta}n\qquad(v=\lambda-i\eta).
\]
By Taylor's formula with integral remainder, $|e^{-z}-1+z|=|z^2\int_0^1(1-s)e^{-sz}ds|\le\frac12|z|^2e^{|z|}$; with $z=v/n$, $|z|^2=(\lambda^2+\eta^2)/n^2$, this gives
\begin{equation}\label{eq:epswindow}
|\varepsilon(\lambda-i\eta)|\le\frac{|\eta|}n+\frac{\lambda^2+\eta^2}{2n^2}\,e^{\sqrt{\lambda^2+\eta^2}/n},
\end{equation}
and, on the real axis, $\varepsilon_0:=\varepsilon(\lambda)\in[-\frac{\lambda^2}{2n^2},0]$, $\varepsilon_k:=\varepsilon^{(k)}(\lambda)=(-1)^{k+1}e^{-\lambda/n}n^{-k}$ $(k\ge1)$. Hence, as in \eqref{eq:IhP2}, $c_d/\mathfrak M=\sum_h\zeta_7^{-5h}\sqrt{\mathsf a/2\pi}\int_{|\eta|\le3/4}e^{\phi}\,\Theta'_h\,\varepsilon\,d\eta+\mathcal I'_{\rm m}/\mathfrak M$, and on the minor arcs $|1-q^7-\frac\lambda n|\le1-\frac\lambda n+|q|^7<2$ since $0<\lambda/n<1$, so $|\mathcal I'_{\rm m}|/\mathfrak M\le2.01\,\mathcal J_{\rm m}$.

Fix a cell $[l_1,l_2]\subset[\hat c_-,\hat c_+]$ and let $\bar\eta_0$, $t_0(n)$ and $\eta_0(n)$ be as in Lemma~\ref{lem:unifcross}. Apply Lemma~\ref{lem:window2} on the window $|\eta|\le\eta_0(n)$, i.e.\ with $t_0=t_0(\lambda,n)\ge t_0(n)$, to $f(\eta)=\Theta'_h(\lambda-i\eta)\,\varepsilon(\lambda-i\eta)$, and sum over $h$. Since $\frac{d}{d\eta}=-i\frac{d}{dv}$, we have $f_1=-i(\Theta'_h\varepsilon)'$, $f_2=-(\Theta'_h\varepsilon)''$, and with $\mathcal S'^{(k)}:=\sum_h\zeta_7^{-5h}\Theta_h'^{(k)}(\lambda)$ (derivatives in $v$; these sums are real by the symmetry $h\leftrightarrow7-h$) we obtain
\begin{multline}\label{eq:cdexp}
\frac{c_d}{\mathfrak M}=-M_2\varepsilon_1\mathcal S'^{(1)}+\mathcal K\varepsilon_0\mathcal S'+\kappa_3M_4\big(\varepsilon_0\mathcal S'^{(1)}+\varepsilon_1\mathcal S'\big)\\
-\frac{M_2}2\big(\varepsilon_0\mathcal S'^{(2)}+\varepsilon_2\mathcal S'\big)+\mathcal R+\mathcal T_1+\mathcal T_2+\frac{\mathcal I'_{\rm m}}{\mathfrak M},
\end{multline}
where $\mathcal S'=\mathcal S'^{(0)}$, $\mathcal R$ collects the remainders of Lemma~\ref{lem:window2}, and $\mathcal T_1$, $\mathcal T_2$ are the contributions of $\eta_0(n)\le|\eta|\le\eta_T$ and $\eta_T\le|\eta|\le\frac34$. The first term is the leading one; it is negative, because $M_2>0$, $\varepsilon_1>0$ and $\mathcal S'^{(1)}\ge b_1\ge1.56$ on every cell (certified). It therefore suffices to show
\begin{multline}\label{eq:crosscrit}
n^2M_2\varepsilon_1\mathcal S'^{(1)}\ >\ n^2\Big(|\mathcal K\varepsilon_0\mathcal S'|+\big|\kappa_3M_4(\varepsilon_0\mathcal S'^{(1)}+\varepsilon_1\mathcal S')\big|+\tfrac{M_2}2\big|\varepsilon_0\mathcal S'^{(2)}+\varepsilon_2\mathcal S'\big|\\
+|\mathcal R|+|\mathcal T_1|+|\mathcal T_2|+\frac{|\mathcal I'_{\rm m}|}{\mathfrak M}\Big)
\end{multline}
for every $n\ge1001$ and every $\lambda$ in the cell. By Lemma~\ref{lem:unifcross}, it suffices to verify the hypotheses \eqref{eq:etabarhyp}, \eqref{eq:unifcrosspos} and \eqref{eq:unifcrosshyp} and the inequality between the bounds of Table~\ref{tab:unifcross} at $n=n_0=1001$. The program \texttt{cert\_r5.cpp} does this on $60$ cells covering $[\hat c_-,\hat c_+]$, in interval arithmetic: on each cell $\bar\eta_0$ is $5/\sqrt{n_0\mathcal G''_{\rm lo}}$ rounded up, $\mathsf m_3,\mathsf m_4,\mathsf m_5$ are computed on $W$, and the constants of \eqref{eq:unifconsts} are the enclosures of Lemma~\ref{lem:unifcross}(a) ($1/n\in[0,\frac1{1001}]$ inside $\Theta'_h$, $\mathsf E_h$ and its derivatives bounded at $n_0$). In the minor-arc bound the program encloses $2.01=201/100$ by interval division.
The binary64 value used for $\gamma_\ast$ is slightly smaller than $0.0569$,
which enlarges the upper bound at $n_0$. All cells pass. The hypotheses hold with $\max\bar\eta_0\le0.1635$, $\min\alpha_{\rm e}(n_0)\ge0.9262$, $\min b_1\ge1.56$, $\min\alpha_2/\alpha\ge0.9300$ and $\min_jn_0\mathrm{gap}_j\ge29.12$; the remaining hypothesis $n_0\gamma_\ast\ge\frac72$ of \eqref{eq:unifcrosshyp} follows directly from
$n_0\gamma_\ast=1001\cdot0.0569\ge56.9$ and is also checked in \texttt{check\_printed.cpp}. The largest ratio of the right-hand side of \eqref{eq:crosscrit} to its left-hand side is at most $0.0928$. Term by term (upper bounds for the largest value over the cells of the ratio to the leading term): $\mathcal R$ $0.0697$, $\kappa_3M_4(\dots)$ $0.0182$, $\mathcal K\varepsilon_0\mathcal S'$ $0.0040$, $\mathcal T_1$ $0.0010$, $\frac{M_2}2(\dots)$ $0.0002$, $\mathcal T_2$ and the minor arcs below $10^{-9}$. The scaled upper bounds for the $\kappa_3M_4$ and $\mathcal K\varepsilon_0$ corrections contain terms of order one. The other five scaled error bounds tend to zero; for $\mathcal T_1$ use $\vartheta\ge0.9300>1/2$. Runs of the program for $n\ge n_0$ with $n_0=10^4,10^5,10^6$ give the total ratios $\le0.0262$, $\le0.0225$, $\le0.0221$ (Remark~\ref{rem:certD}).
\end{proof}

\begin{corollary}[one sign change]\label{cor:onechange}
Let $n\ge1001$ and let $d_1<d_2<\dots<d_r$ be the integers $d\equiv5\pmod7$ with $\Lambda(n)<d\le\frac{21}2n^2$. Then there is an index $i_0\in\{1,\dots,r-1\}$ with $a_{d_i}(n)>0$ for $i\le i_0$, $a_{d_{i_0+1}}(n)\le0$, and $a_{d_i}(n)<0$ for $i\ge i_0+2$.
\end{corollary}

\begin{proof}
Note that $\lambda'_{d_i}=\lambda_{d_i}$ decreases strictly with $i$. By Proposition~\ref{prop:P1}, Lemma~\ref{lem:largelam} and Proposition~\ref{prop:P2}, $a_{d_i}>0$ if $\lambda_{d_i}\ge c_+$ and $a_{d_i}<0$ if $\lambda_{d_i}\le c_-$ (with $c_\pm$ as in \eqref{eq:cpm}). For $n\ge1001$ we have $21n+9\le n^2$ and $0.8/\log^2 n+7/n^2<1$, so $d_1\le\Lambda(n)+7\le n^2$. Thus we have $\mathsf D_{d_1}<\frac17<-\mathcal G'(\frac34)=0.694\ldots$, hence $\lambda_{d_1}>\frac34$ and $a_{d_1}>0$. Since $d_r>\frac{21}2n^2-7$, we have $\mathsf D_{d_r}>\frac32-\frac{1.04}{n^2}>-\mathcal G'(c_-)=0.931\ldots$, hence $\lambda_{d_r}<c_-$ and $a_{d_r}<0$. Let $i_0$ be the largest index with $a_{d_1},\dots,a_{d_{i_0}}>0$; then $1\le i_0\le r-1$ and $a_{d_{i_0+1}}\le0$, so $\lambda_{d_{i_0+1}}<c_+$, and therefore $\lambda_{d_i}<c_+$ for all $i>i_0$. We show $a_{d_i}<0$ for $i\ge i_0+2$ by induction on $i$, using $a_{d_{i-1}}\le0$ (for $i=i_0+2$ this is $a_{d_{i_0+1}}\le0$). If $\lambda_{d_i}\le c_-$, then $a_{d_i}<0$. Otherwise $\lambda_{d_i}\in(c_-,c_+)\subset[\hat c_-,\hat c_+]$ by \eqref{eq:cpm}, and Lemma~\ref{lem:r5identity} with $t=\lambda_{d_i}/n\in(0,1)$ and Proposition~\ref{prop:crossing} give $(1-t)a_{d_i}=a_{d_{i-1}}+c_{d_i}<0$.
\end{proof}

\begin{remark}\label{rem:zero}
The argument does not exclude $a_{d_{i_0+1}}(n)=0$: the continuous main sum has a simple zero at $\lambda_5$ (see \S\ref{ssec:position}), and whether the integer $a_{d_{i_0+1}}(n)$ is zero is not decided by the asymptotic analysis. Lemma~\ref{lem:r5identity} and Proposition~\ref{prop:crossing} only show that a zero, if it occurs, is isolated and is preceded by a positive coefficient. This does not affect Conjecture~\ref{conj:WK}(iii), whose inequalities are non-strict. For $4\le n\le1000$, where Theorem~B applies, the exact computation (program \texttt{exact7.cpp}, Remark~\ref{rem:computations}) shows that no zero occurs at the sign change: in the first half the only vanishing residue-$5$ coefficient is $a_{12}(n)=p_{12}=D_1=0$ (Corollary~\ref{cor:pos}(b)), and the last positive and the first negative residue-$5$ coefficients are at consecutive indices $d$ and $d+7$.
\end{remark}

\subsection{Proof of Theorem D and of the conjecture}\label{ssec:proofD}

\begin{proof}[\proofof{Theorem~D}]
Let $n\ge1001$ and $\Lambda(n)<d\le\frac{21}2n^2$, $\rho=d\bmod7$. By Lemma~\ref{lem:coverage}, $0<\lambda'_d\le\lambda_d\le\lambda^\sharp(n)$.
\begin{itemize}[nosep]
\item If $\lambda_d\ge100$, Lemma~\ref{lem:largelam} gives the bottom pattern \eqref{eq:bottom}, strictly.
\item If $\frac34\le\lambda_d\le100$, Proposition~\ref{prop:P1} gives \eqref{eq:bottom}, strictly.
\item If $\lambda_d<\frac34$, then $\lambda'_d<\frac34$, and for $\rho\ne5$ Proposition~\ref{prop:P2} gives $a_d(n)>0$ ($\rho=0$) resp.\ $a_d(n)<0$ ($\rho\in\{1,2,3,4,6\}$).
\end{itemize}
For $\rho=5$, Corollary~\ref{cor:onechange} gives the single sign change.
\end{proof}

\begin{proof}[\proofof{the Main Theorem}]
Theorem~B proves the assertion for $1\le n\le1000$, including the exceptions at $n=2,3$. Let $n\ge1001$. In the first half $d\le\frac{21}2n^2$, Theorem~C ($d\le\Lambda(n)$) and Theorem~D ($d>\Lambda(n)$) give $a_d(n)\ge0$ for $\rho=0$ and $a_d(n)\le0$ for $\rho\in\{1,2,3,4,6\}$; by palindromy \eqref{eq:palin}, which maps residues $0,1,3,4,6$ of the second half to residues $0,6,4,3,1$ of the first half, (i) and (ii) of Conjecture~\ref{conj:WK} hold. For (iii): in the first half, the residue-$5$ coefficients are $\ge0$ for $d\le\Lambda(n)$ (Theorem~C) and are positive below some $d^\ast$ and nonpositive from $d^\ast$ on in $(\Lambda(n),\frac{21}2n^2]$ (Theorem~D); in the second half they are the mirror images of the residue-$2$ coefficients of the first half, which are $\le0$. Hence $a_{7m+5}(n)$, $0\le m<3n^2$, is $\ge0$ up to some $m^\ast$ and $\le0$ afterwards. Taking $\alpha(n)=m^\ast/(3n^2)$ gives \textup{(iii)}; indices beyond the degree of $P_n$ have coefficient zero.
\end{proof}

\begin{remark}[certification]\label{rem:certD}
\sloppy The programs \texttt{cert\_phase1.cpp}, \texttt{cert\_minor2.cpp}, \texttt{cert\_major2.cpp} and \texttt{cert\_r5.cpp} (C++17, no external libraries; common headers \texttt{iv2.h}, \texttt{em\_common.h} and \texttt{p1\_common.h}) use interval arithmetic in IEEE-754 double precision \cite{MKC09}. The results of $+,-,\times,\div,\sqrt{\ }$ are correctly rounded by the IEEE-754 standard and are moved outward by one unit in the last place. Library functions used to choose a grid or a truncation index need no accuracy guarantee when coverage or the remainder is checked at the actual choice. The functions $\exp$, $\log$, $\sin$, $\cos$ and $\operatorname{atan}$ are evaluated as follows:
\begin{itemize}[nosep]
\item by exact argument reduction, with $\log2$ and $\pi/2$ split into a leading part with at most $31$ significant bits, whose integer multiples are exact, and an enclosed remainder;
\item by tables of $2^{j/256}$, $\log(1+\frac j{128})$, $\sin\frac j{64}$, $\cos\frac j{64}$ and $\operatorname{atan}\frac j{64}$, enclosed at start-up by Taylor series with explicit remainder bounds;
\item by Taylor polynomials of degree at most $11$, with remainders bounded explicitly by $10^{-27}$ or less.
\end{itemize}
These enclosures are built from the operations above and are wider than one unit in the last place: at the test points below their width is at most $232$ units in the last place of the value (for $\exp$ at normal results, and for $\sin$ and $\cos$ where their modulus is at least $10^{-3}$; near the zeros of $\sin$ and $\cos$ the width is at most $36\cdot2^{-52}$).
The function $\erfc$ is bounded by $\erfc(x)\le\frac2{\sqrt\pi}e^{-x^2}/(x+\sqrt{x^2+4/\pi})$ \cite[7.1.13]{AS}. The bounds use the actual binary grid points and cutoffs. The Cauchy radii specified by decimal literals in the programs likewise denote the corresponding binary64 numbers. Two kinds of grids are used. A \emph{covering grid}, for maxima and minima over a range, consists of cells with binary end points, neighbouring cells sharing an end point, so that the cells cover the range; their widths need not be equal. An integral $\int_0^1g(t)\,dt$ with the exact weights $1/N$ (the integrals $\mathcal G^{(k)}(v)=\int_0^1t^k\mathcal L^{(k)}(tv)\,dt$ that give $\mathcal G''$, $\mathcal G'''$ and the window bounds $\mathsf m_k$, and the integral in the bound for $\mathsf E_h$ of Proposition~\ref{prop:EMrep}) is bounded by $\frac1N\sum_j\sup_{B_j}|g|$, resp.\ enclosed by $\frac1N\sum_jg(B_j)$, where $B_j$ is an outward-rounded enclosure of the exact cell $[\frac jN,\frac{j+1}N]$; neighbouring boxes may overlap. The other integrals use the enclosed widths of their own cells (the tail integrals), or enclosed midpoints together with an explicit error bound or a convexity argument. We assume IEEE-754 binary64 arithmetic in round-to-nearest mode with gradual underflow, correct conversion of the decimal inputs and correct rounding of the formatted numerical output. Scaling by powers of $2$ is exact in the normal range when representable, and the final scaling in the exponential is widened outwards also for subnormal results. The programs are compiled without contraction of products and sums (\texttt{-ffp-contract=off}). An end point NaN would be dropped silently by the maxima and minima in the operations, and an infinite end point would make a bound useless; so the operations $+,-,\times,\div$, squaring and $\sqrt{\ }$ of \texttt{iv2.h} stop the program if an end point of their result is NaN, and report infinite end points in the raw operations, before the final outward rounding. In particular, a finite raw end point equal to the largest binary64 number can round out to infinity without incrementing this counter. An infinite or NaN end point of an operand always produces such a result (divisors and arguments of $\sqrt{\ }$ are tested directly). The count is printed at the end of every successful certificate run; it is $0$ in the runs of all four certificates, so no infinite or NaN end point entered these operations.

The enclosures of the five functions were tested against $70$-digit decimal values at $189\,000$ points (programs \texttt{test\_iv2.cpp} and \texttt{check\_iv2.py}), and none of the decimal values lies outside its enclosure. For the optional computations starting at $b>1001$, set $t(n)=\sqrt{25+2\log(n/1001)}$. Choose the initial width $e_b$ by rounding $t(b)/\sqrt{b\mathcal G''_{\rm lo}}$ upwards and take $\eta_0(n)=e_b\sqrt{b/n}\,t(n)/t(b)$ for $n\ge b$. In Lemma~\ref{lem:unifcross} use the moment defects at $t(b)$ and $\vartheta=b e_b^2\alpha_2/t(b)^2\ge\alpha_2/\alpha$. The same monotonicities apply since $t(n)^2=t(b)^2+2\log(n/b)$ and $t(b)\ge5$. The runs with $n_0=10^4$, $10^5$, $10^6$ quoted at the end of the proof of Proposition~\ref{prop:crossing} are a test of Lemma~\ref{lem:unifcross} and are not used in the proof. The program \texttt{cert\_r5.cpp} prints the aggregate bounds on the \texttt{CLAIMS} and \texttt{HYPOTHESES} lines to round-trip precision and the individual error ratios to fewer digits for \texttt{check\_printed.cpp} (Remark~\ref{rem:numerics}). It tests \eqref{eq:etabarhyp} and \eqref{eq:unifcrosspos} using cell bounds and their extrema and prints their extreme values.

The exact computation of Theorem~B for $n\le1000$ (program \texttt{exact7.cpp}) uses multi-limb two's complement integers with $\ell$ limbs, which are exact modulo $2^{64\ell}$. The program stores degrees through $H=\lfloor21N^2/2\rfloor$ for the final cutoff $N$. After each $n$ it checks the top eight bits for $d\le\lfloor21n^2/2\rfloor$, giving $|a_d(n)|\le2^{64\ell-8}$ there and hence everywhere by \eqref{eq:palin}. Starting with $P_0=1$, sign extension preserves the coefficients when $\ell$ increases. Each of the next six factors at most doubles their maximum modulus, so all intermediate values have modulus at most $2^{64\ell-2}<2^{64\ell-1}$. This proves exactness by induction. Discarded higher degrees cannot feed lower ones. The computation needs $3.8$\,GB of memory.

The computations were repeated from the supplied source files
in a fresh working directory, without using any archived
numerical outputs or checkpoints. The programs were compiled
with GNU C++~15.2.0 and GNU C~15.2.0, with Python~3.14.4
for the Python computations. The complete reproduction,
including the optional computations, took approximately
$85$ minutes. The exact computation through $n=1000$
took approximately $47.5$ minutes.

After completion, the regenerated outputs were compared
with the archived outputs using SHA-256 digests.
Of the $28$ comparisons, $23$ were byte-for-byte identical,
four agreed after normalisation of execution times or
directory paths, and one agreed after combining the
standard output and standard error streams.
In particular, all seven certificate logs and the complete
exact computation through $n=1000$ agreed byte for byte.
The reproduction and comparison procedures are described
in the supplementary material~\cite{Sup}.

The arXiv source includes the supplementary material as ancillary files. To reproduce the computations from scratch, run
\texttt{python3 reproduce.py full} from the root directory
of the supplementary archive. The driver requires no
archived numerical results.
\end{remark}

\subsection{The position of the sign change}\label{ssec:position}

The proof of Theorem~D also locates the sign change of residue~$5$, up to a constant factor close to $1$.

\begin{remark}[position of the sign change]\label{rem:position}
Let $n\ge1001$, and let $d_1<\dots<d_r$ and $i_0=i_0(n)$ be as in Corollary~\ref{cor:onechange}; thus $d_{i_0}$ is the last positive and $d_{i_0+1}=d_{i_0}+7$ the first nonpositive residue-$5$ coefficient above $\Lambda(n)$. Then
\begin{equation}\label{eq:position}
0.2945<\frac{d_{i_0}}{21n^2}<\frac{d_{i_0+1}}{21n^2}<0.3107 .
\end{equation}
Indeed, the proof of Corollary~\ref{cor:onechange} gives $\lambda_{d_{i_0}}>c_-$ and $\lambda_{d_{i_0+1}}<c_+$, with $c_\pm$ as in \eqref{eq:cpm}. Since $-\mathcal G'$ is decreasing (Lemma~\ref{lem:Gfun}(b)), $\mathcal G'(\lambda_d)=-\mathsf D_d$, and $\mathsf D_d=\frac d{7n^2}-\frac1{28n^2}$ for $d\equiv5\pmod7$, this means
\[
d_{i_0+1}>7n^2\bigl(-\mathcal G'(c_+)\bigr)+\tfrac14,\qquad d_{i_0}<7n^2\bigl(-\mathcal G'(c_-)\bigr)+\tfrac14 .
\]
With $d_{i_0+1}=d_{i_0}+7$ this gives $\frac{d_{i_0}}{21n^2}>\frac{-\mathcal G'(c_+)}3-\frac9{28n^2}$ and $\frac{d_{i_0+1}}{21n^2}<\frac{-\mathcal G'(c_-)}3+\frac{29}{84n^2}$, and \eqref{eq:position} follows from $-\mathcal G'(c_+)\ge0.88355$ and $-\mathcal G'(c_-)\le0.93200$ (certified, Remark~\ref{rem:numerics}): $\frac{0.88355}3-\frac9{28\cdot1001^2}>0.2945$ and $\frac{0.93200}3+\frac{29}{84\cdot1001^2}<0.3107$. (The index $i_0$ itself counts the residue-$5$ integers above $\Lambda(n)$, so $i_0\approx(d_{i_0}-\Lambda(n))/7$ is of order $0.9\,n^2$.) For $8\le n\le1000$ the exact computation of Theorem~B (Remark~\ref{rem:computations}) shows that \eqref{eq:position} also holds for the last positive and the first negative residue-$5$ coefficients, which are at consecutive indices (Remark~\ref{rem:zero}); for $4\le n\le7$ only the upper bound for the first negative degree fails (for $n=4$ they are $a_{103}(4)$ and $a_{110}(4)$, and $\frac{110}{21\cdot16}=0.327\ldots$).
\end{remark}

Wang and Krattenthaler \cite[Conjecture~11.5]{WK} observed numerically that
$\alpha(n)$ appears to approach $0.302$. We now prove the limiting formula
suggested by the saddle-point calculation in \cite[p.~99]{W25}.

\begin{theorem}[limiting position of the sign change]\label{thm:position}
Let $d_+=d_{i_0(n)}$ be as in Remark~\ref{rem:position}. Write
$S(\lambda)=\mathcal S'_5(\lambda)$ and let $\lambda_5$ be its unique zero in
$[c_-,c_+]$. Put $s_\ast=e^{-\lambda_5}$. Then
\[
 \frac{d_+}{21n^2}=\alpha+O(n^{-1}),\qquad
 \alpha(n)=\alpha+O(n^{-1})
\]
for every admissible threshold in Conjecture~\ref{conj:WK}\textup{(iii)}, where
\begin{equation}\label{eq:alphaWK}
 \alpha=\frac13\int_0^1 u\,
 \frac{s_\ast^u-7s_\ast^{7u}+6s_\ast^{8u}}
 {(1-s_\ast^u)(1-s_\ast^{7u})}\,du
 =0.3021361469\ldots .
\end{equation}
\end{theorem}

\begin{proof}
Put $g=-\mathcal G'$ and $J=[\hat c_-,\hat c_+]$.
Here $S=\sum_h\zeta_7^{-5h}e^{\mathsf C_h}$ is independent of $n$.
The finite sum $\sum_h\zeta_7^{-5h}\Theta'_h$ used in \eqref{eq:cdexp}
depends on $n$. The interval calculations
of \texttt{position\_check.cpp} give $S(c_-)<0<S(c_+)$ and
$\frac{d}{d\lambda}S(\lambda)\ge1.58$ on $[c_-,c_+]$.
Thus $\lambda_5$ exists, is interior and is simple. The same calculation gives
$\lambda_5=0.49606081089\ldots$, $s_\ast=0.6089246106\ldots$ and
$g(\lambda_5)/3=0.3021361469\ldots$.

For $d\equiv5\pmod7$ with $\lambda=\lambda_d\in J$ we first show uniformly that
\begin{equation}\label{eq:position-uniform}
 \frac{a_d(n)}{\mathfrak M}=S(\lambda)+O(n^{-1}).
\end{equation}
On the rectangle $\re v\in J$, $|\im v|\le3/4$, Proposition~\ref{prop:EMrep}
gives $\Theta'_h(v)=e^{\mathsf C_h(v)}+O(n^{-1})$. The same bounds hold
on a slightly larger closed rectangle in $\re v>0$, $|\im v|<2\pi/7$.
Cauchy's inequalities therefore bound the first two derivatives uniformly.
Since $\min_J\mathcal G''>0$ and $\mathcal G^{(4)}$ is bounded on the rectangle,
we can fix $0<\delta<3/4$ with $\mathsf a_{\rm eff}\ge\mathsf a/2$ for the
window $|\eta|\le\delta$. In Lemma~\ref{lem:window} take
$t_0=\delta\sqrt{\mathsf a}$ and $f(\eta)=\Theta'_h(\lambda-i\eta)$.
As $\mathsf a\asymp n$ and $\mathsf k_3=O(n)$, \eqref{eq:windowclaim} and
\eqref{eq:Kbounds} give $\mathcal K=1+O(n^{-1})$ and $\mathcal V=O(n^{-1})$.

For $\delta\le|\eta|\le3/4$ the triangle inequality for
$\sum_{j=0}^6 e^{-jt(\lambda-i\eta)}$ is strict for every $0<t\le1$,
since $e^{it\eta}\ne1$. Integration and compactness give a uniform positive
lower bound for $\mathcal G(\lambda)-\re\mathcal G(\lambda-i\eta)$.
This leaves an exponentially small normalized tail. The minor arcs are
exponentially small by Proposition~\ref{prop:minorP2} and \eqref{eq:minortriv}.
Summing \eqref{eq:IhP2} now gives \eqref{eq:position-uniform}.

Put $d_0=d_++7$, $\lambda_+=\lambda_{d_+}$ and $\lambda_0=\lambda_{d_0}$.
Remark~\ref{rem:position} and \eqref{eq:Dd} give
\[
 \lambda_+>c_-,\qquad \lambda_0<c_+,\qquad
 g(\lambda_0)-g(\lambda_+)=1/n^2.
\]
In fact both saddles lie in $J$ for every $n\ge1001$.
For $0\le y\le0.526$, the probabilities $p_j=e^{-jy}/\sum_{k=0}^6e^{-ky}$
of Lemma~\ref{lem:Gfun}(b) give
\[
 \mathcal L''(y)=\sum_{i<j}p_ip_j(i-j)^2
 \ge p_0p_1\ge e^{-0.526}/49>1/98 .
\]
Thus $-g'(x)=\mathcal G''(x)>1/294$ on $J\subset[0,0.526]$.
Both $c_--\hat c_-$ and $\hat c_+-c_+$ exceed $0.0049$ by the rounding
in \eqref{eq:cpm}. Hence each of $g(\hat c_-)-g(c_-)$ and
$g(c_+)-g(\hat c_+)$ exceeds $0.0049/294>1/n^2$.
The preceding inequalities therefore imply
$\hat c_-<\lambda_0<\lambda_+<\hat c_+$ and
$\lambda_+-\lambda_0<294/n^2$.
As $\mathfrak M>0$, the signs $a_{d_+}(n)>0$ and $a_{d_0}(n)\le0$ give
$S(\lambda_+)\ge-C/n$ and $S(\lambda_0)\le C/n$ for some fixed $C>0$.
Their difference is $O(n^{-2})$ by boundedness of the derivative of $S$ on $J$.
Hence both values are $O(n^{-1})$. Every accumulation point of either saddle
is a zero of $S$ in $[c_-,c_+]$, hence equals $\lambda_5$. Simplicity now gives
$\lambda_+=\lambda_5+O(n^{-1})$, and \eqref{eq:Dd} yields
\[
 \frac{d_+}{21n^2}=\frac{g(\lambda_+)}3+\frac1{84n^2}
 =\frac{g(\lambda_5)}3+O(n^{-1}).
\]
Writing $d_+=7m_++5$, we have $a_{d_++14}(n)<0$ for large $n$ by
Remark~\ref{rem:position} and Corollary~\ref{cor:onechange}.
Thus $m_+\le3\alpha(n)n^2<m_++2$, so $\alpha(n)$ differs from
$d_+/(21n^2)$ by $O(n^{-2})$ even if $a_{d_0}(n)=0$.

Finally put
\[
 F(x)=\frac{\sum_{j=0}^6 jx^j}{\sum_{j=0}^6 x^j}
 =\frac{x-7x^7+6x^8}{(1-x)(1-x^7)}\quad(0<x<1),\qquad F(1)=3 .
\]
Since $-\mathcal L'(y)=F(e^{-y})$, differentiation under the integral gives
$g(\lambda_5)=\int_0^1u F(s_\ast^u)\,du$, proving \eqref{eq:alphaWK}.
\end{proof}

To compare with \cite[p.~99]{W25}, put $s=e^{-\lambda}$ for real $\lambda>0$.
For $\theta=2\pi hj/7$ with $1\le h\le6$ and $1\le j\le3$,
\[
 \arg\frac{1-e^{i\theta}}{1-se^{i\theta}}
 =-\arctan\left(\frac{1-s}{1+s}\cot\frac{\theta}{2}\right),
\]
since the numerator after rationalization has real part
$(1+s)(1-\cos\theta)>0$ and imaginary part $-(1-s)\sin\theta$.
Pairing $j$ with $7-j$ in $\mathsf C_h$ multiplies this argument by
$(7-2j)/7$ in the phase. Pairing $h$ with $7-h$ in $S$ then gives
the real cosine sum for residue~$5$ in Wang's calculation.
Use its exact root $s_\ast$ near $0.6089$ in the following limit.
Set $r=s_\ast^{1/(7n)}$, $f(u)=uF(s_\ast^u)$ and
$R_N=N^{-1}\sum_{k=1}^N f(k/N)$. Then
\[
 \frac{7}{18(7n)^2}
 \left(\sum_{k=1}^{7n}kF(r^k)-\sum_{k=1}^{n}7kF(r^{7k})\right)
 =\frac7{18}\left(R_{7n}-\frac17R_n\right)
 \longrightarrow \alpha .
\]
Indeed $f$ is continuous at zero by $F(1)=3$, so both Riemann sums tend
to $\int_0^1f(u)\,du=3\alpha$. Theorem~\ref{thm:position} identifies the
resulting limit with the limiting normalized degree of the actual sign change.
For $n=100,500,1000$ the exact computation gives normalized last positive
degrees $0.302257$, $0.302162$, $0.302149$, respectively (rounded).

\section{Remarks}\label{sec:remarks}

\begin{remark}[rigour of the numerical constants]\label{rem:numerics}
The principal numerical bounds in \S\S\ref{sec:I} and~\ref{sec:II} were evaluated in interval arithmetic~\cite{MKC09}, by the program \texttt{sec67\_cert.cpp}. It works in IEEE double precision, rounds the result of every operation outward by one unit in the last place, and evaluates $\exp$, $\log$, $\sin$ and $\erf$ by power series with explicit bounds for the tails (for $\erf$ the series with positive terms \cite[7.1.6]{AS}), without using library implementations of these four functions. This covers $F'(0)$, $\lambda_0$, $\kappa$ (including the value $\kappa(27)$ of Lemma~\ref{lem:gauss}), $\Es$, the three parts of $\rho_1(b;m)$ and $\rho_0(G;10^4)$, the constants $k_G$, $\Sigma_Y$, and the margins of Proposition~\ref{prop:margins}. The tables give the resulting certified bounds, rounded in the safe direction. Independently, the values $F'(0)$, $\kappa(X_{10^4})$, $\rho_1(b;10^4)$, $\rho_0(G;10^4)$ and $k_G$ are certified a second time in \emph{decimal interval arithmetic}: decimal arithmetic with $60$ significant digits and directed rounding, $\pi$ enclosed with error $10^{-105}$, $\sin$ and $\erf$ by Taylor series with explicit remainders (program \texttt{certify\_C.py}, which uses the same arithmetic for the bounds discussed below in \S\ref{sec:C}, see below). An independent implementation of the same formulas in \texttt{long double} (\texttt{sec67\_check.cpp}, Remark~\ref{rem:computations}) gives numerical cross-checks at selected arguments. In the C++ logs the decimal displays of interval endpoints are diagnostic. The comparisons use the internal enclosures before formatting.

The margins in \S\S\ref{sec:I}--\ref{sec:II} are large: $\rho_1(b;10^4)\le0.194$ against $1$, and margins above $e^{59}$. Within the same bounds, Proposition~\ref{prop:analytic} already holds from $m=7797$ on: \texttt{sec67\_cert.cpp} checks the hypotheses of Proposition~\ref{prop:master}(b) at $N=7797$ and certifies $\rho_1(b;7797)\le0.9999984<1$, and Lemma~\ref{lem:mono}(b) gives $\rho_1(b;m)<1$ for every $m\ge7797$ (for $m=7796$ the bound exceeds $1$). Proposition~\ref{prop:margins} would allow a much smaller threshold than $K=5000$; we have not optimised these thresholds.

The following quantities in \S\ref{sec:C} were evaluated by the program \texttt{certify\_C.py}, in the same decimal interval arithmetic~\cite{MKC09}. This covers $K$, $\beta$, $C_U$, the bounds for $C_c$ and $C_G$, the comparisons of Lemmas~\ref{lem:Ulow} and~\ref{lem:Glow} with the exact integers (the logarithm of an integer is enclosed from its leading $150$ bits), the values $\Gamma_c(420,5883)$, $\Gamma_c(420,8822)$, $\Gamma_G(420,8822)$, $h_c(1370)$, $h_G(1370)$, the large-$n$ bound on $\bar x$, and the crossover point $1370$ of Lemma~\ref{lem:Lambda}. The quoted values are certified bounds, rounded in the safe direction. The checks of the derivative constants and the two upper bounds on $\bar x$ at $n=420$ are in \texttt{check\_printed.cpp}. The \texttt{long double} calculations in \texttt{thmC\_check.cpp} are numerical cross-checks only.

In \S\ref{sec:C} the smallest margin is $\Gamma_c(420,8822)\ge0.133$. With $n=413$ instead of $420$ the corresponding value is in $[-0.0064,-0.0063]$. We chose $420$ as a sufficient starting point and carried the exact computation of Proposition~\ref{prop:band2} through $n=419$.

\emph{Printed numbers in \S\S\ref{sec:C} and~\ref{sec:D}.} A number in an inequality ($x\le c$, $x\ge c$, and the entries of Tables~\ref{tab:P1} and~\ref{tab:P2}) is a certified bound, rounded in the safe direction. A number followed by $\ldots$ gives the leading digits of the value. Numbers called approximate, numerical or rounded, such as the values \eqref{eq:Sinf}, are rounded to nearest. The main certificates compute their enclosures before formatting the reported results. Table~\ref{tab:majcoef} and \eqref{eq:cpm} specify binary64 inputs. The program \texttt{check\_printed.cpp} compares the bounds and digits specified in its source with enclosures. It does not parse the manuscript. It recomputes the constants of \S\ref{sec:C} in the interval arithmetic of \texttt{iv2.h} (Remark~\ref{rem:certD}), recomputes the data of Lemmas~\ref{lem:Ulow} and~\ref{lem:Glow} from exact integers, with interval logarithms, recomputes the constants of Lemmas~\ref{lem:chipsi} and~\ref{lem:G07}, of Proposition~\ref{prop:P2} and of Corollary~\ref{cor:onechange}, checks the numerical estimates in the proof of Lemma~\ref{lem:largelam} at the extreme values named there (with $\erfc$ enclosed by its positive power series \cite[7.1.6]{AS}), checks the inequalities \eqref{eq:cpm} in exact integer arithmetic, and compares the numbers that come from the certificate runs (Tables~\ref{tab:P1} and~\ref{tab:P2}, Propositions~\ref{prop:P1}, \ref{prop:minorP2}, \ref{prop:P2} and~\ref{prop:crossing}) with the logs of these runs, allowing for the rounding of the printed output. All selected checks pass. The three optional crossing ratios are checked in \texttt{n0} mode and skipped in \texttt{full} mode. The program \texttt{position\_check.cpp} checks the numerical bounds of Remark~\ref{rem:position} and Theorem~\ref{thm:position} using \texttt{iv2.h} and the switch degrees in \texttt{logs/exact7.log}. For $4\le n\le7$ it tests that the pair fails \eqref{eq:position}. To see which bound fails, the four pairs in order are $(103,110)$, $(159,166)$, $(229,236)$ and $(313,320)$. In each pair $(p,q)$ one has $2945\cdot21n^2<10^4p<3107\cdot21n^2<10^4q$.
\end{remark}

\begin{remark}[computations]\label{rem:computations}\sloppy
The following computations were carried out with exact integer arithmetic.
\begin{itemize}[nosep]
\item \emph{Identities.} Lemma~\ref{lem:R} and \eqref{eq:bR} were checked exactly up to $Q^{10^5}$, with $R_a$ computed from the triple product \eqref{eq:JTP}, and Lemma~\ref{lem:ram} up to $Q^{2\cdot10^4}$ (Method~2 of Lemma~\ref{lem:comp} against Method~1). The dissection $P_\infty=A-qB-q^2C+q^5D$ was checked against the product $\prod_{7\nmid k}(1-q^k)$ up to $q^{840}$ (Proposition~\ref{prop:init} for $n=120$). The identities \eqref{eq:thetaprod} used in the proof of Lemma~\ref{lem:ram} were checked exactly up to $Q^{1500}$, and Ramanujan's identity \eqref{eq:ram7} up to $q^{1500}$ (\texttt{lemma32\_check.cpp}).
\item \emph{Lemmas~\ref{lem:comp} and~\ref{lem:compR}.} Method~1 in \texttt{big7.c} ($M=10^6$) and in \texttt{sec67\_check.cpp} ($M=10^5$) confirms $b_m\le0$ on $[4,M]$, $U_m\le0$ on $[0,M]$, positivity and monotonicity of $A,B,C$ on $[0,M]$ and of $D$ on $[2,M]$. The C++ run checks all of Corollary~\ref{cor:pos}, lists the zeros of $b_m$ in $[4,M]$ as $4,7,9$, and checks Lemma~\ref{lem:compR}(a). Method~2 agrees coefficientwise with Method~1 for $m\le2\cdot10^4$ (\texttt{sec67\_check.cpp}). The program \texttt{tcheck.c} evaluates the products for $m\le3\cdot10^4$ and confirms the signs of $b_m$ and $U_m$ there.
\item \emph{Independent C++ check for Theorem~A.} The self-contained program \texttt{sec67\_check.cpp} (no external libraries; fixed-width $512$-bit integers) recomputes, for $M=10^4$ and in a few seconds, everything \S\S\ref{sec:I}--\ref{sec:II} need from the computer: Lemma~\ref{lem:comp} for $4\le m\le10^4$ by both methods, the statements of Corollary~\ref{cor:pos}, and Lemma~\ref{lem:compR}; it also checks Lemmas~\ref{lem:R} and~\ref{lem:ram}, \eqref{eq:bR}, and Propositions~\ref{prop:init} and~\ref{prop:band} for $n\le120$. It also evaluates the analytic constants in \texttt{long double}, compares the bounds of Lemmas~\ref{lem:LB} and~\ref{lem:UB} with the exact coefficients (for instance $\log(G_{10^4}/L_G(10^4))\in[0.07,0.16]$ for $G=A,B,C,D$), and tests Lemmas~\ref{lem:transf}, \ref{lem:gauss} and~\ref{lem:minor} numerically at sample points.
\item \emph{Small $n$.} The program \texttt{exact7.cpp} computes the first half of $P_n$ incrementally in $n$ ($P_{n}=P_{n-1}\prod_{7(n-1)<k\le7n,\,7\nmid k}(1-q^k)$), in multi-limb two's complement integer arithmetic with an overflow guard (Remark~\ref{rem:certD}), and counts first-half sign violations and checks that no positive residue-$5$ term follows a negative one in that half for every $n\le1000$; the computation is documented in Remark~\ref{rem:certD}. Earlier, the first halves of the polynomials $P_n$ were computed directly from the product, in multi-limb C arithmetic, for $n\le250$ (\texttt{borwein7.c}); the first-half summaries agree as specified in the proof of Theorem~B. The band formula of Proposition~\ref{prop:band} was checked against the direct expansion of $P_n$ for all $n\le120$ and all $7n<d\le14n+1$ (\texttt{sec67\_check.cpp}).
\item \emph{\S\ref{sec:C}.} The coefficients $p_d$, $d\le7\cdot20000+6$, were computed by Method~1 in Python and independently in \texttt{thmC\_check.cpp} ($768$-bit integers). For Lemmas~\ref{lem:Ulow} ($100\le J<2\cdot10^4$) and~\ref{lem:Glow} ($10\le N<10^4$), the C++ floating-point estimates give the same minimisers as the interval comparisons of \texttt{certify\_C.py}. Both implementations give the same exceptional positions in Proposition~\ref{prop:band2} and check its formula against the direct expansion of $P_n$ for $n\le40$.
\item \emph{Direct check of Theorem~C.} As an independent test of the whole argument, \texttt{thmC\_check.cpp} expands $P_n$ directly (multiplying out the $6n$ factors, truncated at degree $\Lambda(n)$) for $n=420,700,1370,1500,2000,3000$, with $\Lambda(n)=8822,14702,28783,33655,55388,112321$. No coefficient with $d\le\Lambda(n)$ violates \eqref{eq:bottom}.
\end{itemize}

\emph{Integer sizes for these runs.}
For $t>0$ the logarithms of the generating functions for ordinary and distinct partitions at $e^{-t}$ are at most $\pi^2/(6t)$ and $\pi^2/(12t)$, respectively. Indeed the first is $\sum_{j\ge1}1/(j(e^{jt}-1))$, and the second is at most $\int_0^\infty\log(1+e^{-tx})\,dx$, evaluated by expanding the logarithm. Optimising the coefficient bounds gives
\[
 p(d)\le e^{\pi\sqrt{2d/3}},\qquad p_{\rm distinct}(d)\le e^{\pi\sqrt{d/3}} .
\]
Thus $\log_2 p(T)<371,524,1171,3703$ for $T=10000,20002,100000,1000001$, respectively (use $\pi<22/7$, $\log 2>0.693$). In Method~1, including the recurrence and the theta checks, each sum has fewer than $2^{13}$ signed partition terms by the quadratic exponents. The subsequent block sums and comparisons use fewer than $32\cdot 2^{20}$ such sums. For $W_2$ there are at most two successive differences of stride sums, each stride sum of length $<2^{14}$. Thus even allowing for the addition before halving and the final coefficient comparisons, $2^{46}p(T)$ bounds the absolute values of intermediate integers. The corresponding signed widths are $512$, at least $640$, $1280$ and $3840$ bits.

Partial reciprocal products in Method~2 have nonnegative coefficients bounded by the completed coefficients, each at most $2p(m)$ by \eqref{eq:ABCD} and \eqref{eq:Rprod}. For the separate $640$-bit run of \texttt{tcheck.c}, Lemma~\ref{lem:UB} applied to $B+C$ and $A+R_5$ bounds even the sum of all four components through $m=30000$ by $2e^{2\pi\sqrt{30000/7}}<2^{597}$, independently of Lemma~\ref{lem:comp}.

For direct products the distinct-part bound applies at every intermediate step. At degrees up to $1681,55388,112321$ it is below $2^{108},2^{617},2^{878}$, respectively. In \texttt{borwein7.c} the elementary bound $2^f$ after $f$ factors suffices with $\lfloor f/64\rfloor+2$ active limbs. For \texttt{lemma32\_check.cpp}, the distinct-factor products through degree $1500$ are bounded by $2^{102}$. Before division by $x_j$ the numerator $(Q^7;Q^7)_\infty x_i$ has coefficients of absolute value at most one by \eqref{eq:JTP}. For either denominator progression, the sum of $-\log(1-e^{-kt})$ is at most its first term plus the integral with spacing $7$. Thus all partial divisions are bounded coefficientwise through degree $1500$ by
\[
 1501\, e^{1500t+\pi^2/(21t)}(1-e^{-t})^{-2}<2^{102}\qquad(t=1/50),
\]
which leaves ample room in signed $128$-bit arithmetic.
\end{remark}

\begin{remark}[the failures at $n=2,3$]\label{rem:failures}
By \eqref{eq:ellsum}, $a_d(n)=\sum_\ell w_\ell(d-7n\ell)$, where only $\ell\le1$ contributes for $d\le14n+1$, and only $\ell\le2$ for $d\le21n+2$.

Consider residue $6$ and $h=d-7n-1\in\{26,33\}$, i.e.\ $d=7n+27$ or $d=7n+34$, and assume $n\ge2$ if $h=26$ and $n\ge3$ if $h=33$. Then $d\le21n+2$, so only $\ell\le2$ contributes. (Without this restriction the reduction below fails: for $n=1$ and $d=34$ the terms $\ell=3,4$ contribute as well, and $a_{34}(1)=0$ while $w_2(20)=-1$.) There $p_d=0$, $S_6(h)=0$ and $S(h)\in\{U_3,U_4\}=\{0\}$ (Lemma~\ref{lem:block}). These are the only zeros of $U$ beyond $m=1$, and they come from $b_3=+1$ (see \eqref{eq:bvalues}). Hence $a_d(n)=w_2(d-14n)$ at these positions, with $w_2(e)=0$ for $e<0$. One computes
\begin{equation}\label{eq:w2vals}
w_2(6)=-1,\qquad w_2(13)=+1 .
\end{equation}
The value $w_2(13)=+1$ in \eqref{eq:w2vals} gives the counterexamples
\[
a_{41}(2)=w_2(13)=+1\quad(h=26),\qquad a_{55}(3)=w_2(13)=+1\quad(h=33).
\]
For the next value of $n$, the same two positions pick up $w_2(6)=-1$ instead, which has the correct sign: $a_{48}(3)=-1$ (for $h=26$) and $a_{62}(4)=-1$ (for $h=33$). The position $h=26$ lies in the band for $n\ge4$, and $h=33$ for $n\ge5$; there $a_d(n)=0$, by Proposition~\ref{prop:band}. The mirror images give $a_{43}(2)$ and $a_{134}(3)$. Proposition~\ref{prop:band2} shows that no further failure of this kind occurs in the second band for $n\ge4$.
\end{remark}

\begin{remark}[the constant $\frac45$]\label{rem:constant}
For large $n$ the binding condition is $\Gamma_c>0$. Its main part compares the gain $2\sqrt\nu(\sqrt{N_1}-\sqrt{N_2})\approx\pi n/\sqrt d$ with the loss $\frac74\log d$: the factor $N_2'$ (that is, $z^{-2}$) comes from $x^2$ in Lemma~\ref{lem:tail}, and $J^{-3/4}$ from the size of $U_J$. With $d=c\,n^2/(\log n)^2$ the gain is $\frac{\pi}{\sqrt c}\log n$ and the loss is $\frac72\log n-\frac72\log\log n+O(1)$. So the method works for every $c<(\pi/3.5)^2=4\pi^2/49=0.8056\ldots$ once $n$ is large, and our choice $c=\frac45$ is admissible for all $n$ only thanks to the term $\frac72\log\log n$. A bound for $w_2$ in the cancelling classes that exploits the cancellation in $W_2$ (as $b$ exploits the cancellation in $P_\infty$) would replace $\frac74$ by $\frac54$ and allow $c<(\pi/2.5)^2\approx1.58$. Going beyond $d\asymp n^2/(\log n)^2$ requires a different method: there all $\ell$ up to about $d^{1/2}e^{-\pi n/\sqrt d}$ contribute, and the saddle-point analysis of Wang and Krattenthaler~\cite{WK}, with six dominant neighbourhoods of the primitive $7$th roots of unity, takes over; this is done in \S\ref{sec:D}. The exact data show that the term $\ell=1$ alone determines the sign much further than our bound. At $n=250$, in residue $6$, the relative error $|a_d(n)-w_1(d-7n)|/|a_d(n)|$ is about $0.003$ at $d=10002\approx40n$ and about $0.30$ at $d=25003\approx100n$ (exact computation).
\end{remark}

\begin{remark}[programs]\raggedright
All programs used in the paper are collected in the supplementary archive~\cite{Sup}:
\begin{itemize}[nosep]
\item \texttt{borwein7.c} (first halves of $P_n$, $n\le250$), \texttt{big7.c} (Method~1), \texttt{tcheck.c} (Method~2);
\item \texttt{sec67\_cert.cpp} (interval arithmetic for \S\S\ref{sec:I}--\ref{sec:II}) and \texttt{sec67\_check.cpp} (exact computations for \S\S\ref{sec:dissection}--\ref{sec:II}: the identities, Methods~1 and~2, Lemmas~\ref{lem:comp} and~\ref{lem:compR}, the band formula; \texttt{long double} cross-checks);
\item \texttt{lemma32\_check.cpp} (the identities \eqref{eq:ram7} and \eqref{eq:thetaprod});
\item \texttt{ia.py} and \texttt{certify\_C.py} (decimal interval arithmetic for \S\S\ref{sec:I}, \ref{sec:II} and~\ref{sec:C}, Remark~\ref{rem:numerics});
\item \texttt{exact\_pd.py} (Method~1 to $d=140006$), \texttt{band2\_exact.py} (Proposition~\ref{prop:band2}) and \texttt{thmC\_check.cpp} (all computational inputs of \S\ref{sec:C}, and the direct expansions);
\item \texttt{cert\_phase1.cpp}, \texttt{cert\_minor2.cpp}, \texttt{cert\_major2.cpp}, \texttt{cert\_r5.cpp} (the certificates of \S\ref{sec:D}, Remark~\ref{rem:certD}), with the common headers \texttt{iv2.h} (interval arithmetic and rigorous elementary functions), \texttt{em\_common.h} and \texttt{p1\_common.h};
\item \texttt{exact7.cpp} (Theorem~B for $n\le1000$);
\item \texttt{check\_printed.cpp} (the printed bounds of \S\S\ref{sec:C}--\ref{sec:D} against certified enclosures, Remark~\ref{rem:numerics}) and \texttt{position\_check.cpp} (Remark~\ref{rem:position}, Theorem~\ref{thm:position});
\item \texttt{test\_iv2.cpp} and \texttt{check\_iv2.py} (the test of the elementary functions of \texttt{iv2.h} against $70$-digit values, Remark~\ref{rem:certD}).
\end{itemize}
\end{remark}

\medskip

{\itshape
Saint Petersburg University, 7/9 Universitetskaya nab., St. Petersburg, 199034 Russia.
\par}

\medskip

\noindent
Research is supported by PJSC "Gazprom Neft", agr. \# $\Gamma\Pi$H-26/03000/00502/P.

\medskip

\noindent
\textbf{Use of AI tools.}
Several AI models were used in the preparation of this manuscript. On September 29, 2026, we provided Claude Opus 5.5 with our notes on modulo 5 case we were working on before, a web link to \cite{W25} and asked it to find further results. On October 7, 2026, we became aware of \cite{Ma}, so we decided to research the modulo 7 case, Conjecture 11.5 of \cite{WK}. For each stage, we stated a goal that we considered realistic, so Sections 3-8, 9 and 10 were treated separately.  At each stage, that AI model was used to propose arguments,
derive estimates and develop proofs of intermediate results.

The proof was essentially completed on October 23, 2026. During November and December, we checked the proof on our own, and then asked Claude Fable 5.2 (Extra-Max) and ChatGPT Astra 6.3 (Extra High) to review the manuscript. This review led to several corrections in the manuscript, with no changes to the overall proof strategy. 

The programs were developed with the assistance of the same AI models. The computations were independently repeated on
our local machine, and the results were compared with those
obtained in the respective cloud environments of Claude and
ChatGPT. Remark~\ref{rem:certD} describes the computations
performed.


\begin{thebibliography}{99}
\bibitem{And95} G.~E.~Andrews, \emph{On a conjecture of Peter Borwein}, J.\ Symbolic Comput.\ \textbf{20} (1995), 487--501.
\bibitem{W22} C.~Wang, \emph{An analytic proof of the Borwein conjecture}, Adv.\ Math.\ \textbf{394} (2022), Paper No.~108028.
\bibitem{WK} C.~Wang, C.~Krattenthaler, \emph{An asymptotic approach to Borwein-type sign pattern theorems}, preprint, arXiv:2201.12415 (2022).
\bibitem{BD} A.~Berkovich, A.~Dhar, \emph{New Borwein-type conjectures}, Exp.\ Math.\ \textbf{35} (2026), no.~2, 349--352, \doi{10.1080/10586458.2025.2471935}; arXiv:2407.13788.
\bibitem{Ma} Y.~Ma, \emph{A proof of the Third and Cubic Borwein conjectures}, preprint, arXiv:2610.01156v2 (2026).
\bibitem{W25} C.~Wang, \emph{Analytic aspects of Borwein-type sign pattern problems}, Dissertation, Universit\"at Wien, 2025.
\bibitem{Ber} B.~C.~Berndt, \emph{Ramanujan's Notebooks, Part III}, Springer, New York, 1991.
\bibitem{HR18} G.~H.~Hardy, S.~Ramanujan, \emph{Asymptotic formulae in combinatory analysis}, Proc.\ London Math.\ Soc.\ (2) \textbf{17} (1918), 75--115.
\bibitem{And} G.~E.~Andrews, \emph{The Theory of Partitions}, Addison--Wesley, Reading, MA, 1976.
\bibitem{Gar} F.~G.~Garvan, \emph{A simple proof of Watson's partition congruences for powers of $7$}, J.\ Austral.\ Math.\ Soc.\ Ser.\ A \textbf{36} (1984), 316--334.
\bibitem{Wat} G.~N.~Watson, \emph{Theorems stated by Ramanujan (VII): Theorems on continued fractions}, J.\ London Math.\ Soc.\ \textbf{4} (1929), 39--48.
\bibitem{Coo06} S.~Cooper, \emph{The quintuple product identity}, Int.\ J.\ Number Theory \textbf{2} (2006), no.~1, 115--161.
\bibitem{Mac} I.~G.~Macdonald, \emph{Symmetric Functions and Hall Polynomials}, 2nd ed., Oxford University Press, Oxford, 1995.
\bibitem{Mei} G.~Meinardus, \emph{Asymptotische Aussagen \"uber Partitionen}, Math.\ Z.\ \textbf{59} (1954), 388--398.
\bibitem{SS03} E.~M.~Stein, R.~Shakarchi, \emph{Fourier Analysis: An Introduction}, Princeton University Press, Princeton, NJ, 2003.
\bibitem{Apo} T.~M.~Apostol, \emph{Modular Functions and Dirichlet Series in Number Theory}, 2nd ed., Grad.\ Texts in Math.\ \textbf{41}, Springer, New York, 1990.
\bibitem{FS09} P.~Flajolet, R.~Sedgewick, \emph{Analytic Combinatorics}, Cambridge University Press, Cambridge, 2009.
\bibitem{Ran} R.~A.~Rankin, \emph{The difference between consecutive prime numbers}, J.\ London Math.\ Soc.\ \textbf{13} (1938), 242--247.
\bibitem{Apo76} T.~M.~Apostol, \emph{Introduction to Analytic Number Theory}, Undergrad.\ Texts Math., Springer, New York, 1976.
\bibitem{Apo99} T.~M.~Apostol, \emph{An elementary view of Euler's summation formula}, Amer.\ Math.\ Monthly \textbf{106} (1999), 409--418.
\bibitem{SS03c} E.~M.~Stein, R.~Shakarchi, \emph{Complex Analysis}, Princeton University Press, Princeton, NJ, 2003.
\bibitem{Kat} Y.~Katznelson, \emph{An Introduction to Harmonic Analysis}, 3rd ed., Cambridge University Press, Cambridge, 2004.
\bibitem{Zyg} A.~Zygmund, \emph{Trigonometric Series}, Vol.~I, 3rd ed., Cambridge University Press, Cambridge, 2002.
\bibitem{NP06} C.~P.~Niculescu, L.-E.~Persson, \emph{Convex Functions and Their Applications}, CMS Books Math., Springer, New York, 2006.
\bibitem{Sup} A.~Dorokhin, \emph{Programs and data for ``The modulus-7 Borwein conjecture''}, supplementary material to this paper (archive \texttt{borwein7\_supplement\_v22}), 2026.
\bibitem{AS} M.~Abramowitz, I.~A.~Stegun (eds.), \emph{Handbook of Mathematical Functions}, National Bureau of Standards, Washington, DC, 1964.
\bibitem{MKC09} R.~E.~Moore, R.~B.~Kearfott, M.~J.~Cloud, \emph{Introduction to Interval Analysis}, SIAM, Philadelphia, 2009.
\bibitem{RS78} B.~Richmond, G.~Szekeres, \emph{The Taylor coefficients of certain infinite products}, Acta Sci.\ Math.\ (Szeged) \textbf{40} (1978), 347--369.
\bibitem{SZ23} M.~J.~Schlosser, N.~H.~Zhou, \emph{On the infinite Borwein product raised to a positive real power}, Ramanujan J.\ \textbf{61} (2023), 515--543, \doi{10.1007/s11139-021-00519-3}.
\bibitem{HL} B.~He, L.~Li, \emph{Some conjectures of Schlosser and Zhou on sign patterns of the coefficients of infinite products}, preprint, arXiv:2509.10023.
\bibitem{Pad} J.~S.~Padhi, \emph{Sign patterns of real powers of infinite products: resolution of four conjectures of Schlosser and Zhou}, preprint, arXiv:2609.22324 (2026).
\bibitem{Ler98} M.~Lerma, \emph{An extremal majorant for the logarithm and its applications}, Ph.D.\ dissertation, University of Texas at Austin, 1998.
\bibitem{LV99} X.-J.~Li, J.~D.~Vaaler, \emph{Some trigonometric extremal functions and the Erd\H{o}s--Tur\'an type inequalities}, Indiana Univ.\ Math.\ J.\ \textbf{48} (1999), 183--236, \doi{10.1512/iumj.1999.48.1508}.
\bibitem{AJL11} C.~Alfes, M.~Jameson, R.~J.~Lemke Oliver, \emph{Proof of the Alder--Andrews conjecture}, Proc.\ Amer.\ Math.\ Soc.\ \textbf{139} (2011), 63--78.
\bibitem{Odl88} A.~M.~Odlyzko, \emph{Differences of the partition function}, Acta Arith.\ \textbf{49} (1988), 237--254, \doi{10.4064/aa-49-3-237-254}.
\bibitem{BFG} W.~Bridges, J.~Franke, T.~Garnowski, \emph{Asymptotics for the twisted eta-product and applications to sign changes in partitions}, Res.\ Math.\ Sci.\ \textbf{9} (2022), no.~4, \doi{10.1007/s40687-022-00355-x}.
\bibitem{Yan04} Y.~Yang, \emph{Transformation formulas for generalized Dedekind eta functions}, Bull.\ London Math.\ Soc.\ \textbf{36} (2004), 671--682, \doi{10.1112/S0024609304003510}.
\bibitem{Vaa85} J.~D.~Vaaler, \emph{Some extremal functions in Fourier analysis}, Bull.\ Amer.\ Math.\ Soc.\ (N.S.) \textbf{12} (1985), 183--216, \doi{10.1090/S0273-0979-1985-15349-2}.
\bibitem{CV10} E.~Carneiro, J.~D.~Vaaler, \emph{Some extremal functions in Fourier analysis.~II}, Trans.\ Amer.\ Math.\ Soc.\ \textbf{362} (2010), 5803--5843, \doi{10.1090/S0002-9947-2010-04886-X}.
\end{thebibliography}
\end{document}